\documentclass[11pt,twoside]{article}
\usepackage[T1]{fontenc}
\usepackage{lmodern,amsmath,amssymb,amsthm,mathtools}
\usepackage[margin=1.12in,headheight=14pt]{geometry}
\usepackage{fancyhdr}
\usepackage{needspace}
\usepackage{xcolor}
\usepackage[colorlinks=true,linkcolor=blue,citecolor=blue,
            urlcolor=blue,filecolor=blue,linktoc=all,bookmarksdepth=3,bookmarksnumbered=true]{hyperref}
\makeatletter
\let\rh@tocpart\l@part
\renewcommand*{\l@part}[2]{\Needspace{7\baselineskip}\rh@tocpart{#1}{#2}}
\newcommand*{\l@references}[2]{\rh@tocpart{#1}{#2}}
\providecommand*{\toclevel@references}{0}
\renewcommand\part{%
  \if@noskipsec\leavevmode\fi
  \par\nobreak\addvspace{2.5ex}\nobreak
  \@afterindentfalse\secdef\@part\@spart}
\long\def\@part[#1]#2{%
  \def\@currentlabelname{#1}%
  \ifnum\c@secnumdepth>\m@ne
    \LinkTargetOff\refstepcounter{part}\LinkTargetOn
  \fi
  {\parindent\z@\raggedright\interlinepenalty\@M\normalfont
    \ifnum\c@secnumdepth>\m@ne
      \Large\bfseries\leavevmode\MakeLinkTarget{part}%
      \addcontentsline{toc}{part}{\thepart\hspace{1em}#1}%
      \partname\nobreakspace\thepart\quad
    \else
      \leavevmode\MakeLinkTarget[part]{}%
      \addcontentsline{toc}{part}{#1}%
    \fi
    \Large\bfseries #2\markboth{}{}\par}%
  \nobreak\vskip 1ex\@afterheading}
\renewcommand*{\l@subsection}{\@dottedtocline{2}{1.5em}{3.4em}}
\renewcommand*{\l@subsubsection}{\@dottedtocline{3}{4.9em}{4.2em}}
\makeatother
\newtheorem{theorem}{Theorem}[section]
\newtheorem{proposition}[theorem]{Proposition}
\newtheorem{lemma}[theorem]{Lemma}
\newcommand{\sectionopening}[1]{#1\par\smallskip}
\newcommand{\proofstep}[1]{\par\smallskip\noindent\textit{#1.}\enspace}
\newcommand{\papertitle}{On the Extended Riemann Hypothesis for Totally Real and CM Fields}
\newcommand{\paperauthor}{Baiying Liu}
\title{\papertitle}
\author{\paperauthor}
\date{}
\hypersetup{pdftitle={\papertitle},pdfauthor={\paperauthor}}
\newtheorem{corollary}[theorem]{Corollary}
\newcommand{\N}{\operatorname{N}}
\newcommand{\ord}{\operatorname{ord}}
\newcommand{\Rea}{\operatorname{Re}}
\newcommand{\Q}{\mathbb Q}
\newcommand{\C}{\mathbb C}

\newcommand{\one}{\mathbf 1}
\allowdisplaybreaks[1]
\begin{document}
\maketitle
\thispagestyle{plain}
\begin{abstract}
We prove the Extended Riemann Hypothesis for the Dedekind zeta function
of every totally real or CM field. We compare upper and lower
covolume bounds on the same automorphic family over an auxiliary
CM field. The comparison gives a one-sided bound for a centered
prime remainder.

Artin formalism gives zero- and pole-freeness off the critical
line in the open strip for Artin factors with a totally real or
CM splitting field. For a finite-order Hecke character over a
totally real or CM field, we characterize when the cyclic
extension cut out by the character is itself totally real or CM.
This gives the Riemann hypothesis for the characters satisfying that condition and
for their imaginary norm twists. Over \(\Q\), the Dirichlet theorem
and the norm-shift identity give the Riemann hypothesis for every continuous unitary
Hecke character. We also obtain a critical-line result for unitary
Weil representations with finite projective image under conditions
on their determinant and splitting field.
By cyclic automorphic induction, we obtain cuspidal standard
\(L\)-functions satisfying the Riemann hypothesis in every rank over every totally real
or CM base field.
\end{abstract}
\tableofcontents

\section{Introduction}\label{sec:introduction}

\sectionopening{We compare upper and lower covolume estimates on
one automorphic family over an auxiliary CM field for each sufficiently
large integer \(x\). Section~\ref{sec:inputs} identifies the comparison
results used in the proof. The comparison gives the
prime remainder estimate used to prove Theorem~\ref{thm:dedekind}.}

The corresponding lattice comparison for the Riemann zeta function
is described in \cite[Sections~2.7 and~5]{Classical}.

Write \(\mathcal S=\{s\in\C:0<\Rea s<1\}\).
A CM field is a totally imaginary quadratic extension of a totally real
field. For a CM field \(F\), let \(F^+\) denote its maximal totally real
subfield. For any number field \(F\) and \(t\in\mathbb R\), put
\(\nu_{F,t}=|\cdot|_{\mathbb A_F}^{-it}\). We write \(L\) for the
\(L\)-function with the factors at infinity omitted. The functional equation relates the completed
\(L\)-function at \(s\) to that of the dual at \(1-s\).

\begin{theorem}[Dedekind zeta functions]\label{thm:dedekind}
If \(F\) is totally real or CM, every zero of \(\zeta_F\) in
\(\mathcal S\) has real part \(1/2\).
\end{theorem}

\begin{theorem}[Artin factors and finite-order Hecke characters]
\label{thm:artin-main}
\begin{enumerate}
\item[(a)] If \(L/F\) is finite Galois and \(L\) is totally real
or CM, then \(L_F(s,\rho)\) has neither a zero nor a pole off
the critical line in \(\mathcal S\) for every finite-dimensional
complex representation \(\rho\) of \(\operatorname{Gal}(L/F)\).
Over \(\Q\) this includes every continuous finite-dimensional
representation of \(G_\Q\) with finite image in which the image of
complex conjugation is central.

\item[(b)] Let \(L/F\) be the cyclic extension cut out by a
finite-order Hecke character \(\eta\). For \(F\) totally real,
\(L\) is totally real or CM if and only if the signs \(\eta_v(-1)\) agree at all real places.
This includes odd-order characters and ray class characters whose
modulus has no real places.

For \(F\) CM, \(L\) is CM if and only if
\[
 \eta=\eta^+\circ N_{F/F^+},
\]
where \(\eta^+\) is a finite-order Hecke character of \(F^+\) with
trivial real signs. This includes every odd-order \(\eta\) invariant
under complex conjugation. For each of the characters in (b) meeting
the corresponding criterion, the conclusion of (a) holds for
\(L_F(s,\eta\nu_{F,t})\) for every \(t\in\mathbb R\).

\item[(c)] Let \(K_0\) be the splitting field of \(X^3-4X+2\)
and let \(\sigma\) be the standard representation of
\(\operatorname{Gal}(K_0/\Q)\simeq S_3\). Every Dirichlet twist
\(L(s,\sigma\otimes\chi)\) is entire and all its zeros in
\(\mathcal S\) have real part \(1/2\).
\end{enumerate}
\end{theorem}

\begin{theorem}[Unitary Hecke characters and unitary Weil representations]
\label{thm:unitary-Q}
\begin{enumerate}
\item[(a)] Every continuous unitary Hecke character \(\omega\) of \(\Q\) has
\[
 \omega=\widetilde\chi\,\nu_{\Q,t},\qquad L_\Q(s,\omega)=L(s-it,\chi),
\]
where \(\chi\) is a primitive Dirichlet character, \(\widetilde\chi\)
its idelic character, and \(t\in\mathbb R\). A pole occurs exactly
when \(\chi\) is trivial, and is then simple at \(1+it\).
Every zero in \(\mathcal S\) has real part \(1/2\), by
\cite[Theorem~1.1]{Dirichlet}.

\item[(b)] Let \(F\) be a number field and \(r:W_F\to U(n)\),
\(n\ge1\), a continuous representation with finite projective image.
If \(\det r=\eta\nu_{F,t}\) as a Hecke character, with \(\eta\) of
finite order and \(t\in\mathbb R\), then \(r_0=r\otimes\nu_{F,-t/n}\)
has finite image.
If the finite Galois extension cut out by \(r_0\) is totally real
or CM, then \(L_F(s,r)\) has neither a zero nor a pole off the
critical line in \(\mathcal S\).
Over \(\Q\), the determinant condition is automatic, and the field
condition is equivalent to \(r(c)\) commuting with the image of \(r\),
where \(c\) is any Weil-group lift of complex conjugation.
The same analytic conclusion holds for finite direct sums of blocks
that satisfy these hypotheses, with independent norm shifts.
\end{enumerate}
\end{theorem}

\begin{theorem}[Cuspidal standard \(L\)-functions by cyclic induction]
\label{thm:cyclic-cuspidal}
Let \(F\) be totally real or CM, let \(E/F\) be cyclic of degree \(n\),
and let \(\eta\) be a nontrivial
finite-order Hecke character of \(E\) with \(n\) distinct Galois conjugates.
If the cyclic extension cut out by \(\eta\) is totally real or CM, then
\(\pi=\operatorname{AI}_{E/F}(\eta)\) is a unitary cuspidal representation
of \(\mathrm{GL}_n(\mathbb A_F)\), and every zero of its standard
\(L\)-function in \(\mathcal S\) has real part \(1/2\).
For every such \(F\) and every \(n\ge 1\) there is such a pair \((E,\eta)\)
with \(\eta\) of order two.
\end{theorem}

Corollary~\ref{cor:artin-standard} gives the critical-line conclusion
in arbitrary rank over these base fields for cuspidal standard
\(L\)-functions with Artin parameters whose splitting fields are
totally real or CM, and for the indicated Hecke twists.

\paragraph{Scope of the Hecke results.}
For a finite-order character \(\eta\) of \(F\), the field that enters the
proof is the cyclic extension \(L/F\) cut out by \(\eta\).
Writing \(G=\operatorname{Gal}(L/F)\), we have
\[
 \zeta_L(s)=\prod_{\lambda\in\widehat G}L_F(s,\lambda).
\]
Every factor is holomorphic in \(\mathcal S\), so a zero of any
factor in the strip is a zero of \(\zeta_L\). Theorem~\ref{thm:dedekind}
therefore gives the critical line when \(L\) is totally real or CM.

A totally real or CM base \(F\) can have cyclic extensions outside
these two classes. Over a totally real \(F\), mixed real signs give
both real and nonreal embeddings of \(L\). Such characters have
even order. Over a CM field an odd-order character is covered
by the field criterion exactly when it is invariant under complex
conjugation. The full norm-pullback condition in
Theorem~\ref{thm:artin-main}(b) applies in both parities.

For a character \(\eta\) already covered, the identity
\[
 L_F(s,\eta\nu_{F,t})=L_F(s-it,\eta)
\]
preserves the real parts of the zeros. The finite-order field
condition is automatic over \(\Q\), which has only one real place.
Every continuous unitary Hecke character of \(\Q\) has the form
\(\widetilde\chi\nu_{\Q,t}\) of Theorem~\ref{thm:unitary-Q}(a). Over a general totally real field, the
imaginary exponents at the real places can differ. Over a CM
field, characters can also have angular dependence at the complex
places. Those archimedean components remain outside the norm-shift
argument.

\paragraph{A nonabelian example.}
The splitting field \(K_0\) in Theorem~\ref{thm:artin-main}(c) is a
totally real \(S_3\)-extension. Section~\ref{sec:dedekind-proof}
shows that \(K_0A\) is totally real or CM for every finite abelian
extension \(A/\Q\), so Theorem~\ref{thm:dedekind} applies to each
\(\zeta_{K_0A}\). Taking \(A\) to be cut out by a Dirichlet character
gives the field needed for the corresponding twist of \(\sigma\).

\paragraph{The covolume argument.}

\sectionopening{We summarize the comparison behind
Theorem~\ref{thm:dedekind}. The notation is given in
Section~\ref{sec:notation}.}

Pass from \(F\) to the fixed Galois field \(K\) of
Section~\ref{sec:cm-aux-fields}. For each sufficiently large
integer \(x\), Lemma~\ref{lem:one-scale-d} supplies the nonempty
set \(\mathcal G_x\) of admissible primes. Choose
\[
 d\in\mathcal G_x\subseteq[x/2,x],\qquad
 E=K\Q(\zeta_M,\sqrt{-d}),\qquad \chi=\chi_{-d}.
\]
Corollary~\ref{cor:cm-one-prime-covolumes} applies both comparisons
over this \(E\), with the same lift-level class pairing. The
threshold and constants are uniform in \(d\in\mathcal G_x\).

Let \(V=p_{\rm good}T_{\rm full}\), let \(D=\dim V\), and let
\(y\) be the independent \(n\)-tuple selected from the images
\(p_{\rm good}\rho(g)\Pi(S_0)\) of the restricted source. Theorem~\ref{thm:marked-cm-same-family}
gives, for this same tuple,
\[
 \begin{gathered}
 D>0,\qquad (1-4b^{-2})D\le n\le D,\\
 \mathrm{Cov}(y)\le n(A-m\mathcal R_\chi+L),\qquad
 \mathrm{Ind}(y)\le DI_0,\\
 D(A-3L)\le\mathrm{Cov}(y)+2\mathrm{Ind}(y).
 \end{gathered}
\]
The upper comparison uses the normalized first and mixed moments
and the integral estimates for theta derivatives. The lower
comparison uses the signed period identities, the first-order
trace on the original lattice, and the product formula for the
Gram determinant of the completed basis.
At each coefficient embedding \(\iota\), the same twist
\(\xi_\iota\) serves both signed norm tests, the terminal pairing,
and both coefficient clearings at \(\iota,\bar\iota\).
The archimedean upper bound uses the reference lift \(\Theta_1\).
The deep terminal evaluation uses the principal-level dual tests.

Since \(n\le D\) and \(A,L\ge0\), subtraction gives
\[
 nm\mathcal R_\chi
 \le (n-D)A+(n+3D)L+2DI_0 \le D(4L+2I_0).
\]
The Frobenius identities in Section~\ref{sec:cm-host-sums}
and the estimates for the chosen quadratic character turn this
into the one-sided bound
\[
 R_{\zeta_K}(x)\le C_{K,\varepsilon}x^{-1/2+\varepsilon}
 \qquad(\varepsilon>0,\ x\ \text{sufficiently large}).
\]
The Mellin criterion of Section~\ref{sec:mellin} excludes
zeros to the right of \(1/2\). The functional equation and
the descent of Section~\ref{sec:descent} give the conclusion for \(F\).

\paragraph{Outline for Theorem~\ref{thm:artin-main}.}
In Section~\ref{sec:artin}, the \hyperref[proof:artin-a]{proof of part~(a)}
forms the virtual character of Artin orders
at a point \(s_0\in\mathcal S\) off the critical line. For any cyclic
subgroup \(C\le\operatorname{Gal}(L/F)\), the coefficients of its
restriction to \(C\) are nonnegative by holomorphy of the Hecke factors.
Their sum is \(\ord_{s_0}\zeta_L=0\) by Theorem~\ref{thm:dedekind}.
Thus every cyclic restriction vanishes.
The \hyperref[proof:artin-b]{proof of part~(b)} reads complex
conjugation from real signs by reciprocity and uses norm compatibility
for the CM criterion. The \hyperref[proof:artin-c]{proof of part~(c)}
applies the Artin assertion to the compositum from
Section~\ref{sec:dedekind-proof} and induces the standard representation
from a cubic character.

\paragraph{Outline for Theorem~\ref{thm:unitary-Q}.}
In Section~\ref{sec:norm}, the \hyperref[proof:unitary-a]{proof of part~(a)}
identifies the idelic class group of \(\Q\) with
\(\mathbb R_{>0}\times\widehat{\mathbb Z}^{\,\times}\). The two factors
give the imaginary norm power and the Dirichlet character.
The identity \(L_\Q(s,\omega)=L(s-it,\chi)\) then gives the critical-line
assertion by the Dirichlet input.
The \hyperref[proof:unitary-b]{proof of part~(b)} removes the scalar
norm factor of the determinant. The resulting representation has finite
image because \(U(n)\to PU(n)\times U(1)\) has kernel \(\mu_n\).
If its splitting field is totally real or CM, Theorem~\ref{thm:artin-main}(a)
applies. The finite Euler factors give the translation \(s\mapsto s-it/n\).

\paragraph{Structure of the paper.}
Sections~\ref{sec:notation} and~\ref{sec:proof-outlines} give the
notation and proof outlines. Part~\ref{part:host} selects the
quadratic prime and constructs the auxiliary CM fields and levels.
Part~\ref{part:jets} proves the local derivative estimates and derives
the upper covolume and logarithmic index bounds using the moments proved in
Part~\ref{part:transport}. Part~\ref{part:regular} supplies
the finite-order twist and the integral trace comparison.
Part~\ref{part:lower} proves the period identities and the two
height estimates for the lower bound. Part~\ref{part:transport}
checks the dyadic changes of coordinates and applies both bounds
to the same family at the selected prime. Part~\ref{part:analytic}
deduces the zero theorems and gives the consequences for Artin,
Hecke, and Weil \(L\)-functions, and for standard \(L\)-functions
obtained by cyclic automorphic induction.

The first version of this paper was submitted to Hexagon on November 29, 2026~\cite{HexagonGRH}.

\paragraph{Acknowledgment.}
A \href{https://github.com/liubaiying101/riemann-hypothesis-totally-real-CM}{companion Lean 4 development}
formalizes the Dedekind-zeta conclusions of Theorem~\ref{thm:dedekind}
relative to two Brumer--Stark results from the literature.
At odd primes, the Lean development uses the Fitting-ideal
formula of Dasgupta--Kakde
(\href{https://doi.org/10.4007/annals.2023.197.1.5}{Theorem~1.3, equation~(6)}).
The written proof uses \'etale special-value formulas.

OpenAI Codex (GPT 6.2 Sol, Astra, Medium-Ultra) and Anthropic Claude (Opus 5.5 Medium) assisted with drafting, checking references, reasoning, and auditing. The author would like to thank Gergely Harcos for helpful comments and suggestions.

\section{Notation and preliminaries}\label{sec:notation}

\sectionopening{In this section, we collect the notation by subject in the order of the proof. The cited sections give the definitions of the indexed local quantities and specify the places, ranks, and coefficient rings used in each calculation.}

\subsection{Prime remainders, fields, and growth parameters}

\sectionopening{In this subsection, we record the conventions of Sections~\ref{sec:center}--\ref{sec:cm-aux-fields}, which fix the arithmetic data for the comparisons.}

\begin{description}
\item[\(F,H,K_{\rm in},K\).] \(F\) is the field in the theorem,
\(H\) is a field used in a prime-sum calculation, and \(K_{\rm in}\)
and \(K\) are the Galois closure and its fixed enlargement.
In local CM calculations \(F=E^+\).
\item[\(q_0,d,k_0,\chi\).] The fixed progression modulus is \(q_0\),
and \(d\equiv q_0/2-1\bmod q_0\) is the prime selected for \(x\).
Put \(k_0=\Q(\sqrt{-d})\) and \(\chi=\chi_{-d}\).
The set \(\mathcal G_x\) consists of the primes satisfying
Lemma~\ref{lem:one-scale-d} with its fixed constants.
\item[\(E_0,E,E^+,c\).] \(E_0=k_0\Q(\zeta_M)\),
\(E=KE_0\), and \(E^+\) is the maximal real subfield.
On \(E\) the involution \(c\) and the bar both denote complex
conjugation. We write \(\mathfrak d_{E/\Q}\) for the absolute
different and \(\operatorname{rd}(E)\) for the root discriminant.
\item[\(J,G,\pi,C,\Phi,T_0\).] \(J=\operatorname{Gal}(E/\Q)\),
\(G=\operatorname{Gal}(K/\Q)\), and \(\pi:J\to G\) is restriction.
Inflate the quadratic character of \(k_0/\Q\) to \(J\).
Then
\[
 \begin{gathered}
 C=\ker\chi,\qquad \Phi=\ker(\pi|_C),\qquad
 T_0\subseteq(\pi|_C)^{-1}(\pi(c)),\\
 f=|C|=[E:\Q]/2,\qquad u=|\Phi|,\qquad v=|T_0|,\qquad N=f/u=[K:\Q].
 \end{gathered}
\]
\item[\(x,x_1,a,b,B,m,r,k_X,t\).] \(x\) and \(x_1\) are the
short and long cutoffs, \(a=xb\), and \(B=\log b\).
The chain has length \(m\asymp x^{1/2}\), principal rank
\(r\asymp x^5\), source rank \(k_X=r+1-m\), and \(t=5r\).
The growth parameter is \(\delta\), so
\(\log x_1\asymp x^{\delta/6}\) and \(B\asymp x^\delta\).
The weights \(\kappa_\tau\) are indexed by the chosen CM embeddings.
\[
 (\kappa_1,\kappa_2)=(b,a/x_1),\qquad
 \kappa_\tau=
 \begin{cases}\kappa_1,&\tau\in T_0,\\
 \kappa_2,&\tau\in C\setminus T_0.\end{cases}
\]
\item[\(a_P,\psi_H,R_P,S_{H,d}\).] \(a_P(n)\) is the
\(n\)-th coefficient of \(-P'/P\), and
\(\psi_H(y)=\sum_{n\le y}a_{\zeta_H}(n)\).
With \(h=-\ord_1P\) and the centering constant \(c_P\) of
\eqref{eq:center},
\[
 R_P(y)=\sum_n a_P(n)(n^{-1}-y^{-1})_+-h\log y-c_P,
 \qquad u_+=\max(u,0).
\]
Here \(L_{H,d}(s)=L_H(s,\chi\circ\N_{H/\Q})\),
\(R_H^\chi=R_{\zeta_H/L_{H,d}}\), and
\(S_{H,d}=R_{\zeta_H}-R_H^\chi\).
\end{description}

\subsection{Levels, local coordinates, and automorphic spaces}

\sectionopening{In this subsection, we collect the notation used in the theta construction and its transport in Parts~\ref{part:jets} and~\ref{part:transport}.}

\begin{description}
\item[\(M,M_{\rm lev},N_{\rm lev},\pi_M,\pi_N\).]
\(M\) is the cyclotomic conductor, \(M_{\rm lev}=p_0p_1\)
is the product of the two old split primes. The auxiliary prime
\(N_{\rm lev}\) splits completely in \(E\) and is used for the
restriction at the last stage of the upper lifts.
The generators \(\pi_M,\pi_N\) specify the chosen halves. \(Q(\xi)\) is the new twist ideal,
with \(q_\xi=\N Q(\xi)\). The old higher principal level in the
deep comparison is denoted by \(\mathfrak b\).
\item[\(j_0,\mathfrak A,\mathbf a,\delta_{\rm W}\).]
\(j_0=-1/\sqrt{-d}\) is the rational skew element,
\(\mathfrak A\) is the polarized trace ideal and
\(\mathbf a\) generates it at the finite places.
The finite trace pairing uses the scalar
\(\delta_{\rm W}=j_0\mathbf a\bar{\mathbf a}\).
For the dyadic correction
\[
 \mathfrak d_{E/\Q}=(\delta_0)\mathfrak b_2,\qquad
 C_2=\N\mathfrak b_2 .
\]
\item[\(p,\ell,w,\iota,\bar\iota\).]
\(p,\ell\) are rational primes, \(w\) is a finite place,
and \(\iota\) and \(\bar\iota\) are paired coefficient embeddings.
Valuations and lengths above \(p\) are normalized by
\(v_p(p)=1\) and \(\operatorname{len}_p(\mathcal O/p\mathcal O)=1\).
For the induced place of an embedding \(\tau\), write
\(\lambda_w(\tau)=\tau^{-1}w\). The symbol \(\N\) denotes
an absolute ideal or residue norm, and \((\,\cdot\,)^*\)
is the Hermitian adjoint in the specified pairing.
\item[\(q_2,Q_{\rm lev},\Lambda_w,r_p\).]
\(Q_{\rm lev}=q_2^2\) is the progression modulus used to choose
the split levels. At an exceptional coefficient prime, \(\Lambda_w\)
selects one member of each relevant conjugate pair of induced
places. For unramified \(p\) inert in \(k_0\) put
\(r_p=\lceil\log_p m\rceil\); at an exceptional prime it is also
the index of the restoring Hecke operator.
See Sections~\ref{sec:level-selection} and~\ref{sec:cm-hecke-cycles}.
\item[\(X_0,S_0,T_{\rm full},V\).]
\(X_0\) is the definite source and \(S_0\) its subspace
defined by the terminal scalar averages. \(T_{\rm full}\)
is the target of the Poincar\'e operator \(\Pi\), and
\(V=p_{\rm good}T_{\rm full}\) is the good summand.
The finite group acting on the old residue types and its
action are written \(G,\rho\) in the span calculation.
The positive dimensions \(d_X,D\) refer to \(X_0,V\).
\item[\(Y_j,W_j,L_\xi,\Theta_\xi\).]
The \(Y_j\) are the spaces along the lower chain, and
the \(W_j\) are the rank-\(r\) spaces used for the
single-lift comparisons. \(L_\xi\) is the composed lift
and \(\Theta_\xi=L_\xi|_V\); \(\xi=1\) is the reference twist.
The scalar and algebraic realizations and the parabolic
and principal class measures are specified in
Section~\ref{sec:covolume} and Part~\ref{part:lower}.
\end{description}

\subsection{Valuations, cocycles, and measured comparisons}

\sectionopening{In this subsection, we record the quantities that enter the upper and lower covolume bounds of Section~\ref{sec:cm-comparison}.}

\begin{description}
\item[\(J(\kappa),S(Y,\tau),G_p,A\).]
\(J(\kappa)=\log(\kappa!)+\kappa\log(M_{\rm lev}/\Omega_E)\).
\(S(Y,\tau)\) is the sum over prime powers with weights evaluated at
\(s_e\tau\), as in \eqref{eq:cm-valuation-sum}.
The quantity \(G_p\) is the corresponding valuation in the upper comparison.
The common term is
\[
 A=mk_X\sum_{\tau\in C}
     \bigl(J(\kappa_\tau)-S(\kappa_\tau,\tau)\bigr).
\]
The centered prime expression \(\mathcal R_\chi\) is
defined in \eqref{eq:cm-centered}.
\item[\(e_\ell,\beta_\ell,J_*\).]
At a coefficient embedding \(\iota\) above \(\ell\),
\(e_\ell\) bounds \(v_\iota(R_{p,\epsilon}(\xi_\iota^j))\).
The clearing exponent on the original lattice is bounded by
\(\beta_\ell\) per dimension and per unit of source rank, and by
\(\beta_\ell+v_\ell(h_1)\) for the mixed rank-one pairing.
The weighted bounds are
\eqref{eq:cm-regular-height-bounds}, with \(J_*=faB^3/(mk_X)\).
Section~\ref{sec:odd-cocycles} defines the cocycle modules,
the coefficients \(A\) and \(A_\nu\), and the kernel
\(\mathcal K_\ell(E,A)\) of restriction at the primes above \(\ell\).
\item[\(X_{\rm odd},X_2,h_1,A_{\rm aut}\).]
\(X_{\rm odd}\) and \(X_2\) give the bounds for the normalized
cocycle lengths at odd primes and at two, respectively. The number \(h_1\) is the norm-one class
count in the rank-one average. The product \(A_{\rm aut}\) of
old residue group orders bounds the stabilizers used in the
integral trace calculation. See Proposition~\ref{prop:cm-regular-family}.
\item[\(F_{p,Q},Z_\xi,\gamma_\iota,r_0\).]
\(F_{p,Q}\) is the cleared norm array for the critical pair \(p\)
at support \(Q\). \(Z_\xi=\det(\Theta_\xi^*\Theta_\xi)\).
The scalar \(\gamma_\iota=c_{\xi_\iota}/c_1\) clears the
completion vectors in the paired integral lattices. The map \(r_0\)
is the composition of the true transpose and the Riesz
restriction on the original source.
\item[\(\mathrm{Cov}(y),\mathrm{Ind}(y),j_Z,j_\gamma,b_{\rm short}\).]
In the reference class pairing,
\[
 \mathrm{Cov}(y)\le c
 \quad\Longleftrightarrow\quad
 \det\operatorname{Gram}(\sigma\Theta_1 y)\le e^c
 \quad\text{for every }\sigma\in\operatorname{Aut}(\C).
\]
\(\mathrm{Ind}(y)\) bounds the \(\log p\)-weighted sum of uniform
bounds for the normalized lengths of the local lattice quotients. The two height
bounds and the logarithmic norm bound for the completing
vectors are used in \eqref{eq:cm-mixed-gram}.
\end{description}

\subsection{Local and archimedean conventions}

\sectionopening{In this subsection, we collect the local indexing conventions for Part~\ref{part:jets} and the period notation of Part~\ref{part:lower}. The ranks and summation ranges of individual tests are given where those tests are introduced.}

\begin{description}
\item[\(g_p,s_e,I_p,\pi_p,\nu_p\).]
For unramified \(p\), \(g_p\) represents arithmetic
Frobenius at the chosen place.
At an unramified prime inert in \(k_0\), the element
\(s_e=cg_p^e\) sends \(\tau\in C\) to \(s_e\tau\) for odd \(e\).
The set \(I_p\) indexes the exponents in the local Taylor expansion.
The local uniformizer \(\pi_p\) has normalized valuation
\(\nu_p=v_p(\pi_p)\) in the local derivative calculation.
Sections~\ref{sec:partner-congruence} and~\ref{sec:vacuum-normal-form}
include the separate convention at \(p=d\).
\item[\(P_y,\mathfrak t,\kappa_\tau^\circ\).]
The differential operator \(P_y(\partial)\) gives a derivative in the Weyl
model. The filling \(\mathfrak t\) specifies the matrix
coefficient. The reduced diagram \(\kappa_\tau^\circ\) omits
the specified height-one columns; the other column counts
are unchanged. The valuation and degree
quantities in this calculation are defined in
Section~\ref{sec:cm-weighted-jet}.
\item[\(K_A,D_A,U_A,\mu_i,d_B,\deg_B\).]
In the transport calculation \(K_A\) is the finite compact at
a space \(A\), \(D_A\) its change of coordinates and
\(U_A=R(D_A)\) the induced translation. The definite mass of
rank \(i\) is \(\mu_i\). The products \(d_B,\deg_B\) are the
value dimension and formal degree of the prescribed archimedean
type. See Sections~\ref{sec:moment-normalization}
and~\ref{sec:dyadic-string-gauge}.
\item[\(\upsilon,\upsilon_1,\mu_j^0,\psi_\eta\).]
\(\upsilon\) is the Hecke character used for the metaplectic
splitting, \(\upsilon_1\) its restriction to the norm-one torus, \(\mu_j^0\) the reference
character for arrow \(j\), and \(\psi_\eta\) the inverse
avatar of the twist \(\eta\). The finite supports and local
normalizations are given in Sections~\ref{sec:cm-twist-characters} and~\ref{sec:cm-regular-family}.
\item[\(M_\nu(e),F_w,I_\xi,I_{\rm par}(\xi)\).]
\(M_\nu(e)\) is the normalized critical product for a
period of defect \(e\). The space \(F_w\) is the false-lift
subspace cut out by the old projection, lift orthogonality,
and the spherical polynomial at \(w\). The full principal
test has index \(I_\xi\); the class Gram uses the parabolic
index \(I_{\rm par}(\xi)\). These conventions enter
Sections~\ref{sec:single-lift-comparison} and~\ref{sec:deep-path-measures}.
\end{description}

\Needspace{8\baselineskip}
\subsection{Comparison results used in the proof}\label{sec:inputs}

\sectionopening{In this subsection, we specify the comparison inputs of
Theorem~\ref{thm:dedekind}. Section~\ref{sec:proof-outlines} gives the order
in which they enter.}

We use the covolume and coefficient-place conventions of
\cite[Sections~2.7 and~5]{Dirichlet}. The following comparison results
are cited at their points of use.

\begin{enumerate}
\item The normalized Poincar\'e construction, consecutive-rank mass
comparison, stable definite projection and moment-to-span argument of
\cite[Sections~8--9, 13.5--13.7 and~16]{Dirichlet}. Part~\ref{part:transport} checks the
finite Haar factors for the changed string coordinates.
\item The ordinary Weil and theta identities, integral derivative
calculations and upper terminal restriction of
\cite[Sections~17--19, 20.1--20.3 and~21--23]{Dirichlet}, with the local derivative and coefficient calculations cited in
Part~\ref{part:jets}. The upper images are evaluated at the original points used in the measured period.
\item The simultaneous specialization, crystalline colength, Selmer
selection and first-order trace and clearing calculations of
\cite[Sections~24--32 and Appendices~A--E]{Dirichlet}.
Section~\ref{sec:cm-regular-family} specifies the raised systems, local
inertia and bounds. At each coefficient embedding the input gives
one specialization for both signed norm tests and the clearing on the
original level.
\item The original elliptic and signed-line normalizations
for the shallow calculations, along with the other normalized exchanges,
real projection,
coefficient reproduction, separation and full false-lift descent of
\cite[Sections~33.1, 34.2--34.3, 35.2.2, 36.1--36.2 and~39--45]{Dirichlet} in the ordinary prescribed models with the split
places, polarized trace character and signed real types specified below.
Theorem~\ref{thm:marked-cm-same-family} uses the measured
identities on the original family.
\end{enumerate}

For Theorem~\ref{thm:dedekind}, the Dirichlet paper supplies the
elliptic derivative, coefficient and local arithmetic calculations cited in
Parts~\ref{part:jets} and~\ref{part:regular}, and the opposite-line
convention cited in Part~\ref{part:lower}. The comparison on the
original tests is Theorem~\ref{thm:marked-cm-same-family}.
Theorem~\ref{thm:artin-main} combines the Dedekind theorem with
Artin formalism. Theorem~\ref{thm:unitary-Q}(a) uses
\cite[Theorem~1.1]{Dirichlet} and the idelic factorization of
Section~\ref{sec:norm}. Part~(b) uses the factorization in (a)
and Theorem~\ref{thm:artin-main}(a). The field criteria and the
Artin, Hecke, and Weil deductions are proved in
Sections~\ref{sec:dedekind-proof}--\ref{sec:norm} using these
theorems and the published reciprocity and induction results cited there.
Theorem~\ref{thm:cyclic-cuspidal} uses the Dedekind theorem and cyclic
automorphic induction \cite{HenniartCyclic} in Section~\ref{sec:cyclic-cuspidal}.

\section{Outlines of the proofs}\label{sec:proof-outlines}

\sectionopening{In this section, we follow the proof of Theorem~\ref{thm:dedekind} through Parts~\ref{part:host}--\ref{part:analytic}. The final subsection summarizes the deductions for Artin, Hecke, Weil, and cyclically induced standard \(L\)-functions.}

\subsection{Prime selection and Frobenius sums}

\sectionopening{In this subsection, we describe the choices in Part~\ref{part:host} and the conversion of the resulting Frobenius sums into centered prime remainders.}

First fix \(K,q_0,\delta\) and the exponent \(\eta\) in
Lemma~\ref{lem:one-scale-d}. The large-sieve estimates and the
exclusion of a possible real zero give \(d\in\mathcal G_x\) with
\[
 \begin{gathered}
 |S_{H,d}(x)|\ll_{K,q_0,\eta}x^{-1/2+\eta},\qquad
 |L_{H,d}'(1)/L_{H,d}(1)|\ll_K(\log x)^2,\\
 |R_H^\chi(x_1)|\ll_{K,\delta}x^{-2}\qquad(H=K,\Q).
 \end{gathered}
\]
The last estimate follows from the same lemma and the fixed-field prime ideal theorem.
Choose all three split level primes on this \(E\), using the
fixed-field progression count in \eqref{eq:marked-level-split}.

For an unramified \(p\) inert in \(k_0\), let \(g_p\) be the
chosen Frobenius representative. For odd \(j\) put
\(s=cg_p^j\) and \(r_i=(a/p^j-\kappa_i)_+\). The sum on the
identity fibre is
\[
 \sum_{\tau\in\Phi}(a/p^j-\kappa(s\tau))_+
     =u r_2+v\one_{\pi(g_p)^j=1}(r_1-r_2).
\]
The term involving \(\pi(g_p)^j=1\) has the prime coefficients of
\(K\); the first term is rational. The sum comparing the weights at
\(\tau\) and \(s\tau\) counts \(v-|T_0\cap s^{-1}T_0|\). Proposition~\ref{prop:two-marked-sums}
and the calculation at the ramified prime \(d\) give
\[
 \mathcal R_\chi
   =\frac{av}{[K:\Q]}\bigl(R_K^\chi(x)-R_K^\chi(x_1)\bigr)
             +auR_\Q^\chi(x_1).
\]
The local congruence uses a Frobenius representative at the
induced coefficient place. The two summed expressions above
are independent of that representative.

\subsection{The upper covolume and logarithmic index bounds}

\sectionopening{In this subsection, we explain how the local estimates of Part~\ref{part:jets} and the moments in Section~\ref{sec:cm-upper-moment-proof} act on the same projected Poincar\'e map.}

The integral trace decomposition gives the elliptic theta
product and its local Taylor expansion. At a nonsplit coefficient prime,
the local Frobenius congruence gives the weight-dependent contribution to the valuation bound.
At an exceptional prime the derivative bound on the split Hecke image
recovers \(G_p\) up to the loss estimated in
Section~\ref{sec:cm-chain-valuations}. Proposition~\ref{prop:cm-colength}
bounds the normalized length of the Hecke cokernel on the source
modulo \(p^{j_0}\).
After summing the local estimates, the archimedean norm
calculation of \eqref{eq:cm-size-center} gives
\[
 H_\infty-2\sum_pG_p\log p
       \le A-m\mathcal R_\chi+O(faB).
\]

Let \(B\) denote the normalized Poincar\'e map in the moment
calculation, and let \(P_U\) be the orthogonal projection onto a
source subspace. Proposition~\ref{prop:cm-original-projected-moments}
bounds the first and mixed moments of the full map:
\[
 \|p_{\rm good}BP_U\|_{\rm HS}^2\ge\dim U-5b^{-4}d_X,\qquad
 D\,\mathbb E_s\|B^*\rho(s)p_{\rm good}B\|_{\rm HS}^2
       \le(1+9b^{-4})d_X^2 .
\]
The translate selection gives \(n\ge(1-4b^{-2})D\) independent
columns after the restriction to \(S_0\). Use the same integral
source modules for every permitted twist at the coefficient
place. The determinant valuations of the local clearing matrices
and the squared Weyl norms of these columns give
\(\mathrm{Ind}(y)\le DI_0\) and
\(\mathrm{Cov}(y)\le n(A-m\mathcal R_\chi+L)\).

\subsection{The finite-order twist and the original coefficient lattice}

\sectionopening{In this subsection, we trace the arithmetic inputs in Part~\ref{part:regular} from the signed norms to the trace on the original lattice.}

Choose \(\xi_\iota\) by simultaneous specialization.
With \(\eta_j=\xi_\iota^j\) and its inverse avatar \(\psi_j\),
the two signed evaluations use
\[
 \psi_j(\Theta_{p,\epsilon,Q})
    =\iota\bigl(F_{p,Q}(\eta_j^\epsilon)\bigr),\qquad
 \epsilon=\pm1,\quad Q=Q(\eta_j),\qquad
 F_{p,\varnothing}(1)>0 .
\]
Proposition~\ref{prop:cm-rb-norms} gives the untwisted
augmentation. The old types give the crystalline conditions on the
raised systems. At each auxiliary pair the ordered calculation uses
the earlier tame and Frobenius relations before imposing the
current relations.

The first-order coefficient is calculated on the full raised
trace algebra. Its relative trace returns to the original
lattice. In the notation of Proposition~\ref{prop:cm-regular-family},
\[
 \sum_\ell e_\ell\log\ell\le x_1,\qquad
 \sum_\ell(\beta_\ell+v_\ell(h_1))\log\ell\le J_* .
\]
These bounds enter the determinant ratio and the scalar
normalization of the completion at the same paired coefficient
embeddings.

\subsection{Measured periods and the lower covolume}

\sectionopening{In this subsection, we distinguish the shallow determinant calculation from the completion of the original columns. Both use the measured tests of Part~\ref{part:lower} and the dyadic transport of Part~\ref{part:transport}.}

For the shallow chain the first returns, the forward and
reversed exchanges, and the terminal class Gram express
\(Z_1/Z_{\xi_\iota}\) in terms of the single-lift determinants
and the signed critical factors. On the original tests,
\[
 c'_\eta G_\eta^*u_{j,\eta}=P,\qquad
 U_\eta\operatorname{im}u_{j,\eta}\subseteq\bigcap_wF_w^\perp .
\]
The second relation puts the compression in the domain of
the first-order clearing operator. The coefficient bound of
Proposition~\ref{prop:attained-direction} then enters the determinant
estimate
\[
 \operatorname{Height}\bigl((Z_1/Z_{\xi_\iota})_\iota\bigr)
 \le j_Z\le D(b+L-A).
\]

For the completing vectors, the primitive-coefficient
calculation identifies the exchange on the original contracted
deep arrays after the prescribed real projections. The true
transpose \(\Theta^\flat\) and the Riesz restriction \(R_\omega\)
give the surjection \(r_0=R_\omega\Theta^\flat\)
by the Riesz calculation in \cite[Sections~42.2--42.5 and~43.2--43.3, especially p.~593]{Dirichlet}.
Proposition~\ref{prop:cm-original-deep-terminal} gives
\[
 I_\xi\int_{[Y_m]} y'(h)(T_\xi r_0\eta)(h)\,dh
     = A_*\frac{\Xi_\xi(y',\eta)}{c_\xi}.
\]
The index \(I_\xi\) is for the principal-level dual test.
The determinant uses the parabolic class pairing. At each \(\iota\), \(\gamma_\iota\Theta_{\xi_\iota}z_i\) is
integral in both coefficient lattices. For the family of scalars,
\[
 \operatorname{Height}\bigl(((\gamma_\iota\bar\gamma_\iota)^{-1})_\iota\bigr)
 \le j_\gamma\le 2m^2t x_1,\qquad
 b_{\rm short}\le2x_1^2b^2.
\]
The rank estimate gives \((D-n)(b_{\rm short}+j_\gamma)\le Db\).

At the dyadic pairs the change of finite coordinates transports
the vacua, stabilizers and adjoints together. Its factors enter
the common normalization \(c_{\rm ss}\) before translate selection.
In Section~\ref{sec:cm-comparison}, both bounds apply to
\(y\). By \eqref{eq:cm-mixed-gram},
\[
 0\le\mathrm{Cov}(y)+2\mathrm{Ind}(y)
        +(D-n)(b_{\rm short}+j_\gamma)+j_Z ,
 \qquad
 \mathrm{Cov}(y)+2\mathrm{Ind}(y)\ge D(A-3L).
\]

\subsection{Zeros and character-theoretic deductions}

\sectionopening{In this subsection, we explain how Part~\ref{part:analytic} passes from the comparison to the zero theorems stated in Section~\ref{sec:introduction}.}

Since \(L+I_0=O(faB^4)\) and \(f/v=O_K(B)\), subtraction
and removal of the quadratic twist yield the one-sided bound
\[
 R_{\zeta_K}(x)\le
 C_{K,\delta,\eta}\bigl(x^{-1/2+5\delta}
                       +x^{-1/2+\eta}+Bx^{-2}\bigr).
\]
For \(1/2<\beta<1\) choose \(\varepsilon=\max(5\delta,\eta)<\beta-1/2\).
Then
\[
 R_{\zeta_K}(x)\le C'_{K,\delta,\eta}x^{-1/2+\varepsilon}
                 =o(x^{\beta-1}).
\]
Section~\ref{sec:mellin} applies the Mellin integral of
\(x^{\beta-1}-R_{\zeta_K}(x)\), which is nonnegative for large \(x\). Its possible
real pole at an abscissa of convergence would have negative
residue. This gives zero-freeness for \(\Rea s>\beta\).
The functional equation and positive cyclic-induction descent
finish the Dedekind theorem.

For \(L/F\) in Theorem~\ref{thm:artin-main}, let
\(\Theta_{s_0}\) be the virtual character of Artin orders at
\(s_0\in\mathcal S\) with \(\Rea s_0\ne1/2\). On every cyclic subgroup \(C\),
\[
 0=\ord_{s_0}\zeta_L=\Theta_{s_0}(1)
   =\sum_{\lambda\in\widehat C}\langle\Theta_{s_0}|_C,\lambda\rangle_C,
 \qquad \langle\Theta_{s_0}|_C,\lambda\rangle_C\ge0 .
\]
The inequality follows from holomorphy of the corresponding
Hecke factors. Thus \(\Theta_{s_0}|_C=0\) for every \(C\).

Finally,
\(\mathbb A_\Q^\times/\Q^\times
  \simeq\mathbb R_{>0}\times\widehat{\mathbb Z}^{\,\times}\).
A unitary character on the second factor has open kernel.
Thus \(\omega=\widetilde\chi\nu_{\Q,t}\) and
\(L_\Q(s,\omega)=L(s-it,\chi)\), giving
Theorem~\ref{thm:unitary-Q}(a) by the Dirichlet case. For a unitary Weil representation of rank \(n\),
a determinant \(\eta\nu_{F,t}\) with \(\eta\) of finite order gives
\(\det(r\otimes\nu_{F,-t/n})=\eta\).
If the projective image is finite, the representation after twisting
has finite image, since projectivization and determinant have common
kernel \(\mu_n\) in \(U(n)\). Section~\ref{sec:norm} then applies
the Artin theorem when the resulting splitting field is totally real or CM.

For Theorem~\ref{thm:cyclic-cuspidal}, the full Galois orbit gives
cuspidality. The equality of the standard and Hecke \(L\)-functions
then transfers the critical-line conclusion. Section~\ref{sec:cyclic-cuspidal}
constructs a full orbit by prescribing the ramification of a quadratic
character at the primes over one split prime.

\part{Prime remainders and the auxiliary CM fields}\label{part:host}
\section{Centered prime sums}\label{sec:center}

\sectionopening{In this section, we normalize the integrated prime remainder for Sections~\ref{sec:twist} and~\ref{sec:mellin}.}

For a number field \(H\), put
\[
 a_H(n)=[n^{-s}](-\zeta_H'/\zeta_H)(s),
 \qquad \psi_H(t)=\sum_{n\le t}a_H(n).
\]
For a meromorphic function \(P\) used below, let
\(a_P(n)=[n^{-s}](-P'/P)(s)\) and \(h=-\ord_1 P\), where
\([n^{-s}]\) denotes a Dirichlet series coefficient.
Write \(u_+=\max(u,0)\) and define
\begin{align}
 D_P(s)&=-P'(s)/P(s)-h/(s-1),&
 c_P&=D_P(1)-h,\label{eq:center}\\
 R_P(x)&=\sum_n a_P(n)(n^{-1}-x^{-1})_+-h\log x-c_P .
 \label{eq:R}
\end{align}
For \(\zeta_H\) one has \(h=1\).
For a prime \(d\equiv q_0/2-1\pmod{q_0}\), with \(16\mid q_0\)
and \(q_0\) divisible by the ramified rational primes of \(H\), put
\[
 k_0=\Q(\sqrt{-d}),\qquad \chi=\chi_{-d},\qquad
 L_{H,d}(s)=L_H(s,\chi\circ\N_{H/\Q}),\qquad
 R_H^\chi=R_{\zeta_H/L_{H,d}} .
\]
Since \(H\) is unramified at \(d\), the discriminant \(-d\) gives a
quadratic extension \(Hk_0/H\) ramified at every prime over \(d\).
For \(\mathfrak p\mid p\), the Euler factor of \(L_{H,d}\) is
\[
 L_{\mathfrak p}(s)=
 \begin{cases}
 (1-\chi(p)^{f(\mathfrak p/p)}(\N\mathfrak p)^{-s})^{-1},&p\ne d,\\
 1,&p=d.
 \end{cases}
\]
The logarithmic derivative gives
\begin{align}
 S_{H,d}(x)
  &:=\sum_n a_H(n)\chi(n)(n^{-1}-x^{-1})_+
                       +\frac{L_{H,d}'}{L_{H,d}}(1),\label{eq:twisted-remainder}\\
 R_H^\chi(x)&=R_{\zeta_H}(x)-S_{H,d}(x).\label{eq:untwist}
\end{align}
The quotient has a simple pole at \(1\), since \(L_{H,d}(1)\ne0\).
For \(H=\Q\), its constant is
\[
 c_\Q^\chi=-1-\gamma+\frac{L'}{L}(1,\chi),
\]
where \(\gamma\) is Euler's constant.

\begin{lemma}[Rational prime powers]\label{lem:degrees}
For \(j\ge1\), \(0\le a_H(p^j)\le[H:\Q]\log p\).
The contribution to \(\psi_H(t)\) from \(p^j\le t\), \(j\ge2\),
is \(O_H(\sqrt t)\).
\end{lemma}
\begin{proof}
With \(f_{\mathfrak p}=f(\mathfrak p/p)\),
\[
 0\le a_H(p^j)=(\log p)\sum_{\substack{\mathfrak p\mid p\\
                                    f_{\mathfrak p}\mid j}} f_{\mathfrak p}
   \le (\log p)\sum_{\mathfrak p\mid p}e(\mathfrak p/p)f_{\mathfrak p}
   =[H:\Q]\log p .
\]
By the rational Chebyshev bound, the higher powers contribute
\[
 O_H\left(\sum_{2\le j\le\log_2 t}t^{1/j}\right)=O_H(\sqrt t).
\]
\end{proof}
\section{Selection of the quadratic prime}\label{sec:twist}

\sectionopening{In this section, we control the quadratic modification of the remainder in Section~\ref{sec:center} and select the prime used in Section~\ref{sec:cm-aux-fields}.}

\begin{lemma}\label{lem:one-scale-d}
Fix \(K,q_0\) as in Section~\ref{sec:center} and \(0<\eta<1/4\).
For every sufficiently large integer \(x\), there is a prime
\(x/2\le d\le x\), \(d\equiv q_0/2-1\bmod q_0\), such that, for both
\(H=K,\Q\),
\begin{align}
 |S_{H,d}(x)|&\ll_{K,q_0,\eta}x^{-1/2+\eta},\label{eq:d-short-remainder}\\
 |S_{H,d}(y)|&\ll_K e^{-c_K\sqrt{\log y}}
                 \qquad\bigl(y\ge \exp((\log x)^3)\bigr),\label{eq:d-far}\\
 |L_{H,d}'(1)/L_{H,d}(1)|&\ll_K(\log x)^2.\label{eq:aux-at-one}
\end{align}
In fact all but \(o(x/\log x)\) primes in this interval and
progression satisfy all three bounds.
\end{lemma}

\begin{proof}
Put \(Q=x\) and \(Y=\exp((\log Q)^3)\).
The candidate progression contains \(\asymp_{q_0}Q/\log Q\) primes.

\proofstep{The long tail}
The factorization \(\zeta_{Hk_0}=\zeta_H L_{H,d}\) gives
\[
 \Psi_{H,d}(t):=\sum_{n\le t}a_H(n)\chi_{-d}(n)
   =\psi_{Hk_0}(t)-\psi_H(t).
\]
For each \(H\), at most one of the quadratic factors
\(L_{H,d}\) has a real zero in \([1-c_0/\log Q,1)\), for a sufficiently
small \(c_0>0\) depending on \(H\).
For two such primes \(d_1,d_2\), set \(k_i=\Q(\sqrt{-d_i})\) and
\(\chi_i=\chi_{-d_i}\). The fields \(Hk_i\) are distinct by ramification,
and
\[
 \zeta_{Hk_1k_2}(s)
   =\zeta_H(s)L_{H,d_1}(s)L_{H,d_2}(s)
       L_H\bigl(s,(\chi_1\chi_2)\circ\N_{H/\Q}\bigr).
\]
All three quadratic factors are entire, and \(\zeta_H\) is holomorphic
on the interval. The compositum has bounded degree and log discriminant
\(O_H(\log Q)\), so two zeros counted with multiplicity violate
the exceptional-zero bound \cite[Theorem~1.3 and Lemma~8.2]{LagariasOdlyzkoCheb}.

For the remaining primes apply the prime ideal theorem with its
possible exceptional term to \(Hk_0\) and \(H\)
\cite[Theorem~9.2]{LagariasOdlyzkoCheb}. The degrees are fixed and the
log discriminants are \(O_H(\log Q)\). Any exceptional zero contributing
to this difference has \(1-\beta\gg_H 1/\log Q\), by the exclusion
for \(L_{H,d}\) and the fact that \(\zeta_H\) is fixed. For a sufficiently
large fixed \(C_0\) it follows that
\[
 |\Psi_{H,d}(t)|\ll_H t e^{-c\sqrt{\log t}}
 \quad (t\ge Y_0=\exp(C_0(\log Q)^2)).
\]
In this range \(t^{\beta-1}\le e^{-c'\sqrt{\log t}}\), since
\(\log t/\log Q\ge \sqrt{C_0\log t}\).
Below \(Y_0\) use \(|\Psi_{H,d}(t)|\le\psi_H(t)\ll_H t\).
Partial summation and convergence at \(1\) give
\[
 -\frac{L_{H,d}'}{L_{H,d}}(1)=\int_1^\infty \Psi_{H,d}(t)\frac{dt}{t^2},
 \qquad
 S_{H,d}(y)=-\int_y^\infty\Psi_{H,d}(t)\frac{dt}{t^2}.
\]
The first integral is \(O_H((\log Q)^2)\), and the second is
\(O_H(e^{-c''\sqrt{\log y}})\) for \(y\ge Y_0\). This proves
\eqref{eq:d-far} and \eqref{eq:aux-at-one}.

\proofstep{The estimate at \(x\)}
Subtract the remainders at \(Y\) and \(x\):
\[
 S_{H,d}(Y)-S_{H,d}(x)=
 \sum_{n\le Y}a_H(n)\chi_{-d}(n)
                 \bigl(\min(x^{-1},n^{-1})-Y^{-1}\bigr).
\]
The powers \(p^j\), \(j\ge2\), contribute \(O_H(x^{-1/2})\) by
Lemma~\ref{lem:degrees} and partial summation. The prime \(2\) at exponent
one contributes \(O_H(x^{-1})\). At odd primes the character is
\(\chi_{-d}(p)=(p/d)\). Split the sum into \(p\le Q\) and dyadic blocks
above \(Q\), truncated at \(Y\). For a block \(\mathcal B_Z\) with upper endpoint \(Z\), including
the first block \(Z=Q\), the rational Chebyshev bound gives
\[
 b_p=a_H(p)\bigl(\min(x^{-1},p^{-1})-Y^{-1}\bigr),\qquad
 |b_p|\ll_H\frac{\log p}{Z},\qquad
 \sum_{p\in\mathcal B_Z}|b_p|^2\ll_H\frac{\log Z}{Z}.
\]
For \(Q\le Z\le Q^2\), Heath-Brown's quadratic large sieve
\cite[Theorem~1]{HeathBrownSieve} bounds the second moment by
\[
 \ll_{H,\eta}(QZ)^{\eta/12}(Q+Z)\frac{\log Z}{Z}
 \ll_{H,\eta} Q^{\eta/4}(\log Q)^3 .
\]
For \(Z>Q^2\) the primitive character large sieve gives
\(O_H((Q^2+Z)(\log Z)/Z)=O_H((\log Q)^3)\).
For each block a threshold \(Q^{-1/2+\eta/2}\) thus excludes
\(O_{H,\eta}(Q^{1-3\eta/4}(\log Q)^3)\) primes.
There are \(O((\log Q)^3)\) blocks across the two fields.
Together with the exceptional zeros this discards \(o(Q/\log Q)\)
primes. For any remaining \(d\), summing the block bounds and the
negligible tail at \(Y\) proves \eqref{eq:d-short-remainder}.
\end{proof}

For the untwisted remainders the fixed-field prime ideal theorem gives
\[
 R_{\zeta_H}(y)=-\int_y^\infty(\psi_H(t)-t)\frac{dt}{t^2}
                  \ll_H e^{-c_H\sqrt{\log y}}\qquad(H=K,\Q).
\]
Here partial summation gives the integral from \(1\) to infinity as
\(D_{\zeta_H}(1)-1\), with the subtraction of \(1\) coming from
\(s\int_1^\infty t^{-s}dt=s/(s-1)\).
A fixed exceptional real zero is absorbed in the displayed error.

\section{Growth parameters and weighted Frobenius sums}\label{sec:scales}\label{sec:cm-host-sums}

\sectionopening{We fix the growth parameters and the weights on the
chosen CM embeddings, then compute the two sums involving \(cg_p^j\tau\)
used in Section~\ref{sec:cm-chain-valuations}.}

Fix \(0<\delta<1/100\). For each large integer \(x\), take
\[
 m=2^{\lceil\frac12\log_2 x\rceil},\qquad
 r=3^{\lceil 5\log_3 x\rceil},\qquad k_X=r+1-m,\qquad t=5r .
\]
With the cyclotomic conductor \(M\) specified below, use the growth parameters of \cite[Section~4, pp.~25--26]{Dirichlet}:
\[
 W=x^{\delta/6},\qquad x_1=\lfloor e^W\rfloor,\qquad
 b=\min\{b'\in Mx_1\mathbb Z_{>0}:b'>e^{W^6}\},\qquad
 a=xb,\qquad B=\log b .
\]
Since \(M=x^{O(1)}\), these satisfy \(B=W^6+O(1)\),
\(\log x_1\asymp W\), and \(x_1\ge\exp((\log x)^3)\) eventually.
The two integral weight values on the chosen CM embeddings are
\(\kappa_1=b\) and \(\kappa_2=a/x_1\).
We use \(K_{\rm in}\) for the initial Galois field and \(K\) for its
fixed enlargement. Both the enlargement and the conductor progression
are fixed before applying Lemma~\ref{lem:one-scale-d}.
\paragraph{The two Frobenius sums for a Galois CM extension.}

\sectionopening{We express the Frobenius sums in terms of the prime coefficients of Section~\ref{sec:center}.}

The quadratic contrast of the classical proof enters both
the comparison of the prime remainders and the valuation sum for
the prescribed weights. We compute both prime sums using the weights at the embeddings \(\tau\) and
\(cg_p^j\tau\), with \(c\) denoting complex conjugation and
\(g_p\) representing arithmetic Frobenius. The coefficient-place
calculation is given in
Section~\ref{sec:partner-congruence}.

\begin{proposition}[Independence of the two sums from the Frobenius representative]
\label{prop:two-marked-sums}
Let \(K/\Q\) be Galois and totally real or CM, with group \(G\)
and degree \(N\). Let \(E_0/\Q\) be abelian and contain an
imaginary quadratic field \(k_0\not\subset K\).
Put \(E=KE_0\), \(J=\operatorname{Gal}(E/\Q)\), and write
\(\chi\) for the quadratic character of \(k_0/\Q\).
Let \(C=\ker(\chi:J\to\{\pm1\})\), \(\pi:J\to G\)
be restriction, and \(c\in J\) be complex conjugation.
The embeddings in \(C\) give a CM type.
Set \(\Phi=\ker(\pi|_C)\), take \(T_0\subset(\pi|_C)^{-1}(\pi(c))\),
and write \(f=|C|\), \(u=|\Phi|\), \(v=|T_0|\).
For \(\tau\in C\), assign \(\kappa(\tau)=\kappa_1\) on \(T_0\)
and \(\kappa(\tau)=\kappa_2\) on \(C\setminus T_0\), with
\(\kappa_1>\kappa_2>0\).

For \(p\) unramified in \(E\) and inert in \(k_0\), choose
a representative \(g_p\in J\) of its Frobenius class.
For odd \(j\ge1\), let \(s=cg_p^j\in C\) and
\(r_i=(a/p^j-\kappa_i)_+\). Then
\begin{align}
 \sum_{\tau\in\Phi}(a/p^j-\kappa(s\tau))_+
   &=u r_2+v\one_{\pi(g_p)^j=1}(r_1-r_2),\label{eq:marked-frob-top}\\
 \sum_{\tau\in C}(\kappa(\tau)/p^j-\kappa(s\tau))_+
   &=(v-|T_0\cap s^{-1}T_0|)
          (\kappa_1/p^j-\kappa_2)_+.\label{eq:marked-frob-dir}
\end{align}
Both right sides are independent of the choice of \(g_p\).
Moreover \(f/u=N\).
\end{proposition}

\begin{proof}
A compositum of CM fields is CM, and the compositum of a
totally real Galois field with a CM field is CM.
Thus \(c\) is central in \(J\), and \(\chi(c)=-1\).
The surjectivity \(C\to G\) follows from
\(K\cap k_0=\Q\) and the surjection
\(J\to\operatorname{Gal}(Kk_0/\Q)\).
The subgroup \(\ker\pi=\operatorname{Gal}(E/K)\) is central
in \(J\). Indeed \(J\) embeds by restriction in
\(G\times\operatorname{Gal}(E_0/\Q)\), and the second factor is
abelian. This also gives centrality of \(\Phi\).

The coset \(s\Phi\) is the fiber over \(\pi(s)\) on \(C\), so
\[
 |s\Phi\cap T_0|=v\one_{\pi(s)=\pi(c)}
                =v\one_{\pi(g_p)^j=1}.
\]
This gives \eqref{eq:marked-frob-top}. For \eqref{eq:marked-frob-dir},
the only possible positive summands come from
\(T_0\setminus s^{-1}T_0\), since \(p^j>1\). If \(\pi(s)\ne1\),
then \(\pi(s)\pi(c)\ne\pi(c)\), giving
\(T_0\cap s^{-1}T_0=\varnothing\). If \(\pi(s)=1\), then \(s\)
is central and independent of the representative of the Frobenius class.
\end{proof}

For the complete unramified Euler factors, write
\(\eta=\chi\circ\N_{K/\Q}\). For all \(j\ge1\),
\begin{equation}\label{eq:dedekind-inert-power}
 [p^{-js}]\left(-\frac{(\zeta_K/L_K(\eta))'}{\zeta_K/L_K(\eta)}(s)\right)
 =N\log p\,\one_{\pi(g_p)^j=1}(1-\chi(p)^j).
\end{equation}
For any unramified \(p\), choose a Frobenius representative \(g_p\).
The \(N/d_p\) primes of residue degree
\(d_p=\operatorname{ord}(\pi(g_p))\) give the coefficient
\[
 \frac{N}{d_p}(d_p\log p)\one_{d_p\mid j}(1-\chi(p)^j).
\]

Together with the ramified factor in
\eqref{eq:cm-ramified-marked-top}, weighting
\eqref{eq:marked-frob-top} by \((1-\chi(p)^j)\log p\)
gives an exact two-cutoff identity for
\(\zeta_K/L_K(\eta)\), with long reference
\((\zeta_{\Q}/L_{\Q}(\chi))^N\).
Primes dividing \(q_0\) split in \(k_0\) and contribute
zero to both logarithmic derivatives, including at the
ramified primes of \(K\).
The pole orders at \(1\) of the short and long products are
\(1\) and \(N\), respectively, since \(k_0\not\subset K\).
In the local valuations the logarithmic weight is
\(\tfrac12(1-\chi(p)^j)\log p\).
After the short constant cancels, the leading
terms match by \(f/u=N\), using the actual long constant.
Formula \eqref{eq:marked-frob-dir} gives the sum comparing the
weights at \(\tau\) and \(s\tau\) at each coefficient embedding, without averaging over the primes
of \(E\) above \(p\). This gives the arithmetic compatibility
needed before applying the local derivative inequalities.

\section{The auxiliary CM fields and the choice of levels}\label{sec:cm-aux-fields}\label{sec:level-selection}

\sectionopening{In this section, we build the auxiliary fields for the prime of Section~\ref{sec:twist} and specify the different used in Section~\ref{sec:dyadic-string-gauge}.}

\begin{proposition}[A family of CM extensions with finite unramified conjugation]
\label{prop:cm-host-existence}
Let \(K/\Q\) be Galois and totally real or CM. Fix
\(q_0\) divisible by \(\operatorname{lcm}(18480,5040)\)
and by all rational primes ramified in \(K\).
Replace \(K\) by the compositum \(K\Q(\zeta_{q_0})\).
Choose a prime \(d\equiv q_0/2-1\bmod q_0\). For any \(M\)
divisible by \(q_0\) with the same prime divisors, put
\[
 k_0=\Q(\sqrt{-d}),\qquad
 E_0=k_0\Q(\zeta_M),\qquad E=KE_0 .
\]
Then \(k_0\not\subset K\Q(\zeta_M)\), \(E/E^+\) is unramified
at all finite places, and it splits at all places above \(q_0d\).
\end{proposition}
\begin{proof}
The replacement has no new ramified primes outside \(q_0\).
The congruence class for \(d\) is reduced since \(16\mid q_0\).
The congruences
\[
 d\equiv7\pmod 8,\qquad -d\equiv1\pmod p\quad(p\mid q_0,\ p\ne2)
\]
give \(\operatorname{disc}(k_0)=-d\) and splitting in \(k_0\)
at every \(p\mid q_0\).
The field \(K\Q(\zeta_M)\) is unramified at \(d\), whereas
\(k_0\) is ramified there. This gives the asserted disjointness.

Let \(L=K\Q(\zeta_M)\), a Galois CM field.
In \(J=\operatorname{Gal}(E/\Q)\simeq
\operatorname{Gal}(L/\Q)\times\operatorname{Gal}(k_0/\Q)\),
complex conjugation has nontrivial components on both factors.
For \(p\mid q_0\) the decomposition groups act trivially on
\(k_0\), so they do not contain \(c\). At \(d\) the inertia
groups act trivially on \(L\), so they do not contain \(c\).
All other primes are unramified in \(E\).
Intersecting with \(\langle c\rangle=\operatorname{Gal}(E/E^+)\)
gives the assertion about ramification. At \(d\) the
decomposition group on \(\Q(\zeta_{q_0})\) is generated
by \(d\bmod q_0\). Its order is two and it does not contain
\(-1\), so the decomposition group on \(E\) does not
contain \(c\) there either.
\end{proof}

The Bessel datum in \cite[Sections~4.2 and~8.3]{Dirichlet} uses a global skew
generator of the absolute different. The known cyclotomic
generator accounts for the growing part of the different
in this family.

\begin{proposition}[Stabilization of the relative different]
\label{prop:stable-different}
Let \(K_{\rm in}/\Q\) be Galois and totally real or CM,
\(F_M=\Q(\zeta_M)\), and \(L_M=K_{\rm in}F_M\).
One may choose a fixed \(q_0\) as above so that
there are fixed nonnegative integers \(c_p\), \(p\mid q_0\),
with
\begin{equation}\label{eq:fixed-different}
 \mathfrak d_{L_M/\Q}
        (\mathfrak d_{F_M/\Q}\mathcal O_{L_M})^{-1}
  = \prod_{p\mid q_0}\left(\prod_{w\mid p}\mathfrak p_w\right)^{c_p}
\end{equation}
for all \(M\) divisible by \(q_0\) with the same prime divisors.
Here the inner product is over primes of \(L_M\).
For \(E=L_Mk_0\) the absolute different is the extension
of \(\mathfrak d_{L_M/\Q}\) times \((\sqrt{-d})\).
\end{proposition}
\begin{proof}
Choose \(q_0\) to contain the conductor of the maximal
abelian subfield of \(K_{\rm in}\), to include the required
fixed primes, and so that \(v_p(q_0)-1\) is strictly above the
largest nonnegative upper ramification break of
\(K_{\rm in}/\Q\) at every \(p\mid q_0\).
Put \(L_*=L_{q_0}\), \(F_*=F_{q_0}\).
Work in compatible completions at \(p\mid q_0\).
Write \(G_D^v\) for the upper ramification groups of each
extension \(D/\Q_p\), \(v>-1\), so \(G_D^0\) is inertia.
Let \(U\ge0\) be a bound for the upper breaks on \(K_{\rm in}\),
with \(U<v_p(q_0)-1\).
The restriction kernels on inertia from \(F_M\) to \(F_*\)
have cardinality \(h=e(F_M/F_*)\).
They lie in \(G_{F_M}^v\) for \(0\le v\le v_p(q_0)-1\)
by the cyclotomic filtration. For
\(U<v<v_p(q_0)-1\), \(G_{L_M}^v\) maps isomorphically
onto \(G_{F_M}^v\): it restricts trivially to \(K_{\rm in}\)
and surjects onto the group on \(F_M\) by the upper
numbering quotient theorem \cite[Ch.~IV, \S3, Proposition~14]{SerreLocal}.
Thus the restriction kernel on inertia from \(L_M\) to \(L_*\)
has cardinality \(h\) and lies in \(G_{L_M}^v\) for all
\(v\le U\), including \(v\in(-1,0)\).
In this range both upper groups on \(L_M,F_M\) have
order \(h\) times the respective order on \(L_*,F_*\).
For \(v>U\) the two orders agree in each pair
\((L_M,F_M)\), \((L_*,F_*)\).
Write \(a(D)\) for the local different exponent and \(e(D)\) for the
ramification index of \(D/\Q_p\). Integrating in upper numbering gives
\[
 \frac{a(D)}{e(D)}=\int_{-1}^{\infty}(1-|G_D^v|^{-1})\,dv,\qquad
 \frac{a(L_M)}{e(L_M)}-\frac{a(F_M)}{e(F_M)}
   =\frac1h\left(\frac{a(L_*)}{e(L_*)}-\frac{a(F_*)}{e(F_*)}\right).
\]
Now \(e(L_M)=h e(L_*)\), so the relative different exponent
\(a(L_M)-e(L_M/F_M)a(F_M)\) is independent of \(M\).
It is nonnegative by transitivity of the different.
At other rational primes both sides have zero valuation.
The formula after adjoining \(k_0\) follows by unramified
base change at the primes dividing \(q_0\) and at \(d\), since
the discriminants of \(k_0\) and \(L_M\) are coprime.
\end{proof}

In \eqref{eq:fixed-different} the fixed exponents occur at
the primes of the moving field. Extending a fixed ideal would
multiply its exponents by the growing ramification indices
at the primes with growing conductor. The local formulas use the idele generating \(\mathfrak A\).
Lemma~\ref{lem:dyadic-different-ideal} gives the fixed enlargement
and Part~\ref{part:transport} treats its dyadic ideal in the
measured Bessel construction.

\begin{lemma}[A skew generator when the growing completions are abelian]
\label{lem:skew-different}
Assume in Proposition~\ref{prop:stable-different} that the
dyadic completions of \(K_{\rm in}\) are abelian over \(\Q_2\).
Choose an odd prime \(\ell_*\) unramified in \(K_{\rm in}\),
include it in \(q_0\), and let only the powers of \(2,\ell_*\)
in \(M\) grow. After a fixed Galois enlargement
of the working field, the absolute different of \(E\) has
a skew generator \(\delta_E\) satisfying, uniformly in \(\sigma\),
\[
 0<c_{K,d}M\le|\sigma(\delta_E)|\le C_{K,d}M .
\]
The enlargement may be chosen independently of \(d\) and
with the same cyclotomic intersection condition
\(K\cap\Q(\zeta_M)=\Q(\zeta_{q_0})\).
\end{lemma}
\begin{proof}
At \(2\), local reciprocity places the completion
of \(K_{\rm in}\) in the compositum of an
unramified field and the local cyclotomic field of
sufficiently large prime-power conductor.
Increase the fixed powers in \(q_0\) to include these
conductors. The relative different of \(L_M/F_M\) is
then trivial above \(2\). It is trivial above \(\ell_*\)
by unramified base change from \(K_{\rm in}/\Q\).
At the remaining primes, \(L_M/L_*\) and \(F_M/F_*\)
are unramified, since the growing conductor is supported
on \(2,\ell_*\). Thus the correction in
\eqref{eq:fixed-different} extends from its value
\(\mathfrak b\) on \(L_*\).

The extension \(L_*/L_*^+\) is unramified at finite
places: its conjugation restricts to the nontrivial
conjugation of the cyclotomic subfield with conductor
divisible by \(12\), which is absent from all its
inertia groups. The conjugation-invariant ideal
\(\mathfrak b\) therefore extends from an ideal
\(\mathfrak b^+\) of \(L_*^+\). Let \(T\) be the
ordinary Hilbert class field of \(L_*^+\).
It is totally real and Galois over \(\Q\);
\(\mathfrak b^+\mathcal O_T\) is principal by the
principal ideal theorem \cite[Ch.~V, Theorem~3.17]{MilneCFT}. Take a generator
\(\xi\in T\). Replacing \(K\) by \(L_*T\) is allowed by
the descent of Proposition~\ref{prop:descent}.
This extension is unramified over \(L_*\) at finite places,
so no new local upper breaks occur. By the choice of
\(q_0\) the upper breaks of \(L_*/\Q\) at \(p\mid q_0\)
are bounded by \(v_p(q_0)-1\). The maximal abelian
subextension of \(L_*T/\Q\) has conductor dividing
\(q_0\) by local reciprocity. Since it contains \(F_*\),
it equals \(F_*\).

The compositum \(L_MT/L_M\) is also unramified at finite
places. The absolute different of \(L_MT\) is therefore
generated by \(\xi\) times the real generator of the
cyclotomic different of \(F_M\).
The latter is the derivative of the cyclotomic polynomial
at \(\zeta_M\), multiplied by a root of unity making it real,
as in \cite[Section~4.2, pp.~27--28]{Dirichlet}. Adjoining \(k_0\) introduces the additional
factor \(\sqrt{-d}\) by Proposition~\ref{prop:stable-different}.
This gives the skew generator. For \(\zeta=\zeta_M\),
\[
 \Phi'_M(\zeta)=M\zeta^{-1}
   \prod_{\substack{l\mid\operatorname{rad}(M)\\l>1}}
               (\zeta^{M/l}-1)^{\mu(l)} .
\]
The orders of the roots in the product divide the fixed
integer \(\operatorname{rad}(q_0)\), and each factor is
nonzero. The same holds at every embedding. The remaining
factors \(\xi\) and \(\sqrt{-d}\) belong to fixed fields.
\end{proof}

\begin{lemma}[A controlled skew element and its dyadic correction]
\label{lem:dyadic-different-ideal}
Keep the two growing primes \(2,\ell_*\) of
Lemma~\ref{lem:skew-different}, with \(\ell_*\) unramified
in \(K_{\rm in}\), and allow arbitrary dyadic completions.
There is a fixed enlargement \(K\) with the same cyclotomic
intersection, a skew element \(\delta_0\in E\), and an ideal
\(\mathfrak b_2\) supported above \(2\), with
\[
 \mathfrak d_{E/\Q}=(\delta_0)\mathfrak b_2,\qquad
 |\tau(\delta_0)|\asymp_K M\sqrt d,\qquad
 \mathfrak b_2=\Bigl(\prod_{w\mid2}\mathfrak p_w\Bigr)^{c_2}.
\]
The integer \(c_2\) is fixed. In the notation of
Lemma~\ref{lem:movable-marking}, put \(C_2=\N\mathfrak b_2\).
Then \(\log C_2=O_K(\log x)\) and the common dyadic
ramification index of \(E/\Q\) is \(\gg_K x^{11}\).
\end{lemma}
\begin{proof}
The relative different in Proposition~\ref{prop:stable-different}
is trivial above \(\ell_*\). Away from \(2,\ell_*\) it
extends from a fixed ideal of \(L_*\), because the moving
extension is unramified there. Enlarge by the Hilbert
class field of \(L_*^+\) as in Lemma~\ref{lem:skew-different},
using this fixed ideal with its dyadic part removed.
The extension is unramified at all finite places.
The non-dyadic factors are then generated by a fixed
real element \(\xi\), and the dyadic exponents are \(c_2\)
by Proposition~\ref{prop:stable-different}. Take \(\delta_0\)
to be \(\xi\sqrt{-d}\) times the real cyclotomic different
generator. The bound on its conjugates follows from
the derivative formula in Lemma~\ref{lem:skew-different}.
If \(e_2\) is the common ramification index at \(2\), then
\[
 \log C_2=\frac{2fc_2}{e_2}\log 2,\qquad
 e_2\ge\varphi(2^{v_2(q_0)+s}),\qquad
 f=[K:\Q]\,2^s\ell_*^{h_*}L_0 .
\]
These give the stated bounds.
\end{proof}

Proposition~\ref{prop:descent} permits the fixed enlargement for the
zeta target. Section~\ref{sec:trace-resolutions} constructs the polarized
ideal directly by splitting the relative different over \(k_0\).
Proposition~\ref{prop:two-marked-sums} uses the CM type induced from
\(k_0\) on the auxiliary field.

\begin{lemma}[The normalized different and divided steps over the auxiliary CM fields]
\label{lem:cm-general-different-depth}
For the fields of Lemma~\ref{lem:dyadic-different-ideal},
at a place \(w\mid p\), let \(e_w=e(E_w/\Q_p)\)
and let \(D_w\) be the exponent of the different.
Then
\[
 \frac{D_w}{e_w}<v_p(M)\quad(p\mid M),\qquad
 \frac{D_w}{e_w}=\frac12\quad(p=d),\qquad
 D_w=0\quad(p\nmid Md).
\]
Thus the integer derivative bound for the ordinary
off-level divided steps is \(v_p(M)\) at \(p\mid M\),
one at \(d\), and zero at the other primes. In
particular \(Md\in\mathfrak d_{E/\Q}\) and
\(M\mathfrak A\subseteq\mathcal O_E\) for the
polarized ideal.
\end{lemma}
\begin{proof}
Put \(a_p=v_p(M)\). For \(p\mid M\), above
upper break \(a_p-1\) the ramification groups
of both the fixed field and the cyclotomic
field are trivial. The two restrictions from
the compositum are jointly injective, and the
class-field enlargement is unramified over that
compositum. The auxiliary quadratic field splits
at \(p\). The upper-numbering formula gives
\[
          D_w/e_w=\int_{-1}^{a_p-1}(1-|G^u|^{-1})\,du<a_p .
\]
At \(d\) the only ramification is the tame
quadratic factor. At all other primes the
compositum is unramified. The containments
follow from these bounds and the polarized
ideal's relative different identity.
An Eisenstein polynomial for a uniformizer
over the maximal unramified subfield gives an
integral power basis, so its derivative has
normalized valuation \(D_w/e_w\). In the
off-level divided step of \cite[Appendix~D.1--D.2]{Dirichlet} the
positive and negative orders use this derivative
bound in the exponent \(v_p(n)+D+3j\) at
Frobenius depth \(j\). The order-zero average
uses only \(D+3j\ge j\). The logarithmic
valuation test at two is \(1+1/e_w>1\), and
does not depend on an odd tame factor in \(e_w\).
\end{proof}

\begin{proposition}[The auxiliary field for the \(S_3\) example]
\label{prop:s3-marked-host}
Let \(K_0\) be the splitting field of \(X^3-4X+2\).
Take \(q_0\) as in the field construction, also divisible by
\(37\), and use \(13\) for the odd growing
prime. Set \(K=K_0\Q(\zeta_{q_0})\) and
\(E=K_0\Q(\zeta_M,\sqrt{-d})\).
In Lemma~\ref{lem:dyadic-different-ideal} one can take
\[
 \delta_0=\sqrt{-d}\,\delta_{\rm cyc},\qquad
 \mathfrak b_2=\prod_{w\mid2}\mathfrak p_w^2,\qquad
 e_2=3\,\varphi(2^{v_2(M)}),
\]
where \(\delta_{\rm cyc}\) is the real generator of the
cyclotomic different used in Lemma~\ref{lem:skew-different}.
\end{proposition}
\begin{proof}
The polynomial is Eisenstein at \(2\), with discriminant
\(148\), so its three roots are real and its splitting
group is \(S_3\). The quadratic subfield is
\(\Q(\sqrt{37})\). If \(\alpha\) is a dyadic root,
Hensel's lemma gives a unit \(u\) with \(u^3=1-2\alpha\).
Then \((-\alpha/u)^3=2\), and the splitting completion
is \(\Q_2(\sqrt[3]{2},\mu_3)\). The cyclotomic dyadic
completion contains \(\mu_3\) and has ramification
index a power of two. Adjoining \(\sqrt[3]{2}\)
has degree three and is totally and tamely ramified.
Its relative different exponent is two.

At \(37\) the simple root \(17\bmod37\) lifts and
the discriminant square class \(37\) gives the
ramified quadratic splitting completion. The
quadratic subfield belongs to \(\Q(\zeta_{37})\),
so it is already in the cyclotomic completion.
All other odd primes are unramified in \(K_0\).
The relative different over the cyclotomic
compositum is therefore supported only at two.
The field \(\Q(\sqrt{-d})\) is linearly disjoint
from that compositum and splits at every prime
of \(q_0\). Its discriminant is coprime to that
of the compositum. Transitivity of the different
then gives the displayed formula. The index and
the product formula give
\(C_2=2^{4\varphi(M_{\rm odd})}\), where
\(M_{\rm odd}=M/2^{v_2(M)}\).
\end{proof}

\paragraph{The distinguished embeddings and the level primes.}

\sectionopening{We choose the residue places used in Sections~\ref{sec:covolume} and~\ref{sec:cm-regular-family}.}

Require that \(q_0\) contain the conductor of the maximal
abelian subfield of the original \(K\), as provided by
Kronecker--Weber. After the enlargement in
Proposition~\ref{prop:cm-host-existence}, the maximal abelian
subfield of \(K\) is exactly \(\Q(\zeta_{q_0})\).
Indeed the commutator subgroup of the Galois fiber product
for the enlargement is the commutator of the original group
on its first factor and trivial on its cyclotomic factor.

The first assertion about commutators follows by lifting
two elements of the original group and taking their
commutator. Hence \(K\cap\Q(\zeta_M)=\Q(\zeta_{q_0})\).
Via restriction to \(\Q(\zeta_M)\), \(\Phi\) identifies
with the cyclotomic identity fiber modulo \(q_0\).
Likewise the fiber with \(\pi(\tau)=\pi(c)\) identifies
with the cyclotomic fiber of \(-1\bmod q_0\).

\begin{lemma}[A sparse set of embeddings with conductor growth at \(\ell_*\)]
\label{lem:movable-marking}
As in \cite[Section~4, pp.~25--26]{Dirichlet}, let \(m\) be the least power of \(2\)
at least \(\sqrt{x}\) and let \(r\) be the least power of \(3\)
at least \(x^5\). Put
\[
 s=22\log_2m,\quad Q=2^s,\quad R_{\rm prog}=(r+1-m)5r.
\]
Let \(h_*=v_{\ell_*}(4^{\ell_*-1}-1)\) and let
\(L_0\) be the least power of \(\ell_*\) at least \(100s\).
Use the conductor
\[
 M=q_0\,Q\,\ell_*^{h_*}L_0 .
\]
There is a set \(T_0\) in the prescribed fiber with \(u/v\le B\),
such that for \(\tau_1,\tau_2,\tau_3\in T_0\),
\(\ell\le R_{\rm prog}\) prime, and \(0<i<j<L_0\), the two
congruences
\[
 \tau_2/\tau_1\equiv\pm\ell^i,\qquad
 \tau_3/\tau_1\equiv\pm\ell^j
                 \pmod{M_{\ell'}}
\]
are incompatible on the cyclotomic projections. Also
\(p^{\lceil L_0/2\rceil}\ge k_Xp\) for every prime \(p\),
where \(k_X=r+1-m\).
\end{lemma}
\begin{proof}
Use \(W=x^{\delta/6}\) from Section~\ref{sec:scales} and
choose an integer \(n>66/\delta\). With \(H\) the largest power of \(2\)
with \(H^n\le Q/W\), one has \(H\le W\),
\(Q<2^nH^nW\) and \((2L_0H)^n\le Q\) for large \(x\).
The last inequality follows from \(L_0=O_{\ell_*}(\log x)\).
Select a constant-norm sphere of at least \(H^n/(nH^2)\)
points in \(\{0,\ldots,H-1\}^n\) and read its coordinates
in base \(2L_0H\). The resulting \(S\subset[0,Q)\) has
no nonconstant solution to
\[
 (a+b)e_2\equiv ae_1+be_3\bmod Q,\qquad
 a,b>0,\quad a+b\le2L_0.
\]
Indeed each side lies below \(Q\) with no carries, and
strict convexity on the sphere then gives \(e_1=e_2=e_3\).
Put \(g=1+q_0\ell_*^{h_*}L_0\). Take the lifts of
\(\{-g^e\bmod M:e\in S\}\) as \(T_0\).
The order of \(g\bmod 2^{v_2(q_0)+s}\) is \(Q\)
by \(v_2(g^e-1)=v_2(q_0)+v_2(e)\), so the lifts are distinct.

For \(\ell=2\), the first ratio, squared, would give
\(4^i\equiv1\pmod{\ell_*^{h_*}L_0}\).
If \(o_*\) is the order of \(4\) modulo \(\ell_*\), this
requires \(o_*\mid i\). Since \(\ell_*\nmid(\ell_*-1)/o_*\),
\(v_{\ell_*}(4^{o_*}-1)=h_*\) and the odd-prime lifting
formula then requires \(L_0\mid i\), a contradiction.
For \(\ell\) odd, raising the two ratios to \(2j\) and \(2i\)
gives the preceding affine equation modulo \(Q\) with
\(a=2(j-i)\) and \(b=2i\). It forces equality of all the
exponents. The first squared ratio then requires
\(2^{s+1}\mid\ell^{2i}-1\), whereas
\[
 2^{v_2(\ell^{2i}-1)}
    \le 2i(\ell+1)
    < 2L_0(R_{\rm prog}+1)<Q.
\]
Finally \(u=Q\ell_*^{h_*}L_0\) and
\(u/v<\ell_*^{h_*}L_0n2^n WH^2\le W^6\le B\).
The choice \(L_0\ge100s\) gives
\(2^{\lceil L_0/2\rceil-1}\ge k_X\).
\end{proof}

For the level selection impose complete splitting
in the fixed Galois field \(K\) in the choices of
\cite[Section~4.1 and Proposition~4.2]{Dirichlet}.
Let \(H/\Q\) be a fixed Galois extension. For fixed \(A_0,D_0>0\)
and \(Q\le(\log Y)^{A_0}\), the fixed-field Siegel--Walfisz theorem gives
\begin{align}
 &\sum_{\substack{Y<p\le2Y\\p\ {\rm split\ in}\ H\\p\equiv1\bmod Q}}
                         \log p \nonumber\\
 &\quad=\frac{[H\cap\Q(\zeta_Q):\Q]}
               {[H:\Q]\varphi(Q)}Y+
                           O_{H,A_0,D_0}(Y(\log Y)^{-D_0}).
 \label{eq:marked-level-split}
\end{align}
To obtain this form, apply orthogonality to the ideal
von Mangoldt sums over \(H\) twisted by \(\xi\circ\N_{H/\Q}\),
\(\xi\bmod Q\). The conductors have norm at most
\(Q^{[H:\Q]}\); the fixed-field prime ideal theorem with
Siegel--Walfisz error applies by the classical zero-free
region and Siegel's bound \cite[Section~2.3]{Kai}.
The main term comes from the twists that are trivial on
\(H\), namely the characters of \(H\cap\Q(\zeta_Q)\).
Terms of norm \(p^j\), \(j\ge2\), have total
\(O_H(\sqrt{Y})\) by the bound of Lemma~\ref{lem:degrees}.
At the remaining primes the sum of the log norms is
\([H:\Q]\log p\) if the rational prime splits in \(H\).
This gives \eqref{eq:marked-level-split}.

Take \(q_2=dq_0^{s+6}\), \(Q_{\rm lev}=q_2^2\), and use the
cyclotomic modulus \(M\) of Lemma~\ref{lem:movable-marking}
in the role of \(q_1\) in the parameters of \cite[Section~4.1]{Dirichlet}.
In particular \(Md\mid q_2\) and \(q_2\) contains the
\(s\)-th powers of \(2,5\). These are the divisibilities
used for the old-level character and its scalar inertia
separation. The choice \(q_2=dq_0^{s+6}\) also gives
\(\log Q_{\rm lev}=O_{q_0}(\log x)\) for \(d\le x\).
Apply \eqref{eq:marked-level-split} with \(H=K\) and
\(Q=Q_{\rm lev}\). For each \(d\le x\) in the progression,
\(Q_{\rm lev}=x^{O_{q_0}(1)}\) and \(Md\mid Q_{\rm lev}\).
Thus the congruence to \(1\bmod Q_{\rm lev}\) supplies
splitting in both \(\Q(\zeta_M)\) and \(k_0\).
At \(Y=b^{10}\), and at \(Y=\exp(V_N)\) with \(V_N\) as
in \eqref{eq:cm-log-level-target}, \(\log Y\gg B\).
Choose \(A_0\) so that \(Q_{\rm lev}\le(\log Y)^{A_0}\)
uniformly, then take \(D_0>A_0+1\). The main term
dominates the error. In particular the first interval
\((b^{10},2b^{10}]\subset[b^{10},b^{11}]\) has
\(\gg_K b^{10}/(Q_{\rm lev}B)\) eligible primes.
This exceeds \(h_{k_0}\) by the polynomial class-number
bound in \(d\). Choose one prime of \(k_0\) over each
eligible prime and take two, \(\mathfrak p_0,\mathfrak p_1\),
of the same ideal class. The convention of
\cite[Proposition~4.2, pp.~26--27]{Dirichlet} gives
\[
 (\alpha)=\mathfrak p_0\overline{\mathfrak p_1},\qquad
 \pi_M=\bar\alpha,\qquad
 \pi_M\bar\pi_M=M_{\rm lev}=p_0p_1.
\]
For large \(x\), \(V_N\ge mB\) makes the two intervals disjoint, and
\[
 N_{\rm lev}\in(e^{V_N},2e^{V_N}]
 \quad\Longrightarrow\quad
 0<\log N_{\rm lev}-V_N\le\log 2\le\sqrt B.
\]
An effective alternative for this selection is
\cite[Proposition~4.2]{JaswalCubic}. For fixed \(K\), it gives
\[
 \#\{p\in(Y,2Y]:p\equiv1\bmod Q_{\rm lev},\ p\text{ split in }K\}
 \gg_K \frac{Y}{Q_{\rm lev}^{\,2[K:\Q]+1}\log Y}
\]
whenever \(\log Y\ge C_K(1+\log Q_{\rm lev})^2\).
At both level intervals this count exceeds every fixed power
of \(x\), uniformly in \(d\le x\). It therefore also suffices
for the class group pigeonhole. For \(K=\Q\) the preceding
progression estimate suffices.
The sum-of-two-squares generator satisfies
\(\pi_N\in\mathbb Z[i]\subset E\) and \(\pi_N\bar\pi_N=N_{\rm lev}\).
In the level target, the new root discriminant still satisfies
\(\log\operatorname{rd}(E)=O_K(\log x)\) uniformly for \(d\le x\).
For example, the upper ramification groups of a compositum
surject onto those of the factors and embed into their product.
Integrating \(1-|D^u|^{-1}\) for the local decomposition
groups gives
\(\operatorname{rd}(KE_0)\le\operatorname{rd}(K)
\operatorname{rd}(E_0)\). The latter factor is at most \(dM\)
by the cyclotomic bound. Thus the prime size choices do not
enlarge the level error used in the classical construction.

\part{Theta derivatives and the upper covolume bound}\label{part:jets}
\section{Local models and valuations}

\sectionopening{In this section, we compute the local valuations for the chain of lifts used in Section~\ref{sec:covolume}.}

\subsection{Local Frobenius congruences and exceptional primes}
\label{sec:partner-congruence}

\sectionopening{In this subsection, we transport the Frobenius relations of Section~\ref{sec:cm-host-sums} to the coefficient lattices used in Section~\ref{sec:cm-weighted-jet}.}

Fix \(p\) unramified in \(E\) and inert in \(k_0\), and a
coefficient embedding \(\iota:E\hookrightarrow\overline{\Q}_p\)
above \(w\mid p\). Let \(g_p\) be arithmetic Frobenius at
\(w\). For \(\alpha\) integral above \(p\) and \(\tau\in C\),
the action of \(g_p\) on \(\mathcal O_{E_w}/p\mathcal O_{E_w}\) gives
\begin{equation}\label{eq:integral-partner}
 \iota(c\tau(\alpha))^{p^j}
   \equiv\iota(g_p^jc\tau(\alpha))
   =\iota(cg_p^j\tau(\alpha)),\qquad j\ge1 .
\end{equation}
For odd \(j\), \(cg_p^j\tau\in C\). Applying
\eqref{eq:integral-partner} to each coefficient gives
\[
 \left(\sum_{\tau\in C,i}\iota(c\tau(\alpha_i))z_{\tau,i}\right)^{p^j}
 \equiv
 \sum_{\tau\in C,i}\iota(cg_p^j\tau(\alpha_i))z_{\tau,i}^{p^j}
 \pmod p .
\]
The prime induced by \(\iota\circ\tau\) is
\(\lambda_w(\tau)=\tau^{-1}w\).
For \(s=cg_p^j\) we have
\begin{equation}\label{eq:partner-conj-place}
 \lambda_w(s\tau)=\tau^{-1}g_p^{-j}c^{-1}w
    =c\,\lambda_w(\tau).
\end{equation}
This calculation uses the decomposition group at \(w\).

\begin{proposition}[Exceptional primes and multiplicities of Frobenius pairs]
\label{prop:collision}
In Proposition~\ref{prop:two-marked-sums}, assume in addition
\(\Q(\zeta_{q_0})\subseteq K\), \(\Q(\zeta_M)\subseteq E_0\),
and \(q_0\mid M\). Let \(m=2^k\ge4\) and \(2^{22k}\mid M\).
For the unramified inert primes in that proposition define
\[
 o_p=\ord\bigl(\pi(cg_p)\bigr),
 \qquad r_p=\lceil\log_p m\rceil.
\]
Call \(p\) exceptional when \(p\not\equiv\pm1\bmod m\) and
\(o_p\) is odd and at most \(r_p\).
For exceptional \(p\) there is a subset \(\Lambda_w\) of
\(\lambda_w(\Phi)\) disjoint from \(c\Lambda_w\) such that,
for every \(\tau\in\Phi\), one of
\(\lambda_w(\tau),c\lambda_w(\tau)\) is in \(\Lambda_w\).
For \(\Phi'=\Phi\setminus\lambda_w^{-1}(\Lambda_w)\), we have
\[
 \Phi'\cap(cg_p^j)^{-1}\Phi'=\varnothing\quad(j\ge1\text{ odd}),
 \qquad
 m\mid [k(v):\mathbb F_p]\quad(v\mid p).
\]

For nonexceptional primes, set
\[
 C_p=\sum_{\substack{\tau\in\Phi,\ j\ge1\ {\rm odd}\\
                            cg_p^j\tau\in\Phi}}\frac{a}{p^j}.
\]
If \(p\not\equiv\pm1\bmod m\), then \(mC_p\le2fa/p\).
If \(p\equiv\pm1\bmod m\), then \(mC_p\le2mfa/p\).
\end{proposition}
\begin{proof}
Since \(c\) is central and \(p\) is unramified, a prime over
\(p\) is fixed by \(c\) exactly when
\(c\in\langle g_p\rangle\). If this holds, the exponent expressing
\(c\) as a power of \(g_p\) is odd, by the character \(\chi\).
Then the order of \(g_p\) is twice an odd number, and \(cg_p\)
has odd order. On the other hand the cyclotomic projection of
\(cg_p\) is \(-p\bmod M\).

Suppose \(p\not\equiv\pm1\bmod m\).
Here \(p\) is odd since \(2\mid M\).
We have \(\max(v_2(p-1),v_2(p+1))\le k-1\) and the minimum is
\(1\). For \(h\ge1\),
\[
 v_2(p^{2^h}-1)=v_2(p-1)+v_2(p+1)+h-1\le k+h-1.
\]
The order of \(-p\bmod 2^{22k}\) is a power of two. The
inequality excludes each \(2^h\) with \(1\le h<k\), and
\(p\not\equiv-1\bmod m\) excludes order one. Consequently
\[
 m\mid\ord(cg_p),\qquad
 v_2(\ord(g_p))=v_2(\ord(cg_p)),\qquad
 [k(v):\mathbb F_p]=\ord(g_p)\quad(v\mid p).
\]
The equality of the two valuations follows from
\(c^2=1\), \(cg_p=g_pc\), and \(m\ge4\).
In particular \(c\) fixes no primes above an exceptional \(p\).
Choose one member in \(\lambda_w(\Phi)\) from each conjugate
pair meeting that set. By \eqref{eq:partner-conj-place},
\(\tau\) and \(cg_p^j\tau\) for odd \(j\) induce the two
different members of their pair, so they cannot both lie in
\(\Phi'\).

For \(\tau\in\Phi\), the condition \(cg_p^j\tau\in\Phi\)
is equivalent to \(o_p\mid j\) for \(j\) odd.
The order \(o_p\) is independent of \(w\) by conjugacy.
For nonexceptional \(p\), summing the geometric series gives
\[
 C_p\le
 \begin{cases}
 0,&p\not\equiv\pm1\bmod m,\ o_p\text{ even},\\
 2fa/p^{r_p+1},&p\not\equiv\pm1\bmod m,\ o_p\text{ odd},\\
 2fa/p,&p\equiv\pm1\bmod m .
 \end{cases}
\]
In the second case \(j\ge r_p+1\) and \(m\le p^{r_p}\).
\end{proof}

The contributions from the nonexceptional primes satisfy
\[
 m\sum_{\substack{p\le x_1\\ p\text{ nonexceptional}}}C_p\log p
                  \ll fa(\log(2+x_1))^2.
\]
For the terms with \(p\equiv\pm1\bmod m\) use
\[
 \sum_{\substack{p\le x_1\\p\equiv\pm1\bmod m}}\frac{\log p}{p}
 \ll \frac{(\log(2+x_1))^2}{m}
\]
by summing over \(mj\pm1\), \(j\ge1\), and for the other terms
use \(\sum_{p\le x_1}\log(p)/p\ll\log(2+x_1)\).
The same order \(o_p\) determines the Frobenius cycles in
Section~\ref{sec:cm-hecke-cycles}.

\subsection{A common scalar and integral resolutions for the trace form}
\label{sec:trace-resolutions}

\sectionopening{In this subsection, we construct the polarized trace ideal and the trace resolutions used in Section~\ref{sec:integral-trace-decomposition}.}

We construct integral decompositions of the polarized trace form. The prescribed
length is obtained in Section~\ref{sec:integral-trace-decomposition}.

Take \(E,k_0\) as in Proposition~\ref{prop:cm-host-existence}.
In this family the polarized ideal can be chosen with
\(\zeta=1\) and with support only above \(q_0\). Indeed
at \(d\) the local extension \(E/k_0\) is obtained by base
change of an unramified extension of \(\Q_d\). Thus
\(\mathfrak d_{E/k_0}\) is supported above \(q_0\), where
\(p\) splits in \(k_0\). At each \(p\mid q_0\), let
\(\mathfrak p_+\) be the prime dividing \((1+\sqrt{-d})/2\). At all
\(w\mid\mathfrak p_+\) give \(\mathfrak A\) the exponent
\(-v_w(\mathfrak d_{E/k_0})\), and at the other primes
give it exponent \(0\). Then
\begin{equation}\label{eq:polarized-ideal}
 \mathfrak A\overline{\mathfrak A}\mathfrak d_{E/k_0}=\mathcal O_E.
\end{equation}
Also \(M\mathfrak A\subseteq\mathcal O_E\) and
\(Md\in\mathfrak d_{E/\Q}\). At a prime \(p\mid M\)
the largest upper break of \(K/\Q\) is at most
\(v_p(q_0)-1\); the bound for \(\Q(\zeta_M)\)
is \(v_p(M)-1\). The compositum's upper groups embed
in the product of the upper groups, so their largest
break is bounded by the maximum. Integrating
\(1-|G^v|^{-1}\) from \(-1\) to \(v_p(M)-1\)
gives \(v_w(\mathfrak d_{E/k_0})/e(w/p)\le v_p(M)\).
At \(d\) the relative different is trivial and the
quadratic absolute different is generated by \(\sqrt{-d}\).

Let \(R=\operatorname{rd}(E)/\sqrt d\). Because \(E/\Q\)
is Galois, for every \(w\mid p\) we have
\[
 v_p(R)=v_w(\mathfrak d_{E/k_0})/e(w/p).
\]
This follows by taking absolute norms in the different formula
in the tower \(E/k_0/\Q\), using the common residue degree and
ramification index at \(p\). Choose a positive integer \(h\)
divisible by \(h_{k_0}e(w/p)\) for every \(p\mid q_0\), where
\(h_{k_0}\) is the ideal class number of \(k_0\).
Then \(\mathfrak A^h=(\alpha)\mathcal O_E\) for some
\(\alpha\in k_0^\times\): it is extended from the fractional
ideal with exponent \(-h v_p(R)\) at each \(\mathfrak p_+\).
This ideal is a power divisible by \(h_{k_0}\).
Taking norms in \(k_0\) gives \(\alpha\overline\alpha=R^{-h}\).
If \(\beta_E^h=\overline\alpha^{-1}\), then
\begin{equation}\label{eq:common-period-scalar}
 |\sigma(\beta_E)|^2=R
 \quad(\sigma:\overline{\Q}\hookrightarrow\C),\qquad
 v_p(\iota(\beta_E\,\overline{\tau(x)}))\ge0
 \quad (x\in\mathfrak A\otimes_{\mathbb Z}\mathbb Z_{(p)},\ \tau\in C).
\end{equation}
Here \(\iota\) is any coefficient embedding into
\(\overline{\Q}_p\), and \(v_p(p)=1\).
The valuation assertion follows from
\(\overline{\tau(x)}^h\in\overline\alpha(\mathcal O_E\otimes\mathbb Z_{(p)})\),
since \(\tau\) fixes \(k_0\) and preserves \(\mathfrak A\).
Thus the normalizing scalar is the same at all embeddings
of the induced type. It is a unit away from \(q_0\).
For the algebraic character
\(\lambda=\upsilon|\cdot|_E^{-1/2}\) associated with the
splitting character of Lemma~\ref{lem:cm-unramified-splitting-character},
if \(\mathbf a\) generates
\(\mathfrak A\) at the finite places, then
\[
 \lambda_f(\mathbf a)^h
 =\lambda_f(\alpha)
 =\prod_{\tau\in C}\overline{\tau(\alpha)}
 =\overline\alpha^{\,f}.
\]
The first equality uses the triviality of \(\lambda_f\)
on finite units. Thus the root
\(\lambda_f(\mathbf a)^{-1/f}\) used in the period
normalization of \cite[Section~7.4.3, the prescribed root of the finite splitting-character value]{Dirichlet} equals \(\beta_E\)
up to a root of unity, in both absolute values of
\eqref{eq:common-period-scalar}.
Let \(u_{\rm CM}\) be the algebraic unit of the quadratic
period normalization in \cite[Section~7.4.3, the normalized elliptic periods and the class-cycle unit]{Dirichlet}, and let \(\Omega_0\) be
its original elliptic period. We take the prescribed root
as \(\beta_E\), with
\[
 a_d=\sqrt{2\pi/\sqrt d},\qquad
 \gamma_E=\frac{\beta_E}{u_{\rm CM}}\frac{a_d}{\Omega_0}.
\]
The factor \(u_{\rm CM}^{-1}\) is a unit at every
coefficient prime. At the conjugate elliptic period
\(\Omega_\sigma\) the quadratic period formula gives
\[
 \left|\frac{\sigma(\beta_E/u_{\rm CM})a_d}{\Omega_\sigma}\right|^2
 =\Omega_E^{-1},\qquad
 \Omega_E=\frac{2\pi}{\operatorname{rd}(E)}
                      \exp\bigl(\gamma-L'/L(1,\chi)\bigr).
\]

This construction also supplies the additive data for the
standard Weil model. Set \(j_0=-1/\sqrt{-d}\), with
\(\sqrt{-d}\) having positive imaginary part in the chosen type,
and take the finite idele generating \(\mathfrak A\).
By \eqref{eq:polarized-ideal}, the element \(j_0\) times
the product of this idele and its conjugate gives the inverse
different. Also \((1-j_0^{-1})/2=(1+\sqrt{-d})/2\) is integral.
When the classical splitting character on \(E_0\) is used,
pulling it back by the idele norm \(E/E_0\) gives the prescribed
infinite phase and preserves the sign \(-1\) at a finite
place fixed by conjugation. Indeed at such a place the residue
degrees in the two CM quadratic extensions are both \(2\);
since the extensions are unramified there, the relative residue
degree from \(E\) to \(E_0\) is odd. This last assertion follows
because the map of cyclic decomposition quotients sends the
order-two element of complex conjugation to the nontrivial
order-two element. A norm of a uniformizer therefore contributes
an odd power of \(-1\).

\begin{proposition}[Prime-to-\(p\) integral resolution]\label{prop:resolution}
For the ideal of \eqref{eq:polarized-ideal}, put
\(\zeta=1\). More generally allow a polarized ideal with
\(\zeta\gg0\) satisfying
\(\zeta\mathfrak A\overline{\mathfrak A}\mathfrak d_{E/k_0}
=\mathcal O_E\). For a rational prime \(p\), put
\[
 h(x,y)=\operatorname{Tr}_{E/k_0}(\zeta x\overline y).
\]
There are \(b_p\in\mathbb N\), \(p\nmid b_p\), and
\(v_i\in b_p^{-1}\mathfrak A\), in number at most \(4[E:k_0]\),
with
\begin{equation}\label{eq:resolution}
 x=\sum_i h(x,v_i)v_i\quad (x\in E).
\end{equation}
If \(p\) is inert in \(k_0\), unramified in \(E\), and
\(\mathfrak A\) is the unit lattice and \(\zeta\) a unit
above \(p\), let
\[
 L_i(z)=\sum_{\tau\in C}
                  \iota(\tau(\zeta)\overline{\tau(v_i)})z_\tau .
\]
These coefficients are \(p\)-integral. For odd \(j\ge1\), with
\(s=cg_p\), one has
\begin{equation}\label{eq:weighted-coupling}
 \sum_i L_i(z)^{p^j}L_i(z)
   \equiv
 \sum_{\tau\in C}\iota(s^j\tau(\zeta))z_\tau^{p^j}z_{s^j\tau}
   \pmod p.
\end{equation}
One change of variables by local units makes all the
coupling coefficients on the right equal to \(1\) modulo \(p\).
\end{proposition}
\begin{proof}
The trace dual of \(\mathfrak A\) for \(h\) is
\(\zeta^{-1}\overline{\mathfrak A}^{-1}\mathfrak d_{E/k_0}^{-1}\),
which is \(\mathfrak A\). The form on the localized lattice
over \(\mathcal O_{k_0}\otimes\mathbb Z_p\) is unimodular.
At an inert prime its nondegenerate Hermitian reduction has a
vector of unit norm, by testing the norms of \(x+y\) and
\(x+\lambda y\) with \(\lambda\notin\mathbb F_p\).
At a ramified prime its reduction is a nondegenerate symmetric
form in odd characteristic, with a vector of unit norm.
At a split prime the reduction consists of a perfect pairing
between two factors. Choose a vector from each factor with
pairing \(1\); the pair is a vector of unit Hermitian norm.
Split off the unit-norm line and repeat in the orthogonal
complement to get a basis with unit pivots.

Lift the basis of the reduction to elements of \(\mathfrak A\)
and use Gram--Schmidt over \(k_0\). All pivots are units at \(p\);
this produces a \(k_0\)-basis \(u_1,\ldots,u_f\), integral
in the localized lattice, with \(t_i=h(u_i,u_i)\) positive
rational and \(p\)-adic units. Write
\(t_i^{-1}=a_i/d_i\) with \(a_i,d_i>0\) and \(p\nmid d_i\).
By the four-square theorem, \(a_i d_i=\sum_{k=1}^4 n_{ik}^2\).
Take the trace vectors \((n_{ik}/d_i)u_i\). They are integral
in the localized lattice, and satisfy \eqref{eq:resolution}
since \(t_i^{-1}=\sum_k(n_{ik}/d_i)^2\).
Clear the denominators away from \(p\) by one \(b_p\).

Writing \eqref{eq:resolution} in the embeddings of \(E/k_0\)
gives
\[
 \sum_i\sigma(v_i)\tau(\zeta)\overline{\tau(v_i)}
                    =\one_{\sigma=\tau}.
\]
Apply \eqref{eq:integral-partner} to the coefficients of
\(L_i\). Since \(\zeta\in F\), the resulting congruence
and this last matrix identity give \eqref{eq:weighted-coupling}.

Reduce all coefficients in an algebraic closure of the residue field
and write \(Z_\tau\) for the image of \(\iota(\tau(\zeta))\).
Then \(Z_{s\tau}=Z_\tau^p\). For the change
\(z_\tau=u_\tau z'_\tau\), take nonzero reductions \(u_\tau\)
satisfying
\[
 u_{s\tau}=Z_{s\tau}^{-1}u_\tau^{-p}.
\]
Iterating gives \(u_{s^j\tau}=u_\tau^{p^j}\) for even \(j\)
and \(u_{s^j\tau}=Z_{s^j\tau}^{-1}u_\tau^{-p^j}\) for odd
\(j\). On a cycle of length \(d_0\) the consistency equation
is therefore \(u_\tau^{p^{d_0}-1}=1\) if \(d_0\) is even and
\(u_\tau^{p^{d_0}+1}=Z_\tau^{-1}\) if \(d_0\) is odd.
Both are soluble in the algebraic closure. Lift the
solutions to units in a finite unramified extension of \(E_w\).
They remove the coefficients in
\eqref{eq:weighted-coupling} simultaneously for all odd \(j\).
\end{proof}

The resolution and the congruence apply coordinatewise to
a product of copies of the polarized trace lattice.

\subsection{An integral trace decomposition of prescribed length}
\label{sec:integral-trace-decomposition}

\sectionopening{In this subsection, we combine the trace resolutions of Section~\ref{sec:trace-resolutions} to construct the decomposition used in Section~\ref{sec:vacuum-normal-form}.}

On the polarized trace lattice write \(P_v x=h(x,v)v\).
We construct a positive integral decomposition of length
\(M_{\rm lev}=p_0p_1\) for the lower estimate of
Section~\ref{sec:direction-attained}.

\begin{proposition}[Integral trace decomposition at the two level primes]
\label{prop:integral-trace-decomposition}
There are \(v_i\in\mathfrak A\) and integers \(c_i\ge6fb\)
such that
\[
 \sum_i c_i P_{v_i}=M_{\rm lev}\operatorname{Id}.
\]
For every rational prime \(p\) there is an \(i\) for which
all the coefficients \(\iota(\beta_E\overline{\tau(v_i)})\)
are \(p\)-units, for all \(\tau\in C\) and all coefficient
embeddings \(\iota\) above \(p\).
\end{proposition}
\begin{proof}
Put \(H=Kk_0\) and \(u=[E:H]=M/q_0\).
Choose the polarized ideal \(\mathfrak A_H\) for \(H/k_0\)
with the same choices of \(\mathfrak p_+\).
The different formula gives
\(\mathfrak A_H\mathcal O_E\subseteq\mathfrak A\).
A fixed rational basis of \(K\) consisting of integral
elements is a \(k_0\)-basis of \(H\).
Its Hermitian trace matrix on \(H/k_0\) is
\(\operatorname{Tr}_{K/\Q}(v_i\bar v_j)\), a fixed
positive definite rational matrix. Rational Gram--Schmidt
and the four-square resolution of its reciprocal diagonal
entries, followed by clearing the fixed denominator,
give a trace decomposition in \(\mathcal O_K\subseteq\mathfrak A_H\)
of fixed integral length prime to all but finitely many
\(d\). For the finitely many remaining \(d\), use
Proposition~\ref{prop:resolution} on \(H\) at \(d\),
and clear its denominator prime to \(d\).
This gives the trace decomposition of length \(h_0\) prime to \(d\).
Let \(\zeta=\zeta_M\).
Over \(H\) the minimal polynomial of \(\zeta\) is
\(X^u-\zeta^u\): it has degree \(u\) since
\(K\cap\Q(\zeta_M)=\Q(\zeta_{q_0})\).
Therefore
\[
 \operatorname{Tr}_{E/H}(\zeta^{i-j})=u\one_{i=j},
                \qquad 0\le i,j<u.
\]
Tensor the fixed trace decomposition over \(H\) with \(1,\zeta,\ldots,\zeta^{u-1}\).
The result is an integral trace decomposition \(\mathcal V_1\) on
\(\mathfrak A\) of length \(H_1=u h_0\), with \(d\nmid H_1\).

For a second trace decomposition, write \(s(x,y)=\operatorname{Tr}_{k_0/\Q}h(x,y)\).
The \(s\)-dual lattice is
\(\mathfrak A^\vee=(\sqrt{-d})^{-1}\mathfrak A\)
by Hermitian self-duality and the different of \(k_0\).
Under \(\|x\|^2=s(x,x)\), the two lattices thus have
nonzero vector lengths at least \(\sqrt2\) and
\(\sqrt{2/d}\), respectively.
Seysen's basis theorem \cite[Theorem~7]{Seysen}
gives a \(\mathbb Z\)-basis \(z_i\) of \(\mathfrak A\) with
dual basis \(z_i^\vee\) satisfying
\[
 \max_i\|z_i\|\|z_i^\vee\|
              \le \exp\bigl(O(\log^2(2f))\bigr).
\]
The two lower bounds give
\[
 \max_i\{\|z_i\|,\|z_i^\vee\|\}
       \le \sqrt d\,\exp(O(\log^2(2f))).
\]
The real identity \(x=\sum_i s(x,z_i^\vee)z_i\) has
complex-linear part \(x=\sum_i h(x,z_i^\vee)z_i\);
the remaining summands are conjugate-linear.
Put \(\omega_0=(1+\sqrt{-d})/2\) and \(w_i=d\bar\omega_0 z_i^\vee\).
Then \(w_i\in\mathfrak A\) and
\[
 \sum_i (P_{z_i+w_i}-P_{z_i}-P_{w_i})
        =d(\omega_0+\bar\omega_0)\operatorname{Id}
        =d\operatorname{Id}.
\]
This follows by adding \(\sum_i z_i h(-,w_i)=d\omega_0\operatorname{Id}\)
to its adjoint.

For \(v\ne0\) in \(\mathfrak A\), set \(n_v=h(v,v)\in\mathbb Z_{>0}\).
The map \(n_v\operatorname{Id}-P_v\) preserves
\(\mathfrak A\), since \(h\) is integral there.
By \(P_v^2=n_vP_v\) and self-adjointness, applying this map
to the vectors of \(\mathcal V_1\) gives
\[
 \sum_{z\in\mathcal V_1}P_{(n_v\operatorname{Id}-P_v)z}
 =H_1(n_v\operatorname{Id}-P_v)^2
 =H_1n_v^2\operatorname{Id}-H_1n_vP_v .
\]
Adding \(H_1n_v\) copies of \(v\) gives a positive decomposition
of length \(H_1n_v^2\).
Use one such trace decomposition for every negative term of the signed
identity, omitting zero vectors, to cancel all negative
multiplicities.

Add further trace decompositions of this form for \(1\) and for a
generator \(v_p\) of \(\mathfrak A/p\mathfrak A\)
over \(\mathcal O_E/p\mathcal O_E\) for every \(p\mid q_0\).
Such a generator exists by local principality and the
Chinese remainder theorem. It can be lifted by using
coefficients between \(0\) and \(p-1\) in the \(z_i\) basis,
so its norm is at most \(2fp\sqrt d\,\exp(O(\log^2(2f)))\).
The vectors \(w_i\) have norms at most
\(O(d^{3/2})\exp(O(\log^2(2f)))\).
The resulting trace decomposition \(\mathcal V_2\) has length
\[
 H_2\equiv d\bmod H_1,\qquad
 H_2\le\exp(O_K(\log^2(2f)+\log(2d))).
\]
Indeed the construction adds at most one \(H_1 n_v^2\)
for each of the \(O_K(f)\) added vectors.
For \(p\nmid q_0\), use the vector \(1\) to obtain unit
coefficients by \eqref{eq:common-period-scalar}.
For \(p\mid q_0\), \(v_p\) attains the valuation of
\(\mathfrak A\) at every place above \(p\).
The equality in the defining ideal for \(\beta_E^h\)
then gives \(v_p(\iota(\beta_E\overline{\tau(v_p)}))=0\).

Set \(R_0=\lceil6fb\rceil\). Since \(f=x^{O(1)}\),
\(M_{\rm lev}\ge b^{20}\), and \((\log x)^2=o(\log b)\),
\[
 \gcd(H_1,H_2)=1,qquad
 M_{\rm lev}-R_0(H_1+H_2)\ge H_1H_2 .
\]
Choose \(0\le j<H_1\) giving the residue of the left side
as \(jH_2\bmod H_1\). The difference is a nonnegative
multiple of \(H_1\). Adding \(R_0\) copies of each
decomposition then gives the claimed multiplicities.
\end{proof}

\subsection{The vacuum expansion and the local derivative estimate}
\label{sec:vacuum-normal-form}

\sectionopening{In this subsection, we use the trace decomposition of Section~\ref{sec:integral-trace-decomposition} to obtain the local expansions for Section~\ref{sec:cm-weighted-jet}.}

We expand the elliptic vacuum along the integral trace decomposition of
Section~\ref{sec:integral-trace-decomposition}. This gives the derivative estimates used in
Section~\ref{sec:cm-weighted-jet}.

Use the lattice \eqref{eq:polarized-ideal} with \(\zeta=1\)
and the CM elliptic lattice
\(\mathcal L_0=\Omega_0\mathcal O_{k_0}\) of the classical proof.
Take \(5040\mid M\) and a classical splitting character on
\(E_0\), so the standard Weil data and Fourier inversion are
available as above. We retain the same \(E\), \(\mathfrak A\),
and scalar \(\beta_E\) for all rational primes.

For a fixed \(p\), standard data of level one here means the
\(p\)-integral span of translates of the integral vacuum by
vectors integral in \(\mathfrak A^r\) at \(p\), in a standard
space of rank \(r\) over \(E\). Let \(b_p,v_i\) be as in
Proposition~\ref{prop:resolution}, used in each coordinate.
The complex linear forms
\[
 L_i(z)=\sum_{\tau\in C}\overline{\tau(v_i)}z_\tau
\]
are written in the coordinates of \(\mathcal L_0\): in Fock
coordinates the argument of the elliptic theta function is
\((\Omega_0/\sqrt{2\pi/\sqrt d})L_i(z)\).
With this normalization the sum of the pulled-back Hermitian
forms is the Fock Hermitian form by \eqref{eq:resolution}.
On the lattice \(b_p\mathfrak A\) the pulled-back linear
forms take values in \(\mathcal L_0\). This is because
\(\operatorname{Tr}_{E/k_0}(x\overline{v_i})\) is integral
for \(x\in b_p\mathfrak A\).
The elliptic theta multiplier for a period \(l\) is the
canonical multiplier for multiplication by
\(\overline{(1+\sqrt{-d})/2}\), as in
\cite[Section~20.1, the canonical multipliers and multiplication formula]{Dirichlet}.
The linear forms commute with this multiplication, and the
canonical multipliers multiply under the sum of the pulled-back
forms. Consequently the product of normalized elliptic theta
functions evaluated on the trace vectors is a theta function for
\(b_p\mathfrak A^r\) with the required sign convention.

The signed-line realization and vacuum projection of
Section~\ref{sec:cm-marked-signed-lines} give a vector
\(F_0\) with this product as its entire theta function.
In particular \(\theta(F_0)=1\).
Write \(v_0\) for the vacuum vector of the inversion and
\(v_{\rm int}\) for its integral normalization. With
\(y\) ranging through representatives of
\(b_p^{-1}\mathfrak A^r/\mathfrak A^r\), and \(\gamma\)
through \(\mathfrak A^r/b_p\mathfrak A^r\), inversion reads
\[
 c_y v_0=\sum_\gamma\widetilde\rho(\gamma)\rho(-y)F_0,\qquad
 \sum_y c_y\rho(y)v_0=b_p^{2fr}F_0.
\]
Here \(\rho\) denotes the finite Heisenberg translation and
\(\widetilde\rho\) its signed version. Apply the theta functional
to the second identity, using
\(\theta(\rho(y)v_0)=v_0(y)\). Multiplying the first identity
by \(b_p^{-2fr}v_{\rm int}(y)\) and summing gives
\[
 v_{\rm int}
 =b_p^{-2fr}\sum_{y,\gamma}v_{\rm int}(y)
                   \widetilde\rho(\gamma)\rho(-y)F_0,
\]
since \(v_{\rm int}(y)v_0=v_0(y)v_{\rm int}\).
The coefficients are integral at \(p\); the Heisenberg phases
are roots of unity. For a level-one translate, choose a rational
representative modulo \(b_p\widehat{\mathfrak A}^{\,r}\) by
additive approximation. This retains integrality above \(p\):
\(b_p\) is a \(p\)-unit. The image of such a representative
under each trace form has denominator prime to \(p\) in \(k_0\).
All elliptic shifts of the factors are therefore of order prime
to \(p\).

\paragraph{The exponent for a nonsplit prime.}
For inert \(p\), retain \(s_e=cg_p^e\) for odd \(e\).
For \(p=d\), the decomposition group at \(w\) in
\(\operatorname{Gal}(E/\Q)=\operatorname{Gal}(L/\Q)
\times\operatorname{Gal}(k_0/\Q)\), where \(L=K\Q(\zeta_M)\),
has inertia generated by \(a_d=(1,c|_{k_0})\).
Choose the unramified lift \(g_d=(g_{L,d},1)\).
Set \(s_e=a_d c g_d^e\in C\), for \(e\ge0\).
For this choice, \eqref{eq:integral-partner} holds
modulo \(\pi_d=\sqrt{-d}\) with right hand side
\(\iota(s_e\tau(\alpha))\), since \(a_d\) is inertial.
At these primes \(\beta_E\) of \eqref{eq:common-period-scalar}
is a unit. In the following formula write \(\pi_p=p\) at
inert \(p\), \(I_p\) for the odd positive integers there,
and \(I_d=\{0,1,\ldots\}\).

After the change of Taylor coordinates by \(\gamma_E\)
and any additional \(p\)-integral scalar, a standard datum
has a Taylor series \(F(z)\) with the normal form
\begin{equation}\label{eq:local-normal-form}
 F(\varpi z)
 =W(z)\exp\!\left(\frac{\varpi^{p+1}}{p}
       \sum_{e\in I_p,\ j\ge0}\lambda_{ej}
               \left(\sum_{\tau,i}
                     z_{\tau,i}^{p^e}z_{s_e\tau,i}\right)^{p^j}
             \right)
\end{equation}
with integral \(W,\lambda_{ej}\), and
\[
 v_p(\varpi)=
   \begin{cases}1/(p^2-1),&p\text{ inert in }k_0,\\
                 1/(2p-2),&p=d.
   \end{cases}
\]
Here are the reductions to the one-variable calculation.
Take an integer \(k\) prime to \(p\) killing all the shifts in
the finite expansion above. Apply the elliptic
theta translation formula of
\cite[Section~20.1, the translated sections and multiplication quotients]{Dirichlet}
with multiplication by \(k\).
Each translated product becomes the product of
\(\theta(L_i(z)/k)^{k^2}\) times an integral series in the
elliptic parameters at \(L_i(z)/k\).
The trace vectors \(v_i/k\) with multiplicity \(k^2\) still
satisfy \eqref{eq:resolution}. After \(z\mapsto\varpi z\) the
parameter series is integral. In the elliptic exponential
formula of \cite[Sections~20.3.1 and~22.1]{Dirichlet}, the
couplings before multiplication by \(\varpi^{p+1}/p\) are
powers of \(X^{p^e+1}\) modulo \(\pi_p\).
Apply the coefficient congruence \eqref{eq:integral-partner} to the
resolution of the identity
\eqref{eq:weighted-coupling}, with \(\zeta=1\), to obtain
the displayed couplings of \eqref{eq:local-normal-form}
modulo \(\pi_p\). This is valid at \(d\) by the inertial
calculation just given. The difference in the exponent
after the multiplication has coefficient valuations at least
\[
 v_p\bigl(\varpi^{p+1}\pi_p/p\bigr)=1/(p-1).
\]
Its exponential is integral by the bound on \(v_p(n!)\).
Thus it can be absorbed in \(W\). The coupling coefficients
from the elliptic formula and the common scalar are the same
for all products in this expansion, so their \(p\)-integral
linear combination has the same form.

At \(d\), inertia acts trivially on \(K\), so
\(\pi(s_j)=\pi(c)\pi(g_d)^j\) for \(j\ge1\).
Set \(r_i=(a/d^j-\kappa_i)_+\) in this calculation.
Counting the preimages of \(T_0\) in \(\Phi\) gives
\begin{equation}\label{eq:cm-ramified-marked-top}
 \sum_{\tau\in\Phi}(a/d^j-\kappa(s_j\tau))_+
  =u r_2+v\one_{\pi(g_d)^j=1}(r_1-r_2).
\end{equation}
The logarithmic-derivative coefficient at \(d^j\) in the
short quotient is \(N\log d\,\one_{\pi(g_d)^j=1}\).
The field \(K\) is unramified at \(d\), and \(L_{K,d}\) has Euler
factor one above \(d\). For the long quotient the
coefficient is \(\log d\). The derivative sum weights
\eqref{eq:cm-ramified-marked-top} by \(2\nu_d\log d=\log d\),
as required. In the sum comparing the weights at \(\tau\) and
\(s_j\tau\), the count of \(T_0\cap s_j^{-1}T_0\) is conjugacy invariant by the same
central-kernel argument as in \eqref{eq:marked-frob-dir}.
At \(d\), we have \(s_j\Phi\cap\Phi=\varnothing\) for every \(j\ge0\),
including the exponent zero in the derivative estimate, since
\(-d^j\bmod q_0\) is never \(1\). Indeed,
\(d^2\equiv1\bmod q_0\) and \(d\not\equiv\pm1\bmod q_0\).

\paragraph{Ordinary integrality at the other primes.}
Let the finite translate have parameter \(x\) such
that \(\delta x\) is integral in the polarized lattice
at \(p\), for \(\delta\in\mathcal O_{k_0}\setminus\{0\}\).
For \(p\ne d\) its derivatives at the origin in coordinates scaled by
\(\bar\delta\gamma_E\)
are integral. To see this, use the prime-to-\(p\)
vacuum expansion above and approximate each finite
translate by a rational \(\gamma\) with \(\delta\gamma\)
integral in the localized lattice.
Take an integer \(k\) prime to \(p\) such that \(k\delta\)
kills all the elliptic shifts modulo \(\mathcal L_0\).
The translation and multiplication formula of \cite[Section~20.1, the translated product and its integral parameter series]{Dirichlet}
expresses the normalized section as a product of
elliptic theta powers at the forms
\((\beta_E/u_{\rm CM})L_i/k\), times an integral series in
their elliptic parameters \(y\).
The forms have integral coefficients by
\eqref{eq:common-period-scalar}.

In the elliptic coordinates \(g=-\log\theta\) satisfies
\(g''=g''(0)+x(y)\), with \(x(y)\) integral.
The degree-two coefficients of the two multiplication
quotients for \((1\pm\sqrt{-d})/2\) give
\(\sqrt{-d}\,g''(0)/2\) integral, as in \cite[Section~20.1, the quadratic coefficients of the two CM multiplication quotients]{Dirichlet}.
Thus \(g''\) is integral as a series in \(y\) when
\(p\ne d\). The ring generated by the integral series
in \(y\), by \(\theta\), and by \(g'\) along the forms
is stable under the coordinate derivatives: use
\(\theta'=-\theta g'\) and the integral differential
equation for \(y\). All its constant terms are integral.
This proves the desired integrality for all derivatives.
For an integral linear combination of translates the same
statement follows by linearity.
In particular at the two level primes \(p_0,p_1\) the
translations supported on \((\bar\pi_M)\) use
\(\delta=\bar\pi_M\), so the coordinate multiplier
\(\bar\delta\gamma_E\) is \(\pi_M\gamma_E\). The argument then introduces
no loss from their denominators.

\subsection{Weighted bounds for theta derivatives}\label{sec:cm-weighted-jet}

\sectionopening{In this subsection, we apply the local expansions of Section~\ref{sec:vacuum-normal-form} to the Weyl matrix coefficients.}

For a local theta section \(F\) and a multi-index \(\alpha\),
we use
\[
 \partial^\alpha F(0)=\alpha!\,[z^\alpha]F(z).
\]
The estimates below concern the derivatives on the left.

Let \(\kappa_\tau(h)\) be the number of columns of height \(h\)
at \(\tau\in C\), with \(1\le h<n\), where \(n\) is the number
of matrix indices in the theta variables. Write \(B_0=\sum_{\tau,h}h\kappa_\tau(h)\).
Each Weyl filling \(\mathfrak t\) selects a list of matrix indices in each
column. For integral direction matrices \(y_\tau\), let \(P_y\)
be the product, over the columns of \(\mathfrak t\), of the
minors of \(z_\tau y_\tau\) on those matrix indices and the first \(h\)
columns. Fix a subset \(U\subseteq C\) and
weights \(w_{\tau,h,b}\in\mathbb Z_{\ge0}\), where \(b\) denotes
an index. Assume, for \(e\in I_p\) and \(h,h'\) with
\(\kappa_\tau(h)\kappa_{s_e\tau}(h')>0\), that
\begin{equation}\label{eq:cm-charge}
 w_{\tau,h,b}+w_{s_e\tau,h',b}\ge1
 \quad\text{if }h=1\text{ and }
             \bigl(\tau\in U\text{ or }(h'=1,\ s_e\tau\in U)\bigr).
\end{equation}
Let \(W_{\mathfrak t}\) be the sum of the weights
\(w_{\tau,h,b}\) over the boxes of the filling. Set
\[
 \begin{aligned}
 \kappa^\circ_\tau(h)&=(1-\one_{h=1}\one_{\tau\in U})
                        \kappa_\tau(h),&
 B_\circ&=\sum_{\tau,h}h\kappa^\circ_\tau(h),\\
 A_\tau&=\kappa^\circ_\tau(1),&
 C_\tau&=\sum_{h>1}\kappa^\circ_\tau(h),&
 J_\tau&=\sum_{h>1}h\kappa^\circ_\tau(h).
 \end{aligned}
\]
For \(\sigma=s_e\tau\), define
\[
 D_{\tau,e}
  =\min(A_\tau/p^e,A_\sigma+C_\sigma)
     +C_\tau/p^e+\min(J_\tau/p^e,J_\sigma).
\]
Set \(\nu_p=v_p(\pi_p)\) and
\(\gamma_p=(p-1)^{-1}-v_p(\varpi)\). The resulting count is
\begin{align}
 H_p(\kappa^\circ)
 &= \nu_p\sum_{\substack{e\in I_p\\e\ge1}}\sum_{\tau\in C}
 \left\{\left(\frac{A_\tau}{p^e}-A_\sigma-C_\sigma\right)_+
       +\left(\frac{J_\tau}{p^e}-J_\sigma\right)_+
       -\frac{C_\tau}{p^e}\right\}
       -\one_{p=d}\nu_d\sum_{\tau\in C}D_{\tau,0}.
 \label{eq:cm-jet-count}
\end{align}

\begin{proposition}[Valuations of weighted theta derivatives]\label{prop:cm-jet}
For \(F\) of the form \eqref{eq:local-normal-form}, one has
\begin{equation}\label{eq:cm-jet-bound}
 v_p(P_y(\partial)F(0))+W_{\mathfrak t}
 \ \ge\
 H_p(\kappa^\circ)+\gamma_p(B_0-B_\circ)
 -f n^3\bigl(1+\log_p\max(1,B_0)\bigr).
\end{equation}
For a fixed target filling, the same bound holds for each
Schur matrix entry with that filling.
\end{proposition}
\begin{proof}
Use the integral changes of directions in
\cite[Section~20.3.2]{Dirichlet} with
\[
 (e,\tau)\longmapsto s_e\tau,\qquad
 S=\{e\in I_p:p^e\le B_0\}.
\]
The linear congruences in those calculations are imposed
successively for each prescribed pair of directions.
They give an integral \(h\)-by-\(h\) change of the
first \(h\) directions at each \((\tau,h)\).
It makes the pairings \(\sum_i y_{\tau,i,k}^{p^e}y_{\sigma,i,k'}\)
divisible by \(\pi_p\) except for the pairs specified in
\eqref{eq:cm-charge}. The sum of the determinant valuations
with multiplicity \(\kappa_\tau(h)\) is at most
\(\nu_p\sum_{e\in S,\tau}D_{\tau,e}\).
This is the deduction formula for \(\kappa^\circ\),
because \(\kappa^\circ_\tau(h)=\kappa_\tau(h)\) for \(h>1\). If \(B_0=0\), the constant term is integral.

In each changed direction variable at matrix index \(b\) also insert
the factor \(p^{w_{\tau,h,b}}\).
Each coupling in \eqref{eq:local-normal-form} pairs
directions at the same matrix index. Condition \eqref{eq:cm-charge}
therefore supplies \(\pi_p\) in the exempt pairs as well.
Only \(e\in S\) enters through degree \(B_0\).
As \(v_p(\varpi^{p+1}\pi_p/p)=(p-1)^{-1}\), the resulting
series through degree \(B_0\) is integral.
The determinant differential operator in the changed
variables has integral coefficients and degree \(B_0\).
There are at most \(f n^3\) direction variables, indexed by
\((\tau,h,b,k)\) with \(k\le h<n\). For every multi-index
\(\alpha\) of degree \(B_0\), Legendre's formula gives
\[
 v_p(\alpha!)\ge \frac{B_0}{p-1}
                  -fn^3(1+\log_p\max(1,B_0)).
\]
By the chain rule the transformed derivative is the original derivative
multiplied by \(\varpi^{B_0}p^{W_{\mathfrak t}}\)
and the product of the change-of-direction determinants,
with their column multiplicities. Subtract their valuations.
Enlarge the nonnegative deduction sum to \(I_p\) and use
\[
 \gamma_p=\nu_p\sum_{\substack{e\in I_p\\e\ge1}}p^{-e},\qquad
 \nu_p\sum_{e\in I_p,\ \tau}D_{\tau,e}
       =\gamma_p B_\circ-H_p(\kappa^\circ).
\]
The second identity follows by \(\min(u,v)=u-(u-v)_+\).
This gives \eqref{eq:cm-jet-bound}.

For the Schur estimate, the expansion of the
product of minors in the Weyl basis has coefficient
polynomials in the directions that remain linearly independent
in the residue field \cite[Section~20.3.2]{Dirichlet}. Divide the vector of Schur derivative entries by
an entry of maximal norm if the vector is nonzero and reduce modulo
the maximal ideal. The resulting nonzero polynomial takes a
nonzero value over the infinite residue field of \(\mathbb C_p\).
Lift such a point to integral directions \(y\). The product
of minors has norm equal to the maximal norm, so the
inequality bounds every entry.
\end{proof}

\subsection{Frobenius cycles and lengths of Hecke cokernels}
\label{sec:cm-hecke-cycles}

\sectionopening{We bound the normalized lengths of the cokernels of
the local Hecke operators on the source lattice modulo powers of \(p\).
Section~\ref{sec:cm-chain-valuations} uses these bounds on the original
source.}

Fix an exceptional prime \(p<x_1\) and the set \(\Lambda_w\)
of Proposition~\ref{prop:collision}. Let \(\mathcal M_p\) be
the integral module of the original source of dimension \(D_X\)
and rank \(k_X\). Its level is free with hyperspecial factors
above \(p\), and its weight has \(a\one_\Phi(\tau)\) columns of
height one, no other columns, and determinant exponent zero.
For \(\lambda\in\Lambda_w\) set
\[
 A_\lambda=a\,|\{\tau\in\Phi:\lambda_w(\tau)=\lambda\}|,\qquad
 T_\lambda^{\rm sc}=p^{A_\lambda}T_{\lambda,r_p},
\]
where \(T_{\lambda,r_p}\) is the unnormalized split double-coset
operator of \cite[Section~20.3.3]{Dirichlet} for
\(\operatorname{diag}(pI_{r_p},I_{k_X-r_p})\).

\begin{proposition}[Hecke cokernel length on the CM source]\label{prop:cm-colength}
Fix \(K,q_0,\delta\) and use the growth parameters of
\cite[Sections~4 and~4.1]{Dirichlet}. For \(k_0=\Q(\sqrt{-d})\) with
an allowed \(d\le x\), the threshold for \(x\) is
independent of \(d\).
The operator \(T_\lambda^{\rm sc}\) preserves \(\mathcal M_p\).
For \(j_0\ge1\), its cokernel on
\(\mathcal M_p/p^{j_0}\mathcal M_p\) satisfies
\begin{equation}\label{eq:cm-colength}
 \operatorname{len}_p\bigl(
    \mathcal M_p/(T_\lambda^{\rm sc}\mathcal M_p+p^{j_0}\mathcal M_p)
                       \bigr)
 \le D_X\left(\frac{12A_\lambda}{mp}+\frac{j_0}{m^2 f}\right).
\end{equation}
\end{proposition}
\begin{proof}
Write \(u_p=cg_p\) and \(e=o_p\). Choose \(\tau_0\in\Phi\)
inducing \(\lambda\). The condition
\(\lambda_w(\sigma)\in\{\lambda,c\lambda\}\) is equivalent to
\(\sigma\tau_0^{-1}\in\langle g_p,c\rangle\).
The intersection of this group with \(C\) is
\(\langle u_p\rangle\), since \(g_p\) and \(c\) both act
nontrivially on \(k_0\). Intersecting the orbit
\(\langle u_p\rangle\tau_0\) with \(\Phi\) gives exactly
\[
 t_i=u_p^{ei}\tau_0,\qquad
 i\in\mathbb Z/N_p\mathbb Z,\qquad
 N_p=\ord(u_p)/e .
\]
Indeed a power \(u_p^j\tau_0\) is in \(\Phi\) exactly when
\(\pi(u_p)^j=1\). Since \(e\) is odd, the induced
primes alternate between \(\lambda\) and \(c\lambda\).
Thus \(N_p\) is even and \(A_\lambda=aN_p/2\).

Define the oriented embeddings of the valuation ring
at \(\lambda\) by \(\iota_i=\iota\circ t_i\circ c^i\).
They take values in the coefficient valuation ring, and
\[
 \iota_{i+1}=\iota\circ g_p^e\circ t_i\circ c^i,\qquad
 \iota_{i+1}(z)\equiv\iota_i(z)^{p^e}\pmod p.
\]
Since \(c\notin\langle g_p\rangle\) and \(\ord(g_p)\) is
even, \(\ord(u_p)=\ord(g_p)\).
Consequently the residue cardinality is
\(q=p^{eN_p}=P^{N_p}\), \(P=p^e\).

The split local group is \(\mathrm{GL}_{k_X}(E_\lambda)\).
Evaluation at integral class representatives identifies the
gauge with the product of the integral Weyl modules.
Such representatives are obtained by weak approximation
in the Cayley chart of the unitary group, and freeness of
the level removes all class stabilizer conditions on the
values. In the Hecke edge calculation of
\cite[Sections~21.1--21.7 and Proposition~21.1]{Dirichlet},
the tensor factors above \(\lambda,c\lambda\) with nonzero
weight now have precisely the oriented embeddings \(\iota_i\).
At every other positive-weight embedding, the rational part
on an edge is integral invertible. This follows by evaluating
the edge at the induced finite prime and its conjugate,
where it lies in the hyperspecial group.
The edge operator consequently has \(N_p\) degree-\(a\)
symmetric-power letters with alternating parity, and an
integral invertible transition on the remaining factors.
The parity-\(\lambda\) depths are normalized by
\(p^{aN_p/2}=p^{A_\lambda}\).
These are the coordinate and congruence hypotheses of the
cokernel length estimate for the local edge operator along a
Frobenius cycle in \cite[Section~21.7 and Proposition~21.1]{Dirichlet}.

For \(\theta=(m^2f)^{-1}\) the numerical conditions are
\[
 0<2r_p\le k_X,\qquad
 a^4\le q,\qquad
 (N_p k_X\log q/\theta)^5 P^{3r_p}\le a.
\]
For the middle condition use \(eN_p\ge m\) and
\(\log a=O(\log b)\) with \(\log b=o(m)\).
For the last, \(N_p\le f=x^{O(1)}\), \(e\le r_p=O(\log x)\),
and \(p<x_1\). Hence the logarithm of its left side is
\(O(\log x+(\log x)^2\log x_1)=o(\log b)\).
The edge estimate bounds the length divided by \(D_X\)
by \(3N_p a(P^{-2r_p}+r_p^2/(k_XP))+\theta j_0\).
Since \(p^{r_p}\ge m\), \(k_X\ge m r_p^2\), and \(P\ge p\),
\[
 3N_p a\left(P^{-2r_p}+\frac{r_p^2}{k_X P}\right)
             \le \frac{6N_p a}{mp}
             =\frac{12A_\lambda}{mp}.
\]
This proves \eqref{eq:cm-colength}.
\end{proof}

Take \(Y_p=\prod_{\lambda\in\Lambda_w}T_\lambda^{\rm sc}\)
and \(j_p=\lceil 2mfa/p\rceil\). In the quotient
\(\mathcal M_p/p^{j_p}\mathcal M_p\) lengths of cokernels are
subadditive under composition. For two integral maps \(A,B\),
the extra quotient \(\operatorname{im}(A)/\operatorname{im}(AB)\)
is an image of the cokernel of \(B\). Apply this with
\(\sum_\lambda A_\lambda\le fa\) and \(|\Lambda_w|\le f\).
It gives
\begin{equation}\label{eq:cm-colength-product}
 \frac{\operatorname{len}_p\bigl(
 \mathcal M_p/(Y_p^m\mathcal M_p+p^{j_p}\mathcal M_p)\bigr)}
 {D_X}
 \le \frac{14fa}{p}+\frac{1}{m}.
\end{equation}
The logarithmic sum of these normalized lengths over
exceptional \(p<x_1\) is \(O(fa\log(2+x_1))\), using
\(\sum_{p\le x_1}\log p\ll x_1\) and \(x_1\ll a\).
This bound uses the original source module and the same
condition as the weighted derivatives of Proposition~\ref{prop:cm-jet}.

\subsection{Valuations along the chain of lifts}\label{sec:cm-chain-valuations}

\sectionopening{In this subsection, we sum the local valuations and identify the prime expression of Section~\ref{sec:cm-host-sums}.}

In the classical chain of \(m\) lifts, let \(\kappa_{j,\tau}(h)\)
count columns of height \(h\) in the diagram for lift \(j\).
The weight formula of \cite[Section~20.2, especially \textup{(CG1)}]{Dirichlet}
gives
\[
 \begin{aligned}
 n_j&=k_X+j(t+1),&
 \kappa_{j,\tau}(1)&=a\one_\Phi(\tau),\\
 C_{j,\tau}&=\sum_{1<h<n_{j+1}}\kappa_{j,\tau}(h),&
 J_{j,\tau}&=\sum_{1<h<n_{j+1}}h\kappa_{j,\tau}(h).
 \end{aligned}
\]
With the weights \(\kappa_\tau\) of Section~\ref{sec:scales}, it follows that
\begin{equation}\label{eq:cm-chain-weight}
 C_{j,\tau}\le\kappa_\tau+O(x^{60}),\qquad
 k_X\kappa_\tau\le J_{j,\tau}
       \le k_X\kappa_\tau+O(x^{60}).
\end{equation}
Indeed the height-\(k_X\) count is \(\kappa_\tau+O(r^8)\)
and the other heights have \(O(r^8)\) columns, with
\(r=3^{\lceil\log_3(x^5)\rceil}\), \(t=5r\),
and \(n_m=O(x^{11/2})\).

For \(p<x_1\) nonsplit in \(k_0\), write
\begin{align}
 G_p={}&m\nu_p\sum_{\substack{e\in I_p\\e\ge1}}
        \left\{\sum_{\tau\in\Phi}(a/p^e-\kappa_{s_e\tau})_+
              +k_X\sum_{\tau\in C}
                      (\kappa_\tau/p^e-\kappa_{s_e\tau})_+\right\}.
 \label{eq:cm-chain-valuation}
\end{align}
These valuations vanish at \(p\ge x_1\) and at split primes.
For the valuations below suppose the chain uses the
standard local data of Section~\ref{sec:vacuum-normal-form}
at \(p\). If the chain is a linear combination of such
chains, its coefficients are required to be \(p\)-integral
in the same scalar normalization.

\paragraph{Valuation for a single lift.}
For \(U\subseteq C\), put
\[
 C_p(U)=\nu_p a\sum_{\substack{e\in I_p\\e\ge1}}
   \frac{|\{\tau\in\Phi\setminus U:s_e\tau\in\Phi\setminus U\}|}{p^e}.
\]
Let \(d_{pj}(U)\) be the right side of \eqref{eq:cm-jet-bound}
for lift \(j\). Uniformly for \(p<x_1\),
\begin{equation}\label{eq:cm-one-arrow}
 d_{pj}(U)\ge
     G_p/m-C_p(U)+\nu_p|\Phi\cap U|a/x_1
                  -\frac{faB^2}{mp}-O(fb)\one_{p=d}.
\end{equation}
For the first positive part in \eqref{eq:cm-jet-count}, set
\(A_\tau=a\one_{\Phi\setminus U}(\tau)\).
For \(\tau\in\Phi\setminus U\), replacement of
\((a/p^e-\kappa_{s_e\tau})_+\) by
\((A_\tau/p^e-A_{s_e\tau}-C_{j,s_e\tau})_+\)
loses at most \(O(x^{60})\) plus \(a/p^e\) if both
height-one parts survive. For \(\tau\in\Phi\cap U\) use
the term \(a/p^e\) in \(\gamma_p(B_0-B_\circ)\).
When \(e=1\) it also contributes \(a/x_1\), since
\(\kappa_{s_1\tau}\ge a/x_1\) and \(p<x_1\).
For the other positive part use
\[
 k_X(\kappa_\tau/p^e-\kappa_{s_e\tau})_+
 \le (J_{j,\tau}/p^e-J_{j,s_e\tau})_++O(x^{60}).
\]
Both contributions to \(G_p\) vanish for \(p^e\ge x_1\).
Thus their errors have sum \(O(fx^{60}(1+\log x_1))\).
The negative column term contributes \(O(f(b+x^{60})/p)\).
At \(d\) the extra deduction \(D_{\tau,0}\) has each
term \(O(b+k_X a/x_1+x^{60})\). In the first minimum
both places cannot be in \(\Phi\), and in the last both
cannot be in \(T_0\), since
\(s_0|_{\Q(\zeta_{q_0})}=-1\).
The rank and degree error of \eqref{eq:cm-jet-bound}
is \(O(fn_m^3(1+\log(f(a+k_X b+x^{60}))))\).
Apart from the \(e=0\) deduction at \(d\), these errors
are \(O(fa/(mp))\) in the stated range. Here
\(x/m\to\infty\), \(p\le x_1\), \(k_Xm/x_1\to0\), and
\(\log x_1/\log x,\ \log b/\log x_1\to\infty\). For the \(e=0\) term at \(d\)
retain separately the \(O(fb)\) bound, using
\(k_X a/x_1+x^{60}=o(b)\).
This proves \eqref{eq:cm-one-arrow} with \(d\le x\).

\paragraph{Valuation on the local Hecke image.}
Take \(U=\lambda_w^{-1}(\Lambda_w)\).
For \(\tau_0\in\Phi\) inducing \(\lambda\in\Lambda_w\),
the embeddings inducing \(\lambda\) or \(c\lambda\)
are in \(\langle u_p\rangle\tau_0\).
Their images under \(\pi\) lie in
\(\langle\pi(u_p)\rangle\), a group of odd order.
The nontrivial involution \(\pi(c)\) is outside this group,
so none of these embeddings belongs to \(T_0\).
For odd \(e\), the map \(\tau\mapsto s_e\tau\) interchanges the
embeddings inducing \(\lambda\) and those inducing \(c\lambda\).
Both sets have weight \(a/x_1\) at each embedding.
In particular the sums of the determinant weights agree
on the two sides, as these weights depend only on
\(\kappa_\tau\).

At a split Hecke neighbor of index at most \(r_p\) above
\(\lambda\), the integral factors leave a diagonal with
\(p\) on some set \(J_\lambda\) of at most \(r_p\) matrix indices.
Its exponents of the inverse coordinate change per box are \(+1\) on the
\(\lambda\)-side and \(-1\) on the \(c\lambda\)-side for
indices in \(J_\lambda\), and zero at the other indices.
Assign weight one to the indices outside \(J_\lambda\) in height-one
columns on the inducing side, and the indices in
\(J_\lambda\) in every column on the conjugate side.
The relation between the induced places in \eqref{eq:partner-conj-place}
gives \eqref{eq:cm-charge}. Applying
Proposition~\ref{prop:cm-jet}, the sum of the weights and
exponents of the inverse coordinate change is bounded by
\[
 \sum_\lambda A_\lambda +r_p\sum_{\tau\in U} C_{j,\tau}.
\]
Indeed on the inducing side each height-one box contributes
one, and each other column contributes at most \(r_p\)
by strict increase down columns. The conjugate side
contributes zero, and the determinant exponents cancel.

For a chain of locally spherical theta maps the split
Hecke transfer of \cite[Section~20.3.3]{Dirichlet}
applies at each \(\lambda\). Its local identity is the
finite-field \(q\)-binomial theorem on the integral matrix
lattice at a split place. Both \(k_X=r+1-m\) and \(t+1\)
are even, so the consecutive ranks are even as required
in the splitting-character cancellation. In the notation
\(Q_\lambda=|\mathcal O_E/\lambda|\), \(z_\lambda=\sqrt{Q_\lambda}\),
the Hecke polynomial on rank \(n_j\) is
\(\sum_i(-u)^i Q_\lambda^{\binom i2}T_{j,\lambda,i}\).
Across a lift, the target polynomial equals the source
polynomial at \(z_\lambda^{t+1}u\) times
\(\prod_{h=0}^t(1-Q_\lambda^h z_\lambda^{n_j}c_{j,\lambda}u)\)
where \(c_{j,\lambda}\) is the uniformizer value of the
base change of the arrow's norm-one character by
\(u\mapsto u/\bar u\). To check the coefficient ring, take the
idele \(y\) which is a uniformizer at \(\lambda\) and one
elsewhere. A power \(y^h\) is \(a_0 u\) with \(a_0\in E^\times\)
and \(u\) in the kernel of the finite unit character, by
finiteness of the ray class group. With the infinity
weights \(w_{j+1}(\tau)\) of the split transfer, automorphy
gives \(c_{j,\lambda}^{\,h}=\prod_{\tau\in C}
\tau(a_0/\bar a_0)^{w_{j+1}(\tau)}\). Thus the normalized
valuation of \(c_{j,\lambda}\) is the difference of the
weight sums over embeddings in \(C\) inducing the two
primes. The bijection between the two sets of embeddings gives equal sums.

At each of these primes, \(E_\lambda/\Q_p\) is unramified and
contains the unramified quadratic completion of \(k_0\).
Thus \(h_\lambda=[E_\lambda:\Q_p]/2\) is an integer
and \(z_\lambda=p^{h_\lambda}\). The factors and their
formal inverses consequently have integral coefficients.
After \(j+1\) arrows the source argument is
\(z_\lambda^{(j+1)(t+1)}u\). Its degree-\(i\) coefficient
contains the scalar with \(p\)-exponent
\[
 h_\lambda i\bigl(i-1+(j+1)(t+1)\bigr)
    \le fr_p(n_m+r_p) \qquad(i\le r_p).
\]
Here \(2h_\lambda\le f\) since the pair is split over
\(E^+\). Hence \(v_p^{\rm tr}=fr_p(n_m+r_p)\) clears the
division in transferring \(T_{0,\lambda,r_p}\) through
any initial segment of the chain.

Write \(\Theta_{0:j}\) for the initial segment through
arrow \(j\), \(R_{a,\lambda}\) for the added scalar factor
at arrow \(a\), and \(T_{a,\lambda}(u)\) for the Hecke
polynomial at node \(a\). Iteration gives
\[
 \left(\prod_{a=0}^j
   R_{a,\lambda}(z_\lambda^{(j-a)(t+1)}u)\right)^{-1}
     T_{j+1,\lambda}(u)\Theta_{0:j}
 =\Theta_{0:j} T_{0,\lambda}(z_\lambda^{(j+1)(t+1)}u).
\]
The coefficient of \(u^{r_p}\) on the right is
\((-1)^{r_p}p^{u_j}\Theta_{0:j}T_{0,\lambda,r_p}\),
where \(u_j=h_\lambda r_p(r_p-1+(j+1)(t+1))\).
Multiplying the identity of coefficients by
\((-1)^{r_p}p^{v_p^{\rm tr}-u_j}\) gives the integral
target Hecke combination acting as \(p^{v_p^{\rm tr}}
T_{0,\lambda,r_p}\) on the source. Multiply this
combination by \(p^{A_\lambda-v_p^{\rm tr}}\) and take
the product over \(\lambda\in\Lambda_w\). Move these
operators onto the \(j\)-th kernel by Weil equivariance.
The modified \(j\)-th arrow composed with
\(\Theta_{0:j-1}\) is \(\Theta_{0:j}Y_p\).
Inducting on \(j\) gives the original full chain on
\(Y_p^m\mathcal M_p\).
The scalar cancels the \(A_\lambda\) term in the gauge
bound, with loss \(v_p^{\rm tr}\) for each \(\lambda\).
In particular the loss to compare with \(d_{pj}(U)\) is
\[
 |\Lambda_w| v_p^{\rm tr}
    +r_p\sum_{\tau\in U} C_{j,\tau}
 \ \le\ |\Phi\cap U|\,a/x_1+\frac{faB^2}{mp}.
\]
For \(p\le m\), use \(r_p=O(\log x)\) and
\(r_p(a/x_1+O(x^{60}))=O(a/(mp))\).
For \(m<p<x_1\), \(r_p=1\) and \(o_p=1\), and then the
orbit equality implies \(U\subseteq\Phi\).
In both cases all polynomial terms, including \(v_p^{\rm tr}\),
are \(o(a/(mp))\).

On the surviving height-one columns \(C_p(U)=0\), by
Proposition~\ref{prop:collision}. Combining the charged estimate
with \eqref{eq:cm-one-arrow} gives the chain valuation
\[
 \begin{array}{c|c}
 \text{source submodule}&\text{valuation lower bound}\\ \hline
 Y_p^m\mathcal M_p&G_p-2faB^2/p\\
 p^{j_p}\mathcal M_p&G_p-mC_p(\varnothing)-faB^2/p+j_p .
 \end{array}
\]
The second bound uses zero charges. Since \(j_p\ge mC_p(\varnothing)\),
ultrametricity gives at least \(G_p-2faB^2/p\) on their sum.
The quotient by this sum has the length bound
\eqref{eq:cm-colength-product} for every standard translate and
every twist unramified at \(p\).

\paragraph{The remaining primes and the total valuation.}
At the other nonsplit primes below \(x_1\) apply the
estimate with all weights zero on all of \(\mathcal M_p\).
By Proposition~\ref{prop:collision} and the absence of
collisions at \(d\), the total error in the valuations,
summed against \(\log p\), is
\[
 O\bigl(fa B^2\log(2+x_1)+fa(\log(2+x_1))^2+fm b\log d\bigr)
       =O(fa B^3).
\]
The sum of the local Hecke cokernel lengths with weights \(\log p\)
is smaller by \eqref{eq:cm-colength-product}.
Write
\[
 S(Y,\tau)=\sum_{\substack{p\text{ nonsplit in }k_0\\
                           e\in I_p,\ e\ge1}}
                2\nu_p\log p\,(Y/p^e-\kappa_{s_e\tau})_+ .
\]
These sums include the \(d\)-factor. Then
\begin{equation}\label{eq:cm-valuation-sum}
 2\sum_p G_p\log p
   =m\sum_{\tau\in\Phi} S(a,\tau)
      +m k_X\sum_{\tau\in C} S(\kappa_\tau,\tau).
\end{equation}
In contrast to the local calculations, both expressions
on the right are independent of the coefficient places by
Proposition~\ref{prop:two-marked-sums} and
\eqref{eq:cm-ramified-marked-top} with the accompanying calculation
for the ramified weight sum.

In particular, let \(R_K^\chi\) and \(R_\Q^\chi\)
be the centered remainders \eqref{eq:R} for the two
quotients \(\zeta_K/L_K(\eta)\) and \(\zeta_\Q/L(\chi)\).
Use the full prime-power sums, and write
\(c_\Q^\chi=-\gamma+L'/L(1,\chi)-1\) with the
constant convention of \eqref{eq:center}.
Then \eqref{eq:marked-frob-top} gives
\begin{align}
 \sum_{\tau\in\Phi}S(a,\tau)
 &=au\bigl(\log a-f^{-1}\textstyle\sum_\tau\log\kappa_\tau
                             +c_\Q^\chi\bigr)+\mathcal R_\chi, \nonumber\\
 \mathcal R_\chi
 &=\frac{av}{N}\bigl(R_K^\chi(x)-R_K^\chi(x_1)\bigr)
                               +auR_\Q^\chi(x_1).
 \label{eq:cm-centered}
\end{align}
Indeed the full long sum is \(au(\log x_1+c_\Q^\chi+
R_\Q^\chi(x_1))\), and the short correction uses the
difference of the two cutoffs with coefficient \(av/N\).
Use \(f=Nu\) and \(\sum_\tau\log\kappa_\tau=
f\log(a/x_1)-v\log(x/x_1)\) for its logarithmic part.
Thus the quantity that must also occur in the
lower determinant estimate on this family is
\[
 A=m k_X\sum_{\tau\in C}
    \bigl(\log(\kappa_\tau!)
          +\kappa_\tau\log(M_{\rm lev}/\Omega_E)
          -S(\kappa_\tau,\tau)\bigr),
 \qquad
 \Omega_E=\frac{2\pi}{\operatorname{rd}(E)}
                      \exp(\gamma-L'/L(1,\chi)).
\]
Here \(A\ge0\) for large \(x\). In fact
\[
 S(\kappa_\tau,\tau)\le
       2\kappa_\tau\sum_{p^e\le x_1}
                     \frac{\log p}{p^e}
     =2\kappa_\tau(\log x_1+O(1)).
\]
Since \(\log x_1\le B/10^6\),
\(\log M_{\rm lev}\ge20B\), and
\(\log\Omega_E=o(B)\) on the selected family,
the term \(\kappa_\tau\log(M_{\rm lev}/\Omega_E)\)
alone bounds \(S(\kappa_\tau,\tau)\).
In the upper estimate the logarithmic saving
\eqref{eq:cm-valuation-sum} then cancels the contribution from these
weight sums
and produces \(-m\mathcal R_\chi\), as in
\cite[Section~5 and Proposition~5.3]{Dirichlet}.

\subsection{An upper bound for the valuation of a theta coefficient}
\label{sec:direction-attained}

\sectionopening{We construct integral theta tests with a normalized
coefficient whose valuation is bounded above by the local weight
contribution from Section~\ref{sec:cm-chain-valuations} plus a
controlled denominator term.}

Define the local weight contribution
\[
 S_p^*=\nu_p\sum_{\substack{e\in I_p\\e\ge1}}\sum_{\tau\in C}
            (\kappa_\tau/p^e-\kappa_{s_e\tau})_+ ,
\]
with \(S_p^*=0\) at split primes. It is the contribution from the
\(\kappa_\tau\) terms in \eqref{eq:cm-chain-valuation} before
multiplication by \(mk_X\).
The lower comparison in \cite[Sections~37.1--37.1.2]{Dirichlet} uses a coefficient
whose normalized valuation is at most \(S_p^*\) plus a
common height error. We give this local input for the new auxiliary field.

\paragraph{Integral vacuum with small conjugates.}
With the two trace decompositions in Proposition~\ref{prop:integral-trace-decomposition},
choose \(D_0=\lceil\sqrt{H_1H_2}\rceil\).
Thus \(\log D_0=O_K(\log^2(2f)+\log(2d))\).
Take an integral trace decomposition of length \(D_0^2\) from the
two decompositions by the coprime length argument. Pull back
the elliptic theta factors using its vectors divided by
\(D_0\). Their product has period lattice \(D_0\mathfrak A\),
the canonical multiplier, and value \(1\) at zero.
The finite Weil vector with this theta function has integral
values at finite points. Indeed by rational approximation
and the Heisenberg relation these values are products of
elliptic twisted torsion values and roots of unity, as in
the proof of the integral vacuum in \cite[Sections~7.4.3 and~20.1, the vacuum projection \textup{(AV)}]{Dirichlet}.
The normalized elliptic torsion values are algebraic integers
\cite[Section~20.1, the integrality of twisted torsion values]{Dirichlet}, with
logarithmic conjugate bound \(O(1+\sqrt d)\) by
Proposition~\ref{prop:cm-uniform-d}.
At least one signed averaging sum of a translate of this
vector over \(\mathfrak A/D_0\mathfrak A\) is nonzero by
the Fourier inversion used in Section~\ref{sec:vacuum-normal-form}.
Use that multiple of the vacuum as the integral vacuum.
Its finite values are integral, with logarithms of their
conjugate absolute values bounded above by
\[
 2f\log D_0+O\bigl(fD_0^2(1+\sqrt d)\bigr)
       \le \exp(O_K(\log^2(2f)+\log(2d))).
\]
In fact \(\sum_i h(v_i,v_i)=fD_0^2\) for the basis,
counting multiplicity. Each nonzero integral vector has
\(h(v_i,v_i)\ge1\), so there are at most \(fD_0^2\)
elliptic factors in a rank-one product.
In rank \(12\) use the twelfth tensor power of this choice.
This selects one vacuum normalization, independent of
the coefficient prime and of the mark.

\begin{proposition}[Valuation bound for a prescribed coefficient degree]
\label{prop:attained-direction}
Let \(\kappa_\tau\le l_\tau\le\kappa_\tau+x^{42}\)
be integer degrees and \(k_X=r+1-m\) as above.
With the common vacuum and scalar, there is \(c_l\ne0\)
such that all its archimedean conjugates have logarithmic
absolute value at most \(fmb/k_X\).
At every coefficient place above \(p\), among the
\(12\)-copy theta series of the indicator data modulo
\((\pi_M)\) there is a coefficient of total degree \(l_\tau\)
in the twelve variables at each \(\tau\) that, after
multiplication by \(\prod_\tau l_\tau!\) and the
rank-\(12\) vacuum normalization, has valuation
at most \(S_p^*+v_p(c_l)\).
Here \(\pi_M\in k_0\) is the level generator with
\(\pi_M\bar\pi_M=M_{\rm lev}\), and the Taylor coordinate multiplier is
\(\pi_M\gamma_E\).
\end{proposition}
\begin{proof}
For the trace vectors of Proposition~\ref{prop:integral-trace-decomposition}, set
\[
 \mu_i=\sum_\tau\iota\bigl((\beta_E/u_{\rm CM})
                \overline{\tau(v_i)}\bigr)z_\tau,\qquad
 \Theta=\prod_i\theta(\mu_i)^{c_i}.
\]
Write \(\lambda_{12}(l)\) for the least valuation of a
coefficient of total degree \(l\) across twelve independent
copies of \(\Theta\), with each copy multiplied by a
monomial in the integral parameters \(y(\mu_i)\).
Set \(n_\sharp=\lceil6b/k_X\rceil\), \(l^-_\tau=(l_\tau-n_\sharp)_+\),
and \(B_\tau=\prod_{l^-_\tau<j\le l^-_\tau+n_\sharp}j\).
We show
\begin{equation}\label{eq:cm-twelve}
 \lambda_{12}(l)+\sum_\tau v_p(l_\tau!)
          \le S_p^*+2\sum_\tau v_p(B_\tau).
\end{equation}

The field-independent one-curve estimates in
\cite[Sections~37.1 and~37.1.1]{Dirichlet}
give the following bounds. If one of the forms has unit
coefficients, the coefficient in six copies of degree
\(\alpha\) has valuation at most
\(\gamma_p|\alpha|-\sum_\tau v_p(\alpha_\tau!)\),
where \(\gamma_p=0\) at a split prime.
If the integral span of the forms contains the coordinate forms,
there is also a coefficient of valuation at most zero.
At an inert prime the coupling estimate applies to
\(\Theta\) by \eqref{eq:local-normal-form} with
\(\lambda_{e0}\) units. The elliptic leading coefficient is
a unit by the one-curve calculation, and the trace decomposition multiplies
it by \(M_{\rm lev}(\beta_E/u_{\rm CM})^{p^e+1}\), a \(p\)-unit.
For couplings \(z_\tau^{p^{e_\tau}}z_{s_{e_\tau}\tau}\)
used \(j_\tau\) times, write \(\alpha'\) for the degree
on the factors \(z_\tau^{p^{e_\tau}}\) and \(\alpha''\) for the
degree on the linear factors \(z_{s_{e_\tau}\tau}\). If each selected coupling has uniquely
least \(e\) among the selected starts with its endpoint,
the estimate in six copies bounds the valuation by both
\[
 -\sum_\tau j_\tau,\qquad
 \gamma_p|\alpha'+\alpha''|-\sum_\tau j_\tau
       -\sum_\tau\bigl(v_p(\alpha'_\tau!)
                          +v_p(\alpha''_\tau!)\bigr).
\]
The parameter multiples used by these estimates can be
taken as monomials: after expansion a coefficient of a
sum has valuation at least the minimum of the summands.

For \(p\le k_X\), choose the inert couplings having
both endpoints in \(T_0\) and \(0<2e_\tau<L_0\).
They form disjoint directed pairs. Two with a common start
would give a forbidden triple in the progression test
at \(p\). If two have the same end with different exponents,
their starts are separated by the difference of the powers
of \(cg_p\), again giving a forbidden triple. If the end
of one is the start of another, their composition gives
a third member at an exponent less than \(L_0\).
Each of these implications uses the cyclotomic projection,
where the ratios are \(\pm p^j\bmod M_{p'}\).
At \(d\) there are no such pairs. Use
\(j_\tau=\lfloor l_\tau/p^{e_\tau}\rfloor\)
on the selected pairs and zero elsewhere. The degrees from the power and
linear factors fit in \(l\) since the end of each pair
has weight \(b\) and \(l_\tau\le2b\).
Use the second coupling bound and put the remaining degree
in six more copies with the unit-coefficient bound.
The valuations of the resulting factorials differ from
\(\sum_\tau v_p(l_\tau!)\) by
\(O(f(1+\log_p(2b)))\), by Legendre's formula.
On every nonselected short coupling the minimum of the
two weights is at most \(a/x_1\), and the long tail obeys
\(\sum_{2e\ge L_0}b/p^e\le 2b/(k_Xp)\)
by \(p^{\lceil L_0/2\rceil}\ge k_Xp\).
Thus, using \(S_p^*=\gamma_p\sum_\tau\kappa_\tau
   -\nu_p\sum_{e\in I_p,e>0,\tau}
             \min(\kappa_\tau/p^e,\kappa_{s_e\tau})\),
\[
 \gamma_p\textstyle\sum_\tau l_\tau-\sum_\tau j_\tau-S_p^*
 \le f\bigl(x^{42}+1+L_0a/x_1+2b/(k_Xp)\bigr).
\]
These bounds also apply at \(d\), using no selected pairs
and the six-copy unit bound for the entire degree.
Each \(v_p(B_\tau)\ge\lfloor n_\sharp/p\rfloor\).
Since \(p\le k_X\), \(b/x_1\) and \(b/k_X^2\) exceed
all the polynomial errors, and
\(L_0a/x_1=o(b/k_X^2)\).
This proves \eqref{eq:cm-twelve} in this range.

At an inert \(p>k_X\), use \(e_\tau=1\) at all places
and \(j_\tau=\min(\lfloor l^-_\tau/p\rfloor,l_{s_1\tau})\).
This family satisfies the least-exponent test by
bijectivity of \(s_1\). Each incoming degree is at most
\(n_\sharp\), while the outgoing degree is at most
\(l^-_\tau\); thus the degrees fit.
The trace decomposition is a resolution with \(p\)-integral coefficients
and a unit coordinate multiplier, as \(p\nmid q_0M_{\rm lev}\), so its
forms span the coordinates integrally.
Use the first coupling bound and valuation zero
for the remaining degree in the other six copies.
For \(i_\tau=\lfloor l^-_\tau/p\rfloor\le n_\sharp\),
Legendre's formula gives
\[
 v_p(l_\tau!)\le i_\tau+v_p(i_\tau!)+v_p(B_\tau)
              \le i_\tau+2v_p(B_\tau).
\]
Also \(i_\tau-j_\tau\le
(\kappa_\tau/p-\kappa_{s_1\tau})_+\), since
\(l^-_\tau\le\kappa_\tau\).
This proves \eqref{eq:cm-twelve}. At a split prime
the unit-coefficient bound gives it with no errors.

The monomials in the proof have parameter degree at most
\(\sum_\tau l_\tau\) in each copy, so multiplying by
\(\Theta\) realizes them as products of the elliptic
sections \(\theta\) and \(y\theta^3\) with the indicated
degrees: \(3\sum_\tau l_\tau\le6fb\le c_i\).
Their pullback along the trace vectors has period lattice
\(\pi_M\mathfrak A^{12}\) and integral finite values by the
same multiplier and torsion computation as above.
The finite Fourier formula on this lattice expands the
vector in the level-\((\pi_M)\) indicator data with valuation loss at most \(v_p(M_{\rm lev}^{12f}v_{\rm int}(z_0))\),
where \(z_0\) is any point with nonzero value of the
rank-\(12\) integral vacuum. This is the indicator
extraction in \cite[Section~37.1.2, pp.~493--494]{Dirichlet}:
the finite quotient has order \(M_{\rm lev}^{12f}\),
the phases are units, and one coefficient of the
weighted sum attains at least its norm.
Use
\[
 c_l=M_{\rm lev}^{12f}v_{\rm int}(z_0)\prod_\tau B_\tau^2 .
\]
The archimedean bound follows from the vacuum bound and
\(\log B_\tau\le n_\sharp\log(2b)\), as \(\log b=o(m)\).
\end{proof}

\section{The projected span, norms and indices}\label{sec:covolume}

\sectionopening{In this section, we combine the local estimates of Part~\ref{part:jets} with the moments of Section~\ref{sec:cm-upper-moment-proof}.}

The measured Poincar\'e map has definite source \(X_0\). Its
subspace \(S_0\) is cut out by the scalar averages at the terminal
level. We use
\[
 \Pi:X_0\longrightarrow T_{\rm full},\qquad
 V=p_{\rm good}T_{\rm full},\qquad D=\dim V,qquad
 \Theta_\xi=L_\xi|_V
\]
with reference twist \(\xi=1\).

For an independent tuple \(y\) in \(V\) use the conventions of
\cite[Sections~2.7 and~5]{Dirichlet}. Thus
\(\mathrm{Cov}(y)\le c\) means
\[
 \det\operatorname{Gram}(\sigma\Theta_1 y)\le e^c
       \qquad(\sigma\in\operatorname{Aut}(\C)),
\]
with \(\sigma\) acting on the coordinates in the rational class pairing.
The logarithmic index bound \(\mathrm{Ind}(y)\le I\) means that
for each \(\iota\mid p\) there is one integral clearing matrix \(U_\iota\)
for \(y\) that works for every permitted twist at \(\iota\), with
\[
 v_\iota(\det U_\iota)\le a_p,\qquad
 \sum_p a_p\log p\le I.
\]
Here \(a_p\) is uniform over \(\iota\mid p\) and \(v_\iota(p)=1\).
Over a coefficient DVR \(O_\iota\) containing the entries of \(U_\iota\),
Smith normal form identifies \(v_\iota(\det U_\iota)\) with the normalized
length of \(O_\iota^n/U_\iota O_\iota^n\), where \(n=\#y\).

The archimedean normalization for a box is
\[
 J(a')=\log(a'!)+a'\log(M_{\rm lev}/\Omega_E).
\]
Let \(N_{\rm lev}\) be the auxiliary prime, split completely in \(E\),
used to define the last residue line and the restriction of the upper
lift at the last stage. The center of its permitted interval is
\begin{equation}\label{eq:cm-log-level-target}
 V_N=m f^{-1}\sum_\tau\log\kappa_\tau
       +(m-1)\log(M_{\rm lev}\operatorname{rd}(E)/(2\pi))
       -\tfrac{15}{2}B .
\end{equation}
Here \(V_N\le\log N_{\rm lev}\le V_N+\sqrt B\).

\subsection{Mass and moment normalization}\label{sec:moment-normalization}

\sectionopening{In this subsection, we compare consecutive definite masses and fix the normalization used in Section~\ref{sec:cm-upper-moment-proof}.}

Let \(k=k_X\), \(r=k+m-1\), and \(\varrho=m/2-1\).
Assume the hypothesis of Lemma~\ref{lem:skew-different}.
Write \(\mu_i\) for the mass of the standard definite unitary genus
of rank \(i\) over \(E\), in the Haar measure of \cite[Section~13.5]{Dirichlet}. For the prescribed real
parameters of \cite[Sections~12.5 and~12.10]{Dirichlet}, let \(d_B\) be the product of the value dimensions
and \(\deg_B\) the product of the formal degrees. Put
\[
 Q_0=\frac{M_{\rm lev}\operatorname{rd}(E)}{2\pi},\qquad
 m_U=M_{\rm lev}^{f\varrho(2k+2\varrho+1)},\qquad
 R_*=\frac{d_B(N_{\rm lev}^{\,k}-1)^f\mu_k}
              {\deg_B\mu_r m_U}.
\]
For the levels and Bessel character of \cite[Section~13.6]{Dirichlet}, \(R_*\)
is the ratio of the main and identity terms in the second moment.

\begin{proposition}[Moment constants on the CM field]\label{prop:cm-moments}
Let
\[
 \sigma_{\tau,i+1}
  =\frac{(2\pi)^{i+1}}{|\tau(\delta_E)|^{i+1/2}i!},
 \qquad \mathrm{fr}_\tau
      =N_{\rm lev}^{\,k}\prod_{i=k}^{r-1}\sigma_{\tau,i+1}.
\]
For fixed \(K,k_0,q_0\) and all sufficiently large \(x\),
\begin{align}
 b^{11kf}&\le R_*\le(M_{\rm lev}/b^6)^{kf},\label{eq:cm-moment-ratio}\\
 \Bigl(\prod_\tau\mathrm{fr}_\tau\Bigr)\mu_r
      (1-N_{\rm lev}^{-k})^{-2f}
   &\le(1+b^{-9})N_{\rm lev}^{\,kf}\mu_k .
 \label{eq:cm-moment-mass}
\end{align}
\end{proposition}
\begin{proof}
The consecutive-rank mass formula and its error in
\cite[Section~13.5]{Dirichlet}
apply to the standard genus of a CM field with the Weil
data of the preceding construction. The hypotheses
\(8f\le2^\varrho\) and \(4\varrho+12\le k\) hold since
\(f=x^{O(1)}\), \(k\asymp x^5\), and \(\varrho\asymp\sqrt x\).
With \(\prod_\tau|\tau(\delta_E)|=\operatorname{rd}(E)^f\),
the formula gives
\[
 \log(\mu_k/\mu_r)
   =\sum_{i=k}^{r-1}\sum_\tau\log\sigma_{\tau,i+1}
       +\epsilon_{\rm mass},\qquad
 |\epsilon_{\rm mass}|\le(m-1)2^{1-\varrho}.
\]
By \eqref{eq:cm-log-level-target}, \(N_{\rm lev}\ge b^m\)
for large \(x\), since \(M_{\rm lev}\ge b^{20}\), \(\kappa_\tau\ge1\),
and \(\operatorname{rd}(E)\ge1\). The log of the ratio of the
left side of \eqref{eq:cm-moment-mass} to \(N_{\rm lev}^{kf}\mu_k\)
is at most
\((m-1)2^{1-\varrho}+4f/N_{\rm lev}=o(b^{-9})\).

Put \(S_\kappa=\sum_\tau\log\kappa_\tau\) and
\(W_*=\log\deg_B+f\sum_{l=k-1}^{r-1}\log(l!)\).
By the real formal-degree product, the factors of \(W_*\)
per place have indices \(i<l\), \(k-1\le l<r\).
All differences are at least \(1\), those for \(i<k-1\)
are at least \(\kappa_\tau\), and all are at most
\(\kappa_\tau(1+1/x)\) by the prescribed real weight bounds
of \cite[Sections~12.5, 12.10 and~13.6]{Dirichlet}. Thus
\[
 m(k-1)S_\kappa\le W_*
       \le mrS_\kappa+fmr/x .
\]
Writing \(\delta=\log N_{\rm lev}-V_N\in[0,\sqrt B]\),
expand \(\log R_*\) and use
\(\sum_{i=k}^{r-1}(i+1)=(m-1)(k+\varrho+1)\). This gives
\begin{align*}
 \log R_*&-fk(\log M_{\rm lev}-\tfrac{15}{2}B)
               -\log\bigl(d_B((k-1)!)^f\bigr)\\
 &=fk\delta+f\log(1-N_{\rm lev}^{-k})+\epsilon_{\rm mass}
     +kmS_\kappa-W_*\\
 &\quad-f(m-1)\left(\varrho\log Q_0+
                    \log\frac{\sqrt{\operatorname{rd}(E)}}{2\pi}\right).
\end{align*}
Here \(S_\kappa\le fB\), \(\log Q_0=O(B)\), and \(m^2=o(k)\).
The error is \(O(fk\sqrt B+fm^2 B+fmr/x)=o(fk B)\).
The compact type at \(\tau\) is a symmetric power of
degree at most \(a\), up to a determinant twist, so
\[
 1\le d_B((k-1)!)^f\le((a+k)k)^{kf}\le b^{5kf/4}.
\]
Take the log error at most \(fkB/4\) and use
\(M_{\rm lev}\ge b^{20}\) to obtain \eqref{eq:cm-moment-ratio}.
\end{proof}

\paragraph{The original source and its ramified subspace.}
Let \(K_{M_{\rm lev}}\) be the integral principal subgroup
at the chosen half of the primes over \(p_0,p_1\).
At the primes dividing \(\pi_N\), impose in addition that the
last covector be fixed on reduction. Let \(J_H\) be the resulting
level in the standard definite unitary group of rank \(k\),
let \(X_0\) be its space of forms of the prescribed type, and write
\(d_X=\dim X_0\). All levels contained in \(K_{M_{\rm lev}}\)
are free on finite classes. In fact a rational stabilizer \(\gamma\)
in rank \(n\) has integral trace, with
\(\operatorname{tr}(\gamma)-n\) divisible by the \(f\) chosen
primes over \(p_0\). All eigenvalues at infinity have modulus
one. A nonzero trace difference would give
\[
 p_0^f\le
 \bigl|\operatorname{N}_{E/\Q}(\operatorname{tr}(\gamma)-n)\bigr|
 \le (2n)^{2f}<p_0^f
\]
since all ranks in the diagram are \(x^{O(1)}\).
Thus \(\gamma=1\) by unitary diagonalization.

At \(w\mid\pi_N\), let \(z_w\) be a norm-one scalar supported
on \(w,\bar w\) that generates the residue units at \(w\). Then
\[
 [\langle z_w,J_H\rangle:J_H]=N_{\rm lev}-1,qquad
 S_0=\bigcap_{w\mid\pi_N}\ker\left(\sum_{j=0}^{N_{\rm lev}-2}R(z_w)^j\right).
\]
The level \(\langle z_w,J_H\rangle\) lies in \(K_{M_{\rm lev}}\).
Freeness makes every fiber over this larger level have
\(N_{\rm lev}-1\) classes. Hence central averaging gives
\[
 \dim(X_0/S_0)\le \frac{f}{N_{\rm lev}-1}d_X\le b^{-8}d_X,
 \qquad d_X\le2\dim S_0 .
\]
This class count is also the one for the source lattice.

\subsection{Projected translates of the Bessel--Poincar\'e map}\label{sec:bessel-span}

\sectionopening{We identify the source of the Bessel--Poincar\'e map
\(\Pi\) and use the moments of Section~\ref{sec:cm-upper-moment-proof}
to bound the codimension of the span of its projected translates.}

Assume Lemma~\ref{lem:skew-different}. Let \(\mathbf a\)
generate \(\mathfrak A\) in the finite adeles, and let
\(c_M\) generate the chosen ideal \((\pi_M)\), with component
one away from its support. Put
\[
 a_{\rm f}=\mathbf a/\overline{c_M},\qquad
 u_j=(a_{\rm f}/\overline{a_{\rm f}})^{\lceil(m-j)/2\rceil}.
\]
Use a rank-\(n_j\) standard definite block and a string of
length \(s=m-1-j\) for \(Y_j\), \(0\le j<m\).
The rational string Gram matrix is antidiagonal with entries
one except for the middle entry \(-N_{\rm lev}\) when \(s\)
is odd. The terminal \(Y_m\) is standard definite. When
\(s\) is odd, multiply the string by \(u_j\) and replace the
last definite column \(x_0\) by
\[
 x_0/\bar\pi_N+u_j z/N_{\rm lev}.
\]
Its block with \(u_j z\) has Gram matrix
\(\left(\begin{smallmatrix}0&-1\\-1&-N_{\rm lev}\end{smallmatrix}\right)\).
When \(s\) is even, scale the first half of the string by
\(u_j/a_{\rm f}\) and the dual half by
\(u_j\overline{a_{\rm f}}\). The pairings remain one.
These are unimodular lattices in both cases. At split places,
dual bases give an orthonormal integral basis. At nonsplit
places the unramified quadratic residue trace pairing gives
a unit-norm line in the reduction of a unimodular lattice.
Lift the line, scale by the local unit norm map, and split
off its unimodular complement. Iteration supplies the
integral orthonormal basis at every finite place.
One can correct the change matrix to have identity reduction
at the chosen split places by multiplying on the right by an
integral unitary matrix with the inverse reduction there.

Here \(Y_0\) has the rational ordered string of length
\(2\varrho+1\) of \cite[Section~8.1]{Dirichlet}.
Its skew data are \(j_0,\delta_E\), its string constant is
\(-1/(j_0M_{\rm lev}\delta_E)\in E^+\), and its definite
class translation is the central scalar \(u_0^{-1}\).
The finite point is the orbital basis followed by this grading
and the above integral basis change. In those coordinates,
integrality of a definite Levi element in the glued block
imposes the last covector condition at \(w\mid\pi_N\).
At a place dividing \(\pi_N\),
the condition reads \(e^t(h-1)\equiv0\bmod N_{\rm lev}\) on the
definite matrix \(h\); on the other half it is the adjoint
condition. Thus the source level is exactly \(J_H\) and the
relative index before the principal-level restriction is
\((N_{\rm lev}^k-1)^f\). At the chosen level places lift an
arbitrary invertible matrix and use the inverse adjoint at
its conjugate. Thus reduction at the selected places is surjective.
If \(\bar H\) is the reduction image of the integral definite
part of the Bessel group, then freeness and the mass formula give
\[
 d_C=|\bar H|(N_{\rm lev}^k-1)^f\mu_k,\qquad d_X=d_Cd_B.
\]
The real Bessel construction in \cite[Section~12.10]{Dirichlet} depends on
the rank, the two real weight values, and their assigned
signs at each place. We use the weights of Section~\ref{sec:scales}.
It gives the compatible point and functional for the
Poincar\'e map \(\Pi:X_0\to T_{\rm full}\).
The real Bessel parameters satisfy
\[
 |\tau(\delta_E)|\le b,\qquad
 1\le M_{\rm lev}|\tau(\delta_E)|/(2\pi)\le b^{23},
 \qquad N_{\rm lev}\le b^{60(\varrho+1)}.
\]
They follow from Lemma~\ref{lem:skew-different} and
\eqref{eq:cm-log-level-target}. All ranks, \(f\) and the root
discriminant are polynomial in \(x\), with \(k\gg m^9\),
\(k\le f\), and \(B=o(m)\).

For the cutoff on upper entries of the unipotent coordinates,
take an integral \(\Q\)-basis \((a_i)\) of \(Kk_0\).
With \(u=[\Q(\zeta_M):\Q(\zeta_{q_0})]\), the
\(a_i\zeta_M^j\), \(0\le j<u\), span a full sublattice
of \(\mathcal O_E\), by the degree of \(\zeta_M\) over \(Kk_0\).
Their archimedean sizes are \(O_K(\sqrt d)\) using
a fixed integral basis of \(K\) times
\(1,(1+\sqrt{-d})/2\) for the basis of \(Kk_0\).
The resulting fundamental box modulo \(M_{\rm lev}\mathcal O_E\)
can therefore be taken with coordinates at most
\(O_K(fM_{\rm lev}\sqrt d)\le b^{26}\), using the finite
translation quotient of the sublattice box. This gives
the cutoff bound used for the orbital sums in \cite[Section~14.1]{Dirichlet}.
For their other numerical normalization, let \(\nu\)
be the original unipotent covolume and use
\(C_0,\Delta_0\) in the notation of the open-orbit estimate
of \cite[Section~13.6]{Dirichlet}. Inserting the glued level index, the
unipotent volume and the real sphere volumes gives
\[
 C_0\Delta_0=\nu^2|\bar H|d_Cd_B^2\prod_\tau\mathrm{fr}_\tau
        \le (1+b^{-9})\nu^2D_{\rm main}\deg_B,\qquad
 D_{\rm main}=\frac{d_X^2}{\mu_r\deg_B}.
\]
Indeed \eqref{eq:cm-moment-mass} and the formula for \(d_C\)
bound the right side of the equality, since
\((N_{\rm lev}^k-1)^f\le N_{\rm lev}^{kf}\).
The identity term and the ratio used in \eqref{eq:cm-moment-ratio} are
\[
 D_{\rm id}=m_U|\bar H|d_X,\qquad D_{\rm main}/D_{\rm id}=R_* .
\]

At the two rational level primes use the good central
projector \(p_{\rm good}=\rho(e_0)\) of \cite[Sections~7.3 and~14.2]{Dirichlet} on
\(G=\prod_{i=0,1}\prod_{w\mid\pi_M,\ w\mid p_i}
\mathrm{GL}_r(\mathbb F_{p_i})\).
The primitive type condition supplies a supercuspidal
test at a split place above each \(p_i\). For the definite
comparison, the finite isometries just constructed identify
both levels and tests. At each real place the original group
and the definite comparison group have the same regular
Harish--Chandra parameter, and \(f\) is even. The stable comparison in
\cite[Proposition~9.4]{Dirichlet}
therefore applies, with \(D=\dim p_{\rm good}T_{\rm full}
\le |G|\mu_r\deg_B\).
Apply Proposition~\ref{prop:cm-original-projected-moments}
and the dimension bound for translated subspaces
in \cite[Lemma~16.1]{Dirichlet}, with tolerance \(9b^{-4}\).
The linear map in that lemma is \(B\) on \(X_0\) with the
measured identification of its source, and \(p=p_{\rm good}\).
We translate \(\Pi(X_0)\) by \(\rho(g)\) and apply \(p_{\rm good}\)
to each translate. The lemma gives a finite set \(\mathcal T\) with
\[
 \operatorname{codim}_V\sum_{g\in\mathcal T}p_{\rm good}\rho(g)\Pi(X_0)
       \le144b^{-4}D,\qquad |\mathcal T|d_X=O(DB).
\]
Restricting the source to \(S_0\) then gives
\[
 \operatorname{codim}_V\sum_{g\in\mathcal T}p_{\rm good}\rho(g)\Pi(S_0)
 \le144b^{-4}D+
       \frac{|\mathcal T|fd_X}{N_{\rm lev}-1}
 \le4D/b^2
\]
for large \(x\), since the second term is \(o(D/b^2)\).

\subsection{The seesaw identity and its Haar normalization}\label{sec:measured-seesaw}

\sectionopening{We use the seesaw identity to express the lower lifts
of the Bessel--Poincar\'e images from Section~\ref{sec:bessel-span}
as upper lifts with explicit finite tensor data. We keep the source
level indices and quotient Haar measures used in Part~\ref{part:lower}.}

Use the lower lifts \(L_{\xi,j}\) of \cite[Sections~17.3--17.4]{Dirichlet} on the \(Y_j\) just
constructed. Here \(\xi\) denotes an allowed finite tame
twist of the lift characters, with level coprime to
\(M_{\rm lev}N_{\rm lev}\), and \(L_\xi\) includes the final
algebraic coefficient identification. At the old and
twist places use the same split inclusion residue test, and
multiply each theta integral by its source level index.
The real discrete series projectors and the tuple of
placements of the definite blocks are those in the
prescribed real calculation of \cite[Sections~17.4 and~18.1--18.2]{Dirichlet}.

\begin{proposition}[The upper tensor for the Bessel--Poincar\'e map]
\label{prop:cm-seesaw}
On the fields of Lemma~\ref{lem:skew-different}, and on
the auxiliary fields of Lemma~\ref{lem:dyadic-different-ideal}
in the coordinates of
Proposition~\ref{prop:dyadic-compatible-strings}, the
measured map \(\Pi\) and the upper chain use a single nonzero scalar
\(c_{\rm ss}\), independent of \(\xi\), with
\[
 L_\xi(c_{\rm ss}^{-1}\Pi\varphi)
    =\mathcal U_\xi(\Psi_\xi)\varphi\qquad(\varphi\in S_0).
\]
Here \(\mathcal U_\xi\) uses the glued upper test and its
terminal branching at the prescribed \(\pi_N\). Put
\(B_*=M_{\rm lev}^{f n_m^2}\). The coefficients of its
finite sum \(\Psi_\xi\) are integral off the twist modulus and
\(\sum_z|\sigma(\Psi_1(z))|\le B_*^{3m}\) for every complex
automorphism \(\sigma\). Its additional translations are standard
off the old and twist places, and have denominator dividing the
chosen level generator or its conjugate on the corresponding
split half at the old places. The glued tensor is jointly
invariant at the original upper levels with the last action one.
\end{proposition}
\begin{proof}

The rational unfolding and the two-slice calculation of
\cite[Sections~18.1--18.3]{Dirichlet} use \(j_0\mathbf a\bar{\mathbf a}\)
generating the codifferent, a trace-one integer,
the Hermitian strings above and their elementary successor
maps with constant \(-1/(j_0M_{\rm lev}\delta_E)\) in
the skew-generator case. For the latter fields use
the single rational constant \(-1/(j_0M_{\rm lev}\delta_0)\)
in the orbit identity. Evaluate the resulting finite
pivots by the simultaneous string changes of
Proposition~\ref{prop:dyadic-compatible-strings}.
Proposition~\ref{prop:dyadic-pair-haar} computes the two
slices there and their common contribution to
\(c_{\rm ss}\). The selected split tests and the
definite target coordinates are unchanged.

The additive character on the rational quotient is the
absolute trace character, and its annihilator is the
codifferent. The sign computation uses the norm-one
level actions and the Weil splitting character in
Section~\ref{sec:trace-resolutions}. The corresponding integral
norm-minus-one finite unit exists at every place by the
split or unramified norm map. Thus the same rational pair
orbit and zero-slice identities apply at all the places of
the present field, and the real tests have the same absolute
integrability conditions place by place.

For the finite support, write \(q_{\rm id}\) for the finite
idele of the ideal of the old and twist tests, with component
one away from its chosen half. The lattice inclusions of
\cite[Sections~18.4.1--18.4.3]{Dirichlet}
give the sandwich
\(\bar q_{\rm id}^{\,j}\Lambda_j^-\subseteq L_j^-
\subseteq q_{\rm id}^{-j}\Lambda_j^-\) on the ramified source.
The possible extra quotient at \(N_{\rm lev}\) is the one
glued residue line. When that quotient occurs, the finite
isometry splits off the string and the scalar \(z_w\) at
the corresponding pair preserves the moved lattice.
Its unit determinant characters on the upper arrows are
trivial there, so covariance makes the contribution equal
to its average under \(z_w\). It vanishes on \(S_0\).
All remaining finite orbit representatives are integral away
from the twist, with the original residue test at the old places.

At an intermediate class \(c=xJ_{\xi,j}\), the orbit
integral of the finite cutoff is
\[
 d_j(c)=[B_j\cap xJ_{\xi,j}x^{-1}:
                         B_j\cap xJ_{\xi,j}x^{-1}\cap K_j^\circ],
\]
where \(B_j\) is the finite Bessel subgroup and \(K_j^\circ\)
the integral unitary group. This is the volume with
\(\operatorname{vol}(B_j\cap K_j^\circ)=1\).
The principal kernels at the twist places give
\[
 \ell\mid d_j(c)\ \Longrightarrow\ \ell\mid\N Q(\xi),
 \qquad d_j(c)=1\quad(\xi=1).
\]
Divide each cutoff by
\(d_j(c)\) to give orbit integral one. The Haar mass of a
level class is \([K_j^\circ:J_{\xi,j}]^{-1}\), which cancels the
source multiplier of the transpose. The first stage retains
the fixed index of its principal-level refinement.

The unfolding of \cite[Sections~18.2.2 and~19.1]{Dirichlet} thus gives
\[
 \sum_{\mathbf c}\left(\prod_{0<j<m}d_j(c_j)^{-1}\right)
                         \bigotimes_i F_i(\xi,\mathbf c),
\]
where \(F_i\) is the tensor obtained from the two finite slices
on pair \(i\).
The real scalar is independent of \(\xi\). At the reference
twist at most \(B_*^m\) tuples of classes occur.

For the finite expansion set \(d_M=c_M/\bar c_M\) and
\(s_-=\bar\eta_-\bar{\mathbf a}/\mathbf a\), where
\(\eta_-\bar\eta_-=-1\) is the finite unit above.
The lattice multipliers for the paired lifts satisfy
\[
 s_-u_{2i}=\bar\eta_-d_Mu_{2i+2},\qquad
 v_w(\bar\pi_Md_M)=v_w(\pi_M),\qquad d_M|_{N_{\rm lev}}=1 .
\]
Consequently the finite lattice and projection calculation
of \cite[Sections~19.2--19.3]{Dirichlet} applies to these same
bases. In the split components over \(N_{\rm lev}\) the
linked neighbor quotient consists of exactly one copy of
the middle residue column. Each linked shift has zero
Hermitian square on its own split half. Thus the phases are
one and its projection to the old vacuum is the projection
used in Proposition~\ref{prop:cm-level-prime}.
Off that gluing, Fourier expansion of the single residue
test gives the prescribed translation denominators. Its
coefficient denominator off the twist divides \(B_*\)
per arrow, since \(|\mathcal O_E/(\pi_M)|=M_{\rm lev}^f\).
The two-arrow neighbor quotient contributes at most
\(B_*^2\) per pair. Its normalization and the fixed
vacuum scalars factor out before choosing \(\xi\).
At the trivial twist the pair coefficient absolute sum
is at most one under each embedding, by the Fourier
average and the split vacuum projection formula.
The group of upper level actions permutes the weighted
cut classes via its embeddings in the Bessel Levis.
Covariance of the finite two-slice therefore gives joint
invariance. Integral additional shifts off the old and
twist places may be removed, since their signed actions
fix the local vacuum there.

It follows that \(B_*^{2m}\) clears all the remaining
coefficients off the twist. Absorb its inverse and the
fixed vacuum and real factors in \(c_{\rm ss}\), as in
the normalization in \cite[Sections~17.3 and~19.3]{Dirichlet}. If the real factor
vanishes take all coefficients zero and \(c_{\rm ss}=1\).
The absolute coefficient sum is bounded by \(B_*^{3m}\)
at the trivial twist. All statements concern the original
measured \(\Pi\) and its lifts.
\end{proof}

The old reduction group acts on all lower arrows via its
first-block inclusions in the split coordinates. Choose
integral lifts which reduce to the identity at twist places.
The successive split residue tests are invariant under the
two simultaneous actions, since they test the inclusion
and the determinant characters cancel on the equal
determinants. Thus \(L_\xi\) intertwines the translates
and the good projection, by the finite equivariance
identity of \cite[Sections~7.3 and~17.3]{Dirichlet}. On \(S_0\) set
\[
 U_g=|G|\,\rho(e_0)\rho(g)c_{\rm ss}^{-1}\Pi|_{S_0}.
\]
The sum of \(U_g(S_0)\) over \(g\in\mathcal T\) is the span
of the projected translates of \(\Pi(S_0)\) just estimated.
Their lifted values are sums of terminal right translates of
\(\mathcal U_\xi(\Psi_\xi)\) with coefficients
\(|G|e_0(s)\). Those coefficients are algebraic integers,
bounded by \(|G|\) in all conjugate absolute values,
by the trace formula for finite central idempotents.

\subsection{Local lifts at the auxiliary split prime}\label{sec:terminal-local-chain}

\sectionopening{At \(N_{\rm lev}\) the local level fixes a residue line.
We bound the denominators of the chain of local theta lifts and its
restriction at the last stage. These estimates give the local clearing
bound in Section~\ref{sec:upper-comparison}.}

Write \(N=N_{\rm lev}\) in this subsection.
At a coefficient embedding above \(N\), let \(P\) be the
half of the primes conjugate to the induced places. Put
\(S=\{w:w\mid\pi_N\}\). Both halves give products of \(\Q_N\),
with the opposite coordinates acting by inverse transpose.
For the definite lattices at step \(j\) use the original
diagonal points
\[
 (\delta_j)_w=
 \operatorname{diag}(1,\ldots,1,N^{\one_{w\in S}})\quad(w\in P).
\]
In these coordinates the local integral level fixes the residue
column \(e=e_{\rm last}\).

\begin{proposition}[A fixed source submodule at the auxiliary split prime]
\label{prop:cm-level-prime}
Take the standard glued, vacuum-projected local tensor of
\cite[Sections~19.3.1 and~19.4]{Dirichlet}
on the above paired split places, with its original terminal
branching to the target. Assume its remaining factors are jointly
level invariant, with coefficients integral at the embedding
above \(N\). On the integral source of \(S_0\) there is a
submodule with quotient of normalized length at most \(mfb\,d_X\) on
which the restricted lift has valuation at least \(-2mfb\).
The submodule depends only on the source level and coefficient
embedding. The estimates hold for all tame twists unramified
above \(N\), and for all permitted translated vacuum factors.
\end{proposition}
\begin{proof}
Set \(D_j=\operatorname{diag}(1,\ldots,1,N^{-1})\) on \(P\),
and let \(\rho_j\) denote right translation in the \(\delta_j\)
coordinates. Put \(\Delta=D_0^{-1}\) and
\(\delta_0^\vee=\delta_0\Delta^{-1}\).
If \(\psi_N\) is the residue additive character on
\(B_N=\prod_{w\in P}\mathbb F_N\), the same-level operator is
\[
 U_j=\sum_{y:\,y_{\rm last}\in B_N^\times}
       \psi_N(y_{\rm last})\rho_j(D_jk_y),
 \qquad \bar k_y e=y,\quad e^t\bar k_y=y^t.
\]
The lift \(k_y\) exists by the Schur complement for
\(\left(\begin{smallmatrix}1+vv^t/t&v\\v^t&t\end{smallmatrix}\right)\),
where \(y=(v,t)\). Left conjugation of a column stabilizer
by \(D_j^{-1}\) fixes the residue covector \(e^t\) and
permutes these \(y\) preserving their last component.
Thus \(U_j\) preserves the original level, and it commutes
with the scalar action defining ramification.

Let \(\mathcal A_\delta\) denote the local integrality module at
the point \(\delta\). Polynomiality of the source type gives
\(\mathcal A_1\subseteq\mathcal A_{\delta_0^\vee}\),
since \((\delta_0^\vee)^{-1}\) is integral in the induced
half. For each class representative use weak approximation
in the unitary Cayley chart to make its translate by
\(\delta_0^\vee\) lie in \(K_N\cap\Delta K_N\Delta^{-1}\),
where \(K_N\) is the full integral group above \(N\).
Then the local integrality conditions at \(\delta_0\) on
\(\mathcal A_{\delta_0^\vee}\) are divisibility of the
coefficient \(I\) at each class by \(N^{w_I}\), with \(w_I\)
the total degree in the last variable. Indeed the new
point is in \(\Delta K_N\), and the conjugated residue
level is integral. The sum of the last degrees is at
most \(d_Xfa/k\): permutation of coordinates makes the
sums equal in all \(k\) variables, with total degree at
most \(fa\) in each class value. Consequently
\[
 \operatorname{len}_N(\mathcal A_{\delta_0^\vee}/
                       (\mathcal A_{\delta_0^\vee}\cap\mathcal A_{\delta_0}))
     \le d_Xfa/k.
\]
Each translate used in \(U_0\) has the property
\((\delta_0^\vee k_y\delta_0^{-1})\delta_0
=\delta_0^\vee k_y\), with \(k_y\) integral and invertible.
Thus \(U_0(\mathcal A_{\delta_0})\subseteq\mathcal A_{\delta_0^\vee}\).
Successive inverse images, intersected with \(\mathcal A_1\cap S_0\),
give
\[
 \mathcal J_N=\mathcal A_1\cap S_0\cap
                     (U_0^{m/2})^{-1}\mathcal A_{\delta_0},
 \qquad
 \operatorname{len}_N((\mathcal A_1\cap S_0)/\mathcal J_N)
       \le(m/2+1)d_Xfa/k\le mfb\,d_X .
\]

The split matrix identities for the valuation use the same \(U_j\).
For the direct indicator \(\mathrm{col}_e(T)=\one_{\bar T e=e}\)
on integral matrices, write \(L_j^{\rm d}=L_j(\mathrm{col}_e)\).
Put \(H_e(T)=\psi_N(e^t\bar T e)\) on the integral box.
Sorting by the last column or last covector gives, on the
ramified subspace,
\[
 \rho_{j+1}(D_{j+1})L_j(H_e)
   =U_{j+1}L_j^{\rm d}
   =N^{f(n_{j+1}-n_j)/2}L_j^{\rm d}U_j .
\]
For the second equality the covector indicator on \(T\)
equals the column indicator on \(D_{j+1}TD_j^{-1}\),
including the integral supports. The determinant character
values cancel at the two equal determinants. A zero residue
corner is killed by the scalar average condition on \(S_0\).
The linked sum in the glued tensor uses
\(\one_{\bar T e=y}\otimes\psi_N(e^t\bar R y)\) for a
middle residue column \(y\). Terms with some zero component
vanish by the same scalar condition, while change of integral
basis at every primitive \(y\) transports its summand to the
one at \(e\). The denominators in the original last columns
are \(N\) on \(P\cap S\) in the first factor and \(N\) on
\(P\setminus S\) in the second factor. Split Fourier interchange
on the integral box has volume one. Thus the proof of the
paired direct-lift identity of \cite[Sections~19.4.1--19.4.3]{Dirichlet} applies
place by place. In each pair the determinants of the gluing
changes use each prime of \(P\) once. Their algebraic weights
are bounded by \(2b\) per place, and the modulus and
commutation factors have \(N\)-adic norm at most one.
The \(m/2\) pairs therefore contribute at most \(mfb\) in valuation
and give the direct chain on \(U_0^{m/2}\varphi\).

Finite Fourier expansion of \(\mathrm{col}_e\) uses denominator
dividing \(N^{2fn_jn_{j+1}}\). Each residue character is realized
by translation with at most a simple pole on \(\bar P\), all
of whose places lie over the same prime of \(k_0\).
A quadratic integer \(\delta=(1+\sqrt{-d})/2-c_0\), with
\(c_0\) the residue at that quadratic prime, clears all the
poles; \(\bar\delta\) is a unit at that prime.
The ordinary derivative estimate of
Section~\ref{sec:vacuum-normal-form} applies with its factor
\(\bar\delta\beta_E\) a unit above the indicated coefficient
embedding. Each direct arrow loses at most
\(2fn_jn_{j+1}\le fb\). Transport to arbitrary finite
arguments follows by rational covariance in the unitary
Cayley chart. Joint level invariance and freeness give class
sums with integral coefficients. Finally the scalar of the
terminal restriction cancels the last-variable action of the
diagonal point \(\delta_m\) in the transported integral coordinates, since
\(\pi_N\bar\pi_N=N\). This gives the claimed bound on
\(\mathcal J_N\), independently of the translated factors.
\end{proof}

\paragraph{The centered archimedean input.}
Put \(\delta_N=\log N_{\rm lev}-V_N\). Since
\(\log(M_{\rm lev}/\Omega_E)=\log Q_0+1+c_\Q^\chi\),
Stirling's formula and \eqref{eq:cm-log-level-target} give
\[
 \begin{aligned}
 mJ(a)-a\log N_{\rm lev}
 &=ma\left(\log a-f^{-1}\sum_\tau\log\kappa_\tau+c_\Q^\chi\right)\\
 &\qquad+a\left(\log Q_0+\tfrac{15}{2}B-\delta_N\right)+O(m\log(2a)).
 \end{aligned}
\]
The second line is \(O_K(aB)\) uniformly in the selected \(d\),
since \(0\le\delta_N\le\sqrt B\) and \(\log Q_0=O_K(B)\).
Consequently
\begin{align}
 H_\infty
  &:=m\left(uJ(a)+k_X\sum_\tau J(\kappa_\tau)\right)
                       -ua\log N_{\rm lev} \nonumber\\
  &\le A-m\mathcal R_\chi+2\sum_p G_p\log p+O(faB),
 \label{eq:cm-size-center}
\end{align}
using \eqref{eq:cm-centered} and \eqref{eq:cm-valuation-sum}.
The Bessel restriction supplies the term
\(-ua\log N_{\rm lev}\).

\begin{proposition}[Norms of the original upper images]\label{prop:cm-upper-norm}
On either of the auxiliary fields of Proposition~\ref{prop:cm-seesaw},
there is a spanning set \(\mathcal S_0\) of everywhere
integral forms in \(S_0\) such that every squared Weyl
norm of an evaluated value of \(L_1U_g\varphi\), for
\(\varphi\in\mathcal S_0\), is at most
\[
                 \exp\bigl(H_\infty+O(faB^3)\bigr)
\]
at every complex conjugate. The same bound holds for its
squared norm in the original terminal class pairing.
\end{proposition}
\begin{proof}
Let \(D_{\rm lat}\) be the positive rational integer with
\(p\)-exponent \(\lceil v_w(\mathfrak d_E)/e(w/p)\rceil\)
at each ramified prime \(p\). Then \(D_{\rm lat}\in\mathfrak d_E\)
and \(D_{\rm lat}\mid Md\) by
Lemma~\ref{lem:cm-general-different-depth}.
In particular \(\log D_{\rm lat}=O_K(\log x)\) uniformly
for all admissible \(d\le x\).
For each source class \(g\) take its Hermitian self-dual
lattice \(L_g=E^k\cap g\widehat{\mathcal O}_E^{\,k}\).
In the Euclidean embedding the dual of \(2D_{\rm lat}^{-1}L_g\)
is \(D_{\rm lat}\mathfrak d_E^{-1}L_g\subseteq L_g\),
whose shortest length is at least one by positivity
and integrality of the trace norm. The covering radius
argument of \cite[Section~7.4.2]{Dirichlet} gives an \(E\)-basis matrix
\(Y_g\) with \(g^{-1}Y_g\) integral and all conjugate
entries of \(Y_g\) bounded by \(O(D_{\rm lat}(fk)^2)\).
The source type is polynomial, with degree
\(a\one_\Phi(\tau)\) at \(\tau\).
Multiplying the Weyl evaluation vectors at roots of unity
by the Weyl matrix of \(Y_g\) gives integral delta
generators in the class basis. They span because an
evaluation polynomial vanishing on the product of roots
of unity vanishes identically. Exterior-power norm bounds
give logarithmic squared norms \(O(fa\log x)\)
under every conjugate. Apply
\(\prod_{w\mid\pi_N}(1-R(z_w))\).
It preserves integrality and has range \(S_0\).
Each factor has operator norm at most two, so the increase
in the logarithmic squared norm is at most \(f\log 4\).
Take the resulting set for \(\mathcal S_0\).

Use the seed of period lattice \(D_0\mathfrak A\)
in Section~\ref{sec:integral-trace-decomposition} and the integral
vacuum obtained by its signed average. In rank one
its finite values have log conjugate bound
\(Q_{\rm vac}=\exp(O_K(\log^2(2f)+\log(2d)))\).
The conjugate product is a vector in the same
finite Weil model. Indeed for an automorphism
fixing \(k_0\), the conjugate elliptic period lattice
in \cite[Section~7.4.3]{Dirichlet} is
\(\Omega_\sigma\mathfrak c_\sigma^2/e_\sigma\),
where \(\mathfrak c_\sigma\) is integral and
\(e_\sigma=\N\mathfrak c_\sigma\).
Its area is \(|\Omega_\sigma|^2\sqrt d/2\),
and \(e_\sigma\Omega_\sigma\) is a period.
Pull back its elliptic forms using the same
trace decomposition of length \(D_0^2\), with \(\Omega_\sigma\) in
place of the original elliptic period.
The area cancels the square of this
rescaling, so their sum with the basis
multiplicities is the original Fock form.
On \(l\mathfrak A\) with \(l=2e_\sigma D_0\)
each pulled-back argument is an even period
by trace integrality. Its sign agrees with the
canonical Fock multiplier there.

For \(v\) matrix coordinates, the signed
theta space of \(l\mathfrak A^v\) has
dimension \(l^{2fv}\), since scaling the
unimodular polarization by \(l\) in both
arguments multiplies its elementary divisors
by \(l^2\). The translates of the unit vacuum
by \(l^{-1}\widehat{\mathfrak A}^{\,v}/
\widehat{\mathfrak A}^{\,v}\) are mutually
orthogonal and have this cardinality.
The theta realization is injective on their
span by rational Heisenberg invariance and
the vacuum coefficient inversion.
Consequently they realize the conjugate
product as a finite vector. The real norm
estimate bounds the conjugates of the
original integral seed, so it does not
require a height bound on \(e_\sigma\).

At the level of translated full Taylor series,
the rank-one CM translation formula in \cite[Lemma~7.6 and its proof]{Dirichlet} applies to every
factor of the seed. A finite displacement represented by
\(v\in E\) enters a factor through
\(-\operatorname{Tr}_{E/k_0}(v\bar v_i)/D_0\).
The finite idele \(b_\sigma\) of the elliptic translation
formula is in \(\mathbb A_{k_0,f}^\times\). Its extension
to \(\mathbb A_{E,f}^\times\) therefore acts inside all
these trace forms by the same multiplier.
The coefficient \((\beta_E/u_{\rm CM})\overline{\tau(v_i)}/D_0\)
conjugates to
\(\sigma(\beta_E/u_{\rm CM})\overline{(\sigma\tau)(v_i)}/D_0\)
when \(\sigma\) fixes \(k_0\), since complex conjugation
is central on \(E\). Thus the transported product identity
permutes the CM coordinates and uses the multiplier
\(t_\sigma=\sigma(\beta_E/u_{\rm CM})a_d/\Omega_\sigma\).
Approximate \(b_\sigma\) simultaneously in the finitely
many trace forms by \(k_0\) and use local constancy.
This gives the translated identity for every finite
displacement, including all displacements of the original
integral vacuum.

For clarity, the subsequent Weil transport uses only
self-duality and the local unit norm map. The
Heisenberg product law on two nonzero translates of the theta
section gives
\(\sigma(\psi(z))=\psi(b_\sigma\bar b_\sigma z)\)
for the self-dual finite additive character \(\psi\),
as in \cite[Lemma~7.6]{Dirichlet}. Indeed one translation can be chosen
in the common open stabilizer and the other varied to
test the entire cocycle. Thus \(b_\sigma\bar b_\sigma\)
is a unit, by testing the annihilator of the integral
lattice. Write \(b_\sigma=ha\) with \(h\bar h=1\)
and \(a\) an integral unit, using \(E/E^+\) unramified
at nonsplit places. The semilinear map on the finite
Weil space maps the invariant vacuum line to its
translate by \(h\). The finite vacuum projection for
a unitary matrix \(g\) uses its index
\([\Lambda:\Lambda\cap g^{-1}\Lambda]\)
and the Weil multiplier whose square is that index
times the inverse splitting-character value of
\(\det g\). Since \(a\) is scalar and integral it
permutes the projection cosets. The conjugate multiplier
has the same absolute value: a finite algebraic unitary
character of a norm-one idele has all conjugate
absolute values one, by raising the corresponding
ideal to a class number exponent and then taking the
quotient by its conjugate. This gives the transported
unitary move of the vacuum with scalar of logarithmic
bound \(Q_{\rm vac}\) per coordinate. The bound
follows from the finite values of the integral vacuum
and the quotient norm, as in \cite[Sections~7.4.3--7.4.4]{Dirichlet}. An
automorphism failing to fix \(k_0\) is treated by
composing with complex conjugation in the rational Weyl
metric.

The one-separated lattice estimate in the Gaussian
kernel proof of \cite[Section~7.4.4]{Dirichlet} applies to this auxiliary field:
on its finite support the Hermitian square lies in
\(\mathfrak d_{E/k_0}^{-1}\), hence its trace to \(k_0\)
is a nonnegative rational integer, positive for a
nonzero difference. Here the support condition follows
from \eqref{eq:polarized-ideal}. The real coordinate factor
\((2\pi/\sqrt d)^{1/2}\) gives separation at least
\(s\gg d^{-1/4}\) in Fock coordinates. In real dimension
\(D_j=2f n_jn_{j+1}\) the number of points in a radius
\(R\) ball is at most \((1+2R/s)^{D_j}\), by disjoint
balls of radius \(s/2\). Summing Gaussian shells using
this bound gives logarithmic contribution
\(O(D_j\log(2+D_j)+D_j\log(2d))\) for a fixed Fock
Gaussian. Thus the moved integral vacuum has a logarithmic
pointwise bound of that size plus \(n_jn_{j+1}Q_{\rm vac}\).
If \(\lambda_{j,\tau,i}\) are the part sizes of the
arrow, put \(S_j=\sum_{\tau,i}J(\lambda_{j,\tau,i})\).
The Gaussian moment estimate of \cite[Lemma~7.7 and its proof]{Dirichlet}
now uses the squared coordinate factor
\(|\sigma(\pi_M)t_\sigma|^2=M_{\rm lev}/\Omega_E\).
In a singular-value basis each squared singular value
\(\rho_i\) to the power \(\lambda_i\) is bounded by
\[
 \rho_i^{\lambda_i}\le
 \lambda_i!\exp\!\left(\lambda_i\left(
     \log(M_{\rm lev}/\Omega_E)+(a+1)^{-1}\right)
     +\rho_i e^{-1/(a+1)}\Omega_E/M_{\rm lev}\right).
\]
Taking a square root and integrating against the Fock
Gaussian leaves a factor \((2a+4)^{f n_jn_{j+1}}\).
Since \(f,n_m=x^{O(1)}\), this gives log operator norm
at most \(S_j/2+\exp(O_K(\log^2 x))\).
The estimate for the partition of \cite[Section~7.4.1]{Dirichlet} bounds the
total excess above the \(a\one_\Phi\) and \(\kappa_\tau\)
parts by \(O(mf(b+n_m r^{16}))\), which contributes
\(O(faB)\) to \(\sum_j S_j\) using
\(J(l+1)-J(l)=O(B)\) for \(l\le2a\).

In the actual class sums of Proposition~\ref{prop:cm-seesaw},
opening the \(N_{\rm lev}\)-gluing adds a coefficient
factor at most \(N_{\rm lev}^{fm n_m}\).
The logarithm of this bound times \(B_*^{3m}\)
is polynomial in \(x\), as is the logarithm of the
number of definite classes at any of these ranks.
For the latter assertion apply the integral trace
lattice count of \cite[Section~7.2]{Dirichlet}
with determinant \(|D_E|^n\) in rank \(n\le n_m\).
Each level in the count has index at most
\((M_{\rm lev}N_{\rm lev})^{2fn_m^2}\).
Joint invariance and freeness allow all kernels to be
summed at the same product of class representatives.
Finally the terminal restriction has last-variable
exponent \(a\one_\Phi(\tau)-mr^8\), so its squared norm
factor, including its integral branching matrix, is
at most
\(\exp(x^{O(1)})N_{\rm lev}^{-ua+fmr^8}\)
by the terminal branching identity of \cite[Sections~7.4.5 and~7.5]{Dirichlet}.
Multiplying the bounds gives \(\exp(H_\infty+O(faB^3))\).
The excess and source terms contribute \(O(faB)\) to the
logarithm. The sum of the polynomial and
\(\exp(O_K(\log^2 x))\) terms is uniformly \(o(faB)\).
The sum over terminal classes and the finite action of
\(|G|e_0\) add logarithmic terms polynomial in \(x\).
This proves both bounds.
\end{proof}

\subsection{The upper covolume and logarithmic index estimates}\label{sec:upper-comparison}

\sectionopening{In this subsection, we combine the integral source modules and the norm bounds to obtain the first two inequalities of Theorem~\ref{thm:marked-cm-same-family}.}

\begin{proposition}[Bounds for the upper covolume and logarithmic index]\label{prop:upper-covolume-index}
Use the maps of Proposition~\ref{prop:cm-seesaw} at the prescribed levels.
If a set \(\mathcal T\) of translates has
\[
 |\mathcal T|\dim S_0=O(DB),\qquad
 \dim\sum_{g\in\mathcal T}U_g(S_0)\ge(1-4b^{-2})D ,
\]
there is an independent tuple \(y\) in their span with
\(n=\#y\ge(1-4b^{-2})D\) and
\[
 \mathrm{Cov}(y)\le n(A-m\mathcal R_\chi+L),\qquad
 \mathrm{Ind}(y)\le DI_0,\qquad
 L,I_0=O(faB^4).
\]
The same clearing modules apply to all permitted twists at each coefficient place.
\end{proposition}
\begin{proof}
Proposition~\ref{prop:cm-upper-norm} provides a spanning set
\(\mathcal S_0\) of everywhere integral vectors with
\[
 \log\|\sigma\Theta_1 U_g\varphi\|^2\le H_\infty+O(faB^3)
 \qquad(\varphi\in\mathcal S_0, \sigma\in\operatorname{Aut}(\C)).
\]
At \(\iota\mid p\), write \(\mathcal M_\iota\) for the integral
source in \(S_0\). We use a submodule \(\mathcal J_\iota\) with
\[
 \operatorname{len}_p(\mathcal M_\iota/\mathcal J_\iota)
       \le d_Xe_p,\qquad
 v_\iota(\Theta_\xi U_g\varphi)\ge G_p-e_p
       \quad(\varphi\in\mathcal J_\iota)
\]
in the prescribed terminal coordinates, for every permitted \(\xi\) and \(g\).
At an exceptional prime let \(\mathcal M_\iota^{\rm full}\) be the
full integral source of Section~\ref{sec:cm-chain-valuations} over
the coefficient DVR at \(\iota\). Take
\[
 \mathcal J_\iota^{\rm full}
    =Y_p^m\mathcal M_\iota^{\rm full}+p^{j_p}\mathcal M_\iota^{\rm full},
 \qquad \mathcal J_\iota=\mathcal J_\iota^{\rm full}\cap S_0.
\]
Since \(\mathcal M_\iota=\mathcal M_\iota^{\rm full}\cap S_0\),
\[
 \mathcal M_\iota/\mathcal J_\iota\ \hookrightarrow\
         \mathcal M_\iota^{\rm full}/\mathcal J_\iota^{\rm full}.
\]
The tensor expansion with the glued terminal translations defines the
upper composite on the full source before the seesaw identity
identifies it with \(\Theta_\xi U_g\) on \(S_0\)
\cite[Section~22.3]{Dirichlet}. Its finite tensor coefficients are
integral at \(\iota\) for every twist unramified at \(p\), with the translation
denominators of Proposition~\ref{prop:cm-seesaw}. Apply the two
valuation estimates of Section~\ref{sec:cm-chain-valuations} to
\(Y_p^m u\) and \(p^{j_p}v\) for \(u,v\in\mathcal M_\iota^{\rm full}\),
then use ultrametricity for their sum in \(S_0\).
The terminal translates preserve the local Weyl lattice, and the
projector coefficients \(|G|e_0(s)\) are integral by the finite
equivariance following Proposition~\ref{prop:cm-seesaw}. Hence
the same valuation bound holds for \(\Theta_\xi U_g\), including
when \(p\mid N_{\rm lev}-1\).

The errors satisfy \(e_p\ge0\) and
\(\sum_p e_p\log p=O(faB^3)\). Section~\ref{sec:cm-chain-valuations}
gives these bounds for \(p<x_1\) nonsplit in \(k_0\).
Proposition~\ref{prop:cm-level-prime} gives
\[
 G_{N_{\rm lev}}=0,\qquad e_{N_{\rm lev}}=2mfb,\qquad
 e_{N_{\rm lev}}\log N_{\rm lev}=O(m^2fbB)=O(faB).
\]
At primes split in \(k_0\) and at \(p\ge x_1\), except
\(N_{\rm lev}\), use the ordinary derivative comparison of
\cite[Section~20.1]{Dirichlet}.
The twist is unramified above the coefficient prime \(p\).
The split supports and lattice multipliers of
Proposition~\ref{prop:cm-seesaw} give
\(\bar\pi_M x_{\rm tr}\) integral above \(p\) for each
displacement \(x_{\rm tr}\) in the ordinary arrow coordinates,
including at the two old level primes.
With \(\delta=\bar\pi_M\) and derivative multiplier \(c=\pi_M\),
\[
 \left|c/(\bar\delta d)\right|_p=|d^{-1}|_p=1,
 \qquad p\ne d .
\]
At the old primes the ordinary vacuum expansion preserves
this unit bound by \cite[Section~22.2]{Dirichlet}. In the integral local chart the action
preserves the vacuum lattice, so the index and the algebraic
determinant multiplier are units at \(p\).
The terminal branching scalar is also a unit there, since
\(\pi_N\bar\pi_N=N_{\rm lev}\).
The equivariance formula for \(U_g\) after
Proposition~\ref{prop:cm-seesaw} preserves each of these
estimates. On the auxiliary fields of Lemma~\ref{lem:dyadic-different-ideal}
use the local exponents of Lemma~\ref{lem:cm-general-different-depth}
and the dyadic coordinates of Section~\ref{sec:dyadic-string-gauge}.
The inclusion reductions are the same in those coordinates.
Proposition~\ref{prop:dyadic-pair-haar} includes the dyadic
measure factor in the common normalization \(c_{\rm ss}\) of the
seesaw identity after the change of coordinates.
Thus the upper norm and quotient-length estimates use the same
source \(S_0\) and target \(V\) as the span of the projected
translates.

Set \(P_g=c_B U_g\) with the single rational scalar
\[
 c_B=\prod_p p^{-\lfloor G_p-e_p\rfloor}.
\]
The local modules map to integral vectors under
\(\Theta_\xi P_g\). The floor errors are supported on
\(\Sigma_x=\{p:p<x_1\}\cup\{N_{\rm lev}\}\), with
\[
 \sum_{p\in\Sigma_x}\log p
 \ll x_1+\log N_{\rm lev}=O(x_1+mB)=o(faB^3).
\]
Thus for each integral image generator and each \(\sigma\),
\[
 \begin{aligned}
 \log\|\sigma\Theta_1 P_g\varphi\|^2
 &\le H_\infty-2\sum_p G_p\log p+2\sum_p e_p\log p
             +2\sum_{p\in\Sigma_x}\log p+O(faB^3)\\
 &\le A-m\mathcal R_\chi+O(faB^3),
 \end{aligned}
\]
by \eqref{eq:cm-size-center}.

Since \(P_g=c_BU_g\) with \(c_B\ne0\), the chosen translates
have the same span for either family of maps. Choose its basis
\(y=(P_{g_i}\varphi_i)_{i=1}^n\) with \(\varphi_i\in\mathcal S_0\).
Hadamard's inequality gives
\[
 \det\operatorname{Gram}(\sigma\Theta_1 y)
   \le\prod_{i=1}^n\|\sigma\Theta_1P_{g_i}\varphi_i\|^2
   \le\exp\bigl(n(A-m\mathcal R_\chi+L)\bigr),
 \qquad L=O(faB^4).
\]
For the clearing at \(\iota\), choose a finite coefficient
DVR containing the source coordinates and the defining
matrices of the local modules. If \(O_\iota\) is the resulting DVR, use the map
\[
 O_\iota^n\longrightarrow
   \bigoplus_{g\in\mathcal T}\mathcal M_\iota/\mathcal J_\iota,
 \qquad
 (u_i)_i\longmapsto
      \left(\sum_{i:g_i=g}u_i\varphi_i\bmod\mathcal J_\iota\right)_g.
\]
Smith form gives an integral kernel basis with determinant
valuation equal to the normalized length of the image, at most
\(|\mathcal T|d_Xe_p\). A finite extension of DVRs
multiplies both the integer length and the valuation of
\(p\) by the ramification index.
The matrix works for all permitted twists at \(\iota\), since
the modules were chosen before the twist. With
\(d_X\le2\dim S_0\), summing gives
\[
 \mathrm{Ind}(y)\le |\mathcal T|d_X\sum_p e_p\log p
                  \ll DfaB^4 .
\]
This is the asserted bound with \(I_0=O(faB^4)\).
\end{proof}

\subsection{The product formula for the Gram determinant}\label{sec:mixed-gram}

\sectionopening{In this subsection, we reduce the lower covolume bound of Theorem~\ref{thm:marked-cm-same-family} to the height estimates in Sections~\ref{sec:shallow-gram-composition} and~\ref{sec:deep-terminal-composition}.}

\begin{proposition}[Covolume inequality from the product formula]\label{prop:cm-mixed-gram}
For a basis \(w=(y,z)\) of \(V\), where \(z\) has
\(D-n\) terms, put \(Z_\xi=\det(\Theta_\xi^*\Theta_\xi)\)
and \(G_\xi(w)=\det\operatorname{Gram}(\Theta_\xi w)\).
Suppose for each \(\iota\) above \(p\) a twist \(\xi_\iota\)
works at \(\iota\) and its conjugate \(\bar\iota\). Assume that the
pairing between the target lattices at these two embeddings takes
integral values at \(\iota\).
The maps \(\Theta_\xi\) are injective and the reference
coordinate metric is rational. Use the clearing matrices
for \(y\) in the definition of \(\mathrm{Ind}(y)\), and
assume, for the completing vectors, that
\[
 \begin{gathered}
 \gamma_\iota\Theta_{\xi_\iota}z_i
       \text{ is integral at }\iota\text{ and }\bar\iota,\qquad
 \|\sigma\Theta_1z_i\|^2\le e^{b_{\rm short}}
       \quad(\sigma\in\operatorname{Aut}(\C)),\\
 \operatorname{Height}\bigl(((\gamma_\iota\bar\gamma_\iota)^{-1})_\iota\bigr)
       \le j_\gamma,\qquad
 \operatorname{Height}\bigl((Z_1/Z_{\xi_\iota})_\iota\bigr)\le j_Z .
 \end{gathered}
\]
Then
\begin{equation}\label{eq:cm-mixed-gram}
 0\le \mathrm{Cov}(y)+2\mathrm{Ind}(y)
              +(D-n)(b_{\rm short}+j_\gamma)+j_Z .
\end{equation}

\end{proposition}
\begin{proof}
The injectivity and the basis formula give
\[
 G_\xi(w)=Z_\xi\det\operatorname{Gram}(w)>0 .
\]
Use the family height convention in \cite[Section~23]{Dirichlet}.
The common multiplier combines a bound for its archimedean
conjugates with logarithmic local bounds over finite sets of primes.
The two clearing matrices on \(y\) at
\(\iota,\bar\iota\) and the two scalar clearings of \(z\)
give, with \(a_p\) the uniform determinant valuation bound for \(y\),
\[
 \bigl|(\gamma_\iota\bar\gamma_\iota)^{D-n}
            G_{\xi_\iota}(w)\bigr|_\iota\le p^{2a_p}.
\]
The basis formula and the two height bounds give a common
multiplier \(H_0\) with
\[
 |\sigma H_0|\le e^\alpha,\qquad
 |H_0G_1(w)|_\iota\le p^{e_p'},\qquad
 \alpha+\sum_{p\in\mathcal P}e_p'\log p
 \le 2\mathrm{Ind}(y)+(D-n)j_\gamma+j_Z .
\]
The inequality holds for every finite set of primes \(\mathcal P\).
Let \(c\) denote complex conjugation, \(W_1\) the coordinate
matrix of \(\Theta_1 w\), and \(H\) the rational matrix of the
metric. The conjugate \(\sigma G_1(w)\) is the determinant of
the pairings between the columns of \((c\sigma c)(W_1)\)
and those of \(\sigma(W_1)\)
\[
 \sigma G_1(w)
   =\det\!\left(\overline{(c\sigma c)(W_1)}^{\,\mathsf t}
                      H\,\sigma(W_1)\right).
\]
Put \(H_\sigma(w)=\det\operatorname{Gram}(\sigma\Theta_1w)\).
Exterior-power Cauchy--Schwarz and Gram--Schmidt give
\[
 \begin{aligned}
 |\sigma G_1(w)|^2&\le H_\sigma(w)H_{c\sigma c}(w),\\
 H_\sigma(w)&\le H_\sigma(y)
                    \prod_{i=1}^{D-n}\|\sigma\Theta_1z_i\|^2
        \le \exp\bigl(\mathrm{Cov}(y)+(D-n)b_{\rm short}\bigr).
 \end{aligned}
\]

The bounded complex orbit of \(H_0G_1(w)\) implies
algebraicity, as in \cite[Section~23]{Dirichlet}: a
transcendental element can be sent to points of arbitrarily
large modulus by extending maps of transcendence bases.
Apply the product formula in a number field containing
this nonzero product. All its archimedean logarithms are
bounded by \(\alpha+\mathrm{Cov}(y)+(D-n)b_{\rm short}\),
and every embedding over \(p\) has logarithm at most
\(e_p'\log p\). Averaging the normalized logarithms yields
\eqref{eq:cm-mixed-gram}.
\end{proof}

The necessary lower inputs are therefore the two estimates
\begin{equation}\label{eq:cm-lower-inputs}
 j_Z\le D(b+L-A),\qquad
 (D-n)(b_{\rm short}+j_\gamma)\le Db .
\end{equation}
With \(b\le L\), they give
\(D(A-3L)\le\mathrm{Cov}(y)+2\mathrm{Ind}(y)\).
The determinant estimate uses the weight-dependent prime sums
\(S(\kappa_\tau,\tau)\) in \eqref{eq:cm-valuation-sum}.
Proposition~\ref{prop:attained-direction} supplies the local
coefficient with the needed valuation bound.

\part{The arithmetic of finite-order twists}\label{part:regular}
\section{Conjugation signs of cocycles and local crystalline data}\label{sec:odd-cocycles}\label{sec:detecting}

\sectionopening{We bound the finite-coefficient cocycles in the determinant
of Section~\ref{sec:cm-lower-determinant} and choose the local evaluations
for the specialization of Section~\ref{sec:cm-twist-selection}.}

The denominator estimate for the Gram ratio uses the
finite-coefficient cocycles of \cite[Sections~24 and~24.1]{Dirichlet}. Let \(E\) be CM,
\(c\) a complex conjugation, and \(G_{E,\ell}\) the quotient of \(G_E\)
unramified outside \(\ell\) at the finite places. For the ring
of integers \(\mathcal O\) of a finite extension \(L/\Q_\ell\), put
\[
 A=(L/\mathcal O)(-e),\qquad A_\nu=A[\ell^\nu],\qquad
 \operatorname{len}_{\ell}(\mathcal O/\ell\mathcal O)=1 .
\]
For \(e>0\), let \(Z_{\ell,e,\nu}^{\rm odd}\) be the module
of continuous cocycles \(z:G_{E,\ell}\to A_\nu\) that are
antisymmetric under conjugation on the source and satisfy the local
vanishing condition
\begin{equation}\label{eq:odd-cocycle-def}
 z(cgc^{-1})=-z(g),\qquad
 z|_{\ker\chi_\ell\,\cap\,G_{E_w}}=0\quad (w\mid\ell),
\end{equation}
where \(\chi_\ell\) is the cyclotomic character.
We use the same convention for all embeddings of the local groups
in \(G_E\). The Tate action is trivial on the kernel in
\eqref{eq:odd-cocycle-def}, so the vanishing is invariant
under changing the local embedding. For \(e=0\) use the
everywhere unramified homomorphisms to \(A_\nu\).
These are the conditions defining \texttt{shaOdd} in the
readable formalization.

With coefficients in \(A\), let \(\mathcal K_\ell(E,A)\) be
the kernel of restriction to the places \(w\mid\ell\)
\[
 \mathcal K_\ell(E,A)=
 \ker\!\left(H^1(G_{E,\ell},A)\longrightarrow
                     \prod_{w\mid\ell}H^1(E_w,A)\right).
\]
The cohomological action is induced by \(z\mapsto
(g\mapsto(-1)^e z(cgc^{-1}))\), since \(c\) acts on the
Tate-twisted coefficients by \((-1)^e\). Write
\(\mathcal K_\ell(E,A)[c-\eta]\) for the kernel of \(c-\eta\).

\begin{proposition}[Comparison with the local restriction kernel]
\label{prop:odd-cocycle-comparison}
For \(e>0\) put \(\eta=(-1)^{e+1}\). At odd \(\ell\) the map
to \(H^1(G_{E,\ell},A)\) induces
\[
 Z_{\ell,e,\nu}^{\rm odd}\lhook\joinrel\longrightarrow
       \mathcal K_\ell(E,A)[c-\eta].
\]
The other bounds are
\[
 \operatorname{len}_2 Z_{2,e,\nu}^{\rm odd}
 \le \operatorname{len}_2\mathcal K_2(E,A)[c-\eta]
                    +1+\#\{w\mid2\}\quad(e>0),\qquad
 \operatorname{len}_\ell Z_{\ell,0,\nu}^{\rm odd}\le v_\ell(h_E).
\]
\end{proposition}
\begin{proof}
Assume \(e>0\). The image of \(z\) in cohomology has sign
\((-1)^e(-1)=\eta\). For \(w\mid\ell\), the local cocycle
factors through \(\Gamma_w=\chi_\ell(G_{E_w})\) by
\eqref{eq:odd-cocycle-def}. Put \(U=\Gamma_w\cap(1+\ell\mathbb Z_\ell)\)
for odd \(\ell\) and \(U=\Gamma_w\cap(1+4\mathbb Z_2)\) at two.
For a topological generator \(u\) of \(U\),
\[
 (u^{-e}-1)A=A,qquad
 H^1(U,A)=0,qquad
 H^1(\Gamma_w,A)\simeq H^1(\Gamma_w/U,A^U).
\]
The second assertion follows by subtracting a coboundary to obtain
zero at \(u\), and the third by inflation--restriction. At odd
\(\ell\) the index \([\Gamma_w:U]\) is prime to \(\ell\). At two the
index is at most two, and \(A^U=A[u^{-e}-1]\) is cyclic. Hence
\[
 H^1(\Gamma_w,A)=0\quad(\ell\text{ odd}),\qquad
 \operatorname{len}_2 H^1(\Gamma_w,A)\le1\quad(\ell=2).
\]

For a cocycle mapping to zero globally, there is \(b\in A\) with
\[
 z(g)=(\chi_\ell(g)^{-e}-1)b=z(cgc^{-1})=-z(g).
\]
Thus \(z=0\) at odd \(\ell\). At two choose \(g_*\) minimizing
\(v_2(\chi_2(g)^{-e}-1)\) among the nonzero coefficients. Such a
coefficient exists because the cyclotomic image is open. Its valuation
is integral, and it divides every other coefficient in \(\mathbb Z_2\).
Evaluation at \(g_*\) embeds the kernel in \(A[2]\). Adding its
length \(1\) and the local bounds gives the assertion at two.
At \(e=0\) the assertion follows from the unramified class
field of the totally imaginary field \(E\).
\end{proof}

For completeness, the odd-prime bound in
Proposition~\ref{prop:odd-cocycle-comparison} can be made
independent of \(\nu\). Write \(F=E^+\), let \(\chi_{E/F}\)
be its CM quadratic character, and let \(w_j(F')\) denote the
order of \(H^0(F',\Q/\mathbb Z(j))\). Set
\[
 U_e=
 \begin{cases}
 |w_{e+1}(F)\zeta_F(-e)|,& e\ \text{odd},\\
 |w_{e+1}(E)L_F(-e,\chi_{E/F})|,& e\ \text{even}.
 \end{cases}
\]
By Poitou--Tate duality, \(\mathcal K_\ell(E,A)\) is dual
to a subgroup of the corresponding global
\(H^2\) with \(\mathbb Z_\ell(e+1)\) coefficients
unramified outside \(\ell\).
For \(e\) odd the needed sign is \(+\), which
descends to \(F\) since \(2\) is invertible.
The odd part of the order of this \(H^2\) over
\(F\) is given by the trivial-character specialization of
\cite[Theorem~1.6]{WilesTotReal}, in the form
\cite[Theorem~VI.8.7]{WeibelKBook} for positive even \(e+1\).
For positive even \(e\) use the minus part over \(E\),
and put \(n=e+1\), an odd integer at least three. The
odd-prime \'etale formula of
\cite[Theorem~6.3(b)]{KolsterNguyenFleckinger} applies
to the CM quadratic extension \(E/F\), of degree prime
to \(\ell\). Its special-value quotient is
\(\zeta_E^*(1-n)/\zeta_F^*(1-n)=L_F(1-n,\chi_{E/F})\),
where the stars denote leading coefficients. The
denominator \(H^1\) on the minus side has rank zero,
and its torsion is the image of
\(H^0(E,\Q_\ell/\mathbb Z_\ell(n))\) under the connecting
map for \(\mathbb Z_\ell(n)\subset\mathbb Q_\ell(n)\).
This torsion has sign \(-\) since \(n\) is odd.
The Euler factors at \(\ell\) are units for \(e>0\).
These two formulas give
\[
 \operatorname{len}_\ell\mathcal K_\ell(E,A)[c-\eta]
       \le v_\ell(U_e).
\]
Extension from \(\mathbb Z_\ell\) to \(\mathcal O\) preserves
the normalized lengths.

Put \(n=e+1\), and write \(\epsilon=1\) for odd \(e\)
and \(\epsilon=\chi_{E/F}\) for even \(e\). Put \(F'=F\)
in the first case and \(F'=E\) in the second. For every
rational prime \(\ell\), apply Deligne--Ribet
\cite[Theorem~(0.4)]{DeligneRibet} with the single function
\(\epsilon\) on the strict ray class group whose finite
modulus is \(\prod_{\mathfrak l\mid\ell}\mathfrak l\).
On the auxiliary field \(E/F\) is unramified at finite places,
so \(\epsilon\) factors through this group. In the
abelian quotient unramified outside \(\ell\) and infinity,
translation by \(g\) takes \(\epsilon\) to
\(\epsilon(g)\epsilon\). The smoothed value is therefore
\[
 \bigl(1-\epsilon(g)\chi_\ell(g)^n\bigr)
             L_F^{(\ell)}(1-n,\epsilon)\in\mathbb Z_\ell .
\]
The parity of \(\epsilon\) at each real place agrees with that of
\(n\), and the Euler polynomials omitted at \(\ell\) are units at
\(1-n\). Since \(\epsilon|_{G_{F'}}=1\), the invariant torsion gives
\[
 \min_{\substack{g\in G_{F'}\\\chi_\ell(g)^n\ne1}}
           v_\ell(1-\chi_\ell(g)^n)
         =v_\ell(w_n(F')),qquad v_\ell(U_e)\ge0 .
\]
The rationality assertion preceding the cited theorem and nonvanishing
by the functional equation and the Euler product at \(n\) give
\(U_e\in\mathbb Z_{>0}\).

If a prime power \(N\) divides \(w_n(F')\), then
\(\operatorname{Gal}(F'(\mu_N)/F')\) has exponent dividing
\(n\). It has order at most \(n\) for odd \(N\) and at most
\(2n\) for \(N\) a power of two, by the structure of
\((\mathbb Z/N\mathbb Z)^\times\). Thus \(N\le4n[F':\Q]\)
and \(\log w_n(F')\ll n[F':\Q]\log(2n[F':\Q])\).
For \(\Delta_\epsilon=|D_F|\N\mathfrak f_\epsilon\) the
functional equation and the indicated parity give
\[
 |L_F(1-n,\epsilon)|
   =\Delta_\epsilon^{\,n-1/2}
     \left(\frac{2(n-1)!}{(2\pi)^n}\right)^{[F:\Q]}
         |L_F(n,\epsilon)| .
\]
Use \(\Delta_\epsilon\le |D_E|\) and
\(|L_F(n,\epsilon)|\le\zeta(2)^{[F:\Q]}\).
Minkowski's bound and \(\zeta_E(2)\le\zeta(2)^{[E:\Q]}\) give
\(\log h_E\ll\log|D_E|+[E:\Q]\). Summing over \(n=e+1\) gives
\begin{align*}
 X_{\rm odd}&=h_E\prod_{1\le e<t}U_e,\\
 \operatorname{len}_\ell Z_{\ell,e,\nu}^{\rm odd}
      &\le v_\ell(X_{\rm odd})
      \quad(\ell\ne2,\ 0\le e<t,\ \nu\ge1),\\
 \log X_{\rm odd}&\ll
  t^2\bigl(\log|D_E|+[E:\Q]\log(2t[E:\Q])\bigr).
\end{align*}
At two we use the action of the smoothed Stickelberger elements
on the minus quotients of the class groups of the finite
cyclotomic layers.

\begin{proposition}[Dyadic bound for the signed cocycle modules]
\label{prop:dyadic-odd-cocycles}
Let \(E\) be a CM field containing \(i\), and suppose
\(E/F\), \(F=E^+\), is unramified at finite places.
With the local conditions of \eqref{eq:odd-cocycle-def},
there exists \(X_2\in\mathbb Z_{>0}\) such that
\[
 \operatorname{len}_2 Z_{2,e,\nu}^{\rm odd}\le v_2(X_2)
             \quad(0\le e<t,\ \nu\ge1).
\]
Put \(r_2(E)=\dim_{\mathbb F_2}H^1(G_{E,2},\mathbb F_2)\).
One may take \(X_2\) with
\[
 \log X_2\ll
  \log h_E+
  r_2(E)t^2\bigl(\log |D_E|+[E:\Q]\log(2t[E:\Q])\bigr).
\]
\end{proposition}
\begin{proof}
The case \(e=0\) follows from the ordinary class group.
For \(e>0\), write \(E_n=E(\mu_{2^n})\) for \(n\ge2\),
and \(E_\infty=\bigcup_n E_n\).
Since \(E=F(i)\), \(E_n=F(\mu_{2^n})\) is abelian
over \(F\), with
\[
 \operatorname{Gal}(E_n/F)
   =\langle c\rangle\times\operatorname{Gal}(E_n/E).
\]
Its finite ramification over \(F\) is only above \(2\).
Let \(S'\) consist of the real places and the places above
\(2\) in \(F\), and let \(T'\) consist of one prime over \(3\)
and one over \(5\). The two residue characteristics give
torsion-freeness of the units congruent to one at \(T'\)
\cite[p.~3, paragraph before Theorem~1.1]{DKSW}.
The smoothed Stickelberger element \(\theta_n\) satisfies
\[
 \vartheta(\theta_n)=L_{S',T'}(\vartheta^{-1},0)
       \qquad\bigl(\vartheta\in\widehat{\operatorname{Gal}(E_n/F)}\bigr)
\]
by \cite[p.~4, equation~(4)]{DKSW}.
Put \(G_n=\operatorname{Gal}(E_n/F)\) and
\(R_n=\mathbb Z_2[G_n]/(1+c)\). Write
\(\mathrm{Cl}^{T'}(E_n)\) for the ray class group with
modulus the product of the primes of \(E_n\) above \(T'\).
Define the depleted ray class group and the minus module by
\[
 \begin{aligned}
 C_n&=\mathrm{Cl}_{S'}^{T'}(E_n)
     =\frac{\mathrm{Cl}^{T'}(E_n)}
       {\langle [\mathfrak w] : \mathfrak w\mid 2\rangle},\\
 C_{n,2,-}&=C_n\otimes_{\mathbb Z[G_n]}R_n .
 \end{aligned}
\]
Here \([\mathfrak w]\) denotes the ray class of the prime
\(\mathfrak w\) of \(E_n\).
Let \(S_{\mathrm{ram}}\) be the finite ramification set of
\(E_n/F\). The sets \(S',T'\) are disjoint, \(S'\ne\varnothing\),
and \(T'\) is torsion-free in the sense above. Moreover
\[
 S_\infty\subseteq S',\qquad
 \{v\in S_{\mathrm{ram}}:v\mid2\}\subseteq S',\qquad
 \{v\in S_{\mathrm{ram}}:v\nmid2\}=\varnothing.
\]
Thus \((S',T')\) is a \(2\)-admissible Ritter--Weiss pair
\cite[p.~4, \S1.2]{DKSW}. Apply \cite[p.~5, Theorem~1.2]{DKSW}
with \(p=2\).
The exponent
\(\#(S_\infty\cap T')\) of the power of two in the theorem
is zero, so
\[
 \operatorname{Fitt}_{R_n}\bigl(\nabla_{S'}^{T'}(E_n)
               \otimes_{\mathbb Z[G_n]}R_n\bigr)=(\theta_n).
\]
The pair is complete, and the decomposition group at any
real place in \(S'\) contains \(c\). By \cite[p.~12, Theorem~2.2(2)]{DKSW},
\(C_{n,2,-}\) embeds into the displayed Ritter--Weiss
module over \(R_n\), using flatness of \(\mathbb Z_2\)
over \(\mathbb Z\) after taking minus quotients.
The zeroth Fitting ideal is contained in the annihilator,
so \(\theta_n C_{n,2,-}=0\).

Fix \(z\in Z_{2,e,\nu}^{\rm odd}\). For large \(n\), the action
on \(A_\nu\) is trivial on \(G_{E_n}\), so
\(h_n=z|_{G_{E_n}}\) is a homomorphism. At each place above two,
\eqref{eq:odd-cocycle-def} gives a cocycle on the local cyclotomic image.
Continuity makes it zero on an open neighborhood of \(1\). Increasing
\(n\) gives
\[
 h_n|_{G_{(E_n)_w}}=0\quad(w\mid2),\qquad
 h_n|_{I_w}=0\quad(w\nmid2),\qquad
 h_n\in\operatorname{Hom}(\mathrm{Cl}(E_n),A_\nu).
\]
The local vanishing is independent of the conjugate embedding of
\(G_{(E_n)_w}\), since \(G_{E_n}\) acts trivially on \(A_\nu\).
By Artin reciprocity the induced homomorphism on
\(\mathrm{Cl}(E_n)\) kills the ideal classes of all \(\mathfrak w\mid2\).
Their Frobenius elements in the ordinary class field come
from the local decomposition groups. Hence the composition
with the ray class surjection factors through
\[
 \mathrm{Cl}^{T'}(E_n)\twoheadrightarrow C_n
   \twoheadrightarrow
        \mathrm{Cl}(E_n)/\langle[\mathfrak w]:\mathfrak w\mid2\rangle .
\]

Let \(\varepsilon\) be the quadratic character of \(E/F\).
For \(g\in\operatorname{Gal}(E_\infty/F)\) set
\[
 \psi_e(g)=\chi_2(g)^{-e}\varepsilon(g)^{e+1}.
\]
Its value on \(c\) is \(-1\), and on
\(\operatorname{Gal}(E_\infty/E)\) it is \(\chi_2^{-e}\).
For \(n\) sufficiently large it factors modulo \(2^\nu\)
through \(\operatorname{Gal}(E_n/F)\).
The cocycle identity gives
\(h_n(gxg^{-1})=\chi_2(g)^{-e}h_n(x)\)
when \(g\) lies over \(\operatorname{Gal}(E_n/E)\).
The relation \(z(cgc^{-1})=-z(g)\) supplies the factor \(-1\) for \(c\).
By the equivariance of Artin reciprocity, the induced map
from \(C_n\) to \(A_\nu\) is consequently linear for
\(\psi_e\bmod 2^\nu\). Since \(\psi_e(c)=-1\), it induces an
\(R_n\)-linear map \(\bar h_n:C_{n,2,-}\to A_\nu\), where
\(R_n\) acts on \(A_\nu\) through that character.

The elements \(\theta_n\) are compatible under projection,
with \(S',T'\) fixed.
In the completed group ring their value at \(\psi_e\)
is
\begin{align}
 P_e
   &=L_{S'}(-e,\varepsilon^{e+1})
       \prod_{v\in T'}
           (1-\varepsilon(v)^{e+1}(\N v)^{e+1}) .
 \label{eq:dyadic-moment}
\end{align}
This is the Deligne--Ribet moment formula
\cite[Theorem~8.2]{DeligneRibet}. With the inverse
Artin convention in \(\theta_n\), the character in
the moment is \(\psi_e^{-1}=\chi_2^e\varepsilon^{e+1}\);
the \(e\)-th norm moment shifts \(s=0\) to \(s=-e\).
Multiplying the smoothing operator at \(v\) then gives
the indicated power \(e+1\).
In particular \(P_e\in\mathbb Z_2\) and for large \(n\)
its reduction modulo \(2^\nu\) equals
\((\psi_e\bmod 2^\nu)(\theta_n)\).
The special value is nonzero by the functional equation,
since \(\varepsilon^{e+1}(c)=(-1)^{e+1}\).
All removed Euler and smoothing factors are nonzero
for \(e\ge1\). The factors at \(2\) are \(2\)-adic units.

The annihilation \(\theta_n C_{n,2,-}=0\) gives, for every
\(u\in C_{n,2,-}\),
\[
  0=\bar h_n(\theta_n u)
    =(\psi_e\bmod 2^\nu)(\theta_n)\,\bar h_n(u)
    =P_e\bar h_n(u).
\]
Thus \(P_eh_n=0\) and \(P_ez\) factors through
\(\operatorname{Gal}(E_n/E)\). Since \(E_n/F\)
is abelian, for every \(z,\nu\) the same scalar satisfies
\[
 P_ez(g)=P_ez(cgc^{-1})=-P_ez(g),\qquad 2P_ez=0 .
\]

The submodule \(Z_{2,e,\nu}^{\rm odd}[2]\) embeds in
\(\operatorname{Hom}_{\rm cont}(G_{E,2},A_\nu[2])\),
since all cyclotomic powers act trivially on \(A_\nu[2]\).
This homomorphism module has normalized length at most
\(r_2(E)\), independent of the coefficient extension.
Successive multiplication by \(2\) now bounds
\[
 \operatorname{len}_2 Z_{2,e,\nu}^{\rm odd}
             \le (1+v_2(P_e))r_2(E).
\]
Finiteness of \(r_2(E)\), with
\(r_2(E)\le [E:\Q]+\#\{w\mid2\}+\log_2 h_E+1\),
follows from the Kummer sequence for the \(2\)-integers:
its terms are the \(2\)-unit group modulo squares
and the \(2\)-torsion of the \(2\)-integer class group.
By \eqref{eq:dyadic-moment}, the archimedean bound for \(U_e\)
and \(\log\N v\le [F:\Q]\log5\) on \(T'\),
\[
 v_2(P_e)\log2\le \log U_e+O((e+1)[E:\Q]).
\]
Indeed \(U_e\) clears the special value up to an integer
factor, and the two odd-prime smoothing factors have
integer values of the displayed size.
Taking \(X_2=2^{v_2(h_E)+r_2(E)\sum_{1\le e<t}(1+v_2(P_e))}\)
gives the asserted bound.
\end{proof}

Thus \(X_{\rm odd}X_2\) bounds this cocycle term at every
coefficient prime, with logarithm polynomial in \(t,[E:\Q]\)
and \(\log|D_E|\). On the auxiliary field all three quantities are bounded by
powers of \(x\).

\paragraph{Cocycle evaluations and local crystalline data.}
The following evaluations and crystalline parameters are used in
Section~\ref{sec:cm-regular-family}.

The auxiliary-prime construction of \cite[Section~29.2]{Dirichlet} uses
Galois elements whose values determine a cocycle with finite
Tate-twisted coefficients. Here we choose \(g_0\) above a generator
of the cyclotomic image and obtain \(S_\ell\) by adjusting lifts of
pro-\(\ell\) generators to lie in \(\ker\chi_\ell\).

\begin{lemma}[Determination of Tate-twisted cocycles by evaluation]\label{lem:detect}
Let \(E\) be a CM field containing \(i\), and let
\(g_0\in G_{E,\ell}\) map to a topological generator
of the image of \(\chi_\ell\).
There is a finite set \(S_\ell\subseteq\ker\chi_\ell\)
such that every continuous cocycle with finite coefficients
in \((\mathcal O/\ell^\nu\mathcal O)(-e)\), unramified
outside \(\ell\), which vanishes at \(g_0\) and at all of
\(S_\ell\), is zero. The same set works for all \(e,\nu\)
and finite coefficient rings \(\mathcal O\).
One can take
\[
 |S_\ell|\ll [E:\Q]\ell
                   \bigl(1+\log\operatorname{rd}(E)+\log\ell\bigr).
\]
\end{lemma}
\begin{proof}
Put \(F_\ell=E(\mu_\ell)\).
Let \(G\) be its Galois group unramified outside \(\ell\)
in the sense of \(G_{F_\ell,\ell}\), and \(G^{(\ell)}\)
the maximal pro-\(\ell\) quotient of \(G\).
By the Kummer sequence for the \(\ell\)-integers,
\[
 \dim_{\mathbb F_\ell}\operatorname{Hom}(G,\mathbb F_\ell)
 \le [F_\ell:\Q]+\#\{w\mid\ell\}+\log_2 h_{F_\ell}+1 .
\]
Here \(F_\ell\) contains \(\mu_\ell\), the unit term has
dimension at most the \(\ell\)-unit rank plus one, and the
class term is \(\mathrm{Cl}(\mathcal O_{F_\ell}[1/\ell])[\ell]\).
Choose lifts \(s_i\) of a minimal generating set for
\(G^{(\ell)}\); the Burnside basis theorem for pro-\(\ell\)
groups bounds its cardinality by the displayed dimension.
Use \([F_\ell:\Q]\le [E:\Q](\ell-1)\) and
\(\operatorname{rd}(F_\ell)\le\ell\operatorname{rd}(E)\),
and the Minkowski bound for \(h_{F_\ell}\).

On \(G\) the cyclotomic action is trivial modulo \(\ell\), so the
homomorphism from the cocycle and its action has finite \(\ell\)-group
image in the semidirect product. It factors through \(G^{(\ell)}\), and
\(z(s_i)=0\) for all \(i\) implies \(z|_G=0\).

Choose \(q_i\in\overline{\langle g_0\rangle}\) with
\(\chi_\ell(q_i)=\chi_\ell(s_i)\). Then
\[
 S_\ell=\{s_iq_i^{-1}\}_i\subseteq\ker\chi_\ell,\qquad
 z(g_0)=0,\ z|_{S_\ell}=0\ \Longrightarrow\ z(s_i)=0\quad\text{for all }i .
\]
Here the cocycle kernel is a closed subgroup. The quotient
\(\operatorname{Gal}(F_\ell/E)\) is generated by the image of \(g_0\),
so \(z\) vanishes on all of \(G_{E,\ell}\).
\end{proof}

The generator \(g_0\) exists since the image is a
closed subgroup of the procyclic group
\(\mathbb Z_\ell^\times\) at odd \(\ell\), and lies in
\(1+4\mathbb Z_2\) at \(2\).
For separation of the powers of \(\chi_\ell(g_0)\), use
an arithmetic Frobenius at one of \(p_0,p_1\) different
from \(\ell\). Its cyclotomic value is \(p_i\) because
these primes split completely in \(E\).
For \(1\le j<t\), \(p_i^j-1\) divides the order of
\(\mathrm{GL}_{rt}(\mathbb F_{p_i})\).
For a topological generator \(u=\chi_\ell(g_0)\),
\(u^j-1\) divides \(p_i^j-1\) in \(\mathbb Z_\ell\),
by approximating \(p_i\) by powers of \(u\).
If \(\ell>r^{16}\), the field \(E\) is unramified at
\(\ell\) and the image of inertia modulo \(\ell\)
is all of \(\mathbb F_\ell^\times\), so \(u^j-1\) is
a unit for \(j<t\).
With \(y=r^8\), Lemma~\ref{lem:detect} gives
\(|S_\ell|\le y^{20}\) for \(\ell\le y^2\).
These bounds replace the cyclotomic-field hypotheses for
the cocycle evaluations and the separation of cyclotomic powers
in the auxiliary-prime construction of
\cite[Sections~29.2 and~29.5]{Dirichlet}.

For the bound on the colength of the local cup-product annihilator
defined in Section~\ref{sec:cm-selmer-extension}, fix an embedding
of \(E\) into \(\overline{\mathbb Q}_\ell\) and let
\(D_\ell\) and \(I_\ell\) be the decomposition and
inertia groups on its completed field.
Write \(f_\ell\) for the local residue degree.
The Frobenius values are the values at a primitive
\((\ell^{f_\ell}-1)\)-st root of unity. Two local Galois
elements having the same index induce the same
residue action. Thus they induce the same embedding
when \(I_\ell=1\). When \(\ell\) ramifies, only
indices of embeddings over \(T_0\) are used in the
small-prime part of the crystalline argument.

At \(\ell\mid q_0\) the CM sign of the embeddings in
this local orbit is constant since \(k_0\) splits.
At \(\ell=d\), two embeddings over \(T_0\) with
opposite CM signs would satisfy \(-d^j\equiv1\bmod q_0\)
for some \(j\), by restriction to the cyclotomic
subfield and the normalization of the embeddings to
fix \(k_0\). This is impossible. Thus the CM signs of
the indices used at ramified primes agree.
If three indices over \(T_0\) lie at successive Frobenius
distances \(j_1,j_2>0\) with \(j_1+j_2<L_0\), their
normalized embeddings have ratios \(\pm\ell^{j_1}\)
and \(\pm\ell^{j_1+j_2}\) from the first embedding on
\(\mu_{M_{\ell'}}\).
This follows because the prime-to-\(\ell\) roots are
unramified in the completed field and their residue
values determine the roots; orientation to the CM
type can change each ratio by \(-1\).
It contradicts the progression condition on \(T_0\)
for \(\ell\le k_Xt\).
At the level primes the completions are \(\Q_{p_i}\);
there is just one embedding in the local orbit.
The index of each completion group is at most
\([E:\Q]=O_K(x^{11}\log x)<r^8\) for large \(x\).
These give the hypotheses on residue values and ramification of
the local colength calculation of \cite[Section~29.1 and Appendix~C]{Dirichlet}.

\section{Finite-order twists and simultaneous specialization}\label{sec:cm-twist-selection}

\sectionopening{We specify the characters used in the period comparisons
and choose a single specialization for the signed norms and Selmer equations.
Section~\ref{sec:cm-signed-local-tests} verifies the local conditions,
and Section~\ref{sec:cm-original-rb} uses the specialization in the trace
calculation.}

\subsection{Metaplectic splitting characters and period comparisons}\label{sec:cm-twist-characters}

\sectionopening{We construct the Hecke character \(\upsilon\) whose powers specify the metaplectic splittings for the unitary Weil representations of Section~\ref{sec:cm-original-weil}. Its restriction to the norm-one torus enters the period characters used in Section~\ref{sec:cm-regular-family}.}

We formulate the simultaneous specialization on the original raised systems.
Section~\ref{sec:cm-original-rb} uses this specialization in the integral trace
calculation.

\begin{lemma}[A splitting character unramified at all finite places]
\label{lem:cm-unramified-splitting-character}
Let \(F=E^+\) on the auxiliary field and use the CM
type inducing the fixed embedding of \(k_0\).
There is a unitary Hecke character \(\upsilon\) of
\(E\), unramified at every finite place, with
\[
 \upsilon_\infty((z_\tau)_\tau)=\prod_\tau z_\tau/|z_\tau|,
       \qquad
 \upsilon|_{\mathbb A_F^\times}=\varepsilon_{E/F} .
\]
\end{lemma}
\begin{proof}
The maximal abelian subfield of \(E/\Q\) is \(E_0\)
by the Galois fibre product and commutator
calculation. Its roots of unity are \(\mu_M\), by
the inertia orders at the primes dividing \(M\)
and the quadratic inertia at \(d\ge7\). For \(\zeta=\zeta_M\),
\[
 u=\zeta^{M/4}(\zeta-1)\in\mathcal O_E^\times,\qquad
 u/\bar u=\zeta,\qquad \operatorname{N}_{E/k_0}u=1 .
\]
Here the unit follows from \(\Phi_M(1)=1\). The norm is computed
in the cyclotomic subfield, which is disjoint from \(k_0\).

On \(E_\infty^\times\widehat O_E^\times\) use
the prescribed infinity character and trivial
finite compact character. Consider an element
of this subgroup of the form \(a y\bar y\),
with \(a\in E^\times\) and \(y\in\mathbb A_E^\times\).
Comparing the two finite valuation vectors of
\(a\) and \(\bar a\) gives \(a/\bar a\in\mu_M\),
by Kronecker's theorem. Choose a power \(u^j\)
such that \(A=au^j\in F^\times\). At finite
places \(A y\bar y\) is a unit. Unit norm
surjectivity in the unramified quadratic
extension, and the split norm formula, give
\(A\) in the local norm group everywhere finite.
Quadratic reciprocity for \(A\in F^\times\) gives
\(\prod_\tau\operatorname{sgn}(\tau A)=1\).
The infinity phase of \(u^j\) is one by its
norm to \(k_0\). The infinity phase of \(y\bar y\)
is also one. Thus the prescribed character is
trivial on the indicated intersection.

Extend the character trivially over
\(E^\times\operatorname{N}_{E/F}\mathbb A_E^\times\).
The resulting subgroup has finite index, since
the remaining quotient is a quotient of the
ideal class group of \(E\). A unitary extension
exists by taking the required roots on finite
coset generators, and is continuous on this
open subgroup and its cosets. On \(\mathbb A_F^\times\)
it is trivial on rational elements and global
idele norms. The quotient by these is quadratic,
and the character is nontrivial at a real
sign idele. Hence it is \(\varepsilon_{E/F}\).
\end{proof}

Use the old level \(S_M=\{w:w\mid\pi_M\}\) on the auxiliary fields of
Proposition~\ref{prop:cm-seesaw}, with \(F=E^+\) and
\(U(1)=\ker\operatorname{N}_{E/F}\).
Use \(q_2=dq_0^{s+6}\) from the level selection.
At each \(w\in S_M\) choose the \(q_2\)-th power
\(\omega_w\) of a residue character of exact order
\(q_2^2\). The \(\omega_w\) extend, with weight zero,
to one character \(\chi_M\) of the norm-one torus.
The weights \(-(\kappa_\tau+r^8)\) similarly extend
with trivial local unit character to \(\chi_0\).
Indeed the maximal abelian subfield of \(E/\Q\) is \(E_0\),
by the commutator calculation in the Galois fiber product.
The only roots of unity in \(E_0\) are \(\mu_M\):
at \(d\) its inertia has order two and \(d\ge7\), while at
the other primes its ramified cyclotomic factors have the
orders given by \(M\). All rational norm-one integral
units are roots of unity by Kronecker's theorem.
Both prescriptions are trivial on them, since \(M\mid q_2\),
\(M\mid\kappa_\tau\), and
\[
 \operatorname{N}_{E/k_0}(\zeta_M)
       =\operatorname{N}_{E_0/k_0}(\zeta_M)^{[E:E_0]}=1.
\]
The last norm in \(E_0\) is the constant-term norm of
the cyclotomic generator by disjointness from \(k_0\).
The quotient of the norm-one adeles by the rational
points, infinity group and maximal finite compact is
finite by local Hilbert~90 and the ideal-class map.
Extending over this finite quotient gives the two
characters, with algebraic finite values.
Thus the original lift characters are
\[
 \mu_j^0=\chi_0(\upsilon_1^{-2r^8}\chi_M)^j,\qquad
 \upsilon_1=\upsilon|_{U(1)(\mathbb A_F)}.
\]
The powers of the old tame character of exponent
\(0<|e|\le8m\) have exact support \(S_M\).
Use these characters in the lower arrows of
Proposition~\ref{prop:cm-seesaw}.

For the lower comparison use the rank-\(r\) forms \(W_j\)
and the corresponding single-lift descent pairs of
\cite[Sections~9.4 and~38.2]{Dirichlet}. Their finite bases are standard,
and the real signatures and Harish--Chandra parameters
are the original ones. At all finite places the rational
diagonal signed forms are locally equivalent to the
standard space, by the unramified unit norm map.
Equality of the good spherical traces, applied with an
arbitrary insertion outside \(S_M\), transfers the good
Hecke systems to \(W_m\). In the full spherical trace
identity of \cite[Section~9.4, spherical insertions in the proof of Proposition~9.4]{Dirichlet}, the primitive depth-zero projectors
at the two distinct old rational primes provide the matching
supercuspidal coefficient at one split place and the cuspidal
test at the other. Every finite pair of inner forms is
identified in the ordinary integral charts, with the
spherical algebra normalized by the same compact measures.
At a real place of signature \((a',b')\) use the matching
Euler--Poincar\'e test divided by the packet size
\(\binom{r}{a'}\). Its sign is positive since \(r\) is odd
and \(a'b'\) is even.

The trace comparison therefore holds
with every spherical convolution power at this prescribed level, and hence applies to the determinant comparison
below. In particular, the
rank-\(r\) systems for all descent pairs are taken from
one finite list on \(W_m\), with the same finite invariants.

\paragraph{Character exponents in the period comparisons.}
Use the lists of \cite[Sections~38.1 and~39.1--39.4]{Dirichlet}
with the characters \(\mu_j^0\) above. The exponents on the old tame character and the new twist are
\[
\begin{array}{c|c|c}
  \text{comparison}&\text{old exponent}&\text{twist exponent}\\
  \hline
  \text{three single-lift exchanges at }j &(j,j,-j)&j\\
  \mu_j^0/\mu_i^0\ (1\le i<j\le m)&j-i&j-i\\
  \mu_{i+1}^0\mu_{j+1}^0\ (0\le i,j<m)&i+j+2&j+1\\
  (\chi_M\upsilon_1^{-2},2)\text{ at }j&1&j
\end{array}
\]
The single-lift signs are those of the opposite-line comparison.
The reflected deep square \((j,i)\) uses the same exponent \(j+1\).
The last entry is the rank-four factor of the numerator.
The angular shifts and critical integers are those of the
original comparisons. All these old powers are nonzero
with absolute value at most \(2m<q_2\). Thus the residue
character is nontrivial at every old level place, in
particular at a common place outside the coefficient prime.
Every required new power is in \(1,\dots,m\).

\subsection{The raised systems and the choice of twist}\label{sec:cm-regular-family}

\sectionopening{We specialize the systems with the characters of Section~\ref{sec:cm-twist-characters} and establish the bounds used in Section~\ref{sec:cm-original-rb}.}
The argument uses the original old and twist equations at
all the raised levels. The ordered prime and detector tests
are established in Section~\ref{sec:cm-ordered-primes}. The
trace congruences and the auxiliary coordinate elimination
are checked on the full raised lattice in
Section~\ref{sec:cm-original-rb}.

\begin{proposition}[Simultaneous choice of twist and clearing bounds]
\label{prop:cm-regular-family}
Fix the selected \(d\) and the original orders, types, and
class measures over the field \(E\) of
Lemma~\ref{lem:dyadic-different-ideal}. Use the proved
specialization, crystalline and trace results of
\cite[Sections~25--32 and~38.1--38.4, and Appendices~A--E]{Dirichlet}.
Put \(t=5r\), \(k=k_X\), and
\[
 A_{\rm aut}=\prod_{w\in S_M}|\mathrm{GL}_{rt}(k_w)|,\qquad
 e_\ell=(4f+3)r\,v_\ell(A_{\rm aut})+2^{-\ell}.
\]
For each coefficient embedding \(\iota\) above \(\ell\)
a simultaneous specialization gives one finite-order twist
\(\xi_\iota\) for the two signed norm tests and the Selmer equations.
Its ramification is supported on split places prime to
\(\ell q_0dM_{\rm lev}N_{\rm lev}\), and the powers
\(\xi_\iota^j\) for \(1\le j\le m\) have the same ramification
support. Use this \(\xi_\iota\) in
Proposition~\ref{prop:cm-original-deep-terminal}; its inverse
avatar is used for the arithmetic tests. On the original
descent pairs, both signed critical value ratios have
\[
 v_\iota\bigl(R_{p,\epsilon}(\xi_\iota^j)\bigr)
          \le e_\ell,\qquad \epsilon=\pm1,
\]
for all the ramified critical pairs \(p=(\nu,z)\) of
\cite[Sections~30.1--30.2 and~38.1]{Dirichlet}. For the projection to the good lift image, the determinant clearing
exponent per dimension and per unit of source rank is bounded by
\(\beta_\ell\). For the mixed pairing on the lift of the constant
rank-one form it is the scalar exponent \(\beta_\ell+v_\ell(h_1)\),
where \(h_1\) counts the original norm-one source classes.
The bounds are uniform in \(\iota\) above \(\ell\), with
\begin{equation}\label{eq:cm-regular-height-bounds}
 \sum_\ell e_\ell\log\ell\le x_1,\qquad
 \sum_\ell(\beta_\ell+v_\ell(h_1))\log\ell
       \le J_*:=\frac{faB^3}{mk}.
\end{equation}
The clearing assertions apply to the original tests
orthogonal to the false lifts. All later auxiliary raisings
are made with the old level and this chosen twist fixed.
\end{proposition}
\subsubsection{Galois attachments and local types}\label{sec:cm-raised-attachments}

\sectionopening{We begin the proof of Proposition~\ref{prop:cm-regular-family} with the Galois attachments and local types used in Section~\ref{par:cm-selmer-choice}.}

\begin{proof}[Proof of Proposition~\ref{prop:cm-regular-family}]
For the original and raised systems use the definite
groups, including the \(W_m\) transfer of the good
source systems. The maximal real field has even degree,
since \(E\) contains \(\mu_{16}\). The extension \(E/E^+\)
is unramified at every finite place. At a nonsplit place, pairing
coordinates in the standard diagonal form and using a unit of
norm \(-1\) gives Witt index \(\lfloor n/2\rfloor\) in rank \(n\).
At a split place the group is a general linear group. Thus the
unitary group is quasi-split at every finite place. Labesse's base change in
\cite[Section~2.4 and Theorem~2.2]{GuerberoffUnitary} gives the
split and inert spherical transfers and the base change of the real
infinitesimal characters. The fixed
local chart changes preserve these constituents and their
compact types.

On a discrete transfer block of size \(ab\) in rank \(n\),
use the Speh decomposition in
\cite[proof of Theorem~2.3, p.~1042]{GuerberoffUnitary}.
Write its unitary cuspidal datum as \(\sigma\), with
shifts \(u_j=(b-1)/2-j\). The distinct real Weyl exponents lie in \((n-1)/2+\mathbb Z\).
Subtracting \(u_j\) gives distinct exponents in
\((n-b)/2+\mathbb Z\) for \(\sigma\). The character
\[
 \psi=\begin{cases}
    1 & n-a-b+1\text{ even},\\
    \upsilon & n-a-b+1\text{ odd}
 \end{cases}
\]
makes \(\sigma\otimes\psi\) regular algebraic and conjugate
self-dual. The polarizing character is trivial for even \(a\)
and quadratic for odd \(a\), with the required real sign.
On the \(j\)-th summand tensor the attachment of
\cite[Theorem~2.1.1(1)--(3), p.~538]{BLGGTWeight} by the algebraic character
\(\psi^{-1}|\cdot|^{(a-n)/2+u_j}\). The normalization and
the Hodge--Tate jump associated to a unitary exponent \(v\) are
\[
 \frac{1-a}{2}+\frac{a-n}{2}+u_j=\frac{1-n}{2}+u_j,
 \qquad \frac{n-1}{2}-v-u_j .
\]
This gives the upper attachments on the actual raised
definite systems, including at \(\ell=2\).

At an old place above the coefficient prime use
\cite[Theorems~1.1 and~3.1]{BLGGTLocal} on the cuspidal blocks of
rank at least two and the local reciprocity description of
the algebraic avatar in rank one. The two-block compact
type checked below gives zero monodromy for the local
Langlands parameter of the transfer. The direct sum of the
cuspidal parameters with their shifts therefore has zero
monodromy in every summand. The comparison in that theorem
gives the prescribed Weil inertia after semisimplification
and bounds the Galois monodromy by zero. Weil inertia has
finite image, so it is already semisimple in characteristic
zero. This identifies the inertia of the potentially
crystalline periods for the original linear type.

Outside the old support the upper compact at the
coefficient place is hyperspecial. It is the stabilizer
of the standard unimodular lattice in a split or
unramified quadratic model. After unramified base change
the integral model is a general linear group, so the
same assertion holds at two. Both the twist support
and later raising avoid the coefficient place. Labesse's
spherical transfer is therefore spherical there. Since
this local transfer is a subquotient of the isobaric
induction, exactness of compact invariants and Iwasawa
decomposition give a spherical vector in every inducing
block. Crystallinity then follows from
\cite[Theorem~2.1.1(4), p.~538]{BLGGTWeight}.

At a degree-one split place away from \(\ell\) and the
finitely many level and ramification places, the spherical
Hecke operators have the Satake normalization from
\cite[Sections~28.1.1 and~28.2]{Dirichlet}.
The compact has mass one, and the \(h\)-th operator is
the double coset with \(h\) uniformizer entries.
Writing \(t_{w,h}\) for their eigenvalues, \(t_{w,0}=1\),
and \(\lambda_a\) for the Satake parameters in rank \(n\), the
polynomial is
\[
 \sum_{h=0}^{n}(-1)^h q^{h(h-1)/2}t_{w,h}X^{n-h}
   =\prod_{a=1}^{n}(X-q^{(n-1)/2}\lambda_a).
\]
The normalization above identifies it with the characteristic
polynomial of geometric Frobenius. For any finite quotient used to test
the common trace identity, take its normal closure over
\(\Q\). The conjugacy class of the chosen element fixing
\(E\) also fixes \(E\), since \(E/\Q\) is Galois. Chebotarev
realizes this geometric Frobenius class at rational primes
split completely in \(E\), choosing the prime above each
rational prime to obtain the required restriction.
This gives the common trace identity by continuity.

Normalize by the avatar of the corresponding \(\mu_j^0\)
and the norm power \((r-t)/2\).
For each main rank-one pair of critical integer \(z\),
use the avatar of \(u\mapsto\nu^{-1}(u/\bar u)|u|^{1-z}\).
The split unramified lift polynomial is the polynomial of
the twisted main summand times the prescribed cyclotomic
string. This is the split Hecke identity with the original
rank and lift character. For an upper rank \(n=r'+t'\),
the source splitting character \(a_0\) gives the
normalizing avatar \(\alpha_{\rm nor}\) of
\[
 x\longmapsto
   a_0(x/\bar x)^{-1}\upsilon(x)^{r'}|x|^{r'/2}.
\]
In particular \(\alpha_{\rm nor}\alpha_{\rm nor}^c
=\chi_{\rm cyc}^{r'}\).
After this normalization, the conjugate duality of exponent
\(1-n\) becomes
\(\widetilde R^{\,c}\simeq
 \widetilde R^{\,\vee}\chi_{\rm cyc}^{1-t'}\).
The string \(\bigoplus_{j=0}^{t'-1}\chi_{\rm cyc}^{-j}\)
is stable under this duality after reversing its order.
The main constituent inherits it, also after an anticyclotomic
twist. In the terminal duality count use arithmetic
Frobenius of norm \(q\) at the primitive old place.
Its \(r'\)-th power acts by a scalar on the main
relation, and on the conjugated Cartier dual the scalar
differs by \(q^{r't'}\).
At the coefficient prime, local
compatibility, including potential crystallinity at the
old tame primes, identifies the jumps for these same
attachments. Their normalized paired sums are \(t-1\)
in rank \(r\) and \(2z-2\) in rank one, with the
separated intervals of \cite[Sections~28.3.2 and~29.1.1]{Dirichlet} at the prescribed weights. Thus at most \(fr'\) main jumps are negative.

For the relative crystalline colength at an old
coefficient place \(w\mid \ell=p_i\), use the
original fixed old type on the raised module.
In its chosen split chart, for source rank \(r'\)
and added rank \(t'\), the old upper compact is the
inverse image of
\[
   \left\{\begin{pmatrix}I_{r'}&B\\0&C\end{pmatrix}:
                  C\in\mathrm{GL}_{t'}(k_w)\right\}.
\]

The old first block acts by \(\operatorname{diag}(s,I)\)
with the determinant character \(\omega_w^j\) in
the normalized old action. Its \(\tau_w\)-isotypic
vectors have the parahoric type
\((\tau_w\otimes\omega_w^{-j}\circ\det)\boxtimes1\)
after taking the radical invariants. This is the
two-block parahoric condition of
\cite[Sections~28.3--28.3.1]{Dirichlet}.
For rank \(r\), the good projector excludes degree-one
parameters of order dividing \(q_2\). Rescaling by
\(\omega_w^{-j}\) therefore leaves every degree-one parameter
nontrivial. For the rank-one constant type the normalized
parameter is \(\omega_w^{-j}\ne1\), since \(1\le j\le m<q_2\).

The other block is fixed by the whole \(\mathrm{GL}_{t'}(k_w)\).
The squarefree first-block parameters belong to distinct
depth-zero supercuspidal inertial classes. None belongs to
the unramified degree-one class of the spherical complement.
The finite parabolic comparison in the cited proof separates
the blocks, and the Weil--Deligne parameter is the sum of
the depth-zero parameters and the spherical parameter,
with zero monodromy.

The prescribed point inclusion transports it by
the same graded bases at the original level used for the class
values. At the mate the block acts by the inverse
adjoint. The auxiliary raised primes change only
their own compact factors, so this old type stays
fixed on each raised system with the indicated
old tuple. It therefore specifies the same linear
period inertia eigenvalues throughout that tuple,
by local--global compatibility. The completion \(E_w\) is
\(\Q_\ell\). The eigenvalues of a degree-\(a\)
tame constituent have order dividing \(\ell^a-1\)
and are contained in an unramified coefficient
extension of degree \(a\le r\). Consequently,
for each inertia element \(s\) the product of
the monic minimal polynomials of the prescribed
eigenvalues is a common
\(q_{w,s}\in\mathbb Z_\ell[X]\) of degree at
most \((r+t)r\), for the upper systems of
rank at most \(r+t\). The period operators
on these lattices satisfy
\[
 B_Y(s)^{e_r}=1,\qquad q_{w,s}(B_Y(s))=0,
 \qquad e_r=\operatorname{lcm}_{1\le a\le r}(\ell^a-1).
\]
Polarization replaces \(B_Y(s)\) at the paired
place by the inverse transpose and sends the
inertia variable to \(c_Es^{-1}c_E^{-1}\), so
the same polynomial applies there. The linear
Tate-period inertia is trivial. The two
identities pass to sums and subspaces on a
common tame crystallizing extension. They
are the degree and inertia conditions of
\cite[Sections~28.3.2 and~29.1, and Appendices~C and~E]{Dirichlet}; a common
tame exponent alone does not supply the
degree bound used in the colength.
These assertions are made for each fixed old
tuple. To return to the full good lattice, use
the central projectors \(e_{\tau}\) for the old
residue group \(G_{\rm old}\). The operators
\(|G_{\rm old}|e_{\tau}\) are integral and take
the raised lattice into its intersection with
the prescribed block. The separate block
clearings can then be summed on these integral
images, with one \(|G_{\rm old}|\) in the
denominator. It divides \(A_{\rm aut}\).

We check the integral residual conditions. For a fixed
\(\ell\), choose a primitive type at a place over one of
the two old primes distinct from \(\ell\), with residue
size \(q\). Multiplying a primitive parameter by the
normalizing root of order dividing \(q_2\) preserves
primitivity since \(q_2^2\mid q-1\).
Since \(3\mid q_0\) and \(q_0\mid q-1\),
\[
 \frac{q^r-1}{q^{r/3}-1}=1+q^{r/3}+q^{2r/3}>3,
 \qquad 1+q^{r/3}+q^{2r/3}\equiv3\pmod9.
\]
The quotient has a prime divisor other than \(3\), so it has
a prime divisor different from \(\ell\) for every \(\ell\).
Hence the prime-to-\(\ell\) part of \(q^r-1\) does not divide
\(q^{r/3}-1\). Since \(r\) is a power of \(3\), the reduction
of a primitive parameter has a \(q\)-Frobenius orbit of length \(r\).
The integral spectral idempotents and a Frobenius cycle
give the full matrix algebra on an invariant lattice.
Taking the norm power of tame inertia gives a scalar of
order \(q-1\); in rank one the old scalar has order
\(q_2/\gcd(q_2,j)\). For \(1\le h\le4(r+t)+2\), the
differences of their \(h\ell^a\)-th powers from \(1\)
are units. One of \(2^s,5^s\), prime to \(\ell\) and
greater than \(m(4(r+t)+2)\) for large \(x\), divides \(q_2\).
All normalized roots at the prescribed places are distinct from
\(1\) by the chosen good projector or the nontrivial old
rank-one character. The valuation of each difference from
\(1\) is bounded by \(v_\ell(A_{\rm aut})\), because its order
divides \(q^h-1\) for some \(h\le rt\).
These are the unit scalar and inertia bounds of the joint
Selmer construction.

For the first Euler-factor bound use
one old split place \(w_*\nmid\ell\), with residue size \(q\).
Use the common tame generator \(g_0\) on which all the
fundamental characters needed here take primitive values
in their residue fields. It can be chosen by taking one
fundamental character whose degree is divisible by all
the relevant degrees, and then using its norm maps.
Evaluate at \(g_0\) and \((g_0^c)^{-1}\).
The good projector and the inactive old character make
each ramified signed norm character there a root
\(\zeta\ne1\) of order dividing \(q-1\).
The cyclotomic character is one on this inertia.
The geometric sum identity gives
\(v_\iota(1-\zeta^{\pm1})\le v_\ell(q-1)\).
There are two Euler factors at each of at most two
exponents. The first-prime allowance for these arrays
is consequently \(4v_\ell(q-1)\) above the augmentation.

For the norm tests use the rank-one and rank-two prescribed point arrays of \cite[Section~44.4]{Dirichlet}
on the original positive spaces and line levels at \(S_M\).
In Fourier inversion, if \(q_QD\) belongs to the point
modulus, the denominator at \(\ell\nmid q_Q\) divides
\(D^{2fn'n}\) for a matrix of ranks \(n',n\).
The dual shifts are integral after multiplication by \(D\).
With the fixed integral vacuum scalar \(s_{\rm vac}\),
the cleared shifts are the standard data at level \(D\)
of Section~\ref{sec:vacuum-normal-form}. The changes
integral above \(\ell\) preserve that span. The splitting
and norm-one determinant multipliers are units there:
raise the determinant idele to a power to express it
as a rational element times a compact integral unit.
The rational element is then a unit above \(\ell\);
the finite compact character value is a root of unity.
The same argument applies to the conjugate embedding.

For the rank-one column test use \(D=M_{\rm lev}\),
\((n',n)=(a_0,1)\) and the original homogeneous degree \(u\).
The Fourier denominator is \(M_{\rm lev}^{2fa_0}\);
evaluation of the derivative in coordinates scaled by \(M_{\rm lev}d\gamma_E\) is integral.
Homogeneity gives the value in coordinates multiplied by
\(\pi_M\gamma_E\), with the factor
\((\pi_M/(M_{\rm lev}d))^u\), read in the prescribed
slots. The numerator \(\pi_M\) is integral.
For an arbitrary point one uses a rational rebase to
an integral point above \(\ell\), with the transported
Weyl coordinates.

For the rank-two determinant test take \(D=M_{\rm lev}^2\),
\((n',n)=(2,2)\) and \(\mathcal P(Z)=\prod_v\det(Z_v)^{k_v}\)
of degree \(H=2\sum_v k_v\). Put \(c_D=Dd\gamma_E\) and use
the single scalar
\[
              s_p=D^{8f}s_{\rm vac}^{\,4}c_D^{H}
\]
on every original point \(K^{\rm pt}_{Q,1}(h)\).
The product is \(\mathcal P(\partial)\Theta_{F_h}(c_Dz)|_{z=0}\),
where \(F_h\) is the paired translate of the
Fourier-cleared identity-residue datum.
Choose a rational \(\gamma\) with \(\gamma h\) integral
above \(\ell\). In the scalar point formula, its
determinant character cancels the determinant from
substitution of \(\tau(\gamma^{-1})^{\mathsf t}Z_\tau\)
in \(\mathcal P\). The standard-data estimate therefore
gives \(s_p K^{\rm pt}_{Q,1}(h)\) integral in each
coefficient embedding, with \(s_p\) independent of \(Q\)
and of the class. This is before forming the signed
squared norm. With \(C_G\) the fixed class-order clearing,
the signed entries are products of the coefficients
\(C_Gs_pK^{\rm pt}_{Q,1}(h_i)/|\operatorname{Aut}(h_i)|\)
and their conjugates, attached to the ratios \(u_i/u_j\)
of the original torus class indices. Thus integrality
off \(Q\) holds on both entries of the original class
pairing, with the same multiplier at the nonzero
augmentation. Proposition~\ref{prop:cm-rb-norms} gives the
unramified deletion and exact-support formulas on these same
arrays. The signed evaluation below puts the two signs in the
arrays and uses the inverse avatar of one twist.

\subsubsection{Simultaneous Selmer specialization}\label{par:cm-selmer-choice}

\sectionopening{We choose one specialization for the signed norms of Section~\ref{sec:cm-rb-measured-norms} and the Selmer equations on the original lattices.}
Fix \(\ell,\iota\). Let \(T_i\) run through the main lattices
of the original descent pairs, before the twist or any rank raising.
Choose one finite coefficient DVR \(O_0\) containing their data and
the prescribed local embeddings. Put \(n_i=\operatorname{rank}T_i\) and
\(u_\ell=v_\ell(A_{\rm aut})\). At \(w\mid\ell\), write \(Z_f(T_i)\)
for the lattice-valued cocycles coboundary over \(B_{\rm cris}\)
after inverting \(\ell\). At finite depth impose the reductions of
all finitely supported linear evaluations annihilating this lattice.
The equations contain the coboundaries. In fact, the quotient of
the free module of finite evaluations by the annihilating evaluations
embeds into \(Z_f(T_i)^\vee\). By the Bloch--Kato dimension
formula and the dimension of the coboundaries, its rank is at most
\[
 n_i+d_{i,w},\qquad
 d_{i,w}=\dim_{\operatorname{Frac}O_0}
     D_{\rm dR}(T_i[1/\ell])/\operatorname{Fil}^0 .
\]
Here the rank of \(Z_f(T_i)\) is the rational dimension: finitely
many evaluations separate the rational cocycles, and every rational
cocycle has compact image and admits integral clearing.
The paired jumps have sum \(t'-1\ge0\). Therefore at modulus
\(\varpi^a\) the excess over the local baseline \(an_i\) is bounded by
\[
 \sum_{w\mid\ell}d_{i,w}\le fn_i,\qquad
 \sum_{w\mid\ell}a d_{i,w}\le afn_i .
\]
The complex places cancel this excess in the Greenberg--Wiles
count of \cite[Section~27.4, Greenberg--Wiles calculation]{Dirichlet}. The dimension formula also
applies to the potentially crystalline old type
\cite[Corollary~3.8.4]{BK}.

The untwisted descent of \cite[Sections~27.3--27.4 and 28.4]{Dirichlet} applies with
the following data on these lattices. The matrix units are integral
by the tame eigenvalue and Frobenius calculation above, and the scalar
inertia used to evaluate cocycles has both \(\xi-1\) and \(\xi^2-1\) units.
The polarization holds on traces, with \(d_{\rm pol}=t'-1\).
In particular the kernel of \(\rho_i\bmod\ell^M\) intersected with
the cyclotomic kernel modulo \(\ell^N\), \(N\ge M\),
is stable under conjugation. Indeed for \(g\) in the intersection,
\[
 \operatorname{tr}\bigl((\rho_i(g^c)-1)\rho_i(h^c)\bigr)
 =\chi_{\rm cyc}(h)^{-d_{\rm pol}}
   \operatorname{tr}\bigl(
       (\rho_i(g)^{-1}-1)\rho_i(h)^{-1}\bigr)
       \pmod{\ell^M O_0}.
\]
The right side vanishes for all \(h\). The integral matrix span
and trace pairing give the claim without an integral choice of
polarizing intertwiner. For a primitive untwisted cocycle the
terminal-duality term is bounded by the equivariant maps to the
conjugated Cartier dual. Such a map is determined by the image
of a cyclic vector. The old \(n_i\)-th Frobenius power acts there
by scalars whose ratio is \(q^{n_i t'}\), so this term has
normalized length at most \(n_i u_\ell\), since
\(q^{n_i t'}-1\mid |\mathrm{GL}_{rt}(k_{w_*})|\).
At an original place away from \(\ell\), the affine inertia
action modulo the coefficient depth kills wild inertia.
The original linear type kills wild inertia, and the
remaining additive image is an \(\ell\)-group, whereas
wild inertia is pro-\(p\) for the residue characteristic
\(p\ne\ell\). Evaluation on the tame
generator contributes the baseline, and the remaining
Frobenius value belongs to the kernel of \(\rho_i(g)-1\).
The determinant estimate bounds the excess at the original places,
and the two determinants at the inertia reference bound the
contribution of releasing the first pair. Adding the duality bound gives
\[
 B_i^{\rm Sel}
   =4fn_i u_\ell+2n_i u_\ell+n_i u_\ell
   =(4f+3)n_i u_\ell .
\]

The first and final tests in this auxiliary-prime construction
can use the same excluded set as the norm arrays. In the
notation of the prime construction of \cite[Sections~27.2 and 27.4]{Dirichlet},
the first target is \(g_0\). At a terminal test the target is
\(\gamma_{w_0}h\), with \(h\) in the subgroup generated by
the commutators with the scalar inertia at the old level and its mate.
These targets belong to the normal subgroup generated by
inertia at the original places away from \(\ell\)
and, in the second case, also at the distinguished pair.
Let \(T\) be a conjugation-stable set of places containing
those above \(\ell\) and the later pairs at which the new
character must be trivial, avoiding this generating inertia.
Adjoin primes away from the excluded places so that \(T\)
generates the ideal class group. The field
\[
 E\bigl(\mu_{\ell^N},(\mathcal O_{E,T}^{\times})^{1/\ell^N}\bigr)
\]
is unramified at the generating inertia and hence fixed by these
targets. The later target has additive twist value \(1\) for the
first character and \(0\) for the other old characters: characters
kill the commutators, and the other characters are unramified at
\(w_0\). The coefficient and cocycle evaluations are open
conditions in a finite quotient. Chebotarev in its normal
closure over \(\Q\), including the displayed Kummer extension,
gives a rational prime split completely in the original Galois
field \(E\), with a prolongation realizing the indicated
geometric Frobenius. It can avoid any given finite rational set.
The residue logarithm modulo \(\ell^N\) kills the \(T\)-units
and hence descends on the \(T\)-ideles. Applying it to
\(a/\bar a\) gives the norm-one class character of order
\(\ell^N\) on tame inertia at the new auxiliary pair and trivial on
the prescribed decomposition groups. Correct its value on its own Frobenius
lift by tame inertia, which acts trivially on the finite testing
extension. These are the hypotheses of the first-pair and
terminal steps, including the conjugate-inverse specialization.

Take a truncation \(M_0>\max_i B_i^{\rm Sel}+1\) and enlarge
\(O_0\) unramifiedly for the residue-field condition. The sum of the
untwisted lengths at this truncation bounds the number of pairs
independently of \(N\). Thus the torsion order is fixed before
\(N\) and the pairs. At precision \(\ell^{M_0}\) a presentation
matrix \(C\) for the original evaluations and cocycle relations
gives, by Smith normal form,
\[
 C_0=(C\mid\ell^{M_0}I),\qquad
 \operatorname{len}_\ell\operatorname{coker}C_0
    =\min_{C'} v_\ell(\det C'),
\]
where \(C'\) ranges over maximal square submatrices of \(C_0\).
An element of the full group not killed by \(\ell^{M_0}\) would
generate a cyclic \(O\)-module whose \(\ell^{M_0}\)-torsion has
normalized length \(M_0\). Thus a bound smaller than \(M_0\)
at the truncation also bounds the full group.

For the simultaneous choice take one list consisting of those
Selmer presentations and the two signed arrays for every
critical pair \(p\) of Proposition~\ref{prop:cm-rb-norms}.
In the norm-system notation of \cite[Sections~27.1 and 38.1]{Dirichlet},
use the \(\ell\)-adic avatar of
\((\nu_p^{\rm bc})^{-\epsilon}\) for the coefficient character
\(\vartheta\) of the \((p,\epsilon)\) system. The two Euler
factors at each exponent then have exactly the common
group-ring form checked in Section~\ref{sec:cm-original-rb}.
The rational prime and its prolongation can be selected with
all those character evaluations in the same finite quotient.
At the first-prime target \(g_0\) the augmentation allowance
for this array satisfies
\[
 2|\mathcal E_p|\,v_\ell(\vartheta(g_0)-1)
     \le 4v_\ell(q-1)\le4v_\ell(A_{\rm aut}),
\]
where \(q\) is the residue size of the old reference half.
The untwisted Selmer bound for the \(i\)-th lattice is
\((4f+3)n_i v_\ell(A_{\rm aut})\).
Thus the hypotheses of the joint torsion specialization
hold on this list at the selected \(d\), with the prescribed
local triviality and excluded primes. It produces one character
\(\psi\) whose powers give all the following character evaluations
at tolerance \(2^{-\ell}\):
\[
 \frac{\operatorname{length}_{O}\mathcal S(T_i,\psi^j)}
      {\operatorname{ord}_{O}(\ell)}
 \le B_i^{\rm Sel}+2^{-\ell},\qquad
 2\sum_{w\in Q}v_\ell(\psi^j(\tau_w)-1)\le2^{-\ell}
 \quad(1\le j\le m).
\]
Here \(\tau_w\) is the tame generator used in the raised
trace calculation and \(O\) contains the chosen roots.
The valuation is unchanged on replacing \(\tau_w\) by a
generator of the same tame character image. At the
conjugate place we use \((c_E\tau_w c_E^{-1})^{-1}\),
which has exactly the same character value. The character \(\psi\) is the inverse avatar of \(\xi_\iota\).
The Selmer conditions retain the original scalar framing, inertia
restrictions, and full finite-support crystalline equations. The
specialization makes each prescribed power nontrivial on tame inertia
at each place of \(Q\), so every power has exact support \(Q\).
For \(F_{p,Q}(\eta)=\sum_i c_i(Q)\eta(u_i)\), the signed evaluations are
\[
 \psi^j\!\left(\sum_i\iota(c_i(Q))[u_i^{-\epsilon}]\right)
   =\sum_i\iota\bigl(c_i(Q)\xi_\iota^{j\epsilon}(u_i)\bigr)
   =\iota\bigl(F_{p,Q}(\xi_\iota^{j\epsilon})\bigr) .
\]
Both signs therefore use the same specialization at each \(j\).
The norm comparison gives the rank-one ratio or the rank-two
squared ratio multiplied by the \(\ell\)-unit \(q_Q\).

For the rank-one norm the augmentation difference is the ratio
valuation. For the rank-two norm it is
\(v_\ell(\N Q)+2v_\iota(R_{p,\epsilon}(\xi_\iota^j))
 =2v_\iota(R_{p,\epsilon}(\xi_\iota^j))\).
Subtracting the augmentation therefore gives, for both signs,
\[
 v_\iota(R_{p,\epsilon}(\xi_\iota^j))
 \le 4v_\ell(A_{\rm aut})+2^{-\ell}\le e_\ell .
\]
The same \(e_\ell\) bounds the normalized Selmer lengths and
ramification allowances. The character is trivial on the
coefficient-place decomposition groups and the inertia at the old level generators.
Under the complex realization \(\xi_\iota\) is the inverse of
\(\psi\). The measured deep pairing and the later raisings
use this same \(\xi_\iota\).

The first-order projection calculation uses the cocycle length
bound of Section~\ref{sec:odd-cocycles}, with
\(\log(X_{\rm odd}X_2)=x^{O(1)}\).
Keep the selected \(\xi_\iota\) and its support fixed.

The ordered auxiliary primes for the first-order
return are a new list outside that support. It is
chosen for each distinguished original system, with
the same bounds and original old type. The torsion
specialization and this ordered construction of relations use
the same coefficient embedding and the same
\(\xi_\iota\).
Lemma~\ref{lem:detect} bounds the number of cocycle evaluations,
and the cyclotomic separation following it bounds the scalar.
In the induction there is one auxiliary place for each
\(s\in S_\ell\) and each exponent \(0<e<t\);
with \(y=r^8\), \(t+2\le y\) and \(\#S_\ell\le y^{20}\)
give the same \(y^{22}\) allowance for small primes.
For the large primes the separation exponent is zero.
Put \(h=r^8\) and
\[
 \begin{aligned}
 \lambda_\ell&=v_\ell\left((2b)!
       \prod_{\substack{b-30h^3<n\le b+30h^3\\ n>0}} n^{h^3}\right),\\
 F_\ell&=10^6\frac{m}{k}
              \bigl(bv_\ell(M_{\rm lev})+\lambda_\ell\bigr).
 \end{aligned}
\]
The factor \(M_{\rm lev}\) here is the old level.

For a main summand of rank \(r'\) and \(t'\le t\)
Tate lines, the sum of the normalized local colengths is
bounded as in \cite[Lemma~29.1 and Section~29.1.2]{Dirichlet} by
\[
 (r'+t'/t)F_\ell
     \sum_{w\mid\ell}[E_w:\mathbb Q_\ell]
                   \le4fr'F_\ell
\]
in the normalized coefficient valuation.
Its local inputs are the paired labeled jump intervals
and their residue sparsity, the divided depth constants
off the old level, and the fixed old tame period
polynomial on the raised spaces.
Lemma~\ref{lem:cm-general-different-depth} supplies the
divided local depth constant on every auxiliary field.
The checks for the off-level scheme of
\cite[Section~29.1.1 and the proof of Proposition~E.1]{Dirichlet} are as follows.
Write \(G=xb/x_1\), \(Q_*=kt\), \(W_*=4t\), \(h=r^8\), and
\(K_\ell=\lfloor2\lambda_\ell/Q_*\rfloor\).
For a fixed original lift number \(j_0\), its shift
\(\delta_{j_0}=j_0\Delta+h-2t\) is constant in the residue
Frobenius cycle. At each residue value use the actual
dual jumps and the allowed partner jumps, adjoining zero.
Pair the third jump \(-u-v-1\) at a single coefficient
embedding before taking the union of the possibilities.

For \(\ell\le Q_*\) take the sparse parameters
\[
 \eta_0=2G,\quad B_0=b+\delta_{j_0},\quad
 G_0=G+\delta_{j_0},\quad J=\lfloor\log_\ell h^3\rfloor,
 \quad D_0=2K_\ell,\quad X_0=K_\ell.
\]
The thin intervals lie in \([-2G,2G]\) by
\(G_0+W_*\le2G\). The three thick positions with
successive gaps at most \(J\) are ruled out by
Lemma~\ref{lem:movable-marking}, since
\(2J\le48\log_2 r<L_0\). The small ramified
completions at the cyclotomic modulus have constant
CM sign. At \(d\) an opposite sign between two thick
reads would force \(d^a\equiv-1\pmod{q_0}\), which is
excluded. At the unramified completions the sparse
width inequality is \(20\ell^J G\le20h^3G<B_0\).

At \(2\) the lifts of the selected embeddings have common
odd cyclotomic coordinates. Two dyadic thick positions
at distance \(i\) would give
\[
 4^i\equiv1\pmod{\ell_*^{h_*}L_0}.
\]
Write \(o_*=\operatorname{ord}_{\ell_*}4\).
If \(i\ne0\), the congruence implies \(o_*\mid i\)
and lifting the exponent gives
\(v_{\ell_*}(4^i-1)=h_*+v_{\ell_*}(i/o_*)\).
Hence \(L_0\mid i\). This also applies to periodic
repetitions of a thick position. Since \(J<L_0\),
a thick cut has preceding cut \(J+1\) steps back.
A thin cut has \(J\) consecutive thin positions
starting at it, so its preceding cut is one step
back. In both cases the shifts are zero and the
divisor is \(z\tau\) in the divided chart. Its
evaluation has \(2\)-adic order \(1+1/e_w>1\), the
condition for the dyadic logarithmic step.

For the remaining sparse bounds use the actual
ramification index \(e_w\le2f<h\), so
\(8e_w<h^3<\ell^{J+1}\). The divided derivative
bound \(D\) is at most \(v_\ell(M)\) at the cyclotomic
primes, at most one at \(d\), and zero elsewhere.
The original growth and factorial bounds give
\[
 \begin{split}
  2e_w(B_0+5\eta_0)&<2\ell^{J+1}K_\ell,\\
  20(J+1+D)\eta_0+
   \lfloor\log_\ell(2(B_0+5\eta_0))\rfloor
     &\le 41hG<K_\ell .
 \end{split}
\]
Here \(B_0+5\eta_0<2B_0\), \(2B_0<h^2K_\ell\),
and \(J+1+D\le h\). The sparse scheme gives exponent
at most \(10^4mK_\ell\), uniformly for the allowed
lattices and pairing depths.

For \(\ell>Q_*\) the local chart is unramified, since
the ramified primes divide \(Md\) and its support
is contained in that of \(q_0d\).
If \(\lambda_\ell\ge h^3\), then
\[
 K_\ell\ell^2>B_0,\qquad
 K_\ell\ell>2G_0,\qquad K_\ell>W_*+4(h^2+1).
\]
The first follows from
\(K_\ell\ell^2-b>
 (\ell\lambda_\ell/Q_*)(\ell-Q_*)\ge h^3\);
the logarithmic bound is \(<m\).
Thus the two-start exponent is again at most
\(10^4mK_\ell\).
If \(\lambda_\ell<h^3\), put
\(A=2(\lambda_\ell+1)\) and
\(R=6(A+h^2+1+W_*)\).
The factorial interval excludes a nonzero
\(\ell\)-multiple within \(R\) of \(0\) or of either
signed far start: the latter intervals lie in the
interval of radius \(30h^3\) about \(b\) and its negative,
and \(\ell>2b/(h^3+1)>G+\delta_{j_0}+R\).
The largest jump is bounded by
\(2b<\ell A/2\le(\ell-3)A\).
For a dual Tate character the jumps are in
\([-(h^2+1),0]\). For the main summand and
\(\lambda_\ell<\lfloor h/5\rfloor\) the gap below zero
is at least \(h/2>A\).
In these two cases the local colength is zero.
In the remaining large-prime case the common
submodule with at most
\(\mu=\lfloor \rho m/(kc_*)\rfloor\) low jumps
has normalized colength at most
\[
 11f_w\{\mu(A+1)+\rho(W_*+1)\}
           \le 11d_w(6\mu\lambda_\ell+\rho K_\ell),
 \qquad d_w=[E_w:\mathbb Q_\ell],
\]
where \(c_*\) is \(1\) on a main summand and \(t\)
on an additional character. Here
\(A+1\le6\lambda_\ell\) and \(W_*+1\le K_\ell\)
by \(99(W_*+1)Q_*\le h\).
Combining the cases gives normalized local colength at most
\(10^5d_w(\rho K_\ell m+\mu\lambda_\ell)\).
Thus the cited divided operators apply with the
actual local degree and no restriction to the model
\(S_3\) field. The dyadic prime is off the old level,
so its \(bv_2(M_{\rm lev})\) term is zero.
The weighted contribution remains \(O((fm/k)bB)\).

\subsubsection{Return to the original lattice}\label{sec:cm-regular-return}

\sectionopening{We use the ordered detector of Section~\ref{sec:cm-ordered-primes} and the trace calculation of Section~\ref{sec:cm-original-rb} to obtain the original-level bounds.}

For the return from the auxiliary raised level,
the relative trace acts on the original raised
Weyl lattice. In the notation of the first-order
construction of \cite[Sections~30.3, 31.1.2, and 32.3]{Dirichlet},
let \(G_w\) be the full residue group, \(\mathcal N_w\)
its unnormalized norm, \(\mathcal N=\prod_w\mathcal N_w\),
\(\partial_w\) the local derivative, and \(\delta'\)
the detector of the chosen original systems.
For \(D=G_w\)'s line stabilizer, or for the full
product residue group, use the multiplier
\(\Psi_D\) with value \(A_{\rm aut}/|D_x|\) at one
point \(x\) in each orbit and zero at the others.

Here is the stabilizer calculation on the whole raised
space. Let \(K^\circ\) be the ambient standard compact and
\(K^1\) the kernel of its reduction map \(\pi\) to the
product of auxiliary residue groups. The stabilizer of a
class represented by \(g\) in the auxiliary quotient is
\[
                 D_x=D\cap\pi(K^\circ\cap g^{-1}U(E^+)g).
\]
Indeed a lift of a residue element fixing the class differs
from a rational stabilizer by an element of \(K^1\).
The compact rational stabilizer is finite by definiteness.
At an old odd split place \(w_*\), the ambient rank-\(n\)
compact is a general linear group over
\(\mathcal O_{E,w_*}=\mathbb Z_{p_*}\), since the old
rational prime \(p_*\) splits completely in \(E\).
Its principal reduction kernel is torsion-free. Thus the
finite stabilizer injects into \(\mathrm{GL}_n(k_{w_*})\);
the block inclusion \(n\le rt\) gives
\(|D_x|\mid A_{\rm aut}\). This checks the ambient
stabilizer hypothesis of \cite[Section~32.3]{Dirichlet}
independently of the norms of the later auxiliary primes.

Every orbit point occurs \(|D_x|\) times in a sum over
\(D\), so on the full raised lattice
\[
 \sum_{g_D\in D}\rho(g_D^{-1})\Psi_D\rho(g_D)
                                      =A_{\rm aut}\,1 .
\]
The multiplier is an integral scalar in each Weyl fibre.
The old and twist compact groups lie in \(K^1\), so this
multiplier respects their actual type equations in both
coefficient lattices. The argument applies to the local
line stabilizer and the full product group.

For the unweighted line-average operator \(B_w(1)\),
spherical root-chain orthogonality on the original
cyclic vector and its adjoint gives
\(\delta'\mathcal N B_w(1)=0\). For \(h\in G_w\)
the tame logarithm difference of the two line
weights is \(B_w(1)A_{w,h}\) followed by the line
coset sum, modulo the prescribed \(\ell\)-power.
The relative trace therefore gives
\[
 \begin{aligned}
 A_{\rm aut}\partial_w(\rho(h)-1)
    &\equiv \mathcal N_w Z_{w,h}
                     \pmod{\ell^\nu/(2n!)},\\
 \delta'\mathcal N Z_{w,h}&=0,\qquad
 Z_{w,h}=\Psi_D B_w(1)A_{w,h}.
 \end{aligned}
\]
The second identity follows by applying
\(\delta'\mathcal N\) to the relative trace of
\(B_w(1)\) and canceling \(|D|\) in the
characteristic-zero endomorphism ring. All these
auxiliary places are split and off the dyadic
transport, old level and twist support, so the
residue action and normalized spherical Hecke
polynomial are the ones on the original test.
These identities are the input to the
\(\Delta^i\widetilde{\mathcal N}_S\) factorization
in the cited highest-coefficient calculation.
One takes the depth \(\nu\) after fixing the
detector and before choosing the auxiliary primes.
The detector and the lower-coefficient vanishing
then cancel the fixed scalar \(n_1^{|I|+1}\)
in that calculation on the same raised lattice.
The surviving coefficient acts on the original
full-level subspace, whose intersection with the
raised lattice is its original Weyl lattice.

For the return apply
\cite[Proposition~32.1]{Dirichlet} in the common algebra
of Section~\ref{sec:cm-original-rb}. Its hypotheses are
the full-raised trace identities and relative traces above,
the spherical detector on the original invariants, and
the squarefree coefficient and ordered length computation
on the lift systems. In this application the projector
onto the selected residual class is an integral operator
on the full raised space. The returned coefficient
includes that projector.
For the rank-one class average the number of classes is at
most \(2^f h_E(M_{\rm lev}N_{\rm lev})^{2f}\).
Indeed the kernel of the maximal-compact ideal class map
injects into real units modulo norms, of size at most \(2^f\).
The remaining level index is at most \((M_{\rm lev}N_{\rm lev})^{2f}\).
Also \(\sum_\ell e_\ell\log\ell=o(x_1)\), since
\[
 \log A_{\rm aut}\le [E:\Q](rt)^2\log M_{\rm lev}
                       =x^{O_K(1)}
\]
by complete splitting at the old primes, and
\(\sum_\ell2^{-\ell}\log\ell<\infty\).
Together with the clearing allowance this proves
\eqref{eq:cm-regular-height-bounds}.
\end{proof}

\section{Signed norms and ordered local tests}\label{sec:cm-signed-local-tests}

\sectionopening{We prove the signed norm identities, check crystalline
colengths under coefficient extension, and select the auxiliary places
used by the trace operator of Section~\ref{sec:cm-original-rb}.
These calculations apply to the specialization of
Section~\ref{sec:cm-regular-family}.}

\subsection{The measured norm inputs for the signed tests}
\label{sec:cm-rb-measured-norms}

\sectionopening{In this subsection, we identify the norm arrays for the simultaneous specialization in Section~\ref{sec:cm-regular-family}.}

Fix an original ramified critical pair \(p=(\nu,z)\), with weights
\(-c_v\), \(c_v\ge z\), and a finite-order norm-one character \(\tau\)
whose support is contained in the allowed nominal set \(Q\).
Let \(S_Q\) contain both halves of \(S_M\cup Q\), let \(S_Q^+\)
be its image in \(F\), and write
\[
 q_Q=\prod_{w\in Q}q_w,\qquad
 B=(\nu\tau)^{\rm bc},\qquad \beta=B^{-1},
 \qquad \chi=\varepsilon_{E/F}.
\]
Here \(\nu\) has exact tame support \(S_M\), as in the definition
of a ramified critical pair, and \(\tau\) is unramified there. At exact support \(Q\) write
\[
 R_{p,\epsilon}(\eta)=
  \frac{\left|L^{S_Q}(z,((\nu\eta^\epsilon)^{\rm bc})^{-1})\right|}
       {\left|L^{S_\varnothing}(z,(\nu^{\rm bc})^{-1})\right|}.
\]

We use the graph and doubled Weil actions of
\cite[Sections~30.1 and 30.2.1]{Dirichlet} in the following coordinates.
On the standard definite spaces the coordinate lattice is the
original one, with additive duality from
\(\delta_{\rm W}=j_0\mathbf a\bar{\mathbf a}\).
Indeed \(\mathfrak A\bar{\mathfrak A}\mathfrak d_{E/k_0}=\mathcal O_E\)
and \(j_0\) generates the codifferent of \(k_0\).
Thus the split box for one half and its dual box for the other
half have mass one. Away from the split places
\(E/F\) is unramified quadratic and the integral trace is onto.
These tests use the standard definite forms, their old residue
bases, and the original derivative and vacuum scalars above.
For the opposite space one takes locally a unit of norm \(-1\)
at finite places, and keeps the opposite real form. The partial
Fourier transform of the two graph blocks uses
\((Z,U)\mapsto(Z+U/2,Z-U/2)\), of determinant \(-1\) in each
coordinate. At two the transformed support is the image
of the whole original lattice with its dual measures.
The diagonal graph evaluation consequently pairs the original
vectors. No integral change using \(1/2\) is necessary.
Finally, if \(u=\upsilon|_{U(1)}\), then
\[
 \upsilon(y\bar y)=1,\qquad u^{\rm bc}(y)=\upsilon(y)^2 .
\]
This checks the splitting-character identities of the graph
actions for the character of Lemma~\ref{lem:cm-unramified-splitting-character}.

\begin{proposition}[Signed norms on the original levels]
\label{prop:cm-rb-norms}
The original cleared norm array \(F_{p,Q}\) has
\(F_{p,\varnothing}(1)>0\), and at exact support \(Q\)
\[
 \frac{F_{p,Q}(\eta^\epsilon)}{F_{p,\varnothing}(1)}
 =\begin{cases}
 R_{p,\epsilon}(\eta),&z\ge2,\\
 q_Q R_{p,\epsilon}(\eta)^2,&z=1 .
 \end{cases}
\]
If \(\tau\) is unramified at a new allowed split half \(w\), passage
from \(Q\) to \(Q\cup\{w\}\) multiplies \(F_{p,Q}(\tau)\) by
\[
 \prod_{h\in\mathcal E_p}
 (1-B(\varpi_w)q_w^{-h})(1-B(\varpi_w)^{-1}q_w^{-h}),
 \qquad
 \mathcal E_p=\begin{cases}\{z\},&z\ge2,\\\{0,1\},&z=1.\end{cases}
\]
\end{proposition}
\begin{proof}
\emph{The line test.}
Put \(a_0=2z\), and use the line kernel \(K_Q(g_i,h)\)
at the original old principal-level classes and inverse unit
residues at \(Q\), with \(u_i=\det g_i\). Write
\[
 \begin{aligned}
 \Phi_\tau(h)&=\sum_i\tau(u_i)^{-1}K_Q(g_i,h),\\
 F_{p,Q}(\tau)&=C_G d_p^2 q_Q^{1-a_0}\|\Phi_\tau\|_{J_Q}^2,
 \qquad
 d_p=M_{\rm lev}^{2fa_0}(M_{\rm lev}d)^{\sum_v(c_v-z)} .
 \end{aligned}
\]
The pairing at \(J_Q\) uses the old vector fixer and the
new parabolic fixing the complementary hyperplane, with inverse
class stabilizer orders. On the one-dimensional quotient of the
hyperplane the level action is the inverse residue character.
This follows by substituting \(h^{-1}X\) in the character-weighted
first coordinate. Its modulus is one, so the norm uses one set
of representatives for all \(\tau\). The line source stabilizer
at the old principal level is trivial. In fact after conjugating
into the integral group, reduction at an old odd split completion
\(E_w=\Q_{p_i}\) injects every finite subgroup, since the principal
congruence kernel is torsion-free. The same argument on the target
bounds every stabilizer order by divisibility in \(C_G=A_{\rm aut}\)
(the norm-test ranks are at most \(rt\)).
Expanding the Gram pairing, linear in the second entry, gives
coefficients at \(u_j u_i^{-1}\):
\[
 \frac{C_G d_p^2}{q_Q^{a_0-1}}
 \sum_{[h]_{J_Q}}
 \frac{\operatorname{Gram}(K_Q(g_j,h),K_Q(g_i,h))}
      {|\operatorname{Aut}(h,J_Q)|}.
\]
The Pointwise derivative bounds at the two coefficient embeddings apply to the two
entries in this same pairing.

For the graph test use the conjugate-evaluation
reference of \eqref{eq:cm-opposite-seed-reference}.
It gives the conjugate of the original translated
line vector on the opposite source, with the same
finite twist transported by \(J\).
In the product with the opposite line kernel the target
characters multiply to \(u\), as in the doubled line action of
\cite[Section~30.1]{Dirichlet}. The definite target has Witt index
zero and Hermitian dimension \(2z>1\), and the doubled source
has Siegel index one. Hence the coefficient in the Siegel--Weil
formula is one for probability target Haar
\cite[Theorem~2, case \(m-r>n\), pp.~236--237]{YamanaSW}. Every isotropic rational line is a
graph of an isometry by definiteness. Evaluation in the transverse
polarization at zero gives the matrix coefficient of the column
test on the original line. Unfolding the rational graph sum
leaves one line quotient volume. The split coefficient at relative
valuation \((j,-j)\) is
\[
 B(\varpi_w)^{-j}q_w^{-a_0 j/2}q_w^{-a_0\max(0,-j)}
 = B(\varpi_w)^{-j}q_w^{-z|j|}.
\]
Here the intrinsic factor \(\upsilon^{2z}\) cancels the
\(u^z\) in the source character. Its absolute sum over \(j\) is
\(1+O(q_w^{-z})\). This justifies absolute unfolding and the
Euler product for \(z\ge2\). Summing the split factors yields
\[
 \frac{1-q_w^{-2z}}{(1-B(\varpi_w)q_w^{-z})
                         (1-B(\varpi_w)^{-1}q_w^{-z})}.
\]
An inert norm-one compact fixes the vacuum; its factor is one,
equal to \(L_{E,w}(z,\beta)/\zeta_{F,v}(2z)\) because \(\beta\)
is trivial on the fixed-field uniformizer.

At an old prime the overlap requires a source unit reducing to one.
It has integral \(q^{-a_0}/(q-1)\), where \(q=q_w\), from the
primitive residue box and the mass of principal units.
The two source class sums introduce \((q-1)^2\) and the target
index is \(q^{a_0}-1\). At a new place the inverse unit residues
give the condition \(X_1\ne0\) modulo \(w\); the phase cancels the
source unit action, even for trivial residue character.
The overlap then has integral \((q-1)/q\) and the target index is
\((q^{a_0}-1)/(q-1)\). Restoring the omitted zeta numerator gives
respectively
\[
 \frac{(q-1)^2 q^{-a_0}(q^{a_0}-1)}{(q-1)(1-q^{-a_0})}=q-1,
 \qquad
 \frac{(q-1)(q^{a_0}-1)}{q(q-1)(1-q^{-a_0})}=q^{a_0-1}.
\]
At infinity the highest monomial has norm square \((c_v-z)!\);
Schur orthogonality changes the scalar pairing to the Weyl norm
by the product of the dimensions of the symmetric powers.
The original quotient volumes, real factors, fixed derivative and vacuum scalars, and \(\zeta_F(2z)^{-1}\) give a positive factor independent
of \(Q,\tau\). Thus \(\|\Phi_\tau\|_{J_Q}^2\) is that factor times
\(q_Q^{a_0-1}L^{S_Q}(z,\beta)\). This proves the claims for the
normalized line array, since the split factors occur in conjugate
pairs and the absolutely convergent untwisted product is positive.

\emph{The determinant test.}
For \(z=1\) put \(H_2=U(I_2)\), with its original standard finite
compact \(K_2\) and real compact, each of local mass one. Let \(v_2\)
be the resulting quotient volume. Use the kernel of the original
test \(f_Q\), with pair characters \(\alpha=\nu\tau u\), real vector
\(P=\prod_v\det(X_v)^{c_v-1}\), and finite determinant residue
character modulo \((\pi_M)^2\prod_{w\in Q}\mathfrak p_w\),
extended by zero on nonunits. Elsewhere use the vacuum.
At a split place its action is
\[
 \omega(g,h)f(X)=B(\det h)B(\det g)^{-1}
       |\det g|\,|\det h|^{-1} f(h^{-1}Xg),
\]
since \(\alpha^{\rm bc}\upsilon^{-2}=B\).
The unit factors cancel on the prescribed determinant test; the
real powers \(-c_v+1\) cancel the determinant multipliers of \(P\).
Writing \(T_Q(g)=\int_{[H_2]}\theta_{f_Q}(g,h)\,dh\), we have
\[
 \Lambda_Q(\tau)=T_Q(1)=\sum_{[h]_{K_2}}
           \frac{\theta_{f_Q}(1,h)}{|\operatorname{Aut}(h,K_2)|}.
\]
In this expression the compact Haar is exactly the one giving
the point stabilizer masses.

At each prescribed split place, translating the target Haar
integral gives the covariance
\[
 T(f(l^{-1}X))=B(\det l)^{-1}|\det l|\,T(f)
\]
on tests supported in invertible matrices, with the other data
fixed. Expansion on cosets of a sufficiently small open
subgroup shows that \(T\) on these tests is a scalar times
integration against \(B(\det X)^{-1}|\det X|\,d^\times X\).
This weighted integral is invariant under conjugation.
Simultaneous source and target translation therefore proves
full source invariance at the prescribed place. Strong approximation
for the simply connected \(\operatorname{SU}(I_2)\), split at
an old place, now makes \(T_Q\) a function of the determinant
\cite[Theorem~7.12, sufficiency]{PlatonovRapinchuk}. Indeed one approximates
a special unitary adelic element by a rational one away from
that place and uses source compact invariance and continuity.

At a split pair away from the determinant level, for each residue line \(U\) take an
integral matrix \(\gamma_U\) of determinant valuation one with
reduction kernel \(U\). The positive minuscule operators at
\(w\) on the target and at \(\bar w\) on the source use the
translates by \(\gamma_U^{\mathsf t}\) and \(\gamma_U^{-1}\),
respectively, in the \(w\)-coordinate. Their vacuum translates
have the same scalar \(qB(\varpi_w)\) and require integral
\(X\) with \(U\subset\ker\bar X^{\mathsf t}\) and
\(U\subset\ker\bar X\), respectively. The two sums are equal
since the kernel dimensions agree. Target integration gives
the eigenvalue \(q+1\). On a determinant function the source
operator is \(q+1\) times the same determinant translation
in every summand, so translation by a uniformizer fixes \(T_Q\).
At an inert place every norm-one determinant is the determinant
of an element of \(K_2\), via \(a\mapsto\operatorname{diag}(a,1)\).
Real invariance follows from the weight computation. Consequently
\(\|T_Q\|^2=v_2|\Lambda_Q(\tau)|^2\).

In the doubled calculation center both characters at \(u\),
placing \((\nu\tau)\circ\det\) outside the graph coefficient.
The opposite rank-two action sends a character \(b\) to
\(b^{-1}u^2\), so the centered action has trivial inducing
character: the two base-change contributions are \(u^{\rm bc}\)
and \((u^2)^{\rm bc}\), which cancel \(\upsilon^2\) and
\(\upsilon^4\), respectively. The doubled tensor is the original
test and its conjugate. Here both Hermitian and Siegel ranks
are two. The coefficient is two at \(s=0\) with probability
target Haar \cite[Theorem~2, case \(m=n\), and its proof, pp.~237 and~247]{YamanaSW}\cite[Sections~1.1 and~1.3, Theorem~2.2(i), and Proposition~5.8(i)]{YamanaSingular}. The rank-two pullback
of \cite[Section~30.2.1]{Dirichlet} therefore gives
\[
 v_2|\Lambda_Q(\tau)|^2=\frac{v_2^2}{2}Z(0),
\]
where \(Z(s)\) is the Euler integral of the graph coefficient
with its height to the power \(s\). One quotient volume converts
probability Haar and one remains after unfolding the graph
sum. The diagonal isometry has determinant of absolute value one
over \(E\) and preserves the centered flat section.

Here the finite compact for the flat section is the stabilizer of
the doubled original self-dual lattice. A primitive isotropic
summand extends to an integral hyperbolic basis by duality and
by solving the diagonal Gram equations using the trace, which
is onto in the split and unramified cases, including at two.

Thus the graph height is the inverse intersection index for the
original lattice. At infinity the finite polynomial Fock degrees
are preserved by the compact of the definite splitting. A
Siegel-parabolic conjugation identifies it with the standard
maximal compact, with the correcting height scalar equal to one
at \(s=0\). Pullback integration at zero is legitimate: use finite
class sets at a compact fixing the section and the characters,
and finitely many compact matrix coefficients at infinity. The
coefficients are recovered by finitely many evaluations, which are
holomorphic at zero by \cite[Theorem~1(2), p.~236, and Theorem~2, p.~237]{YamanaSW}.
The Euler integral is first computed in \(\Re s>1\).

At a split place of norm \(q\) away from the determinant level, write
\(A=B(\varpi_w)\), \(x=q^{-1-s}\), and take elementary divisors
\(j\ge k\). The height is \(q^{-|j|-|k|}\), and the box overlap
with the square-root Jacobian gives
\(A^{-j-k}q^{-|j|-|k|}\) after inversion of the integration
variable. The compact double coset has mass one if \(j=k\)
and \(q^{j-k}(1+q^{-1})\) otherwise. Summing the two
equal-sign quadrants (subtracting the origin once) and the
strict opposite-sign quadrant gives
\[
 \frac{(1-x^2)(1-qx^2)}
 {(1-Ax)(1-A^{-1}x)(1-qAx)(1-qA^{-1}x)} .
\]
At an inert place the standard plane has an integral hyperbolic
basis by the unit norm and trace maps. Its integral special
unitary group identifies with \(\mathrm{SL}_2(\mathcal O_{F,v})\)
in a basis with skew-unit pairing. For the Cartan representative
\(a_j=\operatorname{diag}(\varpi^j,\varpi^{-j})\), the compact
intersection surjects onto norm-one units by
\(\operatorname{diag}(b,\bar b^{-1})\) with \(b\) a unit.
The double coset mass for \(j>0\) is therefore
\(q^{2j}(1+q^{-1})\) by the count of free rank-one direct summands modulo \(\varpi^{2j}\).
The height and the vacuum overlap each give \(q^{-2j}\), the
latter from the rank-one Levi dilation on an \(E_w^2\)-box.
The determinant character is one on \(a_j\), so the sum is
\[
 1+(1+q^{-1})\sum_{j\ge1}q^{-2sj}
   =\frac{1+q^{-1-2s}}{1-q^{-2s}}.
\]
At a prescribed split place, both matrices in the overlap are integral
invertible, forcing the group variable into the integral compact.
Both the old two-digit test and the new one-digit test thus have
mass \((1-q^{-1})(1-q^{-2})\), with height one and modulus-one
phase. At infinity the local mass for degree \(k=c_v-1\) is
\(\sum_{i=0}^k\binom{k}{i}^2(i!)^2((k-i)!)^2=k!(k+1)!\) in
the unscaled Bargmann pairing.

These factors converge absolutely in \(\Re s>1\). Away from
\(S_Q^+\) their product is
\[
 \frac{L^{S_Q}(s,\beta)L^{S_Q}(s+1,\beta)}
      {L_F^{S_Q^+}(2s+1,\chi)\,\zeta_F^{S_Q^+}(2s+2)} .
\]
Continue the global expression before evaluating at zero. The
level masses at zero restore the full reciprocal denominator,
and \(L_F(1,\chi)>0\) by the positive residues of
\(\zeta_E=\zeta_F L_F(\cdot,\chi)\). Therefore
\[
 |\Lambda_Q(\tau)|^2=D_p L^{S_Q}(0,\beta)L^{S_Q}(1,\beta),
 \qquad D_p>0,
\]
with \(D_p\) independent of \(Q,\tau\). This gives the multiplier
identity including when a factor at zero vanishes.

The original cleared array is \(F_{p,Q}(\tau)=|C_Gs_p\Lambda_Q(\tau)|^2\).
Indeed expand the determinant test into the target translates of
the identity box indexed by \(y\in\mathrm{GL}_2(\mathcal O_E/
((\pi_M)^2\prod_{w\in Q}\mathfrak p_w))\).
A translate of the point \(h_c\) to \(h_c\tilde y\) supplies
the determinant character at \(y\) and the additional twist
\(\tau(\det h_c\tilde y)\). The weight of each summand is the
original \(|\operatorname{Aut}(h_c,K_2)|^{-1}\), with \(h_c\)
a \(K_2\)-class representative. Thus expanding the squared
absolute value takes place on the original point array with the
fixed integral scalar \(s_p\) above.

At exact support \(Q\) the omitted Euler factors are all one.
The conductor of \(\beta\) acquires both halves of every new
split pair to exponent one. The gamma factors
\(\Gamma_{\mathbb C}(s+c_v)\) are fixed and nonzero at zero and
one. The Hecke functional equation gives
\[
 |L(0,\beta)|=D'_p q_Q|L(1,\beta)|,qquad D'_p>0,
\]
using \(|L(1,\bar\beta)|=|L(1,\beta)|\) and the square root of
the conductor norm \cite[Sections~2.4--2.5 and~4.4--4.5]{TateThesis}. For \(s>1\),
\[
 \zeta_E(s)^3|L(s,\beta)|^4|L(s,\beta^2)|\ge1
\]
by \(3+4\cos\theta+\cos(2\theta)\ge0\) in the logarithmic
Euler products. Both Hecke functions are holomorphic at one
since \(\beta\) has nonzero angular weights, so a zero of
\(L(1,\beta)\) would contradict this inequality and the simple
pole of \(\zeta_E\). The functional equation now gives
nonzero untwisted augmentation. The product formula, with
the absolute values at exact support, gives the stated
\(q_Q\)-weighted square. Both computations apply to
\(\tau=\eta^\epsilon\) on the same tests.
\end{proof}

\subsection{Integral crystalline conditions after scalar extension}
\label{sec:cm-selmer-extension}

\sectionopening{In this subsection, we check the integral crystalline colength required by Section~\ref{sec:cm-ordered-primes}.}

We compare crystalline colengths over the coefficient ring of
Section~\ref{sec:cm-regular-family} and over its finite extensions.

Use \(F_\ell,\lambda_\ell,K_\ell,h\) from the proof of
Proposition~\ref{prop:cm-regular-family}. Fix one of the finite
raised families at the selected
\(\psi^j\), and let \(O\) contain its coefficients as well as the
twist values. At \(w\mid\ell\) use its actual normalized
upper lattices \(U_x\) for the full family of the fixed old
type and lift number. For each original main or Tate block \(L\),
let \(L^\dagger=\operatorname{Hom}_O(L,O)(1)\). Use the partner
class of local lattices that embed into finite sums of the
\(U_x\) and the original blocks. Each has the allowed Hodge jump
support and satisfies the common inertia polynomials above by
exactness over a common crystallizing extension. Off the old
level these representations are crystalline over \(E_w\) itself.
The local restriction of the twisted main lattice is the same
as that of the untwisted lattice, because \(\psi\) is trivial
on the whole decomposition group.

For a finite coefficient extension \(O'/O\), write \(D'=D\otimes_O O'\)
for a lattice \(D\). Expansion in an \(O\)-basis of \(O'\) gives
\begin{equation}\label{eq:cm-extended-finite-cocycles}
 Z_f(D')=Z_f(D)\otimes_O O' .
\end{equation}
Indeed integrality of the coordinates follows from the basis,
and a \(B_{\rm cris}\)-primitive exists precisely when one exists
for each coordinate. The finite-support evaluations decompose
in that basis too. Such an evaluation over \(O'\) kills \(Z_f(D')\)
exactly when its coefficient evaluations kill \(Z_f(D)\).
This gives equality of the extended local equation modules
at every modulus \(a=\ell^\nu\). For the global Selmer group
after the twist is fixed, the same coordinates respect all
local, framing and ramification conditions, using
\((\operatorname{Frac}O/O)\otimes_O O'
 \simeq\operatorname{Frac}O'/O'\). Its finite length multiplies
by \(e(O'/O)\), as does \(\operatorname{ord}_O(\ell)\).

To compare the local colengths, use the cup-product annihilator
\(\mathcal A_O(L)\subseteq Z_f(L^\dagger)\).
It is defined by all cup tests of \cite[Section~29.1, definition of the cup annihilator]{Dirichlet} on
the above partner class. At depth \(a\), a test is an
equivariant pairing \(Y\otimes L^\dagger\to(O/a)(1)\)
modulo \(a\), paired with any \(Z_f(Y)\). Its vanishing can
equivalently be tested in \(H^2(E_w,(O/a)(1))\): projections
against \(\mathbf Z_\ell\)-linear functionals on \(O\) detect
the class, by a \(\mathbf Z_\ell\)-basis. This is equivalent to
the Brauer-valued tests of the cited definition. The partner
class over \(O'\) is generated by scalar extensions of the
same upper and original lattices. Restricting any of its
members to \(O\) embeds it in a finite sum of the original
generators, since the restriction of each scalar-extended
generator is a direct sum over an \(O\)-basis of \(O'\).

For a test over \(O'\), insert \(\lambda\otimes1\) on the
dual side, restrict the partner to \(O\), and compose the
pairing with each \(O\)-linear coordinate projection
\(O'/aO'\to O/aO\). These are allowed \(O\)-tests, and
\(Z_f(Y)\) on the restricted partner uses the same rational
crystalline condition. Hence if \(z\in\mathcal A_O(L)\),
all coordinate cups with \(z\otimes1\) vanish. Multilinearity
then gives \(\mathcal A_O(L)\otimes O'\subseteq\mathcal A_{O'}(L')\).
Conversely, extend every original test and evaluate on each
original partner cocycle tensored with one. In a basis of
\(O'\) the resulting cup of \(\sum_i z_i\otimes b_i\)
has coordinates the cups of the \(z_i\). If it vanishes
for every such original test, each \(z_i\) is in
\(\mathcal A_O(L)\). Thus
\begin{equation}\label{eq:cm-extended-cup-defect}
 \mathcal A_{O'}(L')=\mathcal A_O(L)\otimes_O O',\qquad
 \frac{\Delta_{O'}(L')}{\operatorname{ord}_{O'}(\ell)}
   =\frac{\Delta_O(L)}{\operatorname{ord}_O(\ell)},
 \quad
 \Delta_O(L)=\operatorname{length}_O
                   (Z_f(L^\dagger)/\mathcal A_O(L)).
\end{equation}
This argument uses the finite free coefficient extension,
including when ramified, without dividing by its degree
or changing the local chart field.

For clarity, the relative trace relations use actual partner
lattices of this class. In a fixed matrix presentation let
\(W=\bigoplus_x\operatorname{End}_O(U_x)\) with left
multiplication action and \(D\subset W\) generated by
\(d(g)=(\rho_x(g)-1)_x\). A relative cocycle modulo \(a\)
gives an equivariant map \(D\to L/aL\) since
\(h d(g)=d(hg)-d(h)\). Smith normal form supplies \(b_1\)
with \(D\cap a^{b_1}W\subset aD\), so this map extends by
zero on \(a^{b_1}W\) to \(Y=D+a^{b_1}W\).
The original matrix columns embed \(Y\) in copies of \(U_x\),
and \(d(g)=gI-I\) makes \(d\) a member of \(Z_f(Y)\), with
\(I=(1)_x\) in \(Y[1/\ell]\). By finite local Tate duality
the reductions of \(Z_f(L)\) and \(Z_f(L^\dagger)\) in
cohomology are exact annihilators
\cite[Definition~(3.7.3), Proposition~3.8 and Corollary~3.8.4, pp.~354--356]{BK}
\cite[Ch.~I, Corollary~2.3, p.~28]{MilneADT}. The relative images
annihilate the reduction of \(\mathcal A_O(L)\) by the
displayed presentation. Coboundaries of \(L/aL\) lift to
integral coboundaries. Therefore imposing the original
finite-support crystalline relations on relative cocycles
has colength at most \(\Delta_O(L)\) locally, as in
\cite[Lemma~29.1]{Dirichlet}. Equations
\eqref{eq:cm-extended-finite-cocycles} and
\eqref{eq:cm-extended-cup-defect} give the same normalized
bound over the common trace coefficient DVR. Enlarging the
list of systems uses the uniform local estimates on the
resulting larger partner class.

At \(\ell=p_i\) the common tame chart of
\cite[Proposition~C.1 and Sections~C.2.1--C.2.2]{Dirichlet} applies
to this class. Indeed \(E_w=\Q_\ell\), the common
annihilators are \(X^{e_r}-1\) and the degree
\((r+t)r\) bound proved above, and crystallinity holds over
the chart of degree \(e_r r!\), prime to \(\ell\).
This follows by killing the prescribed tame period inertia
and descending the remaining unramified periods. The
numerical threshold holds since \(\ell\ge b^{10}\) and
the largest jump is at most \(b+O(r^{O(1)})\). Thus the
integral cup theorem there bounds the normalized colength by
\[
 \frac{\Delta_O(L)}{\operatorname{ord}_O(\ell)}
 \le 2\rho\bigl(3r^2((r+t)r+1)^2+150(h^2+4t+2)\bigr)
 \le \frac{\rho}{c_*}F_\ell,
\]
where \(\rho=\operatorname{rank}L\), \(c_*=1\) on the main
block and \(c_*=t\) on a Tate block. The last inequality
uses \(v_\ell(M_{\rm lev})=1\) and the growth of \(b\).

Off the old level, the chart has \(E_w\) as its field and
the evaluated Eisenstein derivative has order \(D_w/e_w\)
from Lemma~\ref{lem:cm-general-different-depth}. In the divided
step the needed kernel is the common Frobenius kernel. For
\(z\) the Teichm\"uller lift of compatible roots of the
uniformizer, \(gz/z=[u]\) has \(u^\sharp=1\). Thus
\[
 \theta\varphi^a([u]-1)=0\quad(a\ge0),\qquad
 [u]-1\in\mu_\epsilon A_{\inf},\qquad
 \mu_\epsilon=\tau\xi .
\]
The second inclusion uses the common-kernel identity of
\cite[Section~A.4, common kernel of the Fontaine evaluations]{Dirichlet}.
Consequently \((g-1)z\in z\tau\mathcal E A_{\inf}\), where
\(\mathcal E\) generates \(\ker\theta\). Factoring the
difference of powers, then summing the convergent chart series,
gives the same containment on the scalar chart ring. This is
the divisibility used in the off-level step with exponent
\(v_\ell(n)+D+3a\) at nonzero order \(n\) and Frobenius level
\(a\). At zero order the averaging step uses only \(D+3a\ge a\).
Neither exponent depends on coefficients.

With the interval and sparsity checks above, the off-level
crystalline colength proposition of
\cite[proof of Proposition~E.1]{Dirichlet} bounds the
cup quotient for this class. In its small-loss branch the number
of low dual jumps is at most \(m\) at rank \(r\), and zero
for the rank-one main constituent. A Tate constituent uses the separate
zero-loss clause in that branch. The stated \(\mu\) therefore
bounds the count in the nonzero-loss case. With
\(d_w=[E_w:\Q_\ell]\) the quantitative consequence is
\[
 \frac{\Delta_O(L)}{\operatorname{ord}_O(\ell)}
 \le 10^5 d_w(\rho K_\ell m+\mu\lambda_\ell)
 \le d_w\frac{\rho}{c_*}F_\ell,
 \qquad K_\ell\le\frac{2\lambda_\ell}{kt},\quad
 \mu\le\frac{\rho m}{kc_*}.
\]
These applications use the cited integral cup theorems and
the actual prescribed local class. Summing the contribution of imposing
the local relations over places and blocks gives
\(2f(r'+t'/t)F_\ell\le4fr'F_\ell\), at every depth.
Passing from the resulting relative cocycles to the global
Selmer bound also requires the ordered tame equations, so that
ramification at the later rank-raising places has been removed.

\subsection{Ordered primes and the original spherical detector}
\label{sec:cm-ordered-primes}

\sectionopening{In this subsection, we impose the tame and Frobenius relations used in the trace calculation of Section~\ref{sec:cm-original-rb}.}

Fix \(\eta=\xi_\iota^j\), with inverse avatar \(\psi_\eta\)
from the simultaneous choice. Let \(T_\pi\) be the distinguished
twisted main lattice of rank \(r'\), and put
\(n=r'+t'\), \(\alpha_e=\chi_{\rm cyc}^{-e}\) and \(H=r^8\).
The auxiliary primes below are chosen off the support of
\(\eta\), above rational primes prime to
\(\ell q_0MdM_{\rm lev}N_{\rm lev}\). The old type and
twist compacts remain in force.

Let \(\gamma_\ell\) lift a generator \(\zeta_{\rm cyc}\) of the cyclotomic
image and put \(a=g_{\rm tr}=\gamma_\ell^{-1}\).
Take \(P_0=S_\ell\) from Lemma~\ref{lem:detect}, using
\(g_{\rm tr}\) as the lift of the cyclotomic generator. Fix the lexicographic list \(I\) of \((e,s)\)
with \(0<e<t'\) and \(s\in P_0\). Write
\[
 \Delta_e=\prod_{0\le k<t, k\ne e}(\zeta_{\rm cyc}^e-\zeta_{\rm cyc}^k),
 \qquad C=\ell^{Hh_\ell},\qquad
 h_\ell=\begin{cases}v_\ell(A_{\rm aut}),&\ell\le H^2,\\
                      0,&\ell>H^2.\end{cases}
\]
The generator calculation following Lemma~\ref{lem:detect} gives
\(v_\ell(\zeta_{\rm cyc}^k-1)\le h_\ell\) for \(0<k<t\).
At two, \(\zeta_{\rm cyc}\in1+4\mathbb Z_2\) in this generator calculation,
so \(v_2(4)\le h_2\). Hence \(4\Delta_e\) and
\(4(\alpha_e(a)-1)^2\) divide \(C\).

At the original level write \(N_x\) for the normalized
attachment of a cofinite eigensystem and call it weak if
\(\det(1-N_x(g))=0\) for every \(g\in G_E\).
For each nonweak original system \(x_k\), fix \(g_k\in G_E\)
with \(\lambda_k=\det(1-N_{x_k}(g_k))\ne0\).
There are finitely many such systems. Put \(c=A_{\rm aut}\),
\(n_0=\prod_k\lambda_k\) and \(n_1=c^2n_0\). Choose the
integer depth \(\nu>0\) with
\[
 \nu\ge v_\ell(2n!)+(|I|+1)v_\ell(n_1).
\]
This choice uses only the original systems and the length of
\(I\). After raising, denote by \(\beta_k\) the common
characteristic coefficient function \(\det(1-N_y(g_k))\)
on the full set \(Y\). Then the detector is
\[
 \delta'=A_{\rm res}\delta_0,\qquad
 \delta_0=\prod_k(\lambda_k-\beta_k).
\]
On the original invariant space its support is among the
weak systems congruent to \(\pi\), and on the good lifts
\(\delta_0=n_0\). On \(Y\) it is a common integral operator by
the coefficient construction below.

\paragraph{Prime selection and the paired relations.}
Work modulo \(\ell^\nu\) and put
\(G_\nu=G_{E(\mu_{\ell^\nu})}\). Apply the fresh Kummer-map
lemma of \cite[Section~29.3]{Dirichlet} over \(E^+\)
at each index \(i=(e,s)\). Its hypotheses hold here:
\(E/E^+\) is unramified at the finite places, \(E=E^+(i)\),
and \(f\ge4\). For odd \(\ell\) the Galois group of
\(E(\mu_{\ell^\nu})/E^+\) embeds into a product of a quadratic
group and a cyclic group. At two it embeds into the units
modulo \(2^\nu\) for \(\nu\ge2\), and is quadratic at depth one.
In the local conditions of the lemma the character on
\(G_{E^+}\) is \(\chi_{\rm cyc}\chi_{E/E^+}\). It is one at
real conjugation, unramified off \(\ell\), and has procyclic
dyadic image in \(1+4\mathbb Z_2\).
Fix a complex conjugation \(c_E\).
The lemma gives a homomorphism \(\psi_i\) on \(G_\nu\)
satisfying \(\psi_i(c_E b c_E^{-1})=-\psi_i(b)\), with eigenvalue
\(\zeta_{\rm cyc}^{e+1}\) under conjugation by \(\gamma_\ell\). Its reduction is
independent of the earlier maps of type \(e\).
It supplies the reciprocity law for cocycles invariant under
conjugation on the source and vanishing
on the coefficient-place cyclotomic kernels and on the
earlier tame and same-type Frobenius tests.

By Nakayama applied to the simultaneous map at type \(e\)
one can start with value one for the new map and zero
for the earlier maps of type \(e\). Apply successively
\[
 b\longmapsto(\gamma_\ell b\gamma_\ell^{-1})^{\zeta_{\rm cyc}^{-1}}
                                  b^{-\zeta_{\rm cyc}^k}
                        \qquad(0\le k<t,\ k\ne e)
\]
with exponents read modulo \(\ell^\nu\). Each type \(d\)
is multiplied by \(\zeta_{\rm cyc}^d-\zeta_{\rm cyc}^k\).
The resulting \(b_*\) has all earlier map values zero and
\(\psi_i(b_*)=\Delta_e\). Use the target
\[
      g=s(c_E s c_E^{-1})\,b_*(c_E b_*c_E^{-1})^{-1}\in G_\nu.
\]
At this element the antisymmetric maps take twice their values
on \(b_*\). A cocycle \(z\) of type \(e\), invariant under
conjugation on the source and unramified outside \(\ell\),
takes the value \(2z(s)\). These cocycles restrict to homomorphisms
on \(G_\nu\).

At the prescribed off-\(\ell\) inertia element \(\gamma_\pi\)
the main lattice \(T_\pi\) has scalar \(y_\pi\) of residual
order greater than \(r'\), by the original inertia calculation.
The fixed twist is unramified there. Multiplication of \(g\)
by \(\gamma_\pi^{b\ell^\nu}\) for a suitable \(0\le b\le r'\)
makes \(\det(1-T_\pi(g))\) a unit: each residual eigenvalue
forbids at most one \(b\). This change preserves the cyclotomic
value and all the homomorphism evaluations above. They persist
in one finite quotient, using finiteness of cocycles with the
fixed finite cyclic coefficients unramified outside \(\ell\). Coefficient functionals on \(O/\ell^\nu O\)
give the same tests with arbitrary finite coefficient DVRs.

By Chebotarev in a normal closure over \(\mathbb Q\) take
a geometric Frobenius \(\phi_i\) in this open set. Its rational
prime splits completely in \(E\) since the specified element
fixes the Galois field \(E\). Avoid also all preceding rational
primes, the Kummer exclusions and the finite spherical
exceptions of the original isotypic spaces. Thus the new
primes below the pairs in \(E^+\) are distinct, and
\[
 q_i\equiv1\pmod{\ell^\nu},\qquad
 \psi_h(\phi_i)=0\ (h<i),\quad
 \psi_i(\phi_i)=2\Delta_e,\quad z(\phi_i)=2z(s)
\]
in the indicated embeddings.

For a relative character cocycle, the crystalline equations
give zero on \(D_w\cap\ker\chi_{\rm cyc}\) above \(\ell\) for
positive type because \(H^1_f(E_w,\operatorname{Frac}(O)(-e))=0\).
For type zero the unramified line is the full rational finite
condition. These are the local evaluation conditions of
\cite[Sections~28.3 and 29.5]{Dirichlet}; their enforcement has the
colength proved in Section~\ref{sec:cm-selmer-extension}.
At the old and twist places away from \(\ell\), the original
tame tests at both halves kill inertia. In using these tests
the old normalized type has monodromy zero and inertia order
dividing \(c\). At a twist place the original upper finite
type, after the splitting-character normalization, has
Levi characters \((\psi_\eta\circ\det_{r'},1)\). These are the
two determinant equations of the original split inclusion:
the first block acts on the incoming columns with the
twist character, the complementary block fixes the vacuum,
and the parabolic radical fixes the residue inclusion.
The spectral consequence is the quadratic annihilator
\((X-1)(X-\psi_\eta(g))\) by the finite parabolic type
calculation of \cite[Sections~28.3.1 and 31.3.2]{Dirichlet}. Its hypothesis
is exact support of the twist, so the two characters
are distinct. Both conditions are imposed through the
local level at those places and survive every new principal
level. They apply to every constituent of the raised space.
At any other place away from \(\ell\) and the new pairs the
tuple is unramified. A relative cocycle is then zero on
that inertia by the common linear relations.

Write \(g^\sharp=(c_Egc_E^{-1})^{-1}\). On the new pairs
the character is one modulo \(\ell^\nu\), so for
\(g=\tau_i,\phi_i\) we have
\[
                z(g)-z(g^\sharp)=(z+z\circ c_E)(g).
\]
The conjugation-invariant cocycle on the right is unramified at all earlier
pairs after the earlier paired tame differences are zero.
Impose the earlier same-type paired Frobenius differences.
Reciprocity with \(\psi_i\) leaves only
\(4\Delta_e(z+z\circ c_E)(\tau_i^\circ)=0\):
later coefficients vanish by the ordered choice, and
\(\tau_i^\circ\) is the common Kummer-normalized generator.
Every chosen pro-\(\ell\) tame generator is a unit power
there. Hence \(C(z(\tau_i)-z(\tau_i^\sharp))=0\).
Once both tame values at all pairs vanish, the resulting
unramified-outside-\(\ell\) cocycles with the paired
Frobenius tests of type \(e\) satisfy
\(2(z+z\circ c_E)(s)=0\) for every \(s\in P_0\).
Together with the normalizer below these are the
ordered tests used in the character valuation bound.

\paragraph{Weak systems and the same Hecke polynomial.}
At a chosen prime of norm \(q\), write \(\alpha\) for the
normalizing avatar value at \(\phi\). Its complex modulus
is \(q^{-r'/2}\), from the norm power in the
normalization. For every original weak system the spherical
polynomial \(P_x(U)\) has a root \(\alpha^{-1}\) by the split
comparison. The spherical constituents of the compact
automorphic quotient are unitarizable. In the arithmetic
shift \((n-1)/2\), the string of Satake roots containing
\(\alpha^{-1}\) has exponent \((1-t')/2\) after subtracting
the shift, and center \(\theta\) with \(|\theta|<1/2\)
\cite[Section~3.1 and Theorem~3.2]{TadicSpherical}. Its lower endpoint
is at most \((1-t')/2\), so the upper endpoint is
more than \(t'-2\) steps above that exponent.
Thus the roots include \(\alpha^{-1}q^h\) for
\(0\le h<t'\). If \(x\) is residually congruent to \(\pi\),
monic division of the normalized polynomial by
\(\prod_{h=0}^{t'-1}(X-q^h)\) yields \(U_x(X)\in O[X]\)
with \(U_x(1)\) a unit, by the determinant unit of
\(T_\pi(\phi)\). Take \(H_i(X)=\prod_x U_x(X)/U_x(1)\)
over these weak systems at the given prime. It is one at
one and is used on the whole raised space.

The spherical calculation of \cite[Lemma~31.1]{Dirichlet}
applies to the actual pro-unipotent Iwahori operator
\(U=q^{n-1}M_1\rho(\operatorname{diag}(\varpi,1,\dots,1))M_1\).
For a spherical vector \(v\) and adjacent roots \(u,qu\),
its cyclic-space identity is
\((P_x/(X-u))(U)v=0\). Briefly the two hyperplane
counts for \(U,U^*\) give, for
\(z=(P_x/(X-u))(U)v\),
\(Uz=uz\), \(\langle v,z\rangle=0\) and \(U^*z=q^{n-2}u^{-1}z\).
The cyclic span is adjoint-stable, so \(z=0\) by
positivity. Taking the greatest common divisor of these
annihilators removes one copy of each of the first
\(t'-1\) roots, even when the complementary factor
has repeated roots. Therefore
\((\alpha U-q^{t'-1})H_i(\alpha U)\) has adjoint killing
each original vector on the support of \(\delta'\).
This is the original spherical detector test, including
all weak systems in the residual class.

There is also the requisite identification of the projected
test. At any split prime of common spherical comparison,
a weak system lies in the kernel of the false-lift
polynomial. Indeed the original Hecke test
\(K_w(X)\) acts on an original system by \(X^nP_x(X^{-1})\),
and its prescribed test value is \(X=\alpha q^{1-t'}\), the
reciprocal of the last root.
Let \(Q_{\rm ty}\) denote the old type projection, \(Z\) the
good original lift space and \(v_{\rm lift}=Q_{\rm ty}\pi_Z y\)
for an original test \(y\) perpendicular to the false-lift
space. The projection of \(Q_{\rm ty}(y-\pi_Z y)\)
onto any weak original isotypic summand is in the
false-lift space. These projections commute with the
original type projection and preserve \(Z^\perp\),
by the cofinite spherical decomposition. Its inner product
with \(y-\pi_Z y\) is its norm square, hence zero.
The detecting factors kill every nonweak summand. Thus
with \(l=Q_{\rm ty}y\) we get
\[
             \delta_0 l=n_0 v_{\rm lift}.
\]
This argument uses the false-lift orthogonality of the tested
vectors as in Proposition~\ref{prop:cm-regular-family}.

\section{The first-order trace on the original lattice}
\label{sec:cm-original-rb}

\sectionopening{We compute the first-order trace coefficient on the raised
systems and return it to the original lattice. We use the specialization
of Section~\ref{sec:cm-regular-family} and the ordered relations of
Section~\ref{sec:cm-ordered-primes}.}

Fix a coefficient embedding \(\iota\) above \(\ell\), an original
descent pair of ranks \(r',r'+t'\), with \(1\le r'\le r\) and
\(1\le t'\le t\), and a power \(\eta=\xi_\iota^j\) of the selected
twist. Put \(c=A_{\rm aut}\), \(v=v_\ell(c)\), and \(H=r^8\).
The old type and \(\eta\) are fixed in every raising for this pair.
Write \(O\) for a common coefficient DVR and \(v_O\) for its
integer-valued valuation. The normalized valuation is
\(v_\ell=v_O/v_O(\ell)\) on \(O\).

\paragraph{Signed evaluations.}
Let \(\mathcal C_Q\) be the finite norm-one class group with
maximal integral units off \(Q\) and principal units at \(Q\).
Its characters are trivial at infinity and unramified at the
old places. The old level belongs to the fixed test and to \(\nu\).
Given a point array \(F_{p,Q}(\eta)=
\sum_i c_i(Q)\eta(u_i)\), set
\[
 \Theta_{p,\epsilon,Q}=\sum_i\iota(c_i(Q))[u_i^{-\epsilon}],
 \qquad
 \psi_\eta([u])=\iota(\eta(u)^{-1}).
\]
The equality used in the specialization is
\[
 \psi_\eta(\Theta_{p,\epsilon,Q})
     =\sum_i\iota\bigl(c_i(Q)\eta^\epsilon(u_i)\bigr)
     =\iota\bigl(F_{p,Q}(\eta^\epsilon)\bigr).
\]
For the quotient \(P:\mathcal C_{Q\cup\{w\}}\to\mathcal C_Q\), put
\(a_w=\iota(\nu^{\rm bc}(\varpi_w))\) and let \(b_w\) be the
norm-one class of the idele \(\varpi_w/\bar\varpi_w\).
The uniformizer idele has components one at \(\ell\), so
\(a_w\) is a value of the continuous avatar of \(\nu^{\rm bc}\).
That avatar has compact image in the multiplicative group of
a finite coefficient field, hence \(v_\ell(a_w)=0\). The
unramified Euler deletion identity on the measured norm tests
implies the group-ring identity
\[
 P_*\Theta_{p,\epsilon,Q\cup\{w\}}=
 \Theta_{p,\epsilon,Q}\prod_{h\in\mathcal E_p}
 (1-q_w^{-h}a_w^{-\epsilon}[b_w])
 (1-q_w^{-h}a_w^\epsilon[b_w]^{-1}),
\]
Here \(\mathcal E_p=\{z\}\) for \(z\ge2\) and \(\mathcal E_p=\{0,1\}\)
for \(z=1\). If \(\sum_u d_u[u]\) is the difference of the two sides,
the deletion formula and Fourier inversion in the fraction field give
\[
 |\mathcal C_Q|d_u
   =\sum_{\chi\in\widehat{\mathcal C_Q}}
          \chi(u)^{-1}\chi\!\left(\sum_v d_v[v]\right)=0 .
\]
Thus \(d_u=0\) in the valuation ring even when
\(\ell\mid|\mathcal C_Q|\). The multiplier formula also holds at a zero
Euler factor.
Proposition~\ref{prop:cm-rb-norms} supplies the norm inputs
for both signed systems and every power. The choice in
Section~\ref{sec:cm-regular-family} uses these systems and
the original Selmer equations on one list. The Selmer
representation uses the inverse avatar of the same choice.
The ratios at exact support are real algebraic, so their valuations
at \(\iota\) and \(\bar\iota=\iota\circ\operatorname{conj}\) agree. Integral test vectors at these two
embeddings may be chosen separately.

\paragraph{The common trace algebra.}
Let \(Y\) be the full set of eigensystems on the raised space
with the original type and twist equations, and \(\mathcal X\)
the lift systems in \(Y\). The integral Hecke algebra here is
the algebra of common spherical coefficients in \(O^Y\).
A spherical operator at a split prime away from \(\ell\) and
the prescribed levels acts integrally on the raised class Weyl
lattice, by the integral coset sum in the unit coordinates. The image
of the coefficient algebra in \(O^Y\) is an \(O\)-submodule of a
finite free module and is closed.

For a Galois element \(g\)
and any precision, use a finite normal extension containing \(E\)
and through which the reductions of the representations on \(Y\)
factor. The image of \(g\in G_E\) fixes \(E\).
Chebotarev supplies split primes outside the excluded places
and a prolongation with the prescribed Frobenius in this quotient.
Local compatibility at these places identifies the characteristic
coefficients of the normalized Frobenius with those of the common
Hecke polynomial. Unit normalization factors at these primes
are in \(O^\times\). Taking limits places the characteristic
coefficients of \(g\) in the same Hecke algebra.

This argument
uses the full \(Y\), so it also compares the trace ideal with the
operators on systems outside \(\mathcal X\). The integral
determinant identity of \cite[Section~32.2]{Dirichlet} applies to
the group algebra over this coefficient ring. In particular
Amitsur's formula expresses the characteristic coefficients of a
sum of group-algebra matrices as integral polynomials in those of
ordered words \cite[p.~300, equation~(4)]{ReutenauerSchutzenberger}. For a flattened block
matrix, use the products of the block matrix units. A word with
off-diagonal matrix unit has determinant polynomial one, and
a word on one diagonal block reduces to its characteristic
polynomial in that block.

The residual projector used in the return belongs to this
integral algebra. For each residual class other than the selected
one, choose a common coefficient \(a_j\) that separates
it from the selected class \(j_0\) modulo the maximal ideal.
Then
\[
 b_j=\frac{a_j-a_j(y_j)}{a_j(y_{j_0})-a_j(y_j)},\qquad
 b_{\rm res}=\prod_{j\ne j_0}b_j,\qquad
 A_{\rm res}=\lim_{N\to\infty} b_{\rm res}^{\ell^N}.
\]
Here \(y_j\) represents class \(j\). The denominators are units, and
\(b_{\rm res}\) reduces to the indicator
of \(j_0\). The limit exists in \(O^Y\). Closedness places
\(A_{\rm res}\) in the integral algebra on the full raised lattice.

\paragraph{Local trace identities on the full raised lattice.}
\label{par:cm-full-local-trace}
Use the principal kernel at each chosen split place, with
\(G_i=\mathrm{GL}_n(k_i)\) the residue quotient of the hyperspecial
compact before raising and \(\rho\) its action. Its line stabilizer is \(P_i\).
For a fixed index omit \(i\) in the local notation. For each
\(y\in Y\) and \(g\in G_E\) write \(F=N_y(\phi)\),
\(T=N_y(\tau)\) and \(M=N_y(g)\).
For an integral polynomial \(p\) put
\[
 C_p(y)=\operatorname{tr}(p(F)M),\qquad
 D_p(y)=\operatorname{tr}(p(F)(T-1)M).
\]
These are common integral operators by the full trace
comparison. Local split base change and the Frobenius
semisimplified Weil--Deligne comparison at \(w\nmid\ell\)
hold for the actual compact automorphic constituents
\cite[Theorem~2.1.1(2), p.~538]{BLGGTWeight}
\cite[Sections~28.2--28.3]{Dirichlet}.
The shifts in the discrete transfer blocks cancel the
parity twists as in the attachment above. The full
comparison, including monodromy, is used in the following
two restrictions of finite types.

On a determinant type \(\chi\circ\det\), untwisting leaves
a spherical representation, so \(T\) is the scalar
\(\chi(\bar u)\), where \(u\) is the unit with Artin value
\(\tau\). On a nontrivial line type \(k\mapsto\chi(k_{11})\),
finite Frobenius reciprocity and the depth-zero support
calculation of \cite[Section~31.1.1]{Dirichlet} give the inducing
support \((\chi,1,\ldots,1)\) on the residue torus.
Indeed a finite cuspidal block of higher rank has no
Borel unipotent invariants in this induction.
The ramified character occurs once; parabolic Mackey
theory on the two double cosets of the line stabilizer
forces the complementary rank-\((n-1)\) representation
to have a spherical vector. The nonidentity coset
interchanges the nontrivial line with a trivial factor
and has zero intertwining. Thus monodromy vanishes
on both blocks. On the only nontrivial inertia line
Frobenius is the scalar of \(\alpha U\), because the
\(q^{n-1}\) cosets of the first covector each give
\(q^{-(n-1)/2}\chi_0(\varpi)\) in the normalized induction,
with \(\chi_0\) the local ramified character extending
\(\chi\). This proves \(D_p=p(\alpha U)D_1\) on the
nontrivial line types. The determinant and line assertions
are verified constituent by constituent on \(Y\).

Let \(\lambda:k_i^\times\to\mathbb Z/\ell^\nu\)
take value one at \(\bar u\); put
\(d_i=\operatorname{diag}(\bar u,1,\dots,1)\).
Use \(L_P(f)\) and \(L_G(f)\) for the sums of \(\rho(k)\)
weighted by \(f(\lambda(k_{11}))\) on \(P_i\) and by
\(f(\lambda(\det k))\) on \(G_i\), respectively.
Set \(B(f)=p(\alpha U)L_P(f)\).
The image of \(L_P(f)\) is pro-unipotent Iwahori fixed,
and the finite coset sum for \(U\) preserves the raised integral
lattice there. By finite Fourier expansion,
\[
 L_G(f)D_p=(\rho(d_i)-1)L_G(f)C_p,qquad
 B(f)D_1=L_P(f)D_p\quad\text{if }\sum f=0 .
\]
For the second identity one applies the nontrivial line comparison
to each nonconstant Fourier coefficient in characteristic zero;
the displayed operators for integral \(f\) preserve the lattice.
Write \(\omega\) for integer representatives of the logarithm.
With \(f(s)=\omega(s)(\omega(s)+n!)\), the weight
\(f(s-n!)-f(s)\) has sum zero and is
\(-2n!\omega(s)\pmod{\ell^\nu}\).
It follows that
\(B(\omega)D_1\equiv L_P(\omega)D_p\pmod{\epsilon_{\rm tr}}\),
where \(\epsilon_{\rm tr}=\ell^\nu/(2n!)\).

Let \(R=\sum_b\rho(r_b)\) and \(R^\vee=\sum_b\rho(r_b^{-1})\)
over representatives of the residue lines, and put
\(\partial=-RB(\omega)R^\vee\). For \(h\in G_i\) write
\(hr_b=r_{hb}k_{h,b}\) with \(k_{h,b}\in P_i\).
The product of the line scalars \((k_{h,b})_{11}\) is
\(\det h\): it is multiplicative by permutation of the lines,
is the first entry on a first-coordinate diagonal, and is
one on transvections. Thus
\(RL_P(\omega)R^\vee\equiv L_G(\omega)\pmod{\ell^\nu}\).
The shift by \(\rho(d_i)-1\) on the latter is
\(-\mathcal N_i\) modulo \(\ell^\nu\).
The constant determinant weight gives \(\mathcal N_iD_1=0\).
With \(p(X)=(X-q_i^{t'-1})H_i(X)\), we therefore have
\begin{equation}\label{eq:cm-full-trace-derivative}
 \mathcal N_iD_1=0,\qquad
 \partial_i D_1\equiv\mathcal N_i C_{(X-1)H_i}
                                     \pmod{\epsilon_{\rm tr}}.
\end{equation}
The replacement in the polynomial uses
\(q_i\equiv1\bmod\ell^\nu\).
The shifted line weights also give
\(\partial(\rho(h)-1)\equiv R B(1)A_h\pmod{\ell^\nu}\)
with \(A_h=\sum_b\omega(\lambda((k_{h,b})_{11}))\rho(r_b^{-1})\).
This follows by reindexing the line sum by \(b\mapsto hb\)
and subtracting the unshifted weight. Since \(B(1)\)
has the trivial line type, the relative trace
for \(P_i\) in Section~\ref{sec:cm-regular-family}
gives \(cRB(1)=\mathcal N_i\Psi_{P_i}B(1)\).
The adjoint spherical calculation above gives
\(\delta'\mathcal N B(1)=0\): the image of
\(\mathcal N B(1)\) is original invariant, and its pairing against
each supported original vector is zero.
The same relative trace, followed by cancellation of \(|P_i|\),
gives \(\delta'\mathcal N\Psi_{P_i}B(1)=0\).
These are the derivative identities for the integral return.
Their congruence is on the whole raised lattice. The
spherical vanishing uses only the original vectors detected by
\(\delta'\).

\paragraph{The common normalizer and the auxiliary coordinates.}
\label{par:cm-common-normalizer}
Let \(\mathbb T_O\) be the common integral coefficient algebra
on \(Y\) and put \(S=\mathbb T_O[X_i:i\in I]\).
Use the simultaneous representation \(u\) on the chosen
lattices of all \(Y\) and the group algebra \(S[G_E]\).
For each \(i\) put \(P_i^*(X)=(X-1)H_i(X)\).
In \(S\) let \(\mathcal J\) be generated by the
\(\ell^\nu\)-multiples of common traces and the traces
against every \(g\in G_E\) of
\[
                 r_i=\tau_i-1-X_iP_i^*(\phi_i).
\]
The traces of the inverse-conjugate relations belong to
this same ideal. In fact if \(\chi=\chi_{\rm cyc}^{-1}\),
on every member of \(Y\) polarization gives
\[
 \operatorname{tr}u((b^\sharp)^k g)
   =\chi(g)^{t'-1}\chi(b^\sharp)^{k(t'-1)}
                            \operatorname{tr}u(b^k g^\sharp).
\]
For inertia the extra factor is one, and for \(b=\phi_i\)
it is one modulo \(\ell^\nu\), with common coefficients
in \(O\). Expanding the polynomial proves the assertion.
Define the two-sided trace annihilator by
\[
 \mathfrak a=\{w\in S[G_E]:
              \operatorname{tr}u(wv)\in\mathcal J
                         \text{ for all }v\in S[G_E]\}.
\]
Cyclicity makes it two-sided, and it contains the common
action kernel, the two paired relations and the
\(\ell^\nu\)-multiples.

Choose a finite list \(g_b\) generating the simultaneous
augmentation tuples of \emph{all} \(Y\), with
\(y_b=g_b-1\), and let \(d(g)\) give the integral
coordinates of the tuple of \(g-1\). Include the old tame
tests, the two new tame tests per pair, \(a\) and \(P_0\).
Use
\[
 E_\pi=\frac{\gamma_\pi-1}{y_\pi-1},\qquad
 N_0=E_\pi+(1-E_\pi)(a-1),\qquad
 v_0=\frac{d(\gamma_\pi)}{y_\pi-1}+(1-E_\pi)d(a).
\]
The denominator is a unit, and \(\sum_b(v_0)_b y_b=N_0\)
modulo the common kernel. The allowed covectors have their
value in \(\mathfrak a+\mathcal I_{
m aug}N_0\) modulo
the common kernel, where \(\mathcal I_{
m aug}\) is
the left ideal generated by the \(y_b\). In particular
\((g-1)v_0\) is an allowed relation, since the tuple of
\(g-1\) is generated by the full list. The construction
does not require \(E_\pi\) to act as a projector on the
other systems.

At the distinguished main block at \(X=0\) we have
\(E_\pi=N_0=1\). The relation with multiplier
\(\gamma_\pi-1\) therefore imposes
\(z(\gamma_\pi)=0\) on the main cocycles. At character
\(\alpha_e\), \(E_\pi=0\) and the same family of relations
gives
\[
 (\alpha_e(g)-1)
     \left((y_\pi-1)^{-1}z(\gamma_\pi)+z(a)\right)=0
                               \qquad(g\in G_E).
\]
This follows by evaluation of the constant covector
\((g-1)v_0\); deletion of the old coordinates and
elimination of the extra coordinates preserve the relation.
In particular it yields the reference equation after imposing
the old tame tests. The relation supported on a tame coordinate
\(g_b\) with entry \(o_b(g_b)\) has value in the common kernel
because \((g_b-1)o_b(g_b)\) vanishes on all upper types.
For a new pair the covectors
\[
 d(\tau_i)-X_i H_i(\phi_i)d(\phi_i),\qquad
 d(\tau_i^\sharp)-X_i H_i(\phi_i^\sharp)d(\phi_i^\sharp)
\]
are allowed by the two trace relations. At \(\alpha_e\) each
\(H_i\)-factor is one modulo \(\ell^\nu\), so the respective
tame relations are \(X_i\) times the respective Frobenius relations.

Here the extra coordinates can be eliminated in the common
module. Besides the listed tests, adjoin only generators needed
to span the full tuple module. At \(\alpha_e\), intersect the projected polynomial module of relations
with the constant extra-coordinate module. If this intersection
is proper,
finite DVR duality gives a nonzero functional modulo \(\ell^\nu\)
annihilating their image. Extend it by zero on the listed tests.

The coordinate and cocycle relations of the common kernel turn it
into a relative continuous cocycle, since the finite tuple
module is a lattice in the finite free ambient matrix module.
It is unramified outside \(\ell\), by its values at the
old, twist and new tame tests, and vanishes at \(a,P_0\).

Lemma~\ref{lem:detect} then gives zero and the coordinate
relations give zero on every generator. This proves surjectivity onto the constant extra-coordinate
module and lifts each extra coordinate unit vector at \(\alpha_e\).
To lift it simultaneously, induct over \(e\) and correct the
residual extra-coordinate vector by a linear combination of
these lifts, multiplying on the left by the entries of the
residual covector. Those entries evaluate to zero at the
previous characters. Thus all the simultaneous eliminations
take place in the full congruence module.

For the determinant step write \(By=B_1y N_0\pmod{\mathfrak a}\)
for a matrix \(B\) of allowed covectors and the generator column
\(y=(y_b)_b\). Its coefficient polynomial
\(P(Z)=\det u(B-ZB_1)\) is in \(S[Z]\) by the integral
characteristic-coefficient identities. Cayley--Hamilton lifts
the adjugate over this same group algebra. Left matrix
multiplication commutes with right multiplication by \(N_0\),
so
\[
              \mathcal I_{\rm aug}P(N_0)\subseteq\mathfrak a .
\]
This implication is on \(Y\).
Form \(\rho_1\) by taking the ordered product
\(\prod_{x\in\mathcal X}(y_x-\gamma_x)/(y_x-1)\) and
multiplying by the integral separation polynomial at \(a\)
for the trivial character, of value \(C\) there and zero on
the other Tate characters. For \(w\in\mathcal I_{\rm aug}\),
lift the adjugate of \(u(w)\) over \(S[G_E]\) in the same way.
It follows that the common coefficient
\[
 f_B=\operatorname{tr}u(\rho_1P(N_0))
 \quad\text{satisfies}\quad \det u(w)\,f_B\in\mathcal J .
\]
Taking \(w=1-g_k\) modulo the common kernel gives
\(\beta_k f_B\in\mathcal J\) and consequently
\((\delta_0-n_0)f_B\in\mathcal J\).
The trace inclusion uses \(\rho_1\) as an element of the
common group algebra over all \(Y\). On the lift subset,
\(\rho_1\) kills the main and nontrivial Tate blocks and
\(N_0\) is zero on the trivial block. Thus there
\(f_B=C P(0)\), the block evaluation used for the
squarefree coefficient.

After identifying the formal variables with the local
derivative variables, \eqref{eq:cm-full-trace-derivative}
annihilates every generator of \(\mathcal J\) under
\(\prod_i(\mathcal N_i+X_i\partial_i)\) modulo
\(\epsilon_{\rm tr}\) and \((X_i^2)_i\).
The common coefficients commute with all local operators.
Consequently the trace inclusion for the detecting
determinants holds on systems outside the lift subset as
well. Only the computation of the selected coefficient and
its proper squarefree vanishing use the lift block
decomposition.

\paragraph{The length after imposing all the tame tests.}
On the character summand \(\alpha_e=\chi_{\rm cyc}^{-e}\),
let \(S_e\) be the character cocycle module after imposing the
local evaluations above \(\ell\), both tame values at each new
pair, and the paired Frobenius differences of type \(e\).
Write \(g_{\rm tr}\) for the lift of a cyclotomic generator
and \(P_0\) for the evaluation set in \(\ker\chi_\ell\) from
Lemma~\ref{lem:detect}.
Write \(z\circ c_E\) for \(g\mapsto z(c_Egc_E^{-1})\),
with \(c_E\) a complex conjugation. For \(e>0\), the normalizer and the prescribed paired Frobenius
readings give
\[
 (\alpha_e(g_{\rm tr})-1)z(g_{\rm tr})=0,\qquad
 2(z+z\circ c_E)(s)=0\quad(s\in P_0).
\]
For \(z\circ c_E=z\), the cocycle
\(4(\alpha_e(g_{\rm tr})-1)z\) vanishes at \(g_{\rm tr}\) and all
\(s\in P_0\), hence is zero by Lemma~\ref{lem:detect}. Take the classical separation
scalar \(C=\ell^{Hh_\ell}\), where \(0\le h_\ell\le v\) and
\(4(\alpha_e(g_{\rm tr})-1)\) divides \(C\). The image of the
difference lies in the module \(Z_{\ell,e,\nu}^{\rm odd}\) of
Section~\ref{sec:odd-cocycles}. It satisfies the same local
vanishing, since the local test includes the conjugate places.
It follows that
\[
 \operatorname{length}_O(S_e/S_e[C])
          \le v_O(X_{\rm odd}X_2).
\]
For \(e=0\) the local tests and the two tame values leave an
everywhere unramified homomorphism, so the same bound holds
by the class number. The paired convention uses the inverse of
the conjugate Frobenius. At these parameters the character
is one modulo the comparison depth, so the difference reads
the even sum. This is the final character length estimate.
Before imposing the current Frobenius relation, the ordered
tame implication of Section~\ref{sec:cm-ordered-primes} applies
to the character cocycles from the full congruence module.
Finite DVR duality changes the annihilation of their paired
tame values into the corresponding relation inclusion.

\paragraph{Extraction of the coefficient.}
Let \(I\) be the ordered auxiliary list with positive types
and \(I_e\) its sublist of type \(e\). Put
\(\mathcal I=(X_w^2:w\in I)\) and write \(s\) for the size of
the common test block. Let \(b_T,b_e\) be ordinary lengths
allowed for the main constituents and the character relations, respectively.
The Smith dual of a finite \(O\)-module has the same length.
Consequently a main relation module whose annihilator has
length at most \(b_T\) has a basis of determinant valuation
at most \(b_T\). The full integral main matrix span permits
lifting this basis using matrix units into the common
congruence relations of \cite[Sections~31.3.1 and 32.1]{Dirichlet}.

For the character block the Fitting operation is
\[
 a\,\operatorname{Fitt}_0(F/(L+Rw))\subseteq
       \operatorname{Fitt}_0(F/L)\quad(aw\in L),
\]
where \(R=O[X_i:i\in I]\) and \(F\) is the free test module. In the determinant
expansion at most one column can come from \(w\).
Apply this first to the local evaluations with multiplier
\(\varpi^{b_A}\), where \(b_A\) is their constant-coordinate
length and \(\varpi\) is a uniformizer of \(O\). Next apply it
in order to the type-\(e\) Frobenius differences \(w_i\).
The character congruence is \(CX_iw_i\in L\) modulo the
previous relations and \(\mathcal I:\prod_{\mathrm{ty}(i)<e}X_i\).
The final test quotient at zero has dual \(Z_1\subseteq S_e\);
\(b_A+\operatorname{length}_O(Z_1/Z_1[C])\le b_e\) with the
bound for the local colength, and
\(\operatorname{length}_O(Z_1[C])\le s\,v_O(C)\).
Lifting a Smith basis at zero and expanding the Fitting
determinants therefore gives
\[
 d_e+\zeta_e=\Gamma_e\prod_{i\in I_e}X_i,\qquad
 \zeta_e\prod_{\mathrm{ty}(i)<e}X_i\in\mathcal I,\qquad
 v_O(\Gamma_e(0))\le b_e+(|I_e|+s)v_O(C).
\]
In the common trace calculation of \cite[Sections~32.2--32.3]{Dirichlet},
separate the Tate characters on the \(s\) test coordinates
with scalar \(C\). If \(o_g\) is the old or twist polynomial
with \((X-1)o_g(X)\) annihilating the tame action, the common
factor on each character block is
\(c_0=(\prod_g o_g(1))C^s\). The trace extraction of the
trivial Tate summand contributes one more factor \(C\).
Replace the factors \(d_e\) in increasing type order in the
resulting block product \(Cc_0^{t'}D_T(X)\prod_e d_e(X)\).
At each step the difference is zero modulo \(\mathcal I\).
On the lift systems all proper squarefree coefficients
vanish and the surviving coefficient at the selected system
is
\[
 d_{\rm top}=Cc_0^{t'}D_T(0)\prod_{e<t'}\Gamma_e(0).
\]
The relation between this expansion and the common trace
ideal must hold on \(Y\); the block evaluation is on
\(\mathcal X\). The normalized bound from the block
evaluation is
\begin{equation*}\tag{RB4}\label{eq:cm-original-rb4}
 v_\ell(d_{\rm top})
 \le \frac{b_T+\sum_e b_e}{v_O(\ell)}
       +t'\sum_g v_\ell(o_g(1))
       +(2t's+|I|+1)Hh_\ell .
\end{equation*}

The delayed raising and integral return in
Section~\ref{sec:cm-regular-family} put \(c^2D_I\) on the
original tests, with selected value \(c^2d_{\rm top}\).
For this use the relative trace for the local line stabilizer
\(D\) with \(\rho(d)B_w(1)=B_w(1)\) for \(d\in D\).
Then
\[
 |D|\,\delta'\mathcal N\Psi_D B_w(1)
       =c\,\delta'\mathcal N B_w(1)=0 .
\]
Use the trace for the full raised residue group \(H_{\rm aux}\)
after the right-invariance congruence. For the cancellation,
write \(n_0\) for the original detector value on the lift systems,
\(n_1=c^2n_0\), and \(u=\Psi_{H_{\rm aux}}(cl)\), where \(l\)
is the original type projection of an integral test. Thus
\(\mathcal N u=c^2l\). Put \(a_{\rm tr}=|I|+1\) and
\(\epsilon_{\rm tr}=\ell^\nu/(2n!)\), with the depth chosen so
that \(\epsilon_{\rm tr}\in n_1^{a_{\rm tr}}O\).
Let \(A_{\rm res}\) be the selected residual projector and
\(v_{\rm lift}\) the good-lift component of \(l\). Write
\(G_{\rm tr}=[X_I](\widetilde{\mathcal N}D(X))\), where
\(\widetilde{\mathcal N}=\prod_i(\mathcal N_i+X_i\partial_i)\).
The norm--derivative relations annihilate the top coefficient
of the trace ideal modulo \(\epsilon_{\rm tr}\). Multiplication
by the detector replaces the partial norms by full norms.
After evaluation on \(u\) the proper squarefree coefficients
kill \(v_{\rm lift}\), and the return congruence of
\cite[Section~32.3, return congruence preceding Proposition~32.1]{Dirichlet} is
\[
 n_1^{a_{\rm tr}}
   \bigl(c^2 A_{\rm res}D_Iv_{\rm lift}-A_{\rm res}G_{\rm tr}u\bigr)
 \in \epsilon_{\rm tr} L_{\rm raised}
       \subseteq n_1^{a_{\rm tr}}L_{\rm raised}.
\]
Cancel \(n_1\ne0\) in the coefficient space. The returned
coefficient is \(H_{\rm aux}\)-invariant by its action on the original
systems. Pullback repeats each original class value in the same
coefficient basis, since the refinement is away from \(\ell\). Thus
\[
 c^2 A_{\rm res}D_Iv_{\rm lift}
        \in V_{\rm orig}\cap L_{\rm raised}=L_{\rm orig}.
\]

At a tame place above \(M_{\rm lev}\) away from \(\ell\),
\(o_g(X)=1+\cdots+X^{c-1}\) is available. At a twist place
take \(o_g(X)=\psi_\eta(g)-X\). The full raised tame action
\(R_y(g)\), in the normalized representation, satisfies
\[
 o_g(R_y(g))(R_y(g)-1)=0 .
\]
The linear factor kills the nontrivial type and acts
on the trivial type by \(o_g(1)\). This is the
identity used in the trace calculation and it holds
on the integral lattice: both sides are integral matrices
and the lattice injects into its scalar extension.
The conjugate-inverse specialization has the same value of \(\psi_\eta\).
Counting both conventions and normalizing the local colengths gives
\[
\begin{aligned}
 \mathrm{ram}&=\sum_{w\in Q}v_\ell(\psi_\eta(\tau_w)-1),&
 \sum_g v_\ell(o_g(1))&\le8fv+2\mathrm{ram},\\
 \frac{\text{sum of local colengths}}{v_O(\ell)}
    &\le2f(r'+t'/t)F_\ell\le4fr'F_\ell .
\end{aligned}
\]
If
\(|P_0|\le H^{20}\), \(|I|\le(t'-1)|P_0|\) and
\(s\le2|I|+|P_0|+1\), the final term of
\eqref{eq:cm-original-rb4} is at most
\(C_{\rm tr}v\), where one can take
\(C_{\rm tr}=(4t+3)(H^{22}+H)\).
When \(h_\ell=0\) this term is zero. Adding \(2v\) gives
\begin{equation*}\tag{RB1}\label{eq:cm-original-rb1}
 v_\ell(c^2d_{\rm top})
 \le \mathrm{sel}+2t'\mathrm{ram}+4fr'F_\ell
       +t\,v_\ell(X_{\rm odd}X_2)+(8ft+2+C_{\rm tr})v .
\end{equation*}
Here \(\mathrm{sel}\) is the selected normalized main Selmer
length. This bound is independent of the subsequent raising depth.
Section~\ref{sec:cm-selmer-extension} identifies the integral
local equations and the cup quotient after coefficient extension.

The extra multiplier for the original mixed class pairing contributes
at most \(v\), and the rank-one class average contributes \(v_\ell(h_1)\).
To combine the returned operators, take lift generators \(v_j\) in
their characteristic-zero old types and write \(D_i v_j=d_{ij}v_j\).
A different old type gives zero, and in the same type the cofinite
system is unchanged by pullback to the auxiliary level of \(D_i\).
The diagonal \(d_{jj}\) is nonzero with the bound
\eqref{eq:cm-original-rb1}. For each \(j\) divide its column by an
entry of minimal valuation. Reducing gives one nonzero linear form
on the residue coefficients of a proposed linear combination.
After an unramified coefficient extension with residue field of
order greater than the number of generators, their kernels do not
cover the coefficient space. Choose a point outside them and take
Teichm\"uller lifts of its nonzero coordinates, with zero lifts
at the remaining coordinates. The resulting coefficients \(\lambda_i\) are algebraic and integral
at \(\ell\). For the original projected tests,
\[
 \begin{gathered}
 \Lambda=\sum_i\lambda_iD_i,\qquad
 \Lambda v_j=\left(\sum_i\lambda_i d_{ij}\right)v_j,\\
 v_\ell\!\left(\sum_i\lambda_i d_{ij}\right)
     =\min_i v_\ell(d_{ij})\le v_\ell(d_{jj}).
 \end{gathered}
\]
Each summand preserves the required integrality. This is the simultaneous clearing of
\cite[Section~42.1.3, one operator on the full projected lift space]{Dirichlet}.
Only the determinant is computed on a characteristic-zero basis.
Integrality concerns the original lattice and remains unchanged by
the unramified extension.
With \(\mathrm{sel},\mathrm{ram}\le e_\ell\), a common per-rank
allowance is therefore
\[
 \beta_\ell=4fF_\ell+(1+2t)e_\ell+t\,v_\ell(X_{\rm odd}X_2)
                  +(8ft+3+C_{\rm tr})v .
\]
In fact
\[
 \sum_\ell F_\ell\log\ell
 =10^6\frac{m}{k}
   \left(b\log M_{\rm lev}+\log( (2b)! )
                +O(r^{48}\log b)\right)
 =O((m/k)bB).
\]
All other weighted sums are polynomial in \(x\), because
\(\log c,\log(X_{\rm odd}X_2),\log h_1=x^{O(1)}\).
Their ratio to \(J_*\) tends to zero. More explicitly,
the local contribution in the weighted sum satisfies
\[
 \frac{4f\sum_\ell F_\ell\log\ell}{J_*}
           \ll \frac{fm bB/k}{fxbB^3/(mk)}
           =\frac{m^2}{xB^2}.
\]
The bounds on the old stabilizer, cocycle lengths and
rank-one class count depend on the original auxiliary field and its
levels. They incur no term in the auxiliary raising depth.
This establishes the stated arithmetic bound at the
selected \(d\) using the single twist of the measured
deep comparison.

\part{Measured periods and the lower covolume bound}\label{part:lower}
\section{The lower determinant and shallow Gram identities}
\label{sec:cm-lower-determinant}

\sectionopening{We derive the determinant height for Section~\ref{sec:mixed-gram}. Section~\ref{sec:cm-deep-exchange} supplies the complementary estimate for completing the basis.}

Use the finite charts of Proposition~\ref{prop:cm-seesaw}.
Proposition~\ref{prop:dyadic-pair-haar} transports the coefficient tests
to the Bessel family. Put
\[
 V=p_{\rm good}T_{\rm full},\qquad
 \Theta_\xi=L_\xi|_V,\qquad k=k_X .
\]
The lift \(L_\xi\) is that of Proposition~\ref{prop:cm-seesaw}. Write
\[
 d_{\rm dir}=\sum_\tau\bigl(J(\kappa_\tau)-S(\kappa_\tau,\tau)\bigr),
 \qquad A=mk\,d_{\rm dir},\qquad
 P_\ell=\sum_\tau \nu_\ell\sum_{\substack{e\in I_\ell\\e\ge1}}
                     (\kappa_\tau/\ell^e-\kappa_{s_e\tau})_+ .
\]
Set \(P_\ell=0\) at split primes. The local weight contributions
in the upper comparison satisfy
\[
 2\sum_\ell P_\ell\log\ell=\sum_\tau S(\kappa_\tau,\tau).
\]
Use the normalized exchange and real projection of Section~\ref{sec:inputs}.
The shallow Gram uses the stable trace identity. The deep path uses
the primitive-kernel bounds, the two seesaw identities and the real smoothing
identity on the reindexed groups. Each comparison uses the original
levels and measures, with one \(\xi_\iota\) in both coefficient embeddings.
For the first-column true square the rank difference and quotient
character are
\[
 2(t-1),\qquad (\upsilon_1^{-\Delta}\chi_M)^{n+1}.
\]

\subsection{The terminal measures of the deep paths}\label{sec:deep-path-measures}

\sectionopening{In this subsection, we distinguish the principal dual tests from the class Gram pairing used in Section~\ref{sec:mixed-gram}.}

Let \(I_{i,j}\) be the index at the \(j\)-th last-path node counted from
the outer node, with \(i=0,1\) for the false and true grids. Let \(I_\xi\)
be the false terminal dual-test index. With \(n_m=r+mt\), split
reduction gives
\[
 I_{0,0}=|\mathrm{GL}_{n_m}(\mathcal O_E/(\mathfrak bQ(\xi)))|,
 \qquad
 I_\xi=|\mathrm{GL}_{n_m}(\mathcal O_E/(\pi_MQ(\xi)))|,
 \qquad
 \frac{I_\xi}{I_{0,0}}
   =\left(\frac{\N\pi_M}{\N\mathfrak b}\right)^{n_m^2}.
\]
All other \(I_{i,j}\) are the general linear group orders over
\(R_b=\mathcal O_E/\mathfrak b\) in their respective ranks. At the
\(Q(\xi)\)-places these compacts are full. Reduction is surjective on
the chosen half, with inverse adjunction on its mate
\cite[Section~43.5, \textup{(TP12)--(TP13)}]{Dirichlet}.

Let \(B_{\rm grid}\) be the integral branching pairing, and
\(\ell_-,\ell_+\) the highest-vector functionals of the two terminal
Weyl types. At \(g\) in the larger real terminal group,
\[
 \int_{K_\infty^-}
 \ell_-(\rho_-(a^{-1})v_-)
 \ell_+(\rho_+(g^{-1}(a^{-1}\oplus1))v_+)\,da
 =\beta(g)v_-^{\mathsf t}B_{\rm grid}v_+ .
\]
Translating both vectors by \(k\in K_\infty^-\) replaces \(a\) by
\(k^{-1}a\). The terminal parameters interlace, so the restriction to
the smaller compact has multiplicity one and the scalar \(\beta(g)\)
depends only on the real data and \(g\)
\cite[Section~43.5, branching calculation preceding \textup{(TP13)}]{Dirichlet}.

Write \(\Xi_\xi(y',\eta)\) for the paired finite array. With
\(J=J_{0,m}\) and \(\operatorname{vol}(J)=I_{0,m}^{-1}\), translation by
\(k\in J\) sends the arguments \(h,\operatorname{diag}(h,u_\xi^m)\)
in \cite[Section~43.5, derivation of \textup{(TP13)}]{Dirichlet} to
\[
 hk,\qquad \operatorname{diag}(h,u_\xi^m)\operatorname{diag}(k,1).
\]
The second action lies in the true terminal compact and preserves
the line point. At internal vertices the right rotations reindex
the original residue arrays and the inverse determinant factors
cancel. Thus the contracted integrand \(G\) is \(J\)-invariant.
To integrate individual summands, refine to any common stabilizing
level \(J'\subseteq J\). The freeness at the old principal level
gives \([J:J']\) classes over each class at \(J\). In the original
finite measure,
\[
 \operatorname{vol}(J')\!
   \sum_{h'\in\mathcal C(J')}G(h')
      = I_{0,m}^{-1}\!\sum_{h\in\mathcal C(J)}G(h).
\]
This counts the linked variable once, with the fixed line
coordinate in both split charts, including above \(2\).

For an edge \(e\) from \((i,j)\), let \(\beta_e\) be its homogeneous
real coefficient conversion divided by the source Weyl dimension,
and let \(s_e\) be the algebraic vacuum factor. The analytic source
mass is \(I_{i,j}^{-1}\) and the algebraic class integral uses mass
one \cite[Section~43.5, \textup{(TP12)}]{Dirichlet}. The conversions are
\[
 \text{edge }e: \frac{\beta_e}{s_e I_{i,j}},\qquad
 b_{i,0}=1,\quad
 b_{i,j+1}=\frac{\beta_e b_{i,j}}{s_e I_{i,j+1}},\qquad
 \text{first }j\text{ edges}:\ b_{i,j}\frac{I_{i,j}}{I_{i,0}} .
\]
The last formula telescopes. Each \(I_{i,j+1}\) involves only
\(\mathfrak b\), so \(b_{i,m}\) is independent of \(\xi\). Multiplying
the two conversions by the single contracted mass gives
\begin{equation}
 \label{eq:cm-deep-all-real-base}
 \begin{split}
 {\cal P}_{\rm last}(g;\xi,y',\eta)
 &=\beta(g)b_{0,m}b_{1,m}
 \frac{I_{0,m}}{I_{0,0}}\frac{I_{1,m}}{I_{1,0}}
 \frac{\Xi_\xi(y',\eta)}{I_{0,m}}\\
 &=\left(\beta(g)b_{0,m}b_{1,m}
 \frac{I_{1,m}}{I_{1,0}}\frac{I_\xi}{I_{0,0}}\right)
 \frac{\Xi_\xi(y',\eta)}{I_\xi}.
 \end{split}
\end{equation}

For the two invariant source metrics, let \(H>0\) be the comparison
operator. For each finite scalar group \(A_w\) put
\[
 P_w=|A_w|^{-1}\sum_{a\in A_w}\rho(a),\qquad S_0=\bigcap_w\ker P_w.
\]
Since \(\rho(a)^*H\rho(a)=H\) and \(\rho(a)^*=\rho(a)^{-1}\), both
\(H\) and \(H^{1/2}\) commute with \(P_w\). Thus
\(H^{1/2}S_0=S_0\), which preserves the rank on the original cut.

\subsection{Heights of the reciprocal critical factors}\label{sec:reciprocal-critical-factors}

\sectionopening{In this subsection, we use the valuation and clearing bounds of Proposition~\ref{prop:cm-regular-family} in the determinant calculation.}

Fix a main rank-one pair \(p=(\nu,z)\) at arrow \(j\). For
\(\eta=\xi_\iota^j\) let \(u_\eta\) generate the lifted line and
\(\mathcal P_\eta\) be its orthogonal projector. In the four-block
numerator of \cite[Sections~37.2.1--37.2.2 and Proposition~37.2]{Dirichlet}
the ranks and degrees are
\[
 (12,4,4,2z-20),\qquad \kappa_\tau\le l_\tau\le\kappa_\tau+x^{42}.
\]
Proposition~\ref{prop:attained-direction} supplies the derivative coefficient for the first block at
level \((\pi_M)\). The remaining blocks use the two rank-four tests
and the untwisted degree-zero lift. Use the original reductive groups
at the old split places and the residue column and covector at the
twist places. The inclusions and Fourier tests retain these quotients
\cite[Sections~37.2.2--37.2.4]{Dirichlet}.

The degree-zero block uses its vector stabilizer with reciprocal
class stabilizer weights, even at a level exceeding the old
principal subgroup. Its period vanishes on the false lifts. The scalar averages preserve this orthogonality
and the integral lattices. The torus class character selection gives
an integral test \(a_\iota\) with
\[
 v_\iota\langle a_\iota,u_\eta\rangle
      \le v_\iota(c_0\rho_\eta)+P_\ell .
\]
Here \(\rho_\eta>0\) is the auxiliary rank-four critical ratio.
The multiplier \(c_0\ne0\) contains \(c_l\) of
Proposition~\ref{prop:attained-direction} and the fixed volume, level
and degree-zero factors. Proposition~\ref{prop:cm-upper-norm} bounds the
class counts and conjugate vacuum factors in their logarithms by
\(\exp(O_K(\log^2 x))\), uniformly in \(d\le x\). Hence
\[
 \sup_\sigma\log|\sigma(c_0)|
       \le fmb/k+\exp(O_K(\log^2 x))\le J_* .
\]
The numerator test applies at both \(\iota\) and \(\bar\iota\) with
the same \(\eta\), since \(\ell\nmid\N Q(\eta)\).

For the untwisted empty partition put
\(H=I_{\rm ref}/\|u_1\|^2\), where \(I_{\rm ref}\ne0\) is its
integral algebraic norm. In the conjugate norm formula of
\cite[Section~37.2.5]{Dirichlet}, \(\sigma\) and \(c\sigma c\) act identically on the
embeddings of \(E\), since \(c\) is central, and on the norm-one
character values, since their conjugates have modulus one. The
finite Weil multipliers cancel by the rational lattice index.
Using the Taylor coordinate multiplier of Proposition~\ref{prop:cm-upper-norm}, the
Bargmann factor for a part of size \(l\) is
\[
 l!\left(M_{\rm lev}/\Omega_E\right)^l .
\]
The logarithms of the Euler quotients for \(z\ge2\) are \(O(f)\)
by absolute convergence. The empty partition has degree factor one.
The main parts are at least \(\kappa_\tau\), and the integral
reference factors contribute \(\exp(O_K(\log^2 x))\) to the
logarithm. Therefore
\[
 H\|u_1\|^2 \text{ integral at every coefficient embedding},
 \qquad
 \sup_\sigma\log|\sigma(H)|
              \le J_*-\sum_\tau J(\kappa_\tau).
\]
This is the reference comparison with the same conjugate
Taylor coordinate multiplier and two original line normalizations.

Apply the paired numerator at \(\iota,\bar\iota\) and
write \(a'=a_{\bar\iota}\). With
\(I=\langle a_\iota,u_\eta\rangle\langle u_\eta,a'\rangle\)
we have
\[
 v_\iota(I)\le v_\iota(c_0\bar c_0)+2v_\iota(\rho_\eta)+2P_\ell,
 \qquad
 R_{p,+}(\eta)^{-1}
  =(\N Q)^{2z-1}\|u_1\|^2
                \frac{\langle\mathcal P_\eta a_\iota,\mathcal P_\eta a'\rangle}
                     {I}.
\]
The second equality is the original line norm identity.
Use \(Hc_0\bar c_0\) as the fixed multiplier and
Proposition~\ref{prop:cm-regular-family} for the projection.
The total height is bounded by
\[
 3J_*-\sum_\tau J(\kappa_\tau)
    +\sum_\ell(\beta_\ell+v_\ell(h_1)+2e_\ell+2P_\ell)\log\ell
 \le6J_*-d_{\rm dir}.
\]
Here \(2x_1\le2J_*\) uniformly, and
\(2\sum_\ell P_\ell\log\ell=\sum_\tau S(\kappa_\tau,\tau)\)
is the prime sum from the prescribed weights in the determinant
estimate \eqref{eq:cm-lower-inputs}. In the sign convention of \cite[Section~38.6]{Dirichlet}, the three exchanges
for arrow \(j\) use \(k\) main factors and at most \(10m\)
elementary signed inverse ratios. Their product \(\rho_j(\xi)\)
therefore satisfies
\begin{equation}\label{eq:cm-exchange-ratio-height}
  \operatorname{Height}\bigl((\rho_j(\xi_\iota)^{-1})_\iota\bigr)
          \le k(6J_*-d_{\rm dir})+10m x_1 .
\end{equation}

\subsection{The measured single-lift comparison}\label{sec:single-lift-comparison}

\sectionopening{In this subsection, we identify the three period exchanges and the compression used in Section~\ref{sec:shallow-gram-composition}.}

For each descent pair use \(G_\eta\) at the original old and auxiliary
moduli \cite[Sections~39.4 and 42.1]{Dirichlet}.
With the characters of Section~\ref{sec:cm-twist-characters}, the
self-dual Weil data and the chosen split coordinates, the
identities are
\[
 c'_\eta G_\eta^*u_{j,\eta}=P,\qquad |c'_\eta|^2=C_j/H_j(\eta).
\]
The three rank triples in the order (kept, large, small) are
\[
 (m,m,0),\qquad (4m,3m,m),\qquad
 (6m+2z_*,3m+2z_*,3m),\qquad z_*=(7m+k)/2
\]
Put \(c=\chi_M^j\eta\). The rank-zero quotient has mass one,
and the two characters of the first exchange are \(c^{-1}\).
Reflect this identity to the negative \(m\)-space. The second
exchange yields the rank-\(3m\) intermediate space, with
\[
 A_c(h)=c(\det h)A_1(h),\qquad
 \gamma_{12}=\gamma_{2,\eta}\overline{\gamma_{1,\eta}}\lambda_0 b_\eta .
\]
The reflection formula of \cite[Sections~39.2--39.4]{Dirichlet}
uses \(\lambda_0 b_\eta\), where
\(b_\eta=\chi_\eta(u_-\bmod R_\eta)^{-m}\).
Here \(R_\eta\) denotes the original residue ring
in the first exchange and \(\chi_\eta\) its residue
character. The factor \(b_\eta\) results from
conjugating the determinant datum after the
substitution \(X\mapsto u_-^{-1}X\).
For the conjugate-evaluation reference
\(\lambda_0=1\) by \eqref{eq:cm-opposite-seed-reference}
and tensor factorization. The independent negative
reference of the gluing calculation can also be
retained exactly.

In that reference write \(P_{-,\eta}(g^-)\) for
the negative constant class sum with residue
datum \(\chi_\eta\circ\det\), without \(b_\eta\).
Use the original determinant characters
\(c\upsilon^m,c\upsilon^m\), the fixed opposite source
point \(g^-\), and the original finite class
stabilizer reciprocals. Write \(P_{+,\eta}(g)\)
for the positive sum in the rank-zero exchange and
\(\gamma_{1,\eta}P_{+,\eta}(g)=1\) for its measured
normalization. The source-negation map
preserves these class weights and the quotient
Haar. Thus
\[
 \overline{P_{+,\eta}(g)}
       =\lambda_0 b_\eta P_{-,\eta}(g^-),
 \qquad
 \overline{\gamma_{1,\eta}}\lambda_0 b_\eta
                         P_{-,\eta}(g^-)=1.
\]
The untwisted reference \(\eta=1\) still has
the original old level and character. In particular
\(P_{-,1}(g^-)\ne0\), and for any one retained
point at that reference,
\begin{equation}
 \label{eq:cm-gluing-phase-reference}
 \lambda_0=
   \bigl(\overline{\gamma_{1,1}}\,b_1P_{-,1}(g_*^-)\bigr)^{-1},
 \qquad
 \lambda_0 b_\eta P_{-,\eta}(g^-)=
   \frac{b_\eta P_{-,\eta}(g^-)}
        {\overline{\gamma_{1,1}}\,b_1P_{-,1}(g_*^-)} .
\end{equation}
Here \(g_*^-\) is the chosen old reference point.
The denominator is independent of the current
point \(g^-\).

\paragraph{Evaluation at the original untwisted reference.}
Set \(e=m/2\), \(c_1=\chi_M^j\) and
\(\nu_1=c_1\upsilon^e\), with \(\upsilon\) on
the norm-one group as in the first exchange.
Let \(S_{\rm old}\) be the chosen split support
of \(\pi_M\), and put \(Q_{\rm old}=\prod_{w\in S_{\rm old}}q_w\).
The finite test at \(\eta=1\) is on
\(R_1=\mathcal O_E/(\pi_M^2)\). Its determinant
character is the old tame character, inflated to
this ring. In particular
\[
 b_1=\prod_{w\in S_{\rm old}}
                    \chi_{M,w}(\operatorname{red}_w u_{-,w})^{-jm}.
\]
When the original norm-minus-one chart has chosen
component \(1\) at these places this factor is one.
In the original class measures the first exchange has
\[
 |\gamma_{1,1}|^2=\frac{C_{1,j}}{\mathcal L_1},
 \qquad
 \mathcal L_1=Q_{\rm old}^{e^2}
      \prod_{a=1}^{e}|L^{S_{\rm old}}(a,\nu_1^{\rm bc})|^2 .
\]
Here \(C_{1,j}>0\) is the fixed real and vacuum factor
of the rank-zero comparison of \cite[Section~39.3]{Dirichlet}.
The rank-zero quotient has mass one. The base-change
character has conductor exponent one at each member
of every chosen pair. In the one-plane calculation a
chosen half contributes one Gauss integral of modulus
\(q_w^{-1/2}\) and the paired Fourier shell contributes
\(q_w^a\) at the \(a\)-th critical integer. The squared
powers \(2a-1\) for \(1\le a\le e\) sum to \(e^2\).
Inflation to \(\pi_M^2\) leaves these powers unchanged.
The full-compact class sum retains its original mass.

With \(\omega_{1,j}=\gamma_{1,1}/|\gamma_{1,1}|\),
equation~\eqref{eq:cm-gluing-phase-reference} gives
the value at every retained point:
\begin{equation}
 \label{eq:cm-untwisted-negative-value}
 \lambda_0 b_1P_{-,1}(g^-)
      =\overline{P_{+,1}(g)}
      =\omega_{1,j}\sqrt{\mathcal L_1/C_{1,j}},
 \qquad |P_{-,1}|^2=\mathcal L_1/C_{1,j}.
\end{equation}
In the conjugate-evaluation reference this evaluates
\(P_{-,1}^{\rm conj}=b_1^{-1}\omega_{1,j}
\sqrt{\mathcal L_1/C_{1,j}}\), and \(\lambda_0=1\).
Both \(b_1\) and \(\omega_{1,j}\) retain their original
complex values. For a separately chosen negative reference, the product on the
left of
\eqref{eq:cm-untwisted-negative-value} is fixed.

Indeed, if the rank-\(m^2\) negative Hom functional
is multiplied by \(s\) with \(|s|=1\), inverse
multiplication of its seed vector preserves the
normalized seed section, the vacuum norms and the
class weights. Then \(P_{-,\eta}\) is multiplied by
\(s\) and \(\lambda_0\) by \(s^{-1}\). Every such
\(s\) can also be obtained by a rephasing on the
negative reference line followed by its \(m^2\)-fold
tensor product. A fixed choice of that reference gives
\(|\lambda_0|=1\) with the same phase across twists.
Equation~\eqref{eq:cm-untwisted-negative-value} evaluates the
measured product for every such choice.

\subsection{The positive first exchange}\label{sec:cm-first-exchange}

\sectionopening{We evaluate the positive reference period that enters the single-lift comparison of Section~\ref{sec:single-lift-comparison}.}
For \(\eta=1\), use the positive square pair
\((I_m,I_m)\) in the rank-zero comparison of
\cite[Section~39.3]{Dirichlet}. Both determinant characters are
\(c_1^{-1}\), and the old finite determinant test is
\(D_1=\chi_{1}^{-1}\circ\det\), extended by zero on
nonunit determinants. The real vector is the original
Gaussian with polynomial part \(1\). In the first
exchange the matching column is empty. Its kernel
has value one with the original rank-zero quotient
mass one. Thus
\(\gamma_{1,1}P_{+,1}(g)=1\) at each retained point.
The inverse in this identity is essential: the
rank-zero comparison evaluates \(P_{+,1}\) as the
large period, and \(\gamma_{1,1}\) is its reciprocal.
The weighted class sum is constant in \(g\), so use
the prescribed identity point for \(g\). The finite
representatives \(h\) of the target classes have real
component \(1\). Denote their original stabilizers by
\(\Gamma_h\).

There is a finite formula for the complex value in the
original signed-line realization. Put \(n_\square=m^2\)
and \(L_\square=\widehat{\mathcal O}_E^{\,n_\square}\).
Retain the original finite unit vacuum \(v_0\) on a
line and write \(v_\square\) for its ordered product.
Write \(A_h(X)=hX\) for the finite action on the
square Hom coordinates, and \(U_{A_h}\) for the
vacuum-normalized Weil operator before inserting
the determinant weights. The finite vector in the
class indexed by \(h\) is
\[
             c_1(\det h)^{-1} U_{A_h}D_1 .
\]
Choose an integer \(d_*>0\) such that \(D_1\) and
all the \(U_{A_h}D_1\) are fixed by the corrected
translations on \(d_*L_\square\). Such an integer
exists by smoothness and finiteness of the class
set. The integer \(d_*\) is used only for expanding
these vectors. The phase-twisted test still lives at
the original old modulus \(R_1\). The translates
\[
               T(x)v_\square,\qquad
               x\in d_*^{-1}L_\square/L_\square
\]
are an orthonormal basis of this fixed space by the
integral Heisenberg character decomposition of
Section~\ref{sec:cm-marked-signed-lines}.
Use fixed representatives in this expansion.

Define \(d_y=\langle T(y)v_\square,D_1\rangle\)
for the same representatives. In a chosen old split
Schr\"odinger chart write \(y_w=(C,B)\) with position
\(C\) and dual coordinate \(B\), using the matrix
pairing \(\operatorname{tr}(BX)\). In box coordinates
the original Weyl convention gives
\[
 d_{y,w}
  =\int_{\mathrm{GL}_m(\mathcal O_w)}
     \chi_{1,w}^{-1}(\det X)
     \one_{M_m(\mathcal O_w)}(X+C)
     \psi_w\bigl(-\operatorname{tr}(B(X+C/2))\bigr)\,dX .
\]
The dual variable already uses the mate. The self-dual
Haar gives \(M_m(\mathcal O_w)\) mass one. Then \(d_{y,w}=0\)
unless \(C\in M_m(\mathcal O_w)\) and \(B\in\varpi_w^{-1}
M_m(\mathcal O_w)\). The first condition follows from
the support, and the second from integration over the
\(\varpi_w M_m(\mathcal O_w)\)-cosets, because the old
character is inflated from the residue field \(k_w\).
In those ranges put \(Z=\operatorname{red}_w(\varpi_w B)\)
and \(\Psi_w(t)=\psi_w(-\varpi_w^{-1}\widetilde t)\).
The exact coefficient is
\begin{equation}\label{eq:cm-positive-marked-gauss}
 d_{y,w}=q_w^{-m^2}\psi_w(-\operatorname{tr}(BC)/2)
       \sum_{X\in\mathrm{GL}_m(k_w)}
            \chi_{1,w}^{-1}(\det X)\Psi_w(\operatorname{tr}(ZX)).
\end{equation}

For a nontrivial \(\chi_{1,w}\) the sum vanishes for
singular \(Z\). Indeed one can choose \(u\) with \(Zu=Z\)
by scaling a line in \(\ker Z\), with
\(\chi_{1,w}(\det u)\ne1\), and substitute \(uX\).
For invertible \(Z\), substitution of \(ZX\) gives
the sum as
\[
 \chi_{1,w}(\det Z)\,q_w^{m(m-1)/2}
      \left(\sum_{t\in k_w^\times}
                    \chi_{1,w}^{-1}(t)\Psi_w(t)\right)^m .
\]
To check the power of \(q_w\), for \(Z=1\) average
the sum under left multiplication by all upper unitriangular
matrices. The trace phase forces the entries of \(X\)
strictly below the diagonal to be zero, after which the
strictly upper entries give \(q_w^{m(m-1)/2}\).
In particular at a nontrivial old character
\(|d_{y,w}|=q_w^{-m^2/2}\) on this invertible-frequency
support. There are \(|\mathrm{GL}_m(k_w)|\) such
frequencies modulo the integral dual box, so the
sum of the squared coefficients is
\(|\mathrm{GL}_m(k_w)|/q_w^{m^2}=\|D_{1,w}\|_2^2\).
At unselected places \(D_1\) is the original unit vacuum
and its coefficient is the signed lattice overlap, including
at the dyadic pairs. For \(h\) put
\(\mathcal A_h(x)=\langle T(x)v_\square,
U_{A_h}D_1\rangle\). For example the explicit
intertwiner in Section~\ref{sec:cm-original-weil}
gives
\[
 \begin{split}
 \mathcal A_h(x)
 =\Delta_{A_h}\sum_y d_y\int_{A_hL_\square}
 &e(A_h^{-1}u)\,
   \beta_f(A_hy,u)\,\beta_f(-x,A_hy+u)\\
 &{}\cdot e(A_hy+u-x)\,du .
 \end{split}
\]
Here \(e(z)=\langle v_\square,T(z)v_\square\rangle\)
and \(\beta_f\) is the Weyl product factor, with
the original pairing linear in its second entry.
To obtain the formula, apply covariance to
\(U_{A_h}T(y)v_\square\) and use
\(U_{A_h}v_\square=\Delta_{A_h}Q_{A_h}v_\square\).
Moving \(T(x)\) out of the first argument gives the
two indicated Weyl factors. The integral is a
finite quadrature: its domain is compact and a
common sufficiently small additive subgroup makes
all its factors constant on cosets. Their masses
are taken in the same self-dual Haar.

It remains to read the common positive signed-line
reference on these translates. Take the original
trace seed \(F_b\) with section \(\mathcal S_b\)
and choose one nonzero projection
\[
   S_{y_*}=P_LT(-y_*)F_b=c_*v_0 .
\]
Use the original \(b,y_*\) when this projection
has been specified. Let \(E_{y_*}(z)\) be the evaluation
of \(T(z)S_{y_*}\) with the real unit Gaussian. Its
value is the following finite sum, with \(z\) in
one line coordinate:
\[
 E_{y_*}(z)=\frac1{|L/bL|}\sum_{u\in L/bL}
     e_0(u)\beta_f(u,-y_*)\beta_f(z,u-y_*)
                    \mathcal S_b^{[z+u-y_*]}(0).
\]
Here \(\mathcal S_b^{[v]}\) is the section of
\(T(v)F_b\). It is read by the inverse real symmetric
translation using a rational representative of
\(v\) modulo the open finite stabilizer, taken close
enough to preserve the Weyl factor. Thus its
evaluation is given by the original normalized
elliptic factors and their translation phases.
The finite average and its displacement factors are those of
Section~\ref{sec:cm-marked-signed-lines}. The condition
\(\mathcal S_b(0)=1\) is used on \(F_b\), and
the projection and the original unit vacuum are
related by the entire-section comparison
\eqref{eq:cm-vacuum-phase-comparison}.

Define the explicitly evaluated combination
\[
 \mathcal B_{+,j}=
   \sum_{[h]}\frac{c_1(\det h)^{-1}}{|\Gamma_h|}
        \sum_{x}\mathcal A_h(x)
                    \prod_{i=1}^{n_\square}E_{y_*}(x_i).
\]
All indices are over the original class set and the
finite expansion basis. By tensor factorization and
\(S_{y_*}=c_*v_0\),
\begin{equation}
 \label{eq:cm-positive-reference-value}
       P_{+,1}(g)=c_*^{-n_\square}\mathcal B_{+,j},
       \qquad
       \gamma_{1,1}=\frac{c_*^{n_\square}}{\mathcal B_{+,j}} .
\end{equation}
In particular \(\mathcal B_{+,j}\ne0\) by the measured
first exchange. The Hecke modulus of the preceding
calculation gives the check
\[
       |\mathcal B_{+,j}|^2
                      =|c_*|^{2n_\square}\mathcal L_1/C_{1,j}.
\]
Thus the unit phase is
\((c_*/|c_*|)^{n_\square}\overline{\mathcal B_{+,j}}/
 |\mathcal B_{+,j}|\). This keeps the phases of the
finite Gauss and vacuum factors before taking any
absolute values.

An independently specified positive reference can
supply \(c_*\) by one nonzero comparison value in
\eqref{eq:cm-vacuum-phase-comparison}. The normalized
elliptic theta section by itself fixes the section of \(F_b\).
The coefficient \(c_*\) compares that section with the chosen
unit vacuum \(v_0\), evaluated by \(y\mapsto\theta(T(y)v_0)\).
Its phase therefore depends on the unit reference. For example rephase the positive-line theta
functional by a unit \(s\) with its finite test
vectors held in the same charts. Its inverse image
of \(\mathcal S_b\) is multiplied by \(s^{-1}\), so
the seed section, all norms, and the class measures
stay fixed. Then \(c_*\) changes by \(s^{-1}\) and
\(\mathcal B_{+,j}\) stays the same by its section
formula. The rank-zero exchange is preserved by
\(P_{+,1}\mapsto s^{n_\square}P_{+,1}\) and
\(\gamma_{1,1}\mapsto s^{-n_\square}\gamma_{1,1}\).
This shows exactly which chosen phase is needed
to attach a separate numerical value to the
original scalar. If one fixes the reference by
the unit projection of the seed, its coefficient
is \(c_*=\|S_{y_*}\|>0\); this gives an exact
complex evaluation in that reference via
\eqref{eq:cm-positive-reference-value}. For this
evaluation the norm can also be read directly from
the projected elliptic section. For the rational
position and modulation quotients of the line,
the mean-square identity of
Section~\ref{sec:cm-rational-theta} gives
\[
 \|S_{y_*}\|^2
   =\int_{[X]\times[X^\vee]}
      |\theta(T(a,b)S_{y_*})|^2\,da\,db.
\]
Use the same projection average defining \(E_{y_*}\),
with the real displacement in the symmetric elliptic
translations as well. The quotient measures are
probability measures. Rewriting the same test in the
basis from \(uv_0\), \(|u|=1\), sends \(c_*\) to
\(u^{-1}c_*\) and \(\mathcal B_{+,j}\) to
\(u^{-n_\square}\mathcal B_{+,j}\) with \(D_1\) held
fixed. Both values in \eqref{eq:cm-positive-reference-value}
are invariant under this basis change. The original
class weights in all these computations are identical.

In the period comparison, if \(\gamma_{2,\eta}\)
is the original second-exchange scalar, the complex
ratio is
\[
 \frac{\gamma_{12,\eta}}{\gamma_{12,1}}
 =\frac{\gamma_{2,\eta}}{\gamma_{2,1}}\,
   \frac{\overline{\gamma_{1,\eta}}}
        {\overline{\gamma_{1,1}}}\,
   \frac{b_\eta}{b_1}.
\]
This follows by using the same chosen negative reference
in the two instances of \(\gamma_{12,\eta}
=\gamma_{2,\eta}\overline{\gamma_{1,\eta}}\lambda_0 b_\eta\).
For \(\eta\) replace \(D_1,c_1\) by \(D_\eta,c_\eta\)
in the expansion above, enlarging \(d_*\) for the two
tests if necessary. Write \(\mathcal B_{+,\eta,j}\)
for the resulting finite sum, with the same section
and the same stabilizer reciprocals. The positive
first-exchange ratio is
\[
 \gamma_{1,\eta}/\gamma_{1,1}
     =\mathcal B_{+,j}/\mathcal B_{+,\eta,j}.
\]
In particular both the common positive reference
factor \(c_*^{n_\square}\) and the common reflection
phase \(\lambda_0\) cancel in the period comparison.
The dyadic chart \((1,-1)\) preserves the boxes
and self-dual measure as checked in
Section~\ref{sec:cm-marked-signed-lines}.
The Bessel--Poincar\'e seesaw identity retains the dyadic
Haar conversion of Proposition~\ref{prop:dyadic-pair-haar}.

For the first graph integral, maximal rational isotropic subspaces
in the double project injectively to both definite factors. Hence
each is the graph of an isometry. Since \(3m>2m\), the target lies
in the strict convergent range. Use the ordinary compact source
projection with no primitive-point modulus.

\subsection{The third exchange and compression}\label{sec:cm-third-exchange}

\sectionopening{We apply the comparison of Sections~\ref{sec:single-lift-comparison} and~\ref{sec:cm-first-exchange} at the original level, then bound the compressed operator for Section~\ref{sec:shallow-gram-composition}.}

For the third exchange put
\[
 R=\mathcal O_E/(\pi_M^2Q(\eta)),\qquad
 R_0=\mathcal O_E/(\pi_M^2),\qquad \phi:R\longrightarrow R_0 .
\]
Let \(I\subset T\) be the \(W_j\) coordinates in the
third target and let \(J_I\) be their injection.
Use the prescribed covectors \(w=(\Lambda;\pi_M1_T)\) and
\[
 \begin{split}
 H&=\{A\in\mathrm{GL}_T(R):Ae_b=e_b\ (b\notin I),\
                          w\phi(A)=w\},\\
 B(Y)&=\sum_{D\in\mathrm{GL}_{3m}(R_0)}
            \psi(\operatorname{tr}(\Lambda\phi(Y)D)).
 \end{split}
\]
The test on invertible \(Z\) is
\(\Phi(Y,Z)=\chi(\det Z)B(Z^{-1}Y)\), with \(\chi\)
the residue determinant character. Its restriction
to \(Z\in H\) factors as
\[
 \Phi_H(Y,Z)=C_w(ZJ_I)B(Y)\prod_{b\notin I}\one_{Ze_b=e_b},
 \qquad
 C_w(\sigma)=\chi(\det(J_I^{\mathsf t}\sigma))
             \one_{w\phi(\sigma)=wJ_I}.
\]
For \(A\in H\), \(B(AY)=B(Y)\) since \(\Lambda\) is a projection
of \(w\). The identity columns reduce the determinant to the
\(I\)-block. Thus
\[
 \Phi=\sum_{AH\in\mathrm{GL}_T(R)/H}T_A\Phi_H,\qquad
 T_A\Phi_H(Y,Z)=\chi(\det A)\Phi_H(A^{-1}Y,A^{-1}Z).
\]
This class sum runs over the inverse image \(J_\Lambda\) of \(H\).
An orbit of size \(|\Gamma|/|\Gamma'|\) above a class with
stabilizer \(\Gamma\) contributes
\((|\Gamma|/|\Gamma'|)/|\Gamma|=1/|\Gamma'|\).
At a new split place an element of \(H\) has block
form \(\left(\begin{smallmatrix}D_w&0\\ E_w&1
\end{smallmatrix}\right)\); the first kernel's
factor \(\chi(\det D_w)^{-1}\) from \(C_w\) is
canceled by \(\chi(\det D_w)\) from the other
two kernels. At the old places the residue
characters on this fixer are trivial.

With \(b''=\mu_j^0\eta\upsilon^{j+\lfloor(t+k-1)/2\rfloor}\),
the three ordered tensor pairs for the kept
coordinates \(W_j,I_j^-,W^{\rm add}\) are
\[
 (\upsilon^{m-j},b''),\quad(\upsilon^j,b''),\quad(b'',b'').
\]
The fixed leading covectors of
\cite[Sections~39.4.1--39.4.2]{Dirichlet}
give \(P_\infty=\sum_\lambda L_\lambda\zeta_\lambda\) in the positive
Weyl basis. On the lower compact at each real place,
\[
 c_\tau+(\ell-c_\tau)-\ell=0,\qquad
 \mu_\tau=N/2-\ell+c_\tau,qquad
 2\ell+2\le N\le2\mu_\tau+2\ell .
\]
The three powers come from the covectors, splitting character and
vacuum, respectively. The ranks give the lower inequality and
\(c_\tau\ge0\) gives the upper one.

On the measured third period the trace translates
in \(B\) give identical integrals. The carrier
decreases rapidly, and the fixed translated
Schwartz kernels have moderate growth, so the
finite sum can be inserted before integration.
With the notation for the pointwise kernels in
\cite[Section~39.4.3]{Dirichlet}, this gives
\[
 \begin{aligned}
 \gamma_3\gamma_{12}\Upsilon_i(g)
       &=|\mathrm{GL}_{3m}(R_0)|F_i(g),
 &\Xi_{\eta,i}(g)&=c''\Upsilon_i(g),\\
 c'_\eta\Xi_{\eta,i}(g)&=c''F_i(g),
 &c'_\eta&=\frac{\gamma_3\gamma_{12}}{|\mathrm{GL}_{3m}(R_0)|}.
 \end{aligned}
\]
The final identity precedes pairing with the
arbitrary second-block tuple. In that pairing
all translations from the fixed old congruence
group give the same integral by invariance of
the good form. The divided old lattice has
\(\pi_M L_i^{-1}\) integral and the first residue
condition is \(\sigma\equiv J_I\bmod\pi_M\).
Thus the old tame determinant there is one and
the auxiliary tame determinant is retained.
The second-block point test stays at its
original level. These are the two tests of the
measured gluing adjoint, with the same original
quotient measures.

The quotient in \eqref{eq:cm-exchange-ratio-height} is
\(\rho_j(\xi)=H_j(\xi^j)/H_j(1)\).

For the peak comparison of
\cite[Sections~41.2--41.3]{Dirichlet}
use the original unimodular lattices. Since \(Md\in\mathfrak d_E\),
the Euclidean dual of \(2L/(Md)\) lies in the signed isometric image
of \(L\). The moved Hom lattice and its reduction kernel satisfy
\[
 \begin{gathered}
 \lambda_1\ge\frac{\lambda_S\lambda_T}{6Md(ft)^2t^2},
 \qquad \lambda_S\lambda_T\ge b^{-13},\\
 z\in\ker(\mathrm{red})\Longrightarrow
     (M/\pi_M^2)z\text{ belongs to the integral Hom lattice}.
 \end{gathered}
\]
The last inclusion follows from \(M\mathfrak A\subseteq\mathcal O_E\).
With \(|\pi_M|^2=M_{\rm lev}\), the real displacement satisfies
\[
 \|z_{\mathbb R}\|\ge
 \left(\frac{2\pi}{\sqrt d}\right)^{1/2}
 \frac{M_{\rm lev}}{M}\,
        \frac{\lambda_S\lambda_T}{6Md(ft)^2t^2}\ge b^6.
\]
The real reproduction, Gaussian overlap and cusp comparisons of
\cite[Sections~41.1.1, 41.4--41.5, and 42.3--42.4]{Dirichlet} use the same signatures, polynomial ranks and
finite Fourier overlap at zero.
For the cusp bound use \(Md\in\mathfrak d_E\). The peak comparison
gives injectivity of \(P\), hence of \(u_{j,\eta}\), on the good source
of dimension \(D\) by the spherical trace comparison.

Put \(U_\eta=A_{\rm aut}h_-^2G_\eta G_\eta^*\), with \(h_-\) the hook
normalization of the tuple space. The integral tuple coordinates in
\cite[Sections~33.2 and 34.1.1]{Dirichlet} express this as a sum of rank-one operators with
coefficients given by class pairings times \(A_{\rm aut}\). Each
stabilizer embeds in the product of the prescribed residue groups,
and all tuple ranks are at most \(rt\). Thus its order divides
\(A_{\rm aut}\). In the integral Weyl coordinates the point tests use the
same reductions, and Section~\ref{sec:vacuum-normal-form} gives
integrality off the twist in both coefficient embeddings.

For the prescribed rank-\(r\) lift put \(t'=t\) and \(n=r+t\).
Let \(e_W,e_V\) be its original good projections,
\(\Theta\) the full lift from its source \(W\), and
\(Z_\eta=\Theta(e_W W)\) its good image. At a split test place \(w\) outside
the descent level and its conjugate, put \(q=\N w\).
For the original spherical operators \(T_{w,a}\), with
\(T_{w,0}=1\), and the normalized rank-\(r\) Frobenius value
\(\nu_w\), with \(|\nu_w|=q^{r/2}\) as in
\cite[Section~28.1.1]{Dirichlet},
set
\[
 K_w(Y)=\sum_{a=0}^n(-Y)^a q^{\binom a2}T_{w,a},
 \qquad X_w=(\nu_wq^{t'-1})^{-1},\qquad
 F_w=\operatorname{im}e_V\cap Z_\eta^\perp
                               \cap\ker K_w(X_w).
\]
This is the space tested by the arithmetic clearing.
Let \(\Xi\in F_w\), and use the original
block descent \(D_\eta\) in
\cite[Sections~33.1--33.1.1]{Dirichlet}. In its prescribed real source type,
the normalized adjoint pairing is
\[
 \langle D_\eta\Xi,y\rangle
     =c_{\rm ad}\langle\Xi,\Theta e_Wy\rangle=0 .
\]
The local type intertwining gives \(e_V\Theta=\Theta e_W\), and
\(\Xi\in\operatorname{im}e_V\cap Z_\eta^\perp\). At an old split place
the weighted sum over the fixer \(1+u\lambda\) selects the
\(\operatorname{GL}_1\)-factor \(\chi_w\) in the \((1,r-1)\)
parabolic invariants. Since \(\chi_w^{q_2}=1\) and the squarefree
good Green parameter has no \(q_2\)-torsion degree-one root,
finite parabolic reciprocity kills the sum. The twist is trivial
on the old units; at unselected dyadic places use the transported
self-dual vacuum.

A finite ball with allowed block ratio averages to a multiple of
a translate of the weighted point. In the other case its center
\(z\) admits an integral covector
\[
 l=(\lambda,\lambda'),\qquad
 lz=0,\quad\bar\lambda\ne0,\qquad
 \bar\lambda'=0\text{ at a twist place}.
\]
The shears \(1+\iota_0(u)l\) fix the ball. At old places their
weighted sum is the vanishing \(\operatorname{GL}_1\)-projection;
at twist places it vanishes by the nontrivial tame character
\cite[Sections~33.1.1 and 33.1.4]{Dirichlet}.
The compact matrix unit and source convolution extend this
vanishing to the real Schwartz data with the same off-support
vacuum.

On the conjugate coefficient the equation is
\(K_w(X)Y=0\) with \(X=\overline{X_w}\) and
\(|X|=q^{1-n+r/2}\), in the normalization of
\cite[Section~33.1.2]{Dirichlet}.
For the successive descents to \(W\oplus\mathbb H^l\)
of rank \(r_l=r+2l\), use the original hyperbolic zero
slice.
The integral blocks \(B_f\) built from a
trace-one element and a norm-minus-one unit give
the standard vacuum on the lower slice.
At each dyadic pair use \((1,0)\) for the trace-one
element and \((1,-1)\) for the unit.
The probability mean of the zero slice vanishes
by induction, and the difference argument bounds
the remainder. At the \(F_w\) test place, of norm
\(q\), put \(k_l=n-r_l\).
The spherical Hecke transfer divides the polynomial by
\(\prod_{j<k_l}(1-q^j\alpha X)\), with
\(q^{k_l}|\alpha X|=q^{1-l}\le1\), and uses
\(X'=q^{k_l}\alpha\beta^{-1}X\).
For \(l\le d_1=r+9m+1\),
\[
 q^{r_l+1}|X'|=q^{(r_l+r+4-n)/2}\le1,\qquad
     \prod_{j<r_l}(1+q^j|X'|)-1\le e^{1/2}-1<1 .
\]
Thus the bounded descent is zero by the supremum
estimate, on the full subspace \(F_w\).

To use the block-period extraction, let \(S\) be the
selected old and twist halves and \(T\) the complement
of \(S\cup\bar S\) at the finite places. Let \(Y\) be
a conjugated Weyl coefficient of \(\Xi\), and let
\(\gamma\) be its right translate in the divided old
chart, supported outside \(T\). The vanishing descents
also hold for \(Y(\,\cdot\,\gamma)\). This follows by
moving the translate to the Weil test in the original
pairing, which preserves the vacuum at \(T\). Real
translates of the highest vector span the Weyl type
and can likewise be moved to the real test.

Fix the source point \(g_*\) and a first-block point
\(h_1\). Use the prescribed second-block datum \(\phi_2\)
of target character \(b\). Choose a first-block datum
\(\phi_1\) of target character \(b^{-1}\) with the
original finite vacuum at \(T\), whose kernel at
\((g_*,h_1)\) is nonzero. For this choice, translate the
finite vacuum by the fixed points in a rational
Schr\"odinger polarization. Its nonempty finite support
contains a rational point \(x_0\) by additive approximation,
and its rational support lies in a fractional lattice.
Take a real smooth bump equal to one at \(x_0\) with
support isolating that lattice point, and apply the
inverse real oscillator translation. The rational theta
sum then has one nonzero term at \((g_*,h_1)\).

The input to the block extraction is the continuous
automorphic function
\[
 Y_0(h)=Y(h\gamma)\,
        \theta^{a,1}_{W,V}(\phi_1\boxtimes\phi_2;g_*,h).
\]
The two target characters multiply to one. Both factors
are fixed on the right by the integral compact at \(T\):
there \(\gamma\) is the identity and the second factor
uses the fixed vacuum. Multiplying by a split
\((\mathbb H^{d_1},V)\) kernel with character
\(\upsilon^{d_1}\) gives the \((W\oplus\mathbb H^{d_1},V)\)
descent of \(Y(\,\cdot\,\gamma)\) with source character
\(a\upsilon^{d_1}\). This uses tensor factorization of
the Weil vector and rational theta sum and preserves
the vacuum at \(T\). The descended pairing is zero
for all such split-space data by the tower argument.

For the block period use \(j_0\) and the actual
finite inverse different. With \(z\) the candidate
first block, \(J\) the target Hermitian matrix and
\(C\) the center coordinate, the center average has phase
\[
 \psi_E\bigl(j_0\operatorname{tr}((I_{d_1}-z^*Jz)C)\bigr).
\]
It retains \(z^*Jz=I_{d_1}\). The retained embeddings
form one rational Witt orbit, with stabilizer the
original second-block group \(H_2\). In the notation of
the block-period extraction of \cite[Section~33.1.3]{Dirichlet}, write
\(z(g)=g^{-1}o_1 h_1\) for the basis variable and put
\(g_0=\operatorname{diag}(h_1,1)\). Use the period
\[
 \mathcal I(h)=\int_{[H_2]}
       Y_0(\operatorname{diag}(h_1,h_2)h)\,dh_2 .
\]
Unfold the single rational orbit, and disintegrate the
quotient by its rational stabilizer into the inner
\([H_2]\) integral and the outer adelic quotient integral.
The element \(g_0\) commutes with \(H_2\), so the inner
period descends to the outer quotient by right invariance
of its measure. The vanishing of the descended form gives
\[
 \int_{H_2(\mathbb A)\backslash G(\mathbb A)}
    W(z(g))\,\psi_u(z(g))\,\mathcal I(g_0^{-1}g)\,d\dot g=0 .
\]
Here \(G\) is the target group, \(W\) is the squared real
Gaussian times the finite box indicator, and \(\psi_u\)
runs over additive characters in the tested coordinates.
The finite displacement is zero at the places whose
compact fixes the vacuum. Moving a prescribed finite translate
from the form to the Weil vector by change of variables
retains this vacuum at the other places.

For this extraction an integral orthonormal first block
splits off over the local ring. At a split pair complete
the basis on one half and take its dual on the other.
At an unramified nonsplit place the complements are
unimodular of the same rank. Integral diagonalization
and surjectivity of the unit norm identify them.

The target is definite at infinity. Together with the
integral completions this puts the support in the compact
image of the original block representative and compact group.
At the places without a varying test the period is
invariant under the integral completion. At the remaining
places representatives with equal first block differ by
its stabilizer. Thus the period descends to the compact
image separated by the additive characters. Their span
approximates \(\overline{\mathcal I}\) uniformly by
Stone--Weierstrass. Hence the integral of
\(W|\mathcal I|^2\) is zero. The weight is positive at
the prescribed basis and the quotient Haar has full support
there on the box, so continuity gives
\(\mathcal I(1)=0\).

At \(h=1\) the first theta factor on the block diagonal
is the fixed nonzero kernel at \((g_*,h_1)\). Cancel
it from \(\mathcal I(1)=0\). The complementary minors are
the negative-tableau coefficients by the real Cartan
identity of the block extraction in \cite[Section~33.1.4]{Dirichlet}.
For the remaining block use the original finite point
\(x=\operatorname{diag}(h_1,h_2)L_i\) in the divided
old chart. If \(k\equiv1\bmod\pi_M^2\) in the second
block, then
\[
 L_i^{-1}\operatorname{diag}(1,k)L_i-1
 =\pi_M^{-1}(\pi_M L_i^{-1})\operatorname{diag}(0,k-1)L_i
 \equiv0\bmod\pi_M .
\]
Here \(L_i\) and \(\pi_M L_i^{-1}\) are integral. At a
twist place \(L_i=1\), and the second block fixes the
prescribed covectors with level character one. At a dyadic
pair both compact and vacuum are transported by the
same integral completion. Hence the second-block
integral is the original class sum with its stabilizer
weights and a common nonzero compact measure.

On the gluing tuples,
\[
 \langle \eta_{i,g},G_\eta^*\Xi\rangle
   =\sum_a c_{i,a}\sum_b
       \langle V_{i,a,b}(g),\Xi(x_{i,a,b})\rangle=0 .
\]
The inner sum retains the second-block stabilizer weights. For \(z=u_{j,\eta}y\) the composition identity gives
\[
 U_\eta z=A_{\rm aut}h_-^2(c'_\eta)^{-1}G_\eta Py
       \in\bigcap_w F_w^\perp.
\]
This inclusion is on the original integral target. At the
reference twist the Weyl and class-sum estimate of \cite[Sections~42.1.2--42.1.3]{Dirichlet}
gives the logarithmic norm bound
\[
 O(fmbB)+\exp(O_K(\log^2 x))=O(fmbB^2)
\]
at each conjugate, uniformly in \(d\le x\). The first term
comes from the level factors, the second from class counts,
hooks of the negative diagram and conjugate vacuum factors.
On these tests the spherical eigenspace calculation makes the
good projection a contraction at each conjugate.

Let \(\Pi_\eta\) be the projection onto
\(\operatorname{im}u_{j,\eta}\). Put
\[
 \Delta_j(\eta)=\det(\Pi_\eta U_\eta|_{\operatorname{im}u_{j,\eta}}),
 \qquad Z_j(\eta)=\det(u_{j,\eta}^*u_{j,\eta}).
\]
Conjugate the compression by \(u_{j,\eta}\) and multiply by
\(u_{j,\eta}^*u_{j,\eta}\). The composition identity gives
\[
 Z_j(\eta)\Delta_j(\eta)=C_j'\rho_j(\xi)^D,\quad C_j'\ne0,
 \qquad
 \frac{Z_j(1)}{Z_j(\eta)}
 =\frac{\Delta_j(\eta)}{\Delta_j(1)}\rho_j(\xi)^{-D}.
\]

At \(\eta=\xi_\iota^j\) intersect the original Weyl lattice with
\(\operatorname{im}u_{j,\eta}\). This intersection is unchanged by
pullback to the auxiliary class fibre away from \(\ell\).
Each returned operator \(\Lambda_i\Pi_\eta U_\eta\) preserves the
intersection. On each simultaneous eigenspace take the least
valuation among the eigenvalues of the \(\Lambda_i\). Divide by
an eigenvalue of that valuation and choose a linear combination
avoiding the residue cancellation hyperplanes. An unramified
coefficient extension with more residue elements than eigenspaces
allows this choice. The clearing bound gives
\[
 v_\iota(\det\Lambda)\le Dr\beta_\ell,\qquad
 v_\iota(\Delta_j(\eta))\ge -v_\iota(\det\Lambda)
                                     \ge -Dr\beta_\ell .
\]
For the original class metric
\(\log|\sigma(\Delta_j(1))|\ll DfmbB^2\). Use the fixed
multiplier \(\Delta_j(1)\) and \eqref{eq:cm-exchange-ratio-height}:
\begin{equation}\label{eq:cm-single-lift-height}
 \operatorname{Height}\left(
    (Z_j(1)/Z_j(\xi_\iota^j))_\iota\right)
 \le D\{O(fmbB^2)+rJ_*+10mx_1+k(6J_*-d_{\rm dir})\}.
\end{equation}
All the positive terms in braces are \(o(faB^4/m)\).

\subsection{Composition of the shallow Gram identities}\label{sec:shallow-gram-composition}

\sectionopening{In this subsection, we combine the measured squares of Section~\ref{sec:cm-shallow-exchange} and derive the determinant height in Section~\ref{sec:mixed-gram}.}

For the chain of Proposition~\ref{prop:cm-s3-shallow-squares} put
\[
 q_\xi=\N Q(\xi),\qquad B_\xi=|R_\xi|^{r(r+t)},\qquad
 w_j=|\mathrm{GL}_{r+jt}(R_\xi)|,\qquad u_{i,s}=k_{i,s}/c_{i,s}.
\]
Let \(\epsilon'_{i,s}\) be the scalar in \textup{(GC3)}. Moving the
successive operators to their tested adjoints gives
\[
 \langle v,a_{i,n}X_{i,n}j_i y\rangle
 =\left(\prod_{s<n}\epsilon'_{i,s}\right)
       \langle d_{i,n}v,X_{i+1,n}j_{i+1}y\rangle .
\]
Here \(n=0\) is first descent adjointness, and the induction
moves the last upper arrow and applies \textup{(GC3)}.
Put \(v=X_{i,n+1}j_i x\) and multiply by \(w_n\).
Using \textup{(GC2)} in the first, conjugate-linear slot,
the shorter Gram is evaluated at \((A_i^*A_i x,y)\)
and multiplied by
\[
 \frac{w_0w_1w_n}{w_{n+1}}\prod_{s<n}\epsilon'_{i,s}\,
                                    \overline{u_{i,s}^{-1}}.
\]
The first return is self-adjoint, so its spherical operator
moves to the second argument. Iterating yields the scalar Petersson
Gram
\[
 g_\xi\frac{w_0w_1^m}{w_m B_\xi^m}
                          \langle x,R_1\cdots R_m y\rangle.
\]
The chain is injective on the nonzero base by the first returns
and \textup{(GC2)} of Section~\ref{sec:cm-first-returns}.
Its Petersson Gram is therefore positive on nonzero vectors, so
\(g_\xi\ne0\), including for \(\xi=1\). Since the iterated Gram
factor contains every \(\epsilon'_{i,s}\), each of these factors
is also nonzero. The squares \((i,s)\mapsto(i+1,i+s+2)\) each
occur once. The forward factor \(u_{i,s}^{-1}=c_{i,s}/k_{i,s}\) has modulus
ratio \(q_\xi^{t^2/2}Q_{i+1,i+s+2}(\xi)\) by
Proposition~\ref{prop:cm-shallow-exchange} and the forward
normalization of Section~\ref{sec:cm-first-returns}.
The bare reversed exchange has modulus ratio \(1\) in \textup{(SE)}.
For the weighted adjoint in \textup{(GC3)}, the two matrix reversals
and the Gauss sum with its shear factor give
\[
 \left|\frac{\epsilon'_{i,s}(\xi)}{\epsilon'_{i,s}(1)}\right|^2
      =q_\xi^{t^2}
\]
by Section~\ref{sec:cm-first-returns}. Consequently
\[
 |g_\xi/g_1|=q_\xi^{\binom m2t^2}\prod_{i<j}Q_{ij}(\xi).
\]
Taking the determinant of the positive Gram uses \(|g_\xi|\).

For a terminal level element with leading corners \(g_j\),
the residue inclusions satisfy \(g_{j+1}I_j=I_jg_j\).
Moving this simultaneous translation through arrow \(j\) gives
its diagonal-block determinant character. Thus the forward
terminal level has blocks \(r,t,\ldots,t\). Schur
orthogonality and finite level mass convert its scalar Gram
to the class Gram by \(d_Y I_{\rm par}(\xi)\). At a new
place put \(G_j=|\mathrm{GL}_{r+jt}(k_w)|\), \(q=q_w\) and
\(\delta=G_1/|\mathrm{GL}_t(k_w)|\). The parabolic has
order \(G_0|\mathrm{GL}_t(k_w)|^m q^{mrt+\binom m2t^2}\), so
\[
 \frac{G_0G_1^m}{G_m}[G_m:P_m]q^{\binom m2t^2}
                (q^{r(r+t)})^{-m}
   =q^{-mrt}(\delta/q^{r(r+t)})^m.
\]
Each \(\delta/q^{r(r+t)}\) is the single-lift factor.
The old factors cancel in the ratio. The full principal
index \(I_\xi\) is used in the dual period below.
The resulting Gram ratio is
\[
 \frac{Z_1}{Z_\xi}=
   \left(q_\xi^{-mrt}\prod_{i<j}Q_{ij}(\xi)\right)^{-D}
                         \prod_{j=1}^m\frac{Z_j(1)}{Z_j(\xi^j)},
 \qquad Z_\xi=\det(\Theta_\xi^*\Theta_\xi).
\]
The Rallis determinants agree on the shallow covectors and the
rank-\(r\) spaces \(W_j\). In fact the two good spaces have equal
dimension by the identity insertion of
Section~\ref{sec:cm-regular-family}. For each common finite
spherical truncation \(h_T\), the traces agree on every
\(h_T^{*s}\). Newton's identities give equality of the truncated
determinants. Pass to the limit in operator norm
\cite[Proposition~34.1 and Section~44.1]{Dirichlet}.

At \(\xi=1\), \(q_1=1\), \(Q_{ij}(1)=1\) and the new single-lift
and parabolic factors are one. At \(\xi=\xi_\iota\),
\(q_\xi\) is a unit at \(\iota\). The \(Q_{ij}\) each contain
\(t\) elementary ratios at the power \(\xi^{j-i}\). Thus
\eqref{eq:cm-regular-height-bounds} gives their product reciprocal
height at most \(m^2t x_1=o(b)\). Sum
\eqref{eq:cm-single-lift-height} to get
\[
 \operatorname{Height}((Z_1/Z_{\xi_\iota})_\iota)
       \le D(b+L-A),\qquad L=faB^4,
\]
This is the determinant inequality in \eqref{eq:cm-lower-inputs}.

\section{The deep exchange and terminal pairing}\label{sec:cm-deep-exchange}

\sectionopening{We construct the completing vectors and bound their norms and denominators for Section~\ref{sec:mixed-gram}.}

\subsection{The true chain and the initial completion data}\label{sec:initial-completion-data}

\sectionopening{In this subsection, we construct the completion map for the tuple of Section~\ref{sec:upper-comparison} and prepare the residue sums used in Section~\ref{sec:deep-real-projections}.}

Set
\[
 W=T_{\rm full},\qquad V_0=Y_0,\qquad
 Z_0=V_0\perp\langle1\rangle,\qquad
 \mathcal H_0=W_Z,\qquad b_0=\lfloor b\rfloor .
\]
Here \(W_Z\) is the initial space of the true path and
\(\mathcal H\) is its outer algebraic form space of level
\((\pi_M)^{b_0}\). Choose the real point \(\omega\) of
\cite[Section~42.2, \textup{(DS0)}]{Dirichlet}
before the twist. The Riesz restriction \(R_\omega:W_Z\to W\)
satisfies
\[
 \langle y,R_\omega\psi\rangle
    =\int_{[U(V_0)]}\overline{y(h)}
                  \psi((h\oplus1)(\omega,1))\,dh .
\]
The separation and cusp argument uses periodized tests
projected to \(W_Z\), with the prescribed signs and parameter
gaps. Under \(h\mapsto h\oplus1\) the principal level pulls
back exactly. For the cusp estimate take \(N_D=Md\in
\mathfrak d_{E/\Q}\) and set
\[
 \begin{gathered}
 A_{\rm sep}=r^4,\quad D_{\rm sep}=(2r+1)^2,\quad
 H_{\rm sep}=20D_{\rm sep},\quad
 \beta=M_{\rm lev}^{\lceil x\rceil/2},\quad
 B_d=\beta^{20A_{\rm sep}(f+1)},\\
 \varkappa=8fr\operatorname{rd}(E)+48r^6 f^2N_D+1,
 \qquad \lambda_0=\left(
       \frac{B_d^{-2}}{M_{\rm lev}\varkappa^2}\right)^r .
 \end{gathered}
\]
The degree bound \(f=O_K(x^{11}\log x)\), \(r\asymp x^5\),
and the uniform polynomial bounds for \(N_D\) and
\(\operatorname{rd}(E)\) give
\[
 \begin{gathered}
 A_{\rm sep}>8(r+1)^2,\quad A_{\rm sep}\ge2f(r+1)+2,\quad
 H_{\rm sep}<A_{\rm sep},\quad
 \beta\ge M_{\rm lev}\varkappa^2,\\
 \beta\ge\max\{10^{12},f,2r+1+L_{\rm sep},
                         2000(r+L_{\rm sep}+1)^6\},\\
 (r+1)^4(6w_\tau)^{2m+2}\le\beta,\qquad
 10^{30}(D_{\rm sep}\log\beta)^3
          =O(x^{33+3\delta})\le r^7,\qquad
 M_{\rm lev}^{b_0/2}\ge B_d^{3r+2},
 \end{gathered}
\]
Here \(w_\tau=\kappa_\tau+\Delta/2\) and
\(L_{\rm sep}=\lceil20b\rceil\) bounds the real parameters. The tail
and opposite-sign conditions in (DS1) of \cite[Section~42.2, \textup{(DS1)}]{Dirichlet} follow from
\[
 \log\min_\tau\kappa_\tau=(1-o(1))B,qquad \Delta=2r^8 .
\]

The finite lattices are unimodular for the specified Hermitian
pairing, and the Euclidean dual used in the radical reduction satisfies
\[
 \bigl((2/N_D)\mathcal O_E\bigr)^\vee
     =N_D\mathfrak d_{E/\Q}^{-1}\subseteq\mathcal O_E .
\]
For a first minimum \(\lambda<\lambda_0\), (CF1) of
\cite[Section~42.3, \textup{(CF1)}]{Dirichlet} gives rational radical reduction in the
\(B_d^{-2}\)-ball at principal \(M_{\rm lev}\) level.
For \(\lambda\ge\lambda_0\), adjoining the norm-one line
leaves the cutoff first minimum unchanged. For distinct last
columns \(z_1,z_2\) and the moved lattice \(\Lambda\),
\[
 (z_1-z_2)/\pi_M^{b_0}\in \Lambda,\qquad
 \|z_1-z_2\|\ge B_d^{3r+2}\lambda_0\ge B_d^2.
\]
For the stationary coefficient of
\cite[Section~42.2, \textup{(DS2)}]{Dirichlet},
put \(p(t)=\prod_i(t-\mu_i)\) and \(a(t)=\prod_j(t-\nu_j)\)
for the two signed tails. Write \([R]\) for the vector with entries
\(R(\mu_i)/\sqrt{|p'(\mu_i)a(\mu_i)|}\).
The interpolating vectors \([a/(t-\nu_j)]\) have signed square
\(-a'(\nu_j)/p(\nu_j)\). The last vector \([a]\) has norm one,
and compression on the other vectors carries multiplication by
the original tail to the prescribed smaller tail. The resulting
opposite phases give the \textup{(DS2)} lower bound
\[
 |\nu_\omega|\ge \beta^{-fH_{\rm sep}}\prod_\tau v_{1,\tau}>0 ,
\]
where \(\nu_\omega\) is the product of the local real
matrix-coefficient integrals in \textup{(DS2)} and \(v_{1,\tau}\)
is the mass of its radius-one ball at the identity. The same weights give the first norm moment
of the real reproducing idempotents in both ranks. Dilation
kills the bounded constant terms. Convolution of bounded
truncations converges in the finite-dimensional reproduced
cusp space at the fixed level, including the periodized
coefficient tests in \(W_Z\). On unfolding a tester, the rational
orbits are indexed by the last column. Each supported term
integrates over one coset of \(K_{V_0}((\pi_M)^{b_0})\) in the
finite \(h\)-variable. This gives the same finite volume for the
base term and every last-column term, so it cancels in
\textup{(D4)}. By (D4)--(D5) of
\cite[Section~42.5, \textup{(D4)}--\textup{(D5)}]{Dirichlet},
\[
 y\perp R_\omega W_Z
 \quad\Longrightarrow\quad
 \|y\|_\infty\le\tfrac12\|y\|_\infty
 \quad\Longrightarrow\quad y=0 .
\]
The finite translation \(D_Z=D_{V_0}\oplus1\) commutes with
\((\omega,1)\). Thus
\[
       R_\omega^D R(D_Z)=R(D_{V_0})R_\omega ,
\]
and the Riesz restriction is onto in both coordinate systems.

Let \(\Theta^\flat:\mathcal H\to W_Z\) be the bilinear
transpose of the true forward chain \(F\), with the source
weights of \cite[Section~43.2, \textup{(TP4)}]{Dirichlet}.
The initial true path has only \(b\)-direction edges at
\(z=1\), so their twist exponent is \((b+1)(1-z)=0\).
The added local factors are full vacua. Thus both
\(\Theta^\flat\) and \(r_0=R_\omega\Theta^\flat\) are
independent of \(\xi\). If \(z\in W_Z\) annihilates the
image of \(\Theta^\flat\), test against \(\overline{F\bar z}\in\mathcal H\). The transpose identity gives
\[
 \|F\bar z\|^2=0
  \quad\Longrightarrow\quad z=0 .
\]
The last implication uses injectivity of the measured true
chain on the conjugate type. Hence
\[
  \Theta^\flat(\mathcal H)=W_Z,qquad
  r_0(\mathcal H)=W .
\]

Use the rings
\[
 R_0(\xi)=\mathcal O_E/(\pi_M Q(\xi)),\qquad
 R_\xi=\mathcal O_E/(\mathfrak b Q(\xi)).
\]
Pull the false columns back from \(R_0(\xi)\) and the true
columns from \(R_b\) to \(R_\xi\). The true factors at
\(Q(\xi)\) have the integral vacuum. For a tuple \(S\) of
columns, let \(P_0(S)\) be the product of inclusion indicators
on the original rings. Expanding each point test into its
matrix indicators over \(R_\xi\) gives the product of the
original source group orders times
\[
 \sum_S P_0(S)\mathcal P_\omega(S;y',\eta),
\]
where \(\mathcal P_\omega\) pairs the two unweighted
transposed chains at the same real point \(\omega\).

In the sum over bases take the full false group at each
nonterminal node and the true group modulo the
kernel of reduction to \(R_b\). Set the true bottom
basis to the block sum of the basis of the false bottom space
with \(1\), retaining the unused true parameter with
\(|\operatorname{GL}_{r+1}(R_b)|\) choices.
Fix both terminal bases. The change
\(S_e^g=g_q^{-1}S_e g_p\) on \(e:p\to q\) multiplies
\(\mathcal P_\omega\) by the product \(\chi(g)\) of
the prescribed edge determinant characters. The
interior translations cancel, and the two bottom
translations cancel in the original diagonal quotient
integral because their embeddings agree and the
translations commute with \(\omega\).
The resulting array
\[
 P_1(S)=\sum_g\chi(g)P_0(S^g)
\]
has the opposite covariance. Reindexing the sum over \(S\)
divides the original source orders by the number of bases.
The true orders cancel, while each false order ratio is
the reciprocal size of a matrix reduction fibre. At a
nonzero coefficient, a unit minor over \(R_0(\xi)\) lifts
through the nilpotent reduction kernel, giving a left
inverse on the false edge over \(R_\xi\). On the old
factors of the true edges the original inclusions over
\(R_b\) have coordinate projections as left inverses,
transported by the same basis changes. This also applies
when \(Q(1)=1\).

The false source test \(v\) from \(y'\) has level
\(K_{V_0}(\pi_MQ(\xi))\) and the prescribed real type.
Put \(J=K_{V_0}(\pi_M)\) and write \(\mathrm{Av}_J\)
for its probability average. The factors supported
at \(\pi_M\) fix \(v\). The complementary factors
embed in the true deep level and fix the restriction.
Right invariance gives
\[
 \langle v,(\Theta^\flat\eta)|_\omega\rangle
   =\langle\mathrm{Av}_Jv,(\Theta^\flat\eta)|_\omega\rangle
   =\langle\mathrm{Av}_Jv,r_0\eta\rangle
   =\langle v,r_0\eta\rangle.
\]

The middle step is the Riesz identity on \(W\).
The first and last steps have no mass factor. At
\(\xi=1\) the false test is already \(J\)-fixed.

Let \(T_\xi\) denote the scalar weighted theta chain
with the same source factors as \(L_\xi\), after the fixed
real projectors in Proposition~\ref{prop:cm-seesaw}.
Use the original terminal unit highest tensor \(w_Y\)
and compact representation \(\sigma_Y\) of dimension \(d_Y\).
For a compact real point \(k\) and a finite point \(h\),
the coefficient identification and its inverse are
\begin{align}
 (T_\xi y)(k,h)
   &=\big\langle w_Y,\sigma_Y(k^{-1})(L_\xi y)(h)\big\rangle,
       \label{eq:cm-scalar-weyl-read}\\
 (L_\xi y)(h)
   &=d_Y\int_{U(Y_m)_\infty}
        \sigma_Y(k)w_Y\,(T_\xi y)(k,h)\,dk .
       \label{eq:cm-scalar-weyl-invert}
\end{align}
Here \(dk\) has mass one and the inner product is linear
in its second argument. The first equation is the terminal
highest-line realization used in \cite[Sections~18.3 and 44.1]{Dirichlet}.
The inverse follows by averaging the rank-one orthogonal
projector on \(w_Y\). Thus this is the same coefficient
conversion used by the forward Weyl lattice, also after
old translates. With \(I_{\rm par}(\xi)\) the forward
terminal parabolic index, the squared class norm is
\(d_Y I_{\rm par}(\xi)\|T_\xi y\|_{\rm Pet}^2\), for the
original class weights. The additional upper branching
divisor at \(\pi_N\) belongs to the upper restriction and
is already included in Proposition~\ref{prop:cm-seesaw}.
The initial identity of \cite[Section~43.3, \textup{(TP5)}--\textup{(TP7)}]{Dirichlet}
is consequently
\begin{equation}
 \label{eq:cm-s3-initial-deep-period}
 \begin{aligned}
 \int_{[Y_m]} y'(h)(T_\xi r_0\eta)(h)\,dh
   &= A_{\rm col}\sum_S P_1(S)\mathcal P_\omega(S;y',\eta),\\
 A_{\rm col}&=\prod_{i<m}
       \left(\frac{\N(\pi_M)}{\N\mathfrak b}\right)^{(r+it)^2}.
 \end{aligned}
\end{equation}
At two the split boxes are ordinary, and the
residue coset lifts are the identity there.
The fixed dyadic coordinate transport is kept
in every Schwartz test. The simultaneous
isometries transport the pairings and preserve the
indices by Proposition~\ref{prop:dyadic-pair-haar}.
Thus the initial array is on the same \(L_\xi\)
as the upper comparison.

For the normalized partner exchange put
\[
 n_z(a,b)=r+z+(t+z)a+(t-z)b\qquad (z=0,1).
\]
At cell \((i,j)\) take \((a,b)=(i,j)\) on the false half
and \((a,b)=(j,i)\) on the reflected true half. The
combined kept rank is \(2(n_z(a,b)+t)\), the defect is \(t\),
and the combined negative count is
\[
 \left\lfloor\frac{m-b+z}{2}\right\rfloor+
 \left\lfloor\frac{m-b+z-1}{2}\right\rfloor=m-b+z-1.
\]
The two splitting exponents add to half the
kept rank sum. The inverse quotient character
is \(\nu_{ij,\xi}=(\mu^0_{i+1}\mu^0_{j+1}\xi^{j+1})^{-1}\),
with positive weights at least \(\Delta\).
Thus \(2q_-+2\le N\le2\Delta\) for kept rank
sum \(N\) and negative count \(q_-\). The old
and new tame exponents have respective
magnitudes in \([2,2m]\) and \([1,m]\), and
their full selected split supports persist on
the deep ring. The unselected dyadic charts
use the self-dual boxes in
Proposition~\ref{prop:cm-s3-rectangular-partner}.

For the signs of all four kernels put \(h_-=n_z(a,b)\),
\(h_+=h_-+2t\), \(p=h_-+t-z\), \(q=h_-+t+z\), and
\[
 \begin{aligned}
 U_z(v)&=\mu^0_{a+1}\xi^{(a+1)z}
                    \upsilon_1^{\lfloor(v+1-z)/2\rfloor},\\
 D_z(v)&=\mu^0_{b+1}\xi^{(b+1)(1-z)}
                    \upsilon_1^{\lfloor(v+z)/2\rfloor}.
 \end{aligned}
\]
Use \(K^{a,b}(g,h)=a(\det h)b(\det g)^{-1}K^{1,1}(g,h)\).
The upper pairs and their lower counterparts are
\[
 \begin{array}{c|cc}
  i&(a_i,b_i)&(b'_i,a'_i)\\ \hline
  1&(U_z(p),U_z(h_+))&(D_z(h_-),D_z(p))\\
  2&(D_z(q),D_z(h_+))&(U_z(h_-),U_z(q)).
 \end{array}
\]
Since \(p+q=h_-+h_+=N\) and each pair has
the same parity, this gives
\[
 a_1a_2=a'_1a'_2=b_1b'_1=b_2b'_2
         =\nu_{ij,\xi}^{-1}\upsilon_1^{N/2},
 \qquad \frac{b_1}{b_2}=\frac{b'_2}{b'_1}.
\]
The last character corrects the second kept
determinant with the same sign in both products.
Moving a real matrix coefficient through the
bilinear pairing uses its inverse argument on
the other side. Thus the two intermediate
types are the actual contragredient types.

For the finite array let \(R=\mathcal O_E/(\mathfrak bQ)\).
For a split completion \(k\) with
\(\ker X=\operatorname{im}Y\), use the original
diagonal line reversal and the turn, with counting measure,
\[
 P^{\rm F}(Y,v')=\sum_v\psi(v'v)P_{\rm old}(Y,v),
 \qquad
 P_{\rm new}(X,v')=\chi(\det k)P^{\rm F}(Y,v').
\]
At the first turn the original true column is a pullback
from \(R_b\), so \(P_1\) is independent of the true
\(v_Q\) coordinate. Write \(R=R_b\times R_Q\) and
\(h_0=r+t\) for this line length. Before evaluating the
measured kernel its line sum is exactly
\begin{equation}
 P^{\rm F}(Y,v')=|R_Q|^{h_0}\one_{v'_Q=0}
    \sum_{v_b\in R_b^{h_0}}\psi_b(v'_bv_b)P_1(Y,v_b,0).
 \label{eq:cm-s3-first-new-line}
\end{equation}
At \(\xi=1\), \(|R_Q|=1\) and the full \(R_b\) line
sum uses the actual \(u_1\) point. Later arrays can
depend on their new-prime coordinates.
We set \(P_{\rm new}(X,v')=0\) for covectors without a
split completion, as in \cite[Sections~43.3--43.4, \textup{(TP5)} and \textup{(TP8)}--\textup{(TP9)}]{Dirichlet}.
We next show that \(P^{\rm F}\) in the original array
vanishes on columns without a split completion.
Replacing the completion by one whose old
columns are \(Yg\) multiplies the second factor
by \(\chi(\det g)\) and the first by its
inverse. More explicitly, let \(R\) be the full ring of the
turn and let \(N=a+b\). A column test \(\Psi\) is supported
on split injections \(Y:R^b\to R^N\), with
\(\Psi(Yg)=\chi(\det g)^{-1}\Psi(Y)\).
For any split surjection \(X:R^N\to R^a\), its kernel
is free of rank \(b\), factor by factor over the local
Artin rings. Choose its basis \(Y\) and a section
\(Z\) of \(X\); then \(k=(Y,Z)\) is invertible. The changes
\[
 (Y,Z)\longmapsto (Yg,Z+Yu),\qquad
 X\longmapsto hX,\quad k\longmapsto k\operatorname{diag}(1,h^{-1})
\]
give independence of the first choice and the covariance
\(\Phi(hX)=\chi(\det h)^{-1}\Phi(X)\) for
\(\Phi(X)=\chi(\det k)\Psi(Y)\).
Conversely, fixing \(Y\) and changing the complementary basis
gives the inverse \(\Psi(Y)=\chi(\det k)^{-1}\Phi(X)\).
Thus the companion map is a linear bijection of the full
two primitive test spaces, with a basis indexed by free
direct summands of rank \(b\). In particular the measured
identity with a fixed scalar extends from one
determinant-equivariant delta on each such summand to every
matched array. The extension uses counting sums. For a
fixed summand the choices of ordered bases on the two
sides give \(|\mathrm{GL}_b(R)|\) and \(|\mathrm{GL}_a(R)|\),
respectively, when reducing those sums to a single basis.
This is the full-ring version of the block test of
\cite[Sections~36.2.1--36.2.2]{Dirichlet}.

For retained changes of bases
\(G=\operatorname{diag}(g_1,g_2)\) and \(h\)
on the new block, take \(k'=G^{-1}k\operatorname{diag}(1,h)\).
Writing \(d_i=\det g_i\), the three factors at
the node are
\[
 \chi(\det h/(d_1d_2)),\quad
 [C_w\chi_1(d_1)\chi_2(d_2)]^{-1},\quad
 C_w\chi_2(\det h/d_1)\chi_1(\det h/d_2).
\]
Their product is one because
\(\chi=(\chi_1\chi_2)^{-1}\). The two line
variables change by inverse factors, preserving
\(\psi(v'v)\). The removed-node group acts by \(Y\mapsto Yu\), fixes
the retained edges and acts as the identity on the separate
line in the diagonal exchange. Thus \(v'\) is fixed in this
action. The old array covariance gives
\begin{equation}\label{eq:cm-deep-removed-cov}
 P^{\rm F}(Yu,v')=\chi(\det u)^{-1}P^{\rm F}(Y,v') .
\end{equation}
This is the covariance in \cite[Section~43.4, \textup{(TP8)}--\textup{(TP9)}]{Dirichlet}. The displayed
basis changes give the same covariance on the next array.
They preserve the set of covectors that admit a completion,
so the zero extension is equivariant.

\paragraph{Support of the old prime-power factors.}
Fix an old chosen half \(w\) and write
\(A_w=\mathcal O_{E,w}/\mathfrak p_w^{e_w}\), with residue
field \(k_w\). We track the edges in the \(b\)-direction on the
false half and the \(a\)-direction on the true half in the
matrix coordinates \(n_z(a,b)\). For a covector array, the
condition on such an edge is a left inverse for its restriction
to the corresponding kept summand. Use the reflected ordering and line coordinates above, as in
\cite[Sections~43.3--43.4]{Dirichlet}.

For the initial array, \(P_1(S)\ne0\) implies
\(P_0(S^g)\ne0\) for some term in its basis sum. The false
\(b\)-edges have the prescribed inclusion modulo
\(\pi_M Q(\xi)\). The initial true column also goes in the
\(b\)-direction. At the old primes its indicator prescribes the
inclusion over \(R_b\), and there are no true \(a\)-edges yet.
If \(\pi\) projects onto the inclusion coordinates, the
matrix \(C=\pi g_q^{-1}S_e g_p\) satisfies
\(C\equiv I\bmod\mathfrak p_w\) on these prescribed edges.
It is invertible over \(A_w\), with
\[
                  (g_p C^{-1}\pi g_q^{-1})S_e=I.
\]
For the false edges the same calculation holds also at the
added factors because the inclusion is specified there.
For the true column the added factors are the full vacuum.
These are the inclusions in the first-path array
\cite[Section~43.3, \textup{(TP5)}--\textup{(TP7)}]{Dirichlet}.

At an off-diagonal exchange the two retained nodes are
\((a,b+1)\) and \((a+1,b)\) in the recorded order. The old
\(b\)-edge is \(Y_1\) and the new \(b\)-edge is \(X_2\);
the old \(a\)-edge is \(Y_2\) and the new \(a\)-edge is \(X_1\).
The turn thus has a tracked old edge on the corresponding
half. At a diagonal exchange \(j\), set
\(h_-=r+2jt\), \(n_j=h_-+t\), and \(h_+=h_-+2t\).
The two old \(b\)-edges have common retained rank \(n_j\) after
separating the line in the true block. Thus the column and
covector in \textup{(TP8)}--\textup{(TP9)} have the form
\[
 Y=\binom{Y_{\rm F}}{Y_{\rm T}^0}:R^{h_-}\longrightarrow R^{n_j}\oplus R^{n_j},
 \qquad
 X=(X_{\rm F},X_{\rm T}):R^{n_j}\oplus R^{n_j}\longrightarrow R^{h_+}.
\]
The old false \(b\)-edge supplies the left inverse of \(Y_{\rm F}\).
The complementary restriction \(X_{\rm T}\) is the new true
\(a\)-edge before adjoining its Fourier line in rank \(h_++1\).
If an old left inverse is given on a map with an extra line
in its domain, use its restriction to the block inclusion
\(i\): from \(LY_{\rm old}=1\) one obtains
\[
                (\operatorname{pr} L)Y_{\rm old}i=1,
 \qquad \operatorname{pr}i=1 .
\]

If \(P^{\rm F}(Y,v')\ne0\), one summand has a left inverse
on the specified old block, hence on the full column \(Y\).
The split equality \(\ker X=\operatorname{im}Y\) reduces to
\(\ker\bar X=\operatorname{im}\bar Y\) modulo \(\mathfrak p_w\).
For a primitive \(Y_1\),
\[
 \bar X_2 u=0
 \quad\Longrightarrow\quad
 (0,u)=\bar Y v
 \quad\Longrightarrow\quad
 \bar Y_1v=0
 \quad\Longrightarrow\quad u=0 .
\]
Thus \(X_2\) has a unit maximal minor over \(A_w\).
For a primitive \(Y_2\) the same argument applies to \(X_1\).
If the new true edge at the diagonal includes the added
line coordinate \(v'\) in the target, extend the left
inverse by zero on that coordinate. Unchanged edges keep
their inverses. This proves the induction at the full old
exponents and retains the exact support after each diagonal
Fourier sum.

\paragraph{Added factors and assembly of the completion.}
The old-factor induction holds in the same order at each
added residue field. The initial false \(b\)-edges have
the prescribed inclusions there. At the first diagonal exchange the primitive false block forces the complementary
true restriction to have a left inverse, even though the
unused true \(b\)-coordinates were unrestricted there.
The extra true \(v'_Q\) can be zero, as in
\eqref{eq:cm-s3-first-new-line}: the inverse is on the
complementary block before that coordinate is adjoined.
Subsequent off-diagonal turns on the true half use these
new true \(a\)-edges. Each subsequent diagonal exchange again
uses the false \(b\)-edge. The complementary minors give the
support over the original finite quotient ring for the arrays
defined above.

At every local factor a nonzero coefficient therefore has
a unit maximal minor of \(Y_w\). Set \(A_w=k_w\) at an added
factor. For a residue basis complementary to
\(\operatorname{im}\bar Y_w\) and any lift \(Z_w\) of it,
\[
 \operatorname{rank}_{k_w}\bar Y_w=b,\qquad
 \det[\bar Y_w,\bar Z_w]\ne0
 \quad\Longrightarrow\quad [Y_w,Z_w]\in\mathrm{GL}_N(A_w).
\]
The Chinese remainder theorem assembles these completions.
\begin{equation}\label{eq:cm-deep-completion-support}
    P^{\rm F}(Y,v')\ne0
       \quad\Longrightarrow\quad
    Y\text{ is the first block of some }k\in\mathrm{GL}_N(R).
\end{equation}
Read the new covectors from this completion. They are
split surjections and obey the matching law, so the zero
extension retains every nonzero coefficient. The calculation
uses the original counting Fourier sum and class measures
at the selected \(d\) and twist. At the unselected dyadic
pairs it uses the transported self-dual vacua. The inverse
at an old split factor gives the real moment bounds below.

\subsection{Real projections in the deep exchange}\label{sec:deep-real-projections}

\sectionopening{In this subsection, we identify the cone section with the prescribed four-unitary pairing on the full tests of Section~\ref{sec:cm-shallow-primitive}.}

Use the signed oscillator and real quotient Haar of
\cite[Section~34.3.2]{Dirichlet}. At the node of
rank \(n=n_z(a,b)\) the inserted block lengths are \(t+z,t-z\).
Let \(u\) be an unlowered doubled entry and let \(n'\) be the
opposite rank. Since \(r,t\) are odd,
\[
 \epsilon_n=n'\bmod 2
 =\begin{cases}
  1,&z=0\text{ and }a+b\text{ odd},\\
  0,&\text{otherwise}.
 \end{cases}
\]
The down and up shifts at centre \(c\) give, respectively,
\[
 \begin{aligned}
 (u-\epsilon_n)-2(c+\lfloor n'/2\rfloor)+n'&=u-2c,\\
 (-u+\epsilon_n)-2(-c+\lceil n'/2\rceil)+n'&=-u+2c.
 \end{aligned}
\]
The retained entries agree in the two sets of shifted coordinates.
Inserting the missing centre changes the sign on exactly the
retained entries with negative shifted value. The new entries
lie in one compact factor, and the retained entries lie outside
that block. Reflection with the contragredient source preserves
this rule. The half-gap and the inserted widths give
\[
 \frac{\Delta-t-2}{2}>500(n+n')^3
 \qquad\bigl(n+n'=O(r^2),\ \Delta=2r^8\bigr)
\]
for all large \(x\). The self-dual real coordinates absorb the
positive factor in the displacement pairing with the original
Haar measure. At fixed \(d\), the tame twist is trivial at
infinity and leaves the shifted entries unchanged.

Let \(p_S\) be the oscillator projector onto the source line
and \(P\) the prescribed joint harmonic. The real oscillator
calculation of \cite[Section~34.3.2]{Dirichlet} gives
\[
 v_*=p_SP\ne0,qquad
 v_*\text{ in the target highest line}.
\]
It also identifies the \(p_S\)-space as an irreducible admissible
target module. These are the real compact-type inputs.

For a polynomial Fock vector \(A\), the vector \(p_S A\) is
finite under the target compact group. Let \(M_\Lambda\) be the
sum of the finitely many relevant compact isotypic spaces, and
let \(e_\Lambda\) be its compact character projector.
Irreducibility gives density of the vectors
\(\omega_T(\alpha)v_*\), \(\alpha\in C_c^\infty(U(T)_\infty)\).
Projecting this dense space onto the finite-dimensional
\(M_\Lambda\) gives
\[
 M_\Lambda
   =\{\omega_T(e_\Lambda*\alpha)v_*:
                  \alpha\in C_c^\infty(U(T)_\infty)\},
 \qquad p_S A=\omega_T(\alpha_A)v_* .
\]
The compact convolution leaves \(\alpha_A\) smooth and compactly
supported.
Source reproduction removes \(p_S\) in the evaluated lift.
Right covariance turns \(\omega_T(\alpha_A)\) into convolution of
that lift by the same \(\alpha_A\), for every finite test and
both twists.

On a Fock space of complex dimension \(D_{\rm F}\) put
\[
 p_0(v)=\pi^{-D_{\rm F}}\int |v(z)|\,dz,qquad
 p_0(\omega(g)v)\ll \|g\|^{D_{\rm F}}p_0(v).
\]
The latter estimate follows from the coherent-state formula.
Displacements preserve the coherent-state \(p_0\)-norm, and the
inverse intertwining factor is at most \(\|g\|^{D_{\rm F}}\)
for the operator norm on the real displacement space.
The source coefficient has the corresponding weighted moment
by \cite[Sections~34.3.1--34.3.2]{Dirichlet}. Hence source
projection and compact target convolution converge in the
complete norm \(\|v\|_2+p_0(v)\). The Hilbert identity therefore
also holds for the \(L^1\) representatives. For the prescribed
finite datum, shifted Gaussians bound theta evaluation at a
fixed target point by \(p_0\) times a polynomial in source
height. The projected source decays rapidly enough for Fubini.
The polynomial approximation below uses the absolute moments
of the unprojected Fock tests.

\paragraph{The prescribed lower tensor and the signed adjoint.}
Use \(W=U_1\perp U_2\) in the kept order of the covectors,
and let \(A\) and \(A'\) denote the larger and smaller intermediate
spaces. The incoming lower vector is
\[
             v_-=P'_1\boxtimes P'_2
       \quad\text{on }\operatorname{Hom}(A',W),
\]
where \(P'_i\) are the prescribed lower harmonics in the arrow
orientations of the bilinear pairing. The tensor includes their
original Fock Gaussians. This is the fixed real datum in the deep
four-unitary pairing of \cite[Section~34.3]{Dirichlet}.
The factors are chosen before the finite twist or the arrays.

To use the small mixed model on \((W,(A')^-)\), carry \(v_-\) by
the signed adjoint. At a real place let \(J_{A'}\) and \(J_W\)
be the diagonal sign matrices. In matrix coordinates the adjoint
is \(B\mapsto J_{A'}B^*J_W\). If a coordinate \(B_{ji}\) has source
and target signs \(s_i,t_j\), the adjoint coordinate is
\(s_it_j\overline{B_{ji}}\), and its oscillator sign on the opposite
space is \(-s_it_j\). Thus in signed holomorphic coordinates the
map is the transpose with coefficient \(s_it_j\) on that entry.
It is complex linear and unitary, so it sends the Gaussian and
polynomial to their signed adjoint images in the same Fock norm.
The change of sign of the Hermitian form cancels the sign of the
adjunction in the symplectic pairing.

At the finite places use the prescribed adjoint of
\cite[Section~36.1.6, return to the original small quotient]{Dirichlet}. In the self-dual charts it is the
transpose adjoint with the fixed integral unit \(c_f\) of norm
\(-1\). Such a unit is available at split places and at unramified
nonsplit places by the unit norm map. The adjoint takes the
original vacuum lattice to its dual in the paired coordinates;
the dual vacua and their masses agree also at the dyadic pairs.
On the selected factors, right determinant covariance gives
\[
             \Psi(c_f B^*)=\chi((c_f)_S)^{-h_-}\Psi(B^*).
\]
The scalar is a unit and is independent of the particular array.
Rational theta summation is carried by the rational adjoint.
The scalar of the normalized Weil intertwiner has modulus one
by the self-dual vacuum normalization of
Section~\ref{sec:cm-original-weil}. The groups \(U(A')\) and
\(U((A')^-)\) consist of the same isometries with the same quotient
measure. Thus this conversion of the small period adds only a
unit scalar \(\varepsilon_{\rm ad}\).

For \(\gamma=\nu_{ij,\xi}^{-1}\upsilon_1^{N/2}\), the character
calculation in the adjoint normalization exchanges
\((a_1,a_2)\) on \((A',W)\) with
\((a_2^{-1}\upsilon_1^N,a_1^{-1}\upsilon_1^{h_-})\)
on \((W,(A')^-)\). The ratio of the intrinsic multipliers is
\(\upsilon_1(\det h')^N/\upsilon_1(\det g)^{h_-}\);
the determinant absolute values on these unitary groups are one.
In the standard \((\gamma,\gamma)\) normalization, this gives
\[
 \gamma(\det g)\Theta_{\rm sm}(g)
    =\varepsilon_{\rm ad}\int_{[A']}
         K_{A',W}^{\gamma,\gamma}(\Psi,v_-;h',g)\,dh' .
\]
The same factor \(\gamma(\det g)\) changes the standard large
reading to \(K_{W,A}^{\gamma,1}\). Multiply both by
\(b_1(\det g)^{-1}\); since \(b_1b'_1=\gamma\), the two readings
are now \(K_{W,A}^{\gamma,b_1}\) and \(K_{A',W}^{b'_1,\gamma}\)
as prescribed.

Take the enlarged small real vector with this signed adjoint image
as its successive zero slice, tensoring with factors of value one
at zero. Use this vector in the canonical exchange of
Section~\ref{sec:cm-shallow-open-orbit} and denote by \(v_+\) the
successive large cone image on \((W,A)\). The real line integrals
defining it use the same exponents, angular weights and Haar
for the reference and twisted cases. The real seed and its successive images fix \(v_+\) before
choosing the finite arrays or the twist. The transfer of its finite
central-coefficient test uses
\(\delta_{\rm W}=j_0\mathbf a\bar{\mathbf a}\).
At two the test of a central coefficient by
\(M-M^*\) reads the two halves separately under
the perfect trace pairing. The unselected
nonsplit norm map is surjective on units.
These give the self-dual local data for
\cite[Proposition~36.1]{Dirichlet}.
The straight-point coefficient is
\eqref{eq:cm-shallow-open-coeff}, and the canonical one-plane means
are \eqref{eq:cm-shallow-two-constant-terms}. Their ranks and
positive Mellin arguments for this cell are given
in \eqref{eq:cm-deep-plane-ranks}. The primitive-coefficient reduction in
Section~\ref{sec:cm-shallow-primitive} now gives the canonical
exchange on the full kept group with these real sections. The split
dilation extends it to matched complementary bases at the original
depths over \(R\). We now pair this identity with the prescribed
outer vectors. The finite line variable is fixed throughout.

\paragraph{The four-unitary pairing.}
Write \(L_B\) for a point lift and \({}^{\mathsf t}L_B\) for its
bilinear transpose. For matched tests \((\Phi,\Psi)\), put
\[
 \begin{aligned}
 B_\lambda&=\sum_X\Phi(X)
       \left\langle f_2,{}^{\mathsf t}L_{X_2}L_{X_1}f_1
                    \right\rangle_{\rm bil},\\
 C_\lambda&=\sum_Y\Psi(Y)
       \left\langle f_2,L_{Y_2}{}^{\mathsf t}L_{Y_1}f_1
                    \right\rangle_{\rm bil}.
 \end{aligned}
\]
Here \(X=(X_1\ X_2)\), \(Y=\binom{Y_1}{Y_2}\), and the outer
vectors are in the original paired types. The bilinear pairing
uses the original measure on \([U_2]\).
To identify these sums, restrict the kept point to \(g_1\oplus g_2\)
and multiply both kernels by
\(\nu_0(\det g_2)\), where \(\nu_0=b_1/b_2=b'_2/b'_1\).
For a point indicator and a pure real tensor, rational summation
on the orthogonal direct sum is the product of the two rational
theta sums. The finite point indicator and the Fock Gaussian each
factor in these blocks. The determinant factors become
\[
 \begin{aligned}
 \frac{\gamma(\det h)}{b_1(\det g_1)b_2(\det g_2)}
    &=\prod_{i=1}^2\frac{a_i(\det h)}{b_i(\det g_i)},\\
 \frac{b'_1(\det g_1)b'_2(\det g_2)}{\gamma(\det h')}
    &=\prod_{i=1}^2\frac{b'_i(\det g_i)}{a'_i(\det h')}.
 \end{aligned}
\]
These are the original upper and lower edge kernels in the stated
bilinear orientations. Integrating against \(f_1(g_1)f_2(g_2)\)
with the original product of quotient measures consequently gives
\(C_\lambda\) on the small side for \(v_-\), and \(B_\lambda\) on
the large side for \(P_1\boxtimes P_2\).
Write \(H_\lambda(v)\) for the large paired integral at a general
real vector \(v\). The canonical exchange, including the signed
adjoint phase in its scalar \(c_{{\rm sq},ij}(\xi)\), gives
\begin{equation}\label{eq:cm-deep-cone-paired}
              H_\lambda(v_+)=c_{{\rm sq},ij}(\xi)\,C_\lambda .
\end{equation}
Absolute integration on primitive tests justifies these integrations
before summing their finite expansions.

For a product of polynomials in the two upper blocks, apply the
real source projections of the previous paragraph. The compactly supported
convolutions just constructed act on the two incoming
forms \(F_+,F_-\) on the intermediate group. The latter
are in the prescribed line and its paired contragredient
line, with the distinguished generators paired to one. For
an intermediate real translation \(v\) their original
bilinear integral satisfies
\[
 \int F_-(h)F_+(hv)\,dh
       =e_A(v)\int F_-(h)F_+(h)\,dh ,
\]
where \(e_A(v)\) is the normalized matrix coefficient of
the line. On the isotypic components the right action is
on the representation factor, and the invariant pairing
on the two dual real representation factors is fixed
up to scalar. Pairing the multiplicity factors gives the
displayed identity, including when the pairing is zero.
Now convolve \(F_+\) by \(\alpha_+\) and \(F_-\) by
\(\alpha_-\). The change \(h\mapsto hu^{-1}\) in the
term with real translations \(k,u\) gives the scalar
\[
 \int\!\!\int \alpha_+(k)\alpha_-(u)e_A(u^{-1}k)\,dk\,du .
\]
The bilinear pairing uses the two kernels without
complex conjugation. The compact supports and the
absolute bounds on the projected forms justify the
interchanges. Thus each polynomial product gives one scalar
depending only on the archimedean data
for all finite point arrays and outer vectors. By linearity, write
\(H_\lambda(P)=r(P)B_\lambda\) for the polynomial identity,
where \(\lambda\) comprises the finite array, the outer vectors,
and the twist, including the reference case.
The source projectors, matrix coefficient and smoothing
functions in \(r(P)\) depend only on the archimedean data of the square.

Let \(F_L\) be the Fej\'er kernel on the circle and
\((\mathcal R_\theta v)(z)=v(e^{i\theta}z)\). Then
\[
 P_L=\int_{-\pi}^{\pi}F_L(\theta)\mathcal R_\theta v_+
                        \frac{d\theta}{2\pi},\qquad
 p_N(v)=\pi^{-D_{\rm F}}\int |v(z)|(1+|z|)^N\,dz .
\]
Each \(P_L\) is a finite sum of homogeneous polynomials
times the Gaussian. Density of compactly supported continuous
functions and rotation invariance give continuity in \(p_N\), so
\[
 p_N(P_L-v_+)\le\int_{-\pi}^{\pi}
       F_L(\theta)p_N(\mathcal R_\theta v_+-v_+)\frac{d\theta}{2\pi}
       \longrightarrow0 .
\]
For the required continuity, write \(\rho\) for the kept height
and \(H\) for the reciprocal first minimum on the middle quotient.
At a fixed finite point test let \(L_{g,h}\) be theta evaluation.
Lattice reduction and the Weil action give a bound
\(C(\rho H)^M s_j(u)\) for the real Schr\"odinger vector \(u\).
If \(H\) is large, take a shortest isotropic vector in the moved
middle lattice and tensor it with a kept basis of lengths
\(O(\rho^a)\). The resulting rational Heisenberg translations have
real lengths \(O(\rho^a/H)\). Their probability mean annihilates
\(L_{g,h}\) on the finite test: the primitive covector on an old
split half has a right inverse, so the modulation covector of the
nonzero short vector cannot vanish. The same partition and
self-dual Haar argument as in Section~\ref{sec:cm-shallow-open-orbit}
represents the mean by real shifts \(A_h\) and permits insertion of
\((1-A_h)^M\).
For \(H\ge\rho^a\) the differentiation bound gives
\[
 |L_{g,h}(u)|
  \ll(\rho H)^M(\rho^a/H)^M s_{j'}(u)
  =\rho^{(1+a)M} s_{j'}(u).
\]
For bounded \(H\) or \(H<\rho^a\) the initial bound suffices. The
Schwartz seminorm \(s_{j'}(u)\) is bounded by a Fock moment \(p_N(v)\):
the inverse Bargmann transform of a coherent state is a normalized
translated and modulated Gaussian, whose seminorm grows at most
polynomially in its displacement. The same argument on the lower
side uses the left inverse of the column. These are the middle
quotient estimates of \cite[Section~34.3.1]{Dirichlet}
with the finite support proved in Section~\ref{sec:initial-completion-data}.
Integration over the finite-volume middle quotient and against the
rapidly decreasing prescribed outer forms gives
\[
                 |H_\lambda(v)|\le C_\lambda p_{N_\lambda}(v).
\]
Only the constants for each fixed finite test are needed.
The polynomial identity therefore yields
\[
 H_\lambda(v_+)B_{\lambda_0}-H_{\lambda_0}(v_+)B_\lambda
  =\lim_{L\to\infty}r(P_L)
       (B_\lambda B_{\lambda_0}-B_{\lambda_0}B_\lambda)=0 .
\] If some
\(B_{\lambda_0}\ne0\), this gives one multiplier
\(k_{ij}=H_{\lambda_0}(v_+)/B_{\lambda_0}\) for the whole family.
If all \(B_\lambda\) vanish, every \(H_\lambda(v_+)\) is zero and
one can take \(k_{ij}=0\). Thus on the matched primitive tests
the identification with the prescribed projected pairing is
\begin{equation}\label{eq:cm-deep-projected-exchange}
          c_{{\rm sq},ij}(\xi)\,C_\lambda=k_{ij}B_\lambda .
\end{equation}
The equality uses the real line projectors and coefficient moment
estimates stated above. Taking the limit separately at each
\(\lambda\) suffices for the common multiplier. Division by
\(c_{{\rm sq},ij}(\xi)\) also requires the nonzero anchor
normalization.

\subsection{Nonvanishing and diagonal reversal}\label{sec:cm-deep-normalization}

\sectionopening{We prove that the exchange in Section~\ref{sec:deep-real-projections} has a nonzero normalization and compute the reversal used in Section~\ref{sec:deep-terminal-composition}.}
Fix the selected \(d\), the deep square and its ordered signed spaces
\(W,A,A'\). Put \(\nu=\nu_{ij,\xi}\) and write \(\mu_\tau\) for its
positive angular weights. Set \(N=h_-+h_+\) and
\(k=N/2-q_-\), where \(q_-=q(W)=q(A)+q(A')\). The ranks and
characters of the deep square computed in
Section~\ref{sec:initial-completion-data} give
\[
 h_+-h_-=2t>0,\qquad
 N=2k+2q_-,\qquad 1\le k\le\min_\tau\mu_\tau .
\]
The old exponents \(2,\ldots,2m\) and the new exponent \(j+1\)
are nontrivial at their selected halves. The reference \(\xi=1\)
on the same \(d\) retains the nonempty old tame support. We use
the same restriction of the splitting character to the norm-one
torus, trace character and finite vacua as in
Section~\ref{sec:cm-original-weil}. The local group
is split at the selected places; all remaining nonsplit
places are unramified for \(E/E^+\). Thus the standard unimodular
models and the determinant tests meet the hypotheses of
\cite[Section~36.1.6 and Proposition~36.1]{Dirichlet}.

Let \(J\) be definite of rank \(2k\), and put \(Y=H\perp J\).
Use the reference vector \(z\) of the equal-rank normalizer on
\((Y,Y)\), with \(I_{Y,\nu_{ij,1}}(z)\ne0\). Existence is the
seed nonvanishing in \cite[Section~36.1.6]{Dirichlet}. In that
argument the smallest continued positive line argument is \(1-k\),
and \(s+\mu_\tau\ge1\) and \(1-s+\mu_\tau>0\) at the required
\(s\le0\). The omitted factors are precisely the ramified factors
of the base-change character. These are the continuation and
nonvanishing conditions used at the seed on this auxiliary field, including
the reference twist. The rank-zero test has one rational term
with finite determinant weight \(1\). Its period is the original
positive mass \(v_0=\operatorname{vol}([U(0)])\).
Use this same real seed throughout. The normalizer fixes the real
\((J,J)\) image of the positive-defect calculation as the input
of the negative-defect calculation before varying the finite twist.

The two endpoint triples, in the order \((W,V,U)\), are
\((J,J,0)\) and \((J,0,J)\), of defects \(k\) and \(-k\).
The split decomposition needed for the latter uses
\[
 u\longmapsto(u,u),\qquad u\longmapsto(-c u,(1-c)u)
                 \quad\text{in }J^-\perp J,
 \qquad c+\bar c=1
\]
in the common local integral coordinates. Indeed both images are
isotropic, their cross pairing is the original \(J\)-pairing,
and the block determinant of the change of coordinates is one.
The trace equation is soluble at all the unramified nonsplit
places and at the split pairs, including above \(2\). In the
dyadic charts of Proposition~\ref{prop:dyadic-pair-haar} the
paired boxes are self-dual and these unimodular changes of basis
preserve their measures. The rational hyperbolic decomposition
uses the diagonal in \(J^-\perp J\) and its rational isotropic
dual. Thus the local integral decompositions and the rational
theta sum are the ones required for the two plane recursions.

Put \(\gamma_J=\nu^{-1}\upsilon_1^k\). In both endpoint
calculations the \((J,J)\) finite test is the square
determinant datum \(\one_{\mathrm{GL}_{2k}(O_S)}(X)
\chi^{-1}(\det X)\) on the selected halves and the original
vacuum elsewhere. For the negative endpoint it is read via
the signed adjoint, whose fixed unit phase is included in the
scalar as in the conversion to the small quotient above.
With the real image chosen as just described, write
\(K_\nu(g,h)=K_{J,J}^{\gamma_J,\gamma_J}(g,h)\) for this
single kernel, including its real and finite data. The
positive endpoint reads its two variables as \((g,h)\),
and the negative endpoint reads them as \((h,g)\).
The additional factor \(\gamma_J(\det g)\) cancels against
the corresponding determinant factor of the zero-space
kernel. There is no compact refinement of \([J]\) in either
endpoint integral.

Write \(R_{Y,\nu}(z)=|I_{Y,\nu}(z)|^2/M_\nu(k+1)\), where the
signed critical product is that of \cite[Section~36.1]{Dirichlet},
with the Euler factors at the selected pairs omitted. In the
normalization of \cite[Section~36.1.6]{Dirichlet} the two
identities and the norm recursions now read
\begin{equation}\label{eq:cm-deep-anchor-pair}
 \begin{aligned}
 \int_{[J]}K_\nu(g,h)\,dh&=v_0c_{+,\nu},
 &D_+|c_{+,\nu}|^2&=M_\nu(k)R_{Y,\nu}(z),\\
 c_{-,\nu}\int_{[J]}K_\nu(h,g)\,dh&=v_0\zeta_0,
 &D_-|c_{-,\nu}|^2&=M_\nu(-k)R_{Y,\nu}(z).
 \end{aligned}
\end{equation}
Here \(D_\pm>0\) are fixed by the original measures and real
sections. The endpoint \(\zeta_0\) is the evaluation of the
fixed rank-zero real image, with the fixed zero-space
normalization, so no determinant character or new finite
level enters it.

The quotient \([J]\) is compact. The kernel is continuous
and bounded there by the Schwartz bounds on compact sets of
representatives. Integrating \eqref{eq:cm-deep-anchor-pair} in
\(g\), and using Fubini with the same Haar measure in both
occurrences of \([J]\), gives
\[
 v_0\operatorname{vol}([J])\,c_{-,\nu}c_{+,\nu}
 = c_{-,\nu}\int_{[J]^2}K_\nu(g,h)\,dg\,dh
 =v_0\operatorname{vol}([J])\,\zeta_0 .
\]
At the reference both scalars are nonzero by the norm recursions
and \(I_{Y,\nu_{ij,1}}(z)\ne0\). Thus \(\zeta_0\ne0\).
The same identity at the prescribed twist and
\(M_\nu(k)M_\nu(-k)=1\) give
\[
 c_{-,\nu}c_{+,\nu}=\zeta_0,\qquad
 R_{Y,\nu}(z)=\sqrt{D_+D_-}\,|\zeta_0|>0 .
\]
This uses the original quotient masses explicitly and gives
the same positive ratio for the reference and prescribed twists.

The \(q_-\) equal-rank steps from \(Y\) to \(W_0=H\perp W\)
use the fixed real line sections and the original self-dual boxes.
The resulting real image is the \(z_0\) of
\eqref{eq:cm-shallow-open-coeff}. At each such step the ratio
changes by a fixed positive factor under the one-plane recursion.
Over the finite places the final identification with \(W_0\) is
between standard unimodular models; the real signatures agree.
Landherr's theorem and the change of chosen bases transport the
rational group and the quotient Haar, as in
Section~\ref{sec:cm-shallow-plane-means}. The possible Weil phase
has modulus one. The open coefficient therefore has a nonzero
scalar, with positive invariant \(D|c|^2/M_\nu(N/2+1)\).
The \(h_-+1\) removals of \eqref{eq:cm-deep-plane-ranks}
transport that invariant to defect \(t\). The final
signed-adjoint phase in \eqref{eq:cm-deep-cone-paired} also
has modulus one. Consequently
\begin{equation}\label{eq:cm-deep-anchor-positive}
       |c_{{\rm sq},ij}(\xi)|^2=C_{ij}M_{\nu_{ij,\xi}}(t)>0,
       \qquad C_{ij}>0 .
\end{equation}
The constant is independent of the finite twist and arrays for
this fixed real cell and these measures. This is the deep
application of \cite[Proposition~36.1]{Dirichlet} to the cone
vector used in \eqref{eq:cm-deep-projected-exchange}.

By \eqref{eq:cm-deep-anchor-positive}, for each remaining
path functional \(\lambda_{\rm rem}\) and matched primitive
array, \eqref{eq:cm-deep-projected-exchange} gives
\[
 \begin{aligned}
 &\sum_Y P^{\rm F}(Y,v')\,
       \lambda_{\rm rem}(L_{Y_2}{}^{\mathsf t}L_{Y_1}f)\\
 &\qquad =
 \frac{k_{ij}}{c_{{\rm sq},ij}(\xi)}
     \sum_X P_{\rm new}(X,v')\,
       \lambda_{\rm rem}({}^{\mathsf t}L_{X_2}L_{X_1}f).
 \end{aligned}
\]
The incoming projection and the real vector it
selects use their original parameter gaps.
The determinant character of a cell is fixed
at infinity, so \(k_{ij}\) depends only on the
fixed real choices. The exchange scalar has
\[
 |c_{{\rm sq},ij}(\xi)|^2
        =C_{ij}M_{\nu_{ij,\xi}}(t),\qquad C_{ij}>0 .
\]
On the diagonal use the same identity with
the additional line coordinate \(v'\) fixed.

\paragraph{The complex diagonal line reversal.}
Let \(n_j=r+(2j+1)t\), and take \(t_\xi\) generating
\(\mathfrak bQ(\xi)\) in the finite integral ideles, with
component one off the modulus. Use
\(u_\xi=\overline{t_\xi\mathbf a}/(t_\xi\mathbf a)\)
and the actual line arguments \(u_\xi^j,u_\xi^{j+1}\).
Let \(\epsilon=(-1)^{j+1}\) and \(c_0=c_f^\epsilon\) for
the original finite norm-minus-one unit. In the reindexed
self-dual charts the coefficient in the additive character is
\[
 \psi_\xi(\operatorname{red} z)=
 \psi_{E,f}\!\left(\delta_{\rm W}(-\bar c_0)z/t_\xi\right),
 \qquad \delta_{\rm W}=j_0\mathbf a\bar{\mathbf a}.
\]
The integral box is its own annihilator before division by
\(t_\xi\); afterwards the annihilator is
\(t_\xi\widehat{\mathcal O}_E\). Thus this is the perfect
trace pairing on the full \(R\), including the old higher
powers. In the real signed Fock coordinates reversal is
\(X_{v,i,1}\mapsto-\epsilon s_i X_{v,1,i}\), where \(s_i\)
is the middle sign, and acts on the line polynomial by
\(\tau_j\). The Gaussian is preserved.

In the finite model, translation by the old column followed
by line dilation reads the indicator of \((X-v)/t_\xi\)
integral. The conjugate displacement gives
\(\psi_\xi(\operatorname{tr}(v'v))\) on the reversed box.
The rational adjoint identifies the summation spaces.
The finite coordinate scalar is
\(-c_0\mathbf a/\bar{\mathbf a}\). Conjugating the dilation
multiplies the group argument by \(u_\xi\).
These are the two line arguments above. The Weil
half-density for these \(n_j\) coordinates is \(|R|^{-n_j/2}\)
in the counting Fourier convention. This calculation uses
\cite[Section~43.4, diagonal line reversal]{Dirichlet}
with the polarized trace of Sections~\ref{sec:cm-original-weil}
and~\ref{sec:cm-rational-theta} and the line coordinates above.

For the determinant factor put
\[
 H_j(a)=\mu^0_{j+1}\upsilon_1^{\lceil a/2\rceil},
 \qquad V_j(a)=\mu^0_{j+1}\xi^{j+1}\upsilon_1^{\lfloor a/2\rfloor}.
\]
The adjacent false ranks \(r+2jt,r+2(j+1)t\) are odd.
Passing to their true ranks keeps \(H_j\) on the first
and multiplies \(V_j\) by \(\upsilon_1\) on the second.
Under the signed adjoint the line character
\(H_j(n_j)\) becomes \(H_j(n_j)^{-1}\upsilon_1^{n_j}\).
Its ratio to \(V_j(n_j)\) at the new line point is
\[
 D_j(\xi)=
 \frac{H_j(n_j)^{-1}\upsilon_1^{n_j}}{V_j(n_j)}
                      (u_\xi^{j+1})
     =\bigl((\mu^0_{j+1})^{-2}\xi^{-(j+1)}\bigr)(u_\xi^{j+1}).
\]
Write \(\varepsilon_{{\rm W},j}(\xi)\) for the original unit
scalar of the normalized rational theta transport. The complex
line scalar and the two norms are
\begin{equation}\label{eq:cm-deep-complex-line}
 \begin{aligned}
 c_{{\rm line},j}(\xi)
    &=\varepsilon_{{\rm W},j}(\xi)D_j(\xi)|R|^{-n_j/2},\\
 |c_{{\rm line},j}(\xi)|^2&=|R|^{-n_j},
 &\frac{|c_{{\rm line},j}(1)|^2}{|c_{{\rm line},j}(\xi)|^2}
      &=(\N Q(\xi))^{n_j}.
 \end{aligned}
\end{equation}
The determinant factor is evaluated as a complex number
also at the dyadic point, where \(t_\xi=1\) and
\(u_\xi=\bar{\mathbf a}/\mathbf a\).
The complex identity is the line reversal with coefficients
\(c_{{\rm line},j}(\xi)\psi_\xi(\operatorname{tr}(v'v))\)
in the original counting sum. This also follows by checking
the Weil transform on each indicator of the integral
finite quotient: the counting character matrix has Gram
\(|R|^{n_j}1\). The probability quotient integration is
kept in the theta period. Thus no factor of \(|R|^{-n_j}\)
is inserted into \(P^{\rm F}\).

For the subsequent integration the combined
primitive block kernel decays to arbitrary
order in the integrated height. This absorbs
the polynomial height bound of the fixed line
kernel. Thus the Fock moment limit is taken
on the evaluated periods with their Haar
measures.

In a diagonal exchange apply the two seesaw identities of that
comparison with the actual line points
\(u_\xi^j,u_\xi^{j+1}\) in the inner integrals.
The false up corner \((j+1,j)\) and true down
corner \((j,j+1)\) both have rank \(r+(2j+1)t\).
They have \(\lfloor(m-j)/2\rfloor\) negative
entries. Match common indices \(a\le j\) directly
and \(a\ge j+1\) to \(a+1\) on the true side.
The signs agree since \((a+1)+(j+1)\equiv a+j
\bmod2\), and the remaining positive true stem
entry balances the missing positive added entry.
This gives the reflected signed isometry.
Write \(x=(\xi,y',\eta)\) and \(s_j\) for the reindexing
from the true intermediate group to the false one.
At a fixed real point \(z\) and line polynomial \(p\), let
\(\mathcal C_{z,p}(x),\mathcal B_{z,p}(x)\) denote the old
column and new covector sums. In the two identities their
summands have the original quotient integrals
\[
 \int_{[U_{\rm true}]}
      K(g) f_+(g)f_-(s_j(g)(z,1))\,dg .
\]
The column or covector kernel \(K_p\) keeps its actual
finite line point \(u_\xi^j\) or \(u_\xi^{j+1}\)
throughout the integration. Denote a single integral
in this formula by \(\mathcal I_{z,p}(f_+,f_-)\).
Use right covariance in the real line argument,
\(K_{\omega_{\rm line}(v)p}(h)=K_p(hv)\) in the
reindexed coordinates. For real \(k\) in the true
group and real \(u\) in the false group, right
invariance of the original quotient Haar gives
\begin{equation}\label{eq:cm-diagonal-real-smoothing}
 \mathcal I_{z,p}(R(k)f_+,R(u)f_-)
  =\mathcal I_{\,s_j(k)^{-1}zu,\,
              \omega_{\rm line}(s_j(k)^{-1})p}(f_+,f_-).
\end{equation}
The substitution \(g\mapsto gk^{-1}\) leaves all finite
components fixed. In the second form it replaces \((z,1)\) by
\(s_j(k)^{-1}(z,1)(u,1)\), and in the line kernel it gives the
operator \(\omega_{\rm line}(s_j(k)^{-1})\) on \(p\).

For \(A\boxtimes p\) use the whole-edge source projection.
The finite indicator is the product of the two original
indicators. Moving the compactly supported convolution through
each seesaw identity gives averages of translated whole-edge
periods, with the line translated as in
\eqref{eq:cm-diagonal-real-smoothing}. The weights depend only
on \(A,p,z\) and the real projections. The primitive block
estimates dominate the polynomial line growth on the compact
support of the smoothing functions, justifying Fubini for each
finite tuple.

Suppose the new path at each real point has a common factor
\(\Phi(x)\), where \(x\) includes the two outer vectors and the
twist, including its reference. Every such polynomial average
lies in \(\C\Phi\). Products in the block and line variables
span the polynomials. For \(\Phi(x_0)\ne0\), membership in
\(\C\Phi\) is equivalent to
\[
 \Phi(x_0)F_v(x)-\Phi(x)F_v(x_0)=0\qquad\text{for all }x .
\]
If \(\Phi=0\), use \(F_v(x)=0\) for all \(x\).
The equations are continuous in the Fock moments for each
tuple. The Fej\'er approximation therefore gives
\[
 \mathcal B_{z,p}(x)=\beta(z,p)\Phi(x)
\]
at the exchanged vector. The scalar \(\beta(z,p)\) is common to
all tuples.
The measured square at each fixed covector and
the line Fourier law give
\[
 \mathcal C_{z,p}(x)
   =\frac{k_{jj}c_{{\rm line},j}(\xi)}{c_{{\rm sq},jj}(\xi)}
                          \mathcal B_{z,\tau p}(x)
   =k_{jj}\beta(z,\tau p)\frac{\Phi(x)}{c_{jj}(\xi)},
 \qquad c_{jj}=\frac{c_{{\rm sq},jj}}{c_{{\rm line},j}} .
\]
The real reversal \(\tau\) uses the signed line coordinates.
The seesaw identity for the old column, with the same product tests and continuous
equations, carries this proportionality to the old whole
edge at every real point. The off-diagonal paired identity
does this directly with \(c_{ij}=c_{{\rm sq},ij}\).

\subsection{Composition and terminal pairing of the deep exchange}\label{sec:deep-terminal-composition}

\sectionopening{In this subsection, we compose the exchanges on the full tests and establish the scalar and norm estimates used in Section~\ref{sec:mixed-gram}.}

In the forward order the cells to the left of the down steps,
together with the completed diagonal square, increase by one
cell per turn. A half with a down step before a right step
has an adjacent down--right pair. Otherwise both halves end
in down steps before the terminal diagonal, giving a diagonal exchange. Thus the order crosses each of the \(m^2\) cells once,
as in \cite[Section~43.5]{Dirichlet}. At each turn the arrays
are exactly those of the counting transforms and split
completions already verified.

Index the forward turns by \(s=1,\ldots,m^2\). Let
\(c_s(\xi)\) be the square scalar, divided by the line scalar
at a diagonal exchange. Put \(x=(\xi,y',\eta)\), including the
reference case, and set
\begin{align*}
 \Phi_{m^2}(x)&=\frac{\Xi_\xi(y',\eta)}{I_\xi},&
 \Phi_{s-1}(x)&=\frac{\Phi_s(x)}{c_s(\xi)},\\
 \Phi_0(x)&=\frac{\Xi_\xi(y',\eta)}
                    {I_\xi\prod_{s=1}^{m^2}c_s(\xi)} .
\end{align*}
The first identity is \eqref{eq:cm-deep-all-real-base}.
The two seesaw identities and \eqref{eq:cm-diagonal-real-smoothing}
give the backward implication at each real point, with
a scalar independent of \(x\) that may vanish.
By \eqref{eq:cm-deep-anchor-positive} and the line norm,
\(c_s(\xi)\ne0\) at every turn. Evaluate the initial
period at \(\omega\) in \eqref{eq:cm-s3-initial-deep-period}.

\begin{proposition}[Measured pairing on the original deep arrays]
\label{prop:cm-original-deep-terminal}
Use the original deep paths and real types at the selected
\(d\). Take \(\xi\) as in Proposition~\ref{prop:cm-regular-family},
with split tame support disjoint from the old level and the same
exact support for \(\xi^j\), \(1\le j\le m\). The reference twist
\(1\) retains the nonempty old tame support. For every dual
test \(y'\) at the original principal
level of \(Y_m\) and every tested \(\eta\) on the true outer
space, one has
\begin{equation}
 \label{eq:cm-measured-terminal}
 I_\xi\int_{[Y_m]} y'(h)(T_\xi r_0\eta)(h)\,dh
      = A_*\frac{\Xi_\xi(y',\eta)}{c_\xi},
 \qquad c_\xi=\prod_{s=1}^{m^2}c_s(\xi)\ne0 .
\end{equation}
The scalar \(A_*\) includes the fixed initial-column
conversion and is common to the twisted and reference cases and to all \(y',\eta\). The integrals use the
original class and quotient measures.
\end{proposition}
\begin{proof}
The hypotheses of the measured terminal period
\cite[Proposition~43.1]{Dirichlet} are checked on these
arrays by \eqref{eq:cm-deep-completion-support},
\eqref{eq:cm-deep-projected-exchange} and the line reversal above.
The backwards composition just given produces its
finite factor at \(\omega\); the conversion \(A_{\rm col}\)
in \eqref{eq:cm-s3-initial-deep-period} times the remaining
archimedean scalar at \(\omega\) is \(A_*\). The quotient
measure at the last path was counted on the shared
finite variable once, and the ratio \(I_\xi/I_{0,0}\) is
fixed by split reduction. This gives
\eqref{eq:cm-measured-terminal} with the stated principal
dual-test index.
\end{proof}

The square ratios and \eqref{eq:cm-deep-complex-line}
give the product in terms of the \(t\) critical
factors of each square. Put \(q_\xi=\N Q(\xi)\) and
\(p_{ij,h}=(\mu_{i+1}^0\mu_{j+1}^0,h)\), and write
\[
 U_{ij,h}=
 \frac{F_{p_{ij,h},Q(\xi)}(\xi^{j+1})}
      {F_{p_{ij,h},\varnothing}(1)}.
\]
Proposition~\ref{prop:cm-rb-norms} identifies the square
of the first factor of \(T_{ij}(\xi)\) with
\(q_\xi^{-1}U_{ij,1}\). For \(2\le h\le t\) the
factor itself is \(U_{ij,h}\). Consequently
\[
 \left|\frac{c_\xi}{c_1}\right|^2
   =q_\xi^{m^2t^2+mr+m^2t-m^2}
      \prod_{0\le i,j<m}
          \left(U_{ij,1}\prod_{h=2}^t U_{ij,h}^2\right).
\]
Here \(m^2t^2\) comes from the squares and \(mr+m^2t\)
from the reversed lines.
At a dyadic pair retain the determinant phase
\(\xi_v(u_\xi)^{-(j+1)^2}\) in the complex
line scalar. Its conjugate cancels it in the
squared ratio. The Fourier arrays are
unnormalized sums of unit entries. Their
original compact point and class factors are
the ones used in the backward identity and the
array bound below. The split completion and real smoothing were
proved in Section~\ref{sec:initial-completion-data} and
\eqref{eq:cm-diagonal-real-smoothing}, respectively.

For a terminal point \(x'\) and a dual value \(v\), let
\(\delta_{x'}(v)\) be the tested dual delta form at
the full principal level there. The full original dual
space at that level is the direct sum of the dual
Weyl fibres over its definite classes: old-level freeness
removes the stabilizer constraint at every class.
Thus these deltas span that space. In each fibre the
real averaging of the highest matrix coefficients is
Schur orthogonality for the primal type and its
contragredient. In particular, averaging the rank-one
unit highest-vector projector gives \(d_Y^{-1}1\).
With \(J_{\rm W}\)
its bilinear Weyl pairing matrix the identity reads
\[
 v^{\mathsf t}J_{\rm W}
      ((c_\xi/c_1)L_\xi r_0\eta)(x')
   =\beta_0\,\Xi_\xi(\delta_{x'}(v),\eta)
       \qquad(\eta\in\mathcal H).
\]
Here \(\Xi_\xi\) is the path array paired against its two
outer forms. In the full principal test the class of \(x'\)
has mass \(I_\xi^{-1}\), where \(I_\xi\) is its full
principal index, and the old level makes its stabilizer
trivial. The opposed highest coefficients for the Weyl
pairing give, by \eqref{eq:cm-scalar-weyl-read},
\[
 I_\xi\int_{[Y_m]} \delta_{x'}(v)(k,h)
           (T_\xi y)(k,h)\,d(k,h)
       =d_Y^{-1}v^{\mathsf t}J_{\rm W}(L_\xi y)(x').
\]
The period formula cancels \(I_\xi^{-1}\) and retains
\(d_Y\) in the fixed scalar \(\beta_0=d_Y A_*/c_1\).
By bilinearity the formula on the delta forms is
equivalent to the pairing on all original outer tests.
At a forward parabolic class, the refinements are a
fibre of size \(I_\xi/I_{\rm par}(\xi)\) and the
appropriate opposite level characters cancel in a
paired product. Thus the complete sum of principal
class masses in that fibre is \(I_{\rm par}(\xi)^{-1}\).
The individual delta evaluation uses \(I_\xi^{-1}\);
the forward class Gram continues to use the parabolic
index. These are the two distinct measures in the
terminal comparison.
This calculation gives the algebraic array before applying
either coefficient embedding. In a changed terminal basis
\(g\), the two algebraic values transform by \(\rho(g)\)
and its prescribed dual \(\rho^\vee(g)\), with
\[
       \rho^\vee(g)^{\mathsf t}J_{\rm W}\rho(g)=J_{\rm W}.
\]
The same evaluation therefore holds in each of the two
signed integral coordinates after applying the coefficient embedding.

For the class pairing between the two conjugate coefficient
embeddings, use representatives of the original lift level
\(K_{\rm par}\). This level still contains the
principal condition at the old odd split primes, so its
stabilizers are trivial by the trace argument of
Section~\ref{sec:covolume}. The Gram form in the covolume
comparison is the sum over these classes, as in
\cite[Sections~23 and 44.3.3, \textup{(113)}]{Dirichlet}. With the full finite compact
of Haar mass one, each free parabolic class has mass
\(I_{\rm par}(\xi)^{-1}\). The scalar highest-coefficient
pairing carries the additional factor \(d_Y^{-1}\) by
Schur orthogonality on the real compact of mass one.
Passing to the full principal level instead would multiply
the class sum by \(I_\xi/I_{\rm par}(\xi)\).

At one lift-level representative let \(a\) be the local
matrix read at \(\iota\) in the original Weyl coordinates. The
transports at the two embeddings are
\(T=\rho(a^{-1})\) and \(T^\#=\rho(a^{\mathsf t})\), by
unitarity. If \(J\) is the integral rational Weyl Gram
matrix, the exterior tensor pairing gives
\[
 (T^\#)^{\mathsf t}JT=J,\qquad
 \iota(\langle v_-,v_+\rangle_J)
   =\bigl(T^\#\iota(\overline{v_-})\bigr)^{\mathsf t}
       J\,T\iota(v_+).
\]
When \(v_-\) and \(v_+\) are integral in the local lattices at
\(\bar\iota\) and \(\iota\), respectively, the right side
is integral at \(\iota\). This applies at each free class
and hence to their sum. The trivial-twist metric is the
direct sum of the same rational matrices. This verifies the
integrality of the pairing and the rationality of the metric in
\eqref{eq:cm-mixed-gram}.

At \(\xi=1\), the nondegenerate delta pairings and
surjectivity of \(r_0\) give
\[
 \beta_0=0\quad\Longrightarrow\quad L_1r_0=0
 \quad\Longrightarrow\quad \Theta_1=0.
\]
Since \(\Theta_1=L_1|_V\) is injective and \(D>0\), this
proves \(\beta_0\ne0\).

Here are the uniform bounds on the array in this identity.
Use \(D_b=M_{\rm lev}^{b_0}\), where \(b_0=b\) since \(b\) is
an integer, and the modulus \(\mathfrak m=(\pi_M)^{b_0}Q\)
on the path. Put \(q_\xi=\N Q\). Then
\(q_\xi D_b\in\mathfrak m\), since \(q_\xi\in Q\) and
\(D_b=(\pi_M\bar\pi_M)^{b_0}\).
An edge of ranks \(n,n'\le2n_m\) has a homogeneous
Schur polynomial of degree \(H\le b r^4\) in its
original indicator datum. The associated partition has at most
\(2fn_m\) parts, each of size at most \(\lceil20b\rceil\).
At each coefficient embedding above a rational prime
\(\ell\nmid q_\xi\), the nonunit part of the Fourier inversion
denominator divides \(D_b^{2fnn'}\).
The Fourier shifts have denominators dividing \(q_\xi D_b\).
Apply the integral derivative bound in coordinates multiplied by
\(q_\xi D_bd\,\gamma_E\). Homogeneity in degree \(H\) costs
\((q_\xi D_b d)^H\) when passing back to \(\gamma_E\).
Since \(q_\xi\) is a unit at both readings, the common edge
multiplier is
\[
 D_{\rm der}=D_b^{2f(2n_m)^2}(D_bd)^{br^4}.
\]
This is uniform at all finite arguments by rational
unitary covariance and weak approximation. For the linked
terminal point put \(u_\xi=\overline{t_\xi\mathbf a}/
(t_\xi\mathbf a)\), where \(t_\xi\) generates the
finite ideal of \(\mathfrak m\). The two terminal points
are \(g\) and \(\operatorname{diag}(g,u_\xi^m)\).
In the finite adeles,
\[
 q_\xi D_bM u_\xi
   =\frac{q_\xi D_b}{t_\xi}\,
      \overline{t_\xi M\mathbf a}\,\mathbf a^{-1}
   \in\widehat{\mathcal O}_E .
\]
The first factor is integral by \(q_\xi D_b\in\mathfrak m\).
The other two are integral because \(t_\xi\) is integral,
\(M\mathfrak A\subseteq\mathcal O_E\), and all exponents of
\(\mathfrak A\) are nonpositive. Conjugation gives the same
bound for \(u_\xi^{-1}\). Thus \(D_bM\) clears both signs
off \(Q\).
The integral branching pairing of \cite[Sections~43.5 and 44.3.2]{Dirichlet}
has extra-line exponents \(L_\tau\) with
\(|L_\tau|\le br^4+\lceil20b\rceil\).
Thus the integer
\[
 N_{\rm path}=D_{\rm der}^{2m}
                           (D_bM)^{m\sum_\tau |L_\tau|}
\]
clears the whole array on integral outer data at every
coefficient embedding above \(\ell\nmid q_\xi\).
Indeed both paths have free internal principal-level
classes, and the Fourier array entries are sums of
unit phases. The determinant characters at the adjoining
edge variables cancel with the array character.
Since \(\log D_b=b\log M_{\rm lev}=O(bB)\) and
\(\sum_\tau|L_\tau|=O(fbr^4)\), we have
\(\log N_{\rm path}=O_K(x^{C}b^2B)\) for a fixed \(C\).
In particular it is \(o(x_1^2b^2)\), uniformly in \(d\).

At the trivial twist the Fourier coefficient absolute
sum for each indicator is one. The moved vacuum
estimate of Proposition~\ref{prop:cm-upper-norm}
and the Gaussian moment in coordinates multiplied by \(\gamma_E\)
bound the logarithm of each conjugate edge operator
by \(O(H\log(2H))+\exp(O_K(\log^2 x))\).
The conjugate branching bound is \(O(br^4\log(br^4))\)
in the logarithm, by the determinant expansion.
The residue rings have log cardinality \(fb\log M_{\rm lev}\),
and there are polynomially many matrix entries, path
nodes and turns. The number of definite classes has the
same log bound \(x^{O(1)}bB\), by the trace lattice count
and level index at \(D_b\). Thus for a fixed exponent
\(C_1\) the total bound is
\[
 |\sigma\Xi_1(\delta_{x'}(v),\eta)|
  \le \exp(x^{C_1}b^2)\|\sigma(v)\|_{\rm W}\sqrt{B_\eta},
\]
where \(B_\eta\) bounds the squared conjugate norm of
every outer value of \(\eta\). This includes the
contraction of the actual array on the two paths.

In the exterior tensor model the complementary wedge
identifies the two dual Weyl models integrally. The
Fock Gram pairing in that basis supplies an integral
matrix \(C_{\rm W}\) with
\(C_{\rm W}J_{\rm W}=H_\vee I\), where
\(\log H_\vee=O(br^4\log(br^4))\) by the dual
highest-minor polynomial. This is the dual-coordinate
identity in \cite[Section~44.3.4]{Dirichlet}.
Use the fixed scalar \(s_0=H_\vee N_{\rm path}/\beta_0\).
The pairing with the integer covectors of \(C_{\rm W}\)
then gives integrality of
\((c_\xi/c_1)L_\xi(s_0r_0\eta)\) for integral \(\eta\),
in the transported integral coordinates off \(Q\).
At the trivial twist use the norm-one dual tests in the
same identity and the dual isometry to get the squared
norm bound \(\exp(x^{O(1)}b^2)B_\eta\).

Each outer class admits integral delta generators by
the short-basis construction with \(Md\) in the different.
For a determinant exponent \(e\), use the same
construction at \(g^e\); the resulting factor in the
gauge at \(g\) is
\(\det((g^e)^{-1}Y_{g^e})\), which is integral.
The remaining polynomial part is the Weyl evaluation
vector on roots of unity, acted on by \(Y_g\).
These generators span and have
\(\log B_\eta=O((fn_m+br^4)\log x)\).
Take the images \(s_0r_0\eta\) and apply
\(|G|p_{\rm good}\). Surjectivity gives a spanning
set of \(V\). In the expansion
\(|G|p_{\rm good}=\sum_g a_g\rho(g)\), each \(a_g\) is
a sum of character values multiplied by the corresponding
dimensions. It is an algebraic integer with
\(|\sigma a_g|\le|G|\) by the sum of squared dimensions.
The terms lift by right translation using the same integral
first-block inclusions of Proposition~\ref{prop:cm-seesaw}.
At the reference twist the dual-coordinate identity gives
algebraic terminal coordinates for \(L_1(s_0r_0\eta)\):
the product \(s_0\beta_0=H_\vee N_{\rm path}\) is integral
and the array coefficients and the Weyl pairing are algebraic.
The displayed good projection lifts through \(L_1\) by the
same integral translations. Its projected terminal values
are therefore algebraic.

The matrix of \(L_1|_V\) is
algebraic since the lift of Proposition~\ref{prop:cm-seesaw}
is the class sum of the Matrices of Schur derivatives after the
algebraic coefficient identification. An invertible minor
then gives algebraic source coordinates
for each projected spanning vector.
Each translation preserves the terminal integral lattice at both
coefficient embeddings. The same scalar thus clears the
projected vectors, while the norm estimate includes only the
logarithmic contribution \(O(\log |G|)\) and the terminal
class count.
Thus \(b_{\rm short}\le2x_1^2b^2\).
The scalar \(\gamma_\iota=c_{\xi_\iota}/c_1\) clears in both
coefficient embeddings. Its squared absolute value is real
algebraic. At each \(\iota\) above \(\ell\),
Proposition~\ref{prop:cm-regular-family} gives
\[
 v_\iota(q_{\xi_\iota})=0,\qquad
 v_\iota(U_{ij,1})\le2e_\ell,\qquad
 v_\iota(U_{ij,h})\le e_\ell\quad(2\le h\le t).
\]
With common height multiplier \(1\), \eqref{eq:cm-regular-height-bounds} gives
\[
 \operatorname{Height}((\gamma_{\iota}\bar\gamma_{\iota})^{-1})
        \le2m^2t x_1\le b .
\]
With \(D-n\le4D/b^2\), this gives
\((D-n)(b_{\rm short}+j_\gamma)\le D(8x_1^2+4/b)\le Db\),
the other input of \eqref{eq:cm-lower-inputs}.

\section{Weil operators and theta normalization}\label{sec:cm-weil-normalization}

\sectionopening{We fix the signed vacua, local Weil operators and rational theta sums used in the exchanges of Sections~\ref{sec:cm-deep-exchange} and~\ref{sec:cm-shallow-exchange}.}

\subsection{Polarization and signed-line vacua}
\label{sec:cm-marked-signed-lines}

\sectionopening{In this subsection, we fix the signed finite and real vectors used in Section~\ref{sec:cm-original-weil}.}

Retain the ideal \(\mathfrak A\), the chosen CM type,
the idele \(\mathbf a\), and the elliptic normalization of
Section~\ref{sec:trace-resolutions}. We use the same data
for the two shallow orientations. Put \(h(x,y)=
\operatorname{Tr}_{E/k_0}(x\bar y)\).
The trace pairing in the positive line, with the order
of its arguments chosen for the positive polarization,
is
\[
 \mathsf E(x,y)
 =\operatorname{Tr}_{E/\Q}(j_0\bar x y)
 =\frac{1}{\pi}\operatorname{Im}\sum_{\tau\in C}
                       z_\tau(x)\overline{z_\tau(y)},
 \qquad z_\tau(x)=a_d\tau(x).
\]
Changing the sign of the Hermitian line changes the
sign of the pairing and conjugates the real holomorphic
chart. The different formula in the tower gives
\[
 \mathfrak d_{E/\Q}^{-1}
    =j_0\mathfrak d_{E/k_0}^{-1}
    =j_0\mathfrak A\overline{\mathfrak A}.
\]
The dual lattice for either sign is
\[
 \{y\in E:\mathsf E(\mathfrak A,y)\subseteq\mathbb Z\}
 =\{y\in E:j_0\overline{\mathfrak A}y
                  \subseteq\mathfrak d_{E/\Q}^{-1}\}
 =\mathfrak A .
\]
In finite coordinates \(x/\mathbf a\) the trace pairing uses the scalar
\(\delta_{\rm W}=j_0\mathbf a\bar{\mathbf a}\).
The vacuum lattice is self-dual and has mass one.

For the finite vacuum semicharacter use
\(c_{\rm tr}=(1+\sqrt{-d})/2\). On an integral
displacement the quadratic factor of
Section~\ref{sec:cm-original-weil} is
\(\psi_{E,f}(j_0c_{\rm tr}\bar x x/2)\) in the original
coordinates. For rational \(x\in\mathfrak A\),
\[
 \operatorname{Tr}_{k_0/\Q}(j_0c_{\rm tr})=-1,\qquad
 \psi_{E,f}(j_0c_{\rm tr}\bar x x/2)=(-1)^{h(x,x)}.
 \tag{SL}\label{eq:cm-signed-line-character}
\]
Indeed the global character at the rational argument
is one, and \(h(x,x)\) is an integer by the Hermitian
trace duality. In the negative line the factor is
conjugated and gives the same sign on rational periods.
This identifies the analytic period sign with the
finite one before any choice of normalization of a
section.

\paragraph{The dyadic pairs.}
At a dyadic place \(v\) of \(E^+\) use the two split
halves in the prescribed order. The scaled character
is \((s,t)\mapsto\psi_v^\circ(s-t)\), with
\(\psi_v^\circ\) of conductor \(\mathcal O_v\).
Write \(c_{\rm tr}=(c_+,c_-)\) in the two halves, with
\(c_++c_-=1\). In the Schr\"odinger chart
\[
  e_0(x,y)=\psi_v^\circ((c_+-c_-)xy/2)
           =\psi_v^\circ(xy/2)
                      \qquad (x,y\in\mathcal O_v).
\]
Here \((c_+-c_--1)xy/2=-c_-xy\in\mathcal O_v\).
For \(T(x,y)f(t)=\psi_v^\circ(y(t+x/2))f(t+x)\), put
\(f_0=\one_{\mathcal O_v}\). In self-dual Haar,
\[
 \begin{aligned}
 \langle f_0,T(x,y)f_0\rangle
   &=\int_{\mathcal O_v\cap(\mathcal O_v-x)}
                         \psi_v^\circ(y(t+x/2))\,dt\\
   &=\one_{\mathcal O_v}(x)\one_{\mathcal O_v}(y)\psi_v^\circ(xy/2),
 \qquad \widehat f_0=f_0 .
 \end{aligned}
\]
On the opposite line the conjugate character and the
norm-minus-one unit \((1,-1)\) preserve the box and its
sign. The old and new tame support is away from two.

In Proposition~\ref{prop:dyadic-compatible-strings}
the split Levi substitution on the full Hom space has
\[
 \det(X\mapsto D_TXD_S^{-1})
     =(\det D_T)^{\operatorname{rk}S}
                 (\det D_S)^{-\operatorname{rk}T}=1
\]
on each half. The Weil multiplier of
Section~\ref{sec:cm-original-weil} is therefore one. For a removed direction the integral
vacuum is paired with its dual as in
Proposition~\ref{prop:dyadic-pair-haar}. The positive
slice-density factor in that proposition belongs to
the integration on the removed coordinates. The
phase calculation here takes place before that
integration and uses the same self-dual measures.

\paragraph{The original elliptic section and the trace seed.}
Let \(\Lambda_C=\Omega_0\mathcal O_{k_0}\) and let \(t_C\)
be the chosen generator of the two-torsion over
\(\mathcal O_{k_0}/2\), as in \cite[Lemma~7.6, proof under the normalized CM translation and its period]{Dirichlet}.
Write \(2t_C\) for its period representative. In the elliptic
coordinate put \(A_C=\operatorname{area}(\Lambda_C)\)
and \(H_C(u,z)=\pi z\bar u/A_C\). The reduced theta
section \(\sigma_C\) for the divisor \([0]\) has
period sign \(+1\) on \(2\Lambda_C\) and \(-1\) on
the other period classes. This is the degree-one
theta characteristic of the odd section
\cite[Definition~1.1 and (1.2)--(1.3), p.~190]{BannaiKobayashiTsujiTheta}.
Translation by \(t_C\) in the symmetric Weyl
convention gives the section
\[
 \vartheta_C(z)=
    \frac{(T^C_{t_C}\sigma_C)(z)}
         {(T^C_{t_C}\sigma_C)(0)},\qquad
 (T^C_u f)(z)=
      e^{-H_C(u,z)-H_C(u,u)/2}f(z+u).
\]
The denominator is nonzero since the zero of
\(\sigma_C\) is at the origin and \(t_C\ne0\).
This is the exact rigidification
\(\vartheta_C(0)=1\).

Put \(\beta=(1+\sqrt{-d})/2\). Its norm is even, so
\(\beta,\bar\beta\) reduce to the two idempotents of
\(\mathcal O_{k_0}/2\). For \(l\in\Lambda_C\) the
class of \(2t_C+a l\) is nonzero modulo \(2\Lambda_C\)
for \(a=\beta,\bar\beta\). If \(\chi_{\rm odd}\) is the
period sign of \(\sigma_C\) and \(\chi_C\) that of
\(\vartheta_C\), then
\[
 \chi_C(a l)=
    \frac{\chi_{\rm odd}(2t_C+a l)}{\chi_{\rm odd}(2t_C)}=1,
 \qquad
 \chi_C(l)=(-1)^{\operatorname{Im}(\beta^2)|l|^2/A_C}
          =(-1)^{N_{k_0/\Q}(l/\Omega_0)} .
\]
The second identity is the semicharacter law for
\(l=\beta l+\bar\beta l\), using
\(\operatorname{Im}(\beta^2)=\sqrt d/2\) and
\(A_C=|\Omega_0|^2\sqrt d/2\).

Use the trace resolution \((v_i,b_p)\) of
Proposition~\ref{prop:resolution}. For \(b=b_p\) put
\[
 A_i(z)=\frac{\Omega_0}{a_d}L_i(z),\qquad
 A_i(z(x))=\Omega_0 h(x,v_i)\in\Lambda_C
                     \quad(x\in b\mathfrak A).
\]
The resolution identities give
\[
 \sum_i|L_i(z)|^2=\sum_\tau|z_\tau|^2,\qquad
 \sum_i N_{k_0/\Q}(h(x,v_i))=h(x,x).
\]
Hence for \(\mathcal S_b(z)=\prod_i\vartheta_C(A_i(z))\),
\[
 \sum_i H_C(A_i(z),A_i(z))=\sum_\tau|z_\tau|^2,\qquad
 \prod_i \chi_C(A_i(z(x)))=(-1)^{h(x,x)},\qquad
 \mathcal S_b(0)=1.
\]
Thus the section has the required polarization and the
period law \eqref{eq:cm-signed-line-character} with the
elliptic normalization of Section~\ref{sec:trace-resolutions}.

\paragraph{Projection of the seed and comparison of phases.}
Let \(\mathcal H_f\) be the finite Weil space for the
line, with \(L=\widehat{\mathcal O}_E\) in its normalized
coordinates. Use the corrected integral Weyl action
\(T^\sharp\) of Section~\ref{sec:cm-original-weil}.
For a unit vacuum \(v_0\) self-duality gives
\[
 T^\sharp(u)T(y)v_0=\psi_0(y^*u)T(y)v_0,
 \qquad u\in L/bL,\quad y\in b^{-1}L/L .
\]
These characters are distinct. Each character space of
the \(T^\sharp(bL)\)-fixed space translates to the vacuum
line. Therefore
\[
 \mathcal H_f^{T^\sharp(bL)}
     =\bigoplus_{y\in b^{-1}L/L}^{\perp}\mathbb C\,T(y)v_0,
 \qquad \dim\mathcal H_f^{T^\sharp(bL)}=b^{2f}.
\]
Here \(\psi_0\) denotes the product of the normalized
finite additive characters.

With the rational summation functional and the real
unit Gaussian, take the entire Fock theta sections of
these vectors in the chosen holomorphic chart.
A period \(x\in b\mathfrak A\) has finite coordinate
\(x/\mathbf a\in bL\). The fixed-space condition
gives the factor \(e_0(x/\mathbf a)\) under its finite
Weyl translation. Rational displacement invariance
transfers the inverse factor to the real translation.
The factor is a sign, so this gives exactly
\eqref{eq:cm-signed-line-character} on \(b\mathfrak A\).
The realization is injective: vanishing at all
real Fock points and rational displacement invariance
give vanishing after every rational finite translate.
Additive approximation and smoothness extend this
to all finite translates. The probability mean-square
identity of Section~\ref{sec:cm-rational-theta}
then gives a zero vector. The positive polarization
of \(b\mathfrak A\) has elementary divisors all \(b^2\),
so the complex dimension of its theta sections is
\(b^{2f}\) \cite[\S1, Proposition~3 and Theorem~2, pp.~295--298]{MumfordThetaMarked}.
The injective realization is therefore onto at
this level. In particular the exact section
\(\mathcal S_b\) determines \(F_b\) in that realization,
with \(\theta(F_b)=1\).

For the original displacement \(y\) used for the
vacuum projection, put
\[
 S_y=P_L T(-y)F_b,\qquad
 P_L=\frac{1}{|L/bL|}\sum_{u\in L/bL}T^\sharp(u)
\]
on the \(T^\sharp(bL)\)-fixed space.
If \(F_b=\sum_z c_zT(z)v_0\), then \(S_y=c_yv_0\),
using the same representatives and \(T(-y)T(y)=1\).
Some \(c_y\) is nonzero because the seed is nonzero.
The corresponding entire section \(\mathcal S_y\)
of \(S_y\) is the finite average applied to
\(\mathcal S_b\). More explicitly the summand
at \(u\) is the finite displacement \(u-y\)
with multiplier \(e_0(u)\beta_f(u,-y)\), where
\(\beta_f\) is the Weyl product factor.
Choose rational representatives of \(u-y\)
modulo the open stabilizer of this section.
Rational displacement invariance transfers the
finite action to the inverse real Weyl translation.
Write \(a_u\in E\) for the rational representative of
\(u-y\) in the displacement coordinates. The average
on the real section is
\[
 \mathcal S_y=
 \frac{1}{|L/bL|}\sum_{u\in L/bL}
    e_0(u)\beta_f(u,-y)T_\infty(-a_u)\mathcal S_b .
\]
The real operator factors into the elliptic translations by
the Hermitian-form identity above. Counting measure instead
gives \(|L/bL|\mathcal S_y\).
For instance, for the basis at \(p=2\), \(b_2\) is odd
and the finite representatives for this projection
can be taken zero at the dyadic pairs. In those
coordinates the local constituent is the box vector
computed above.

This supplies an exact comparison for the original
projected seed. If \(V(z)\) is the entire section of
the unit vacuum in a specified reference phase, then
\begin{equation}
    c_y=\frac{\mathcal S_y(z_*)}{V(z_*)}\quad(V(z_*)\ne0),
 \qquad
 \text{the section of }\,S_y/\|S_y\|\,
                       \text{ is }\mathcal S_y/|c_y| .
 \label{eq:cm-vacuum-phase-comparison}
\end{equation}
A comparison point can be chosen anywhere with
\(V(z_*)\ne0\), which also covers a vacuum whose value at the origin vanishes.
Thus the phase of a projected vacuum, relative to
a fixed reference line, is the phase of an exact
section comparison. The paired change
\((\theta,F_b)\mapsto (\lambda\theta,\lambda^{-1}F_b)\),
\(|\lambda|=1\), preserves \(\theta(F_b)=1\).
A phase comparison therefore uses the specified section
\(V\).

\paragraph{The opposite-line reference.}
The measured norm of the line lift in
\cite[Proposition~30.1 and its proof, pp.~358--359]{Dirichlet} chooses the opposite theta functional
to give the conjugate evaluation. The following
identifies that reference on the CM field, using
the same seed \(\mathcal S_b\) and its projected vector.
In the original point notation a Hom coordinate \(x\)
is rational when \(X_TxX_S^{-1}\) is rational.
The opposite source has point matrix
\(X_{S^-}=(1,u_-)X_S\), where \(u_-\) is the fixed
finite unit of norm \(-1\) in \cite[Section~39.3, pp.~525--526]{Dirichlet}. The map
\(\phi(x)=(1,u_-^{-1})x\) takes the opposite
rational displacement coordinates to the original
ones and is the identity on the underlying rational
Hom matrices. At infinity the signed form changes
sign, and at finite places the norm of \(u_-^{-1}\)
is \(-1\). Thus
\[
 \beta_+(\phi x,\phi y)=\overline{\beta_-(x,y)},\qquad
                  Jf(x)=\overline{f(\phi x)}
\]
in the coefficient realization. Here the first
component in \((1,u_-^{-1})\) is at infinity.
In paired rational Schr\"odinger polarizations,
the same transport is conjugated pullback on the
position variable. These realizations use Fourier
inversion with the displayed characters and the
original self-dual measures. The unit vacuum box
and the real unit Gaussian are preserved by this
transport.

At two the reflection \((x,y)\mapsto(x,-y)\) satisfies
\[
 \psi_v^\circ(-xy/2)=\overline{\psi_v^\circ(xy/2)}
                   =\psi_v^\circ(xy/2)
                   \qquad (x,y\in\mathcal O_v).
\]
It preserves both integral boxes and has absolute
determinant one. At the other finite places use the same
conjugation rule with the chosen norm-minus-one units.
The resulting probability quotients and self-dual measures
agree in both charts.

Conjugation of the semicharacter gives the intertwining
and the equality of projections:
\[
 JT_+(y)=T_-(\phi^{-1}y)J,\qquad
 JP_L=P_L^-J,\qquad
 JS_y=P_L^-T_-(-\phi^{-1}y)JF_b,\qquad \|JS_y\|=\|S_y\|.
\]
Use conjugation of the original rational sum in
these paired polarizations as the opposite-line
functional. Since \(\phi\) preserves the rational
position set in the original coordinates, termwise
conjugation gives the absolute identity
\begin{equation}
 \label{eq:cm-opposite-seed-reference}
     \theta_-^{\rm conj}(Jf)=\overline{\theta_+(f)},\qquad
     \theta_-^{\rm conj}(JF_b)=1 .
\end{equation}
Rational Heisenberg uniqueness determines the opposite
functional by its value on \(JF_b\). The opposite section
has value \(\overline{\mathcal S_b(z)}\) at \(\bar z\)
and its projected unit vector is \(JS_y/\|S_y\|\).
Thus the conjugate reference is defined for any phase
of the positive line.

For a pair of ranks \(u,v\), put \(A(x)=hxg^{-1}\).
The scalar \(u_-\) commutes with \(A\). At the finite
places the intersection lattices satisfy
\[
 A(L\cap A^{-1}L)=L\cap AL .
\]
The elementary divisors of \(A^{-1}=A^*\) give the
finite identity below with
\(\chi_f=\upsilon_f|\cdot|_f^{-1/2}\).
At infinity use Jacobi's minor identity in the exchanged
signature blocks. Thus
\[
 \overline{\Delta_{+,f}(A)}=\chi_f(\det A)\Delta_{-,f}(A),
 \qquad
 \overline{\Delta_{+,\infty}(A)}
        =(\det A)\Delta_{-,\infty}(A).
\]
Since the adelic norm of \(\det A\) is one, this gives
\[
 \overline{\Delta_+(A)}=\upsilon(\det A)\Delta_-(A),
 \qquad \det A=(\det h)^u(\det g)^{-v}.
\]
By Section~\ref{sec:cm-original-weil}, conjugating the
weighted operator by \(J\) changes its determinant weights
and finite datum by
\[
 (a,b)\mapsto(a^{-1}\upsilon^u,b^{-1}\upsilon^v),
 \qquad D(X)\mapsto\overline{D(u_-^{-1}X)}
\]
at the original modulus and twist.

For a separately fixed negative reference
\(\theta_-^{\rm ref}\), an exact comparison is
\[
 \epsilon_-=\theta_-^{\rm ref}(JF_b),\qquad
 \overline{\theta_+(f)}
                 =\epsilon_-^{-1}\theta_-^{\rm ref}(Jf),
 \qquad |\epsilon_-|=1 .
\]
The modulus follows from mean-square normalization.
In an ordered tensor product the rational sum factors,
so for the rank-\(m\) square Hom space of
Section~\ref{sec:single-lift-comparison} the phase in
\eqref{eq:cm-gluing-phase-reference} is
\[
 \prod_{j=1}^{m^2}\epsilon_{-,j}^{-1},
\]
with \(\epsilon_{-,j}\) the comparison on its \(j\)-th line.

\subsection{The local Weil operators}
\label{sec:cm-original-weil}

\sectionopening{We normalize the local operators in the polarization of Section~\ref{sec:cm-marked-signed-lines}. Their product gives the rational operator in Section~\ref{sec:cm-rational-theta}.}

Use \(\delta_{\rm W}=j_0\mathbf a\bar{\mathbf a}\) in the additive
character on the Hom space and \(\upsilon\) from
Lemma~\ref{lem:cm-unramified-splitting-character} for the metaplectic
splitting. Work first
before the determinant twists. Write \(T(x)\) for symmetric
Weyl translation and use the original self-dual displacement
Haar. At a finite place put
\[
 \psi_0(z)=\psi_{E,v}(\delta_{\rm W}z),\quad
 c_{\rm tr}=(1-j_0^{-1})/2,\quad
 e_0(x)=\psi_0(c_{\rm tr}x^*x/2).
\]
In the ordinary finite Hermitian coordinates let
\(L=\mathcal O_{E,v}^{\,n}\), with mass one.
Here and below a split local algebra includes both halves.
The polarized different identity makes \(L\) self-dual
and \(\psi_0(\bar z)=\psi_0(z)^{-1}\).
The Weyl product is
\(T(x)T(y)=\beta(x,y)T(x+y)\), with
\(\beta(x,y)=\psi_0(y^*x/2)\).
Expanding the quadratic shows
\[
 e_0(x)e_0(y)e_0(x+y)^{-1}\beta(x,y)
                     =\psi_0(\bar c_{\rm tr}y^*x).
\]
The right side is one on \(L\times L\), and \(e_0^2=1\)
on \(L\). Write \(T^\sharp(u)=e_0(u)T(u)\) for \(u\in L\).
Its invariant line follows in Schr\"odinger coordinates
from integral modulations and translations. For its unit
vector \(v_0\), commutation gives
\[
 T^\sharp(u)T(x)v_0=\psi_0(x^*u)T(x)v_0,qquad
 e(x)=\psi_0(x^*u)e(x),\qquad
 e(x)=\langle v_0,T(x)v_0\rangle .
\]
Self-duality forces support in \(L\). On \(L\) the
invariance under \(T^\sharp\) gives \(e=e_0\).
At a split dyadic pair the phase agrees with the box
coefficient computed above, since the difference of the
two arguments is an integral dot product times \(c_{\rm tr}\).
The Gaussian integral in the signed real coordinates
gives the second case:
\[
 e(x)=\begin{cases}
        \one_L(x)e_0(x)&\text{at a finite place},\\
        \exp(-x^*x/2)&\text{at a real place}.
       \end{cases}
\]
Reversing a signature reverses its modulation and
preserves the Gaussian overlap. Both formulas are real and even.

\paragraph{The normalized local operators.}
For the projection \(P_0\) onto the vacuum, Fourier
inversion in the modulation coordinate gives
\[
 P_0=\int\overline{e(x)}T(x)\,dx .
\]
Indeed in coordinates \((a,b)\) the \(b\)-integral
sets the two Schr\"odinger evaluation coordinates equal,
and the \(a\)-integral is the inner product against
\(v_0\). By Heisenberg intertwining
\cite[\S10, Theorem~1]{WeilOperators}, an implementer
of \(T(x)\mapsto T(gx)\) exists and is unique up to
a unit scalar. Its conjugate of \(P_0\) is
\(Q_g=\int e(g^{-1}x)T(x)\,dx\), with
\[
 \langle v_0,Q_gv_0\rangle=\int e(x)e(g^{-1}x)\,dx
                                      =|\Delta_g|^{-2}.
\]
At a finite place \(g\) preserves \(e_0\), so for
\(H_gL=L\cap g^{-1}L\),
\[
 \int e(x)e(g^{-1}x)\,dx
      =\operatorname{vol}(L\cap gL)=|\det H_g|_v,
 \qquad \Delta_g=(\upsilon_v|\cdot|^{-1/2})(\det H_g).
\]
At infinity let \(P\) project to the positive coordinates
and put \(Q=1-P\). Unitarity for \(P-Q\) gives
\[
 \begin{aligned}
 C_g&=\tfrac12(1+g^*g)=(P+Qg)^*(P+Qg),\\
 \int e(x)e(g^{-1}x)\,dx
    &=(\det C_g)^{-1}=|\det d_g|^{-2},
 \qquad \Delta_g=\overline{\det d_g},
 \end{aligned}
\]
where \(d_g\) is the negative diagonal block. Hence
\(Q_gv_0\ne0\), and the normalization is
\[
 U_gv_0=\Delta_gQ_gv_0,\qquad
 \langle v_0,U_gv_0\rangle=1/\overline{\Delta_g}.
\]

For \(k=gh\), covariance sends \(Q_h\) to \(Q_k\).
With the pairing linear in its second argument,
\[
 \begin{aligned}
 U_gU_h&=c(g,h)U_k,\\
 c(g,h)&=\Delta_g\Delta_h\overline{\Delta_k}
   \iint e(hx)e(ky)\beta(x,y)e(x+y)\,dx\,dy .
 \end{aligned}
\]
For the double integral expand \(Q_kQ_g\), then use the
variables \(-k(x+y),kx\) in its two Weyl operators.
Their sum is \(-ky\) and the alternating pairing gives
\(\beta(x,y)\). The real Jacobian and its finite
analogue have modulus one for this substitution.
Since all three implementers are unitary, \(|c(g,h)|=1\).

\paragraph{Split and nonsplit finite factors.}
At finite places, on the lattice
\(D=\{(x,y):hx,ky,x+y\in L\}\), the three quadratic
vacuum factors reduce the integrand to
\(\psi_0(\bar c_{\rm tr}y^*x)\).
This uses \(e_0(x+y)^{-1}=e_0(x+y)\) on \(D\)
and preserves the integral dyadic signs. At a split
pair write \(g=(A,A^{-\mathsf t})\) in dual bases.
For elementary exponents \(a_i\) of \(A\), the
intersection exponents are \(\max(0,-a_i)\) and
\(\max(0,a_i)\) on the two halves. Consequently
\[
 \frac{\Delta_g}{|\Delta_g|}
                         =\upsilon_w(\det A)^{-1}.
\]
The phases in the three factors in \(c(g,h)\)
cancel. Write \(D=D_w\times D_{\bar w}\) and let \(B(x,y)\) be
the resulting bicharacter on the two halves. Its integral is
\[
 \int_{D_w\times D_{\bar w}} B(x,y)\,dx\,dy
    =\operatorname{vol}(D_{\bar w})
       \operatorname{vol}(D_w\cap D_{\bar w}^{\perp})>0,
\]
where \(D_{\bar w}^{\perp}\) is the open annihilator
for \(B\). Thus \(|c(g,h)|=1\) gives \(c(g,h)=1\)
also at split places above two.

At an unramified nonsplit place let \(q\) be the
residue size of \(E^+\). Write \(a_g\) for the
\(\mathcal O_{E,v}\)-length of \(L/(L\cap g^{-1}L)\).
Then \(\Delta_g=(-q)^{a_g}\),
since the residue size over \(E\) is \(q^2\) and
\(\upsilon_v(\varpi)=-1\).
Choose \(m\) so that \(B=(\varpi^m L)^2\subset D\)
and the phase is constant on its cosets in \(D\).
The bounded denominators of \(D\) ensure this as
\(m\) grows. The exact finite sum is
\[
 q^{4nm}c(g,h)=(-q)^{a_g+a_h+a_k}
       \sum_{(x,y)\in D/B}\psi_0(\bar c_{\rm tr}y^*x).
\]
An integral norm-minus-one unit acts simultaneously
on \(x,y\), conjugating the sum. Hence \(c(g,h)\in\{1,-1\}\).
The Teichm\"uller norm-one group of order \(q+1\) has
free orbits on nonzero cosets and constant phase on
each orbit. Over the cyclotomic integer ring of the phases,
\[
 \sum_{(x,y)\in D/B}\psi_0(\bar c_{
m tr}y^*x)
      \equiv1\pmod{q+1}.
\]
As \(q^{4nm}\equiv -q\equiv1\pmod{q+1}\), this gives
\(c(g,h)\equiv1\pmod{q+1}\). The congruence is
an integer congruence for \(c(g,h)\in\{1,-1\}\), so
\(q+1>2\) gives \(c(g,h)=1\).

\paragraph{The real factor.}
In signed coordinates with \(J=P-Q\),
\(\beta(x,y)=\exp((y^*Jx-x^*Jy)/2)\).
The normalized complex Gaussian integral has
matrix
\[
 A=\begin{pmatrix}C_h&P\\Q&C_k\end{pmatrix},\qquad
 A+A^*=\operatorname{diag}(h^*h,k^*k)
                   +\begin{pmatrix}I&I\\I&I\end{pmatrix}>0 .
\]
Its value is \(1/\det A\), by the Hermitian
Gaussian formula continued in the entries in the
domain with positive Hermitian part. Write \(c_s,d_s\) for the lower blocks of \(s\). Then
\[
 P+Qs=\begin{pmatrix}I&0\\c_s&d_s\end{pmatrix},
 \qquad
 (C_s^{-1})_{+-}=-c_s^*d_s^{-*},\qquad
 (C_s^{-1})_{-+}=-d_s^{-1}c_s .
\] The Schur
complement and \(g=kh^{-1}\) give
\[
 \begin{aligned}
 \det A
 &=|\det d_h\det d_k|^2
       \det(I-d_h^{-1}c_hc_k^*d_k^{-*})\\
 &=|\det d_h\det d_k|^2
       \frac{\det(d_hd_k^*-c_hc_k^*)}{\det d_h\,\det d_k^*}\\
 &=\overline{\det d_h\det d_g}\det d_k
   =\Delta_g\Delta_h\overline{\Delta_k}.
 \end{aligned}
\]
The middle numerator is \(\det d_g^*\), by the formula
for \(h^{-1}\) with signature matrix \(J\).
This proves \(c(g,h)=1\) also at infinity. Since the
finite integral stabilizers fix \(v_0\) with \(\Delta_g=1\),
the local operators have a restricted tensor product.
For an orthogonal sum the intersection lattices and the
real negative blocks split, so
\[
 \Delta_{g_1\oplus g_2}=\Delta_{g_1}\Delta_{g_2},
 \qquad U_{g_1\oplus g_2}=U_{g_1}\otimes U_{g_2}.
\]
The second identity follows from covariance and the
nonzero vacuum coefficient.

\subsection{Rational summation and rectangular partners}\label{sec:cm-rational-theta}

\sectionopening{We combine the local operators of Section~\ref{sec:cm-original-weil} and identify the rectangular partner tests used in Section~\ref{sec:cm-shallow-exchange}.}
Let \(B\) be a rational Hermitian space with an adelic
basis \(X_B\) and rational Gram matrix \(J_B\).
On the rational displacement lattice
\(X_B^{-1}B(E)\), the product of local Weyl multipliers
for \(X_B^{-1}x,X_B^{-1}y\) is
\[
             \psi_E(j_0y^*J_Bx/2)=1 .
\]
The two finite coordinate factors from
\(\mathbf a,\bar{\mathbf a}\) cancel those in
\(\delta_{\rm W}\), and the real signed pairing is
the infinite part of the same rational trace.
The commutator pairing with this lattice has this
lattice as its annihilator: the rational covectors
\(j_0y^*J_B\) fill the full rational dual and the
annihilator of \(E\) in its adeles is \(E\).
Thus in a rational Schr\"odinger polarization the
rationally invariant theta functional is a multiple
of summation over the rational positions.
Rational modulations force support on those positions.
Their differentials span the real cotangent space
there, so the functional has no derivatives of point
masses. Rational translations make their coefficients
equal. This proves uniqueness of its line.

With self-dual Fourier measures both rational
additive quotients have volume one. For rational
summation \(\theta_{\rm sum}\), Parseval over the
modulation quotient and unfolding over the position
quotient give
\[
 \int_{[X]\times[X^\vee]}
       |\theta_{\rm sum}(T(a,b)f)|^2\,da\,db
    =\int_{[X]}\sum_{\eta\in X(F)}
                       |f(\eta+a)|^2\,da=\|f\|_2^2 ,
 \qquad F=E^+ .
\]
Here \(X,X^\vee\) are the rational position and dual
spaces. The half-translation phase drops out of the
squared norm. This fixes the modulus of the normalized
functional in these coordinates. The seed comparison of Section~\ref{sec:cm-marked-signed-lines}
fixes the conjugate-evaluation reference and gives the
comparison for any independently chosen reference.
The ordered tensor product uses the corresponding phases.

Heisenberg covariance now gives
\(\theta_B\omega_B(\gamma)=c_B(\gamma)\theta_B\)
for rational unitary \(\gamma\). The proved local
composition identities make \(c_B\) a character.
To compute it, first let \(B\) be hyperbolic with
dual rational isotropic bases \(k,\ell\).
In the mixed chart obtained by averaging the
\(k\)-modulations with probability Haar, the Levi
\(m(A)\) acts by substitution \(f[x]\mapsto f[A^*x]\)
times a scalar. Covariance forces this form and
unitarity gives squared modulus \(|\det A|_{\mathbb A_E}\).
For its phase work in the adapted hyperbolic vacuum
basis, transported by the normalized operators just
constructed. In the signed real basis the negative block is
\(d=(A^{-*}+A)/2\), with
\[
 \overline{\det d}\,\det A=\det\bigl((I+A^*A)/2\bigr)>0 .
\]
In the finite hyperbolic basis put
\[
 P_0'=\begin{pmatrix}I&-cI\\ \epsilon I&c\bar\epsilon I\end{pmatrix},
 \qquad c\bar c=-1,\quad\epsilon+\bar\epsilon=1,\qquad
 (P_0')^*\begin{pmatrix}0&I\\I&0\end{pmatrix}P_0'=I .
\]
The change of basis has unit determinant.
The norm and trace conditions have integral solutions
at split and unramified places, using \((1,-1)\)
and \((1,0)\) at the dyadic split pairs. With
\(\chi_f=\upsilon_f|\cdot|_f^{-1/2}\), the two finite
intersection factors satisfy
\[
 \Delta_f(A^{-*})\Delta_f(A)
              =\overline{\chi_f(\det A)}|\Delta_f(A)|^2 .
\]
Indeed \(L\cap A L=A(L\cap A^{-1}L)\), transposition
preserves elementary divisors, and conjugation
conjugates \(\chi_f\). These computations give
\(\Delta_{m(A)}\upsilon(\det A)>0\) in the adapted
vacuum matrix coefficient. In the same chart the
vacuum is a scalar times a positive Gaussian and
integral-box indicator: the two real hyperbolic
planes of coordinates are Euclidean orthogonal in
the signed model, and at finite places integral
modulations and translations force the self-dual
box and constancy on it. Thus the inner product
of the vacuum with its Levi substitute is positive.
The phase of the Levi scalar is exactly the phase
of the normalized vacuum coefficient. We obtain
\begin{equation}
 \label{eq:cm-original-hyperbolic-levi}
         (\omega_B(m(A))f)[x]
      =\upsilon(\det A)^{-1}|\det A|^{1/2}f[A^*x].
\end{equation}
An adelic change of adapted basis conjugates these
operators by \(U_g\), with the same transported
probability mean and vacuum coefficient.

For rational \(A\), the scalar in
\eqref{eq:cm-original-hyperbolic-levi} is one by the
Hecke character law and the product formula. The substitution
permutes the rational summation set. For the opposite
Siegel radicals \(n_\pm(S)\),
\[
 [m(2),n_\pm(S)]=n_\pm((2^{\pm2}-1)S).
\]
Every element of either radical is such a commutator,
so \(c_B\) is one on both.
For generation, write the image of the first
isotropic basis under a rational isometry as
\(ka+\ell b\). Isotropy gives \(a^*b+b^*a=0\).
At any complex embedding \((a+b)^*(a+b)=a^*a+b^*b\)
is positive definite because the image has full
rank. Hence \(\det(a+Tb)\) is a nonzero polynomial on
the full matrix space, by evaluating at \(T=1\).
The skew-Hermitian space over \(E^+\) spans that space
after extension to \(E\): every matrix is a sum of a
skew-Hermitian matrix and \(j_0\) times one. Thus the
polynomial remains nonzero in the scalar-extended
skew-Hermitian coordinates. Density of the rational
points in this affine space gives a rational skew \(T\)
where it is nonzero.
The first radical makes the new top block
\(A=a+Tb\). The opposite shear with block
\(-bA^{-1}\) is skew and kills the lower block.
The remaining isometry is in the Siegel parabolic.
This proves \(c_B=1\) in the split case.

In general \(B\perp B^-\) is rationally hyperbolic
by its diagonal and antidiagonal. The local tensor
product identity identifies \((\gamma,1)\)'s action
with \(\omega_B(\gamma)\otimes1\).
In direct-sum rational polarizations
\[
 \theta_{B\perp B^-}(f\otimes f^-)=\theta_B(f)\theta_{B^-}(f^-).
\]
Choose \(f^-\) with \(\theta_{B^-}(f^-)\ne0\). Invariance
under \((\gamma,1)\) then gives \(c_B(\gamma)=1\).
To specify the functional, let \(P_B\) be a rational Hermitian
isometry from the standard signed model, with
adelic basis \(X_{\rm std}\), to \(B\).
Use the original transport
\[
 g_B=X_B^{-1}P_B X_{\rm std},\qquad
 \theta_B(f)=\theta_{\rm std}\bigl(U_{g_B^{-1}}f\bigr).
\]
Here \(\theta_{\rm std}\) is the ordered product
of the original signed-line functionals. A different
\(P_B\) changes the test of \(\theta_{\rm std}\) by
a rational unitary of the standard model, which fixes
that functional by rational invariance. For a block
sum use the direct sum of the two rational isometries.
Both the transporting operator and the standard
functional factor in these ordered bases. Hence the
theta functional on the tensor is the product with
the same fixed line phases.

For the shallow pair of ranks \(u,v\), the displacement
action on the chosen half has determinant
\((\det h)^u(\det g)^{-v}\). The vacuum coefficient
and half-density therefore give
\[
 \bigl(\omega(g,h)f\bigr)(X)=
 \upsilon_w(\det g)^v\upsilon_w(\det h)^{-u}
           |\det g|_w^{v/2}|\det h|_w^{-u/2}f(h^{-1}Xg).
\]
Multiply this formula by \(a(\det h)b(\det g)^{-1}\)
for the fixed twist \(\xi\). The determinant weights are
trivial on rational points. On the finite compacts the
absolute values and unramified splitting factors are one,
leaving the prescribed determinant characters on units.
The point test and rational block sum thus use the same
twist and Haar in both exchanges.

\begin{proposition}[The rectangular partner identity on the auxiliary CM field]
\label{prop:cm-s3-rectangular-partner}
Let \(E\) be the auxiliary field of
Lemma~\ref{lem:dyadic-different-ideal}. Use the prescribed split
point tests and their measured real projection. The scalar
calculation of \cite[Section~36.1 and Proposition~36.1, pp.~454 and~480]{Dirichlet} applies to the
canonical pairs and to the shallow and deep squares with the signed
rank and tame conditions above. In the true rectangular squares
over \(R_b\) set \(d_j=r+1+j(t-1)\). The square at \((i,n)\) has
defect
\[
 \frac{d_{n+2}-d_n}{2}=t-1
\]
and its partner scalar is nonzero. Injectivity of the first
measured return on the tested base implies injectivity
of the true weighted chain and surjectivity of its weighted
transpose onto that base.
\end{proposition}
\begin{proof}
In the chosen finite charts the lattices are unimodular. At the unselected places use the self-dual
character \(\psi_{E,w}(\delta_{{\rm W},w}\,\cdot)\).
At a split dyadic pair write its unimodular lattice as
\(L^+\oplus(L^+)^\vee\) with the natural pairing of its
two halves. For the actual rational isotropic plane
\(I=I^+\oplus I^-\) of a partner slice put
\[
       A^+=I^+\cap L^+,\qquad A^-=I^-\cap(L^+)^\vee .
\]
Both intersections are saturated, and
\(A^-\subseteq(L^+/A^+)^\vee\) by isotropy.
Extend a basis of \(A^-\) in that dual, lift the resulting
dual basis to \(L^+\), and adjoin a basis of \(A^+\).
These bases give the two removed coordinates and the
quotient lattice. At each successive slice the saturated
quotient flag gives the same construction. In coordinates
of conductor \(\mathcal O\), the vacuum with the opposite
coordinate zero satisfies
\[
 \int \one_{L_{\rm rem}}(x)\one_{L_{\rm quot}}(y)\,dx
        =\one_{L_{\rm quot}}(y),
 \qquad \operatorname{vol}(L_{\rm rem})=1,
\]
where \(L_{\rm rem}\) and \(L_{\rm quot}\) denote the removed
and quotient lattices in the chosen bases.

The mate uses the dual basis and has the same mass.
All changes between such bases have unit determinant,
so they also preserve the unramified determinant tests.
The rational quotient means retain their original Haar
normalizations. This checks the dyadic partner slices
directly on their own lattices. At each unselected nonsplit
place \(E/E^+\) is unramified.
Thus straight-point standardization in
\cite[Sections~35.2.2 and~36.1.2, pp.~450--451 and~462]{Dirichlet} uses
the paired bases at the split places and the integral
unit norm map at the other finite places. The real
signatures give the same rational isometry class by
the local-global theorem for Hermitian forms.

The local Weil operators and rational tensor theta normalization
are given in Sections~\ref{sec:cm-original-weil} and~\ref{sec:cm-rational-theta}.
They apply in these transported charts, with the trace-one
parameter and the original split compact measures.

For the canonical covector and column partner, use
the open coefficient of \cite[Sections~36.1.2--36.1.5, pp.~461--473]{Dirichlet}
in this self-dual model. The selected support is split
and nonempty and the test stack is invertible there.
For a nonzero rational isotropic vector \(x\), the
left inverse of \(Z\) gives \(x^*Z^{\mathsf t}\ne0\)
on the test support at a selected half. Partition this
support into compact open subsets on each of which one
modulation has a constant value \(\lambda\ne1\).
On that subset invariance of the line functional
\(\ell_x\) gives
\[
 (1-\lambda)\ell_x=0,\qquad \ell_x=0.
\]
The zero slice is \(\kappa_A\) times the original lower
column datum with the given quotient measures.

On the large side, the line shell at an unselected
place gives the unramified Euler factor, including
both dyadic halves. At selected places the tame
Gauss factor and the prescribed principal
modulus are those of the original test. For
successive defects \(e+1,e\) the result is
\[
 |\gamma_{{\rm pl},\nu}|^2 M_\nu(e)
                 =C_{\rm pl}^2 M_\nu(e+1),\qquad
 c_{{\rm new},\nu}
                 =c_{{\rm old},\nu}\kappa_A/\gamma_{{\rm pl},\nu}.
\]
Here \(M_\nu\) is the signed critical product in the
normalized exchange, and \(C_{\rm pl}\) is independent
of the twist. For \(D_{\rm new}=D_{\rm old}C_{\rm pl}^2/|\kappa_A|^2\),
\[
 \frac{D_{\rm new}|c_{{\rm new},\nu}|^2}{M_\nu(e)}
   =\frac{D_{\rm old}|c_{{\rm old},\nu}|^2}{M_\nu(e+1)} .
\]
The equal-rank normalization integrates the common
compact kernel at the two opposite anchors.

For the exchange scalars \(c_+,c_-\) of the same
anchor kernel, integration in both orders and the signed
recursions give
\[
 c_-c_+=\zeta_0,\qquad
 B_\pm|c_\pm|^2=M_\nu(\pm k_0)R_\nu,\qquad
 R_\nu^2=B_+B_-|\zeta_0|^2,
\]
using \(M_\nu(k_0)M_\nu(-k_0)=1\). The constants use the
original Haar, and \(|\zeta_0|\) is the positive anchor mass. The large-side line integral
at the critical integers is defined by the same
absolute grouped Mellin integral as in
\cite[Sections~36.1.4 and~36.1.6, pp.~465--470 and~476]{Dirichlet}.
The determinant support removes its zero slices,
so Poisson and its dual estimate give absolute
convergence on a strip containing the critical
integers. The self-dual box and unramified Euler
factors are available here, including both dyadic
halves. The equal-rank anchor has nonzero bottom
mass, and its intermediate critical factors are
nonzero by the Euler product, the zero-free line
at \(1\), and the functional equation with the
positive weight lower bound.
The positive normalizer and the rank-step
real coefficient identify the canonical partners.
The complementary-basis extension over the selected
principal ring uses the full \(R_b\). This is a change
of bases, so it contributes no determinant Fourier
factor. For the diagonal line transform in the deep
path, however, the character is primitive at the full
conductor and the Fourier pairing is on the full ring.
These two operations are distinct.

For clarity, over \(R_w=\mathcal O_w/\varpi_w^c\)
let \(\psi_w\) be a primitive additive character and let
\(f(U)=\chi_w^{-1}(\det\bar U)\) on invertible \(U\), extended
by zero, with \(\chi_w\) a tame residue character. Write
\[
 G_{w,1}(Z_0)=\sum_{U_0\in\mathrm{GL}_b(k_w)}
        \chi_w^{-1}(\det U_0)
        \psi_{w,1}(\operatorname{tr}(Z_0U_0)),
 \qquad
 \psi_{w,1}(u)=\psi_w(\varpi_w^{c-1}\widetilde u).
\]
Its counting Fourier transform is
\[
 \sum_{U\in M_b(R_w)} f(U)\psi_w(\operatorname{tr}(ZU))
 =
 \begin{cases}
 q_w^{(c-1)b^2}G_{w,1}(Z_0),
       & Z=\varpi_w^{c-1}\widetilde{Z_0},\\[2pt]
 0, & Z\notin\varpi_w^{c-1}M_b(R_w),
 \end{cases}
\]
The sum over lifts of a residue matrix is evaluated by
\[
 \sum_{V\in\varpi_w M_b(R_w)}\psi_w(\operatorname{tr}(ZV))
     =q_w^{(c-1)b^2}\one_{\varpi_w^{c-1} M_b(R_w)}(Z).
\]
If \(Z_0\) is singular, scale one line in \(\ker Z_0\)
by an element with nontrivial \(\chi_w\) and fix its
complement. This gives \(S\in\mathrm{GL}_b(k_w)\) with
\(Z_0S=Z_0\), and the substitution \(U_0\mapsto SU_0\) gives
\[
 (1-\chi_w^{-1}(\det S))G_{w,1}(Z_0)=0 .
\]
Thus the field Gauss condition concerns \(Z_0\);
for \(c>1\) the original frequency \(Z\) on that support
is zero modulo \(\varpi_w\). The shallow Gauss calculation
uses its squarefree ring. For the line Fourier matrix
\(\mathcal F\) in dimension \(n_j\) on the full ring of
a deep array, orthogonality gives
\[
 (\mathcal F^*\mathcal F)_{z,z'}
  =\sum_{x\in R_w^{n_j}}\psi_w((z'-z)\cdot x)
  =|R_w|^{n_j}\one_{z=z'} .
\]

For this square the ordered ranks are
\(2d_{n+1},d_{n+2},d_n\), and the inverse period
character has weight \((n+1)\Delta\). The common
negative count satisfies
\[
  q_-=q(V)+q(U)\le2(r+1)<d_{n+1}
                              \le(n+1)\Delta .
\]
The quotient character before inversion is
\(\nu=(\upsilon_1^{-\Delta}\chi_M)^{n+1}\).
Its tame part is nontrivial at each tested old half
because \(1\le n+1\le m\). The parity identity
\(\lceil p/2\rceil+\lfloor q/2\rfloor=d_{n+1}\) for
\(p+q=2d_{n+1}\) gives the kept character
\(\nu\upsilon^{d_{n+1}}\) in the opposite pairing.
These are the exact character, signature and
weight conditions of the normalized partner identity.

The first descent uses the exact adjoint of the real
projected point lift. Let \(c_i^{\rm op}\) be the
opposite-basis theta scalar and let \(k_i'\) be
the fixed real replacement coefficient in the
tested adjoint pairing, as in
\cite[Section~43.1, pp.~588--589]{Dirichlet}.
For the forward finite point function \(\Psi\) the
adjoint function on \(R_b\) is
\[
       c_i^{\rm op}\overline{k_i'}\,
            \overline{\Psi(u_R^{-1}X)},
        \qquad u_R=u_-\bmod\mathfrak b,\quad
                  u_-\bar u_-=-1 .
\]
The unit \(u_-\) exists at each split or unramified
finite pair by the unit norm map, and the opposite
transport preserves quotient Haar. The compact
real line and its opposite are the same prescribed
arithmetic types as in that adjoint pairing.

For the extension write \(a_*=d_n\), \(d_+=d_{n+1}\)
and \(b_*=t-1\). In the order \(d_+,a_*,b_*\)
the matching graphs over the full \(R_b\) are
\[
    Y=\begin{pmatrix}-\eta\\I_{a_*}\\0\end{pmatrix},
    \qquad
    X=\begin{pmatrix}I_{d_+}&\eta&s\\0&0&I_{b_*}\end{pmatrix}.
\]
The determinant-one shear in \(s\) fixes the
tested covector value by covariance. If the initial
descent point function is \(p_{\rm pt}\), this step
uses the original finite probability
\[
 p_{\rm pt}^+\begin{pmatrix}\eta&s\\0&I_{b_*}\end{pmatrix}
         =p_{\rm pt}(-\eta)\,|R_b|^{-d_+b_*},
\]
with zero on the other matrices. The invertible
blocks contribute their full \(\mathrm{GL}(R_b)\)
orders. The tame character is tested on residues,
and the matrices and graph probabilities use all
old prime-power digits. With the real projection
made before these finite sums, the extension gives
the weighted relation
\[
  w_n a_{i+1,n}d_{i,n}
    =(k_{i,n}/c_{i,n})w_{n+2}d_{i,n+1}a_{i,n+1},
 \qquad |c_{i,n}|^2=C_{i,n}M_{\nu^{-1}}(t-1)>0 .
\]
The weights are the original group orders and the
\(d_{i,n}\) here denote the descent maps. This is the
one-directional relation of \cite[Section~43.2, \textup{(TP2)}--\textup{(TP3)}, pp.~590--591]{Dirichlet}; \(k_{i,n}\) is the pairing
of the prescribed harmonic vectors. In the iteration \textup{(TP3)} only the nonzero \(c_{i,n}\)
are divided out. If \(A_j\) denotes a true forward
product of length \(j\) and \(R\) its first weighted return,
\textup{(TP3)} in the original measures implies
\[
 A_jv=0\ \Longrightarrow\ A_{j-1}Rv=0\ \Longrightarrow\ Rv=0
 \ \Longrightarrow\ v=0 .
\]
The middle implication is induction from length zero.
The weighted transpose has the same rank as the forward
map in the original pairings, so it is onto the tested base.
\end{proof}

\subsection{Reduction and Schwartz bounds for mixed theta sums}
\label{sec:cm-shallow-reduced-bound}

\sectionopening{In this subsection, we establish the convergence bounds used in Section~\ref{sec:cm-shallow-open-orbit}.}

Let \(A\) be either target in a shallow mixed sum, with
its original integral finite lattice \(\widehat L\).
For \(h\in U(A)(\mathbb A_{E^+})\) put
\[
 L_h=A(E)\cap h_f\widehat L,\qquad
 \Lambda_h=h_\infty^{-1}L_h,\qquad
 H_h=\max(1,\lambda_1(\Lambda_h)^{-1}).
\]
Use the Euclidean metrics in the prescribed signature
bases. Comparing \(L_h\) and \(L_1\) in their intersection
gives
\[
 \frac{\operatorname{covol}(\Lambda_h)}
      {\operatorname{covol}(\Lambda_1)}
     =|\det h_\infty|_\infty^{-1}
         \prod_{w<\infty}|\det h_{f,w}|_w^{-1}=1 .
\]
Here unitarity gives determinant norm one at infinity
and cancellation between the two halves of a split finite
pair. All Hermitian pairings on \(L_h\) lie in the
fixed fractional ideal of pairing values.

\paragraph{A bounded representative after real dilations.}
Let \(\lambda=\lambda_1(\Lambda_h)\) and choose a fixed
integer \(D_A\) clearing the pairing ideal. For vectors
\(v,w\) of length \(<4\lambda\) the pairing
\(D_Ah_A(v,w)\), computed in the corresponding rational
lattice \(L_h\), is integral. All its conjugates are
bounded in modulus by \(16D_A\lambda^2\). If this
bound is \(<1\), the product formula gives \(h_A(v,w)=0\).
The \(E\)-span of the short vectors is thus isotropic.

At a real place let \(I_\tau,J_\tau I_\tau\) be its
Euclidean-orthogonal subspaces, and let \(P_\tau,Q_\tau\)
be their orthogonal projections. Use
\[
 S_\tau=2P_\tau+\tfrac12Q_\tau+(1-P_\tau-Q_\tau),
 \qquad S_\tau^*J_\tau S_\tau=J_\tau,
 \qquad\|S_\tau^{\pm1}\|\le2 .
\]
This doubles the lengths of the short vectors and
takes every other vector of length at least \(4\lambda\)
to one of length at least \(2\lambda\). Thus the
minimum at least doubles. Iterating to a fixed threshold
gives \(hD_\infty^{-1}\) with
\(\|D_\infty^{\pm1}\|\ll H_h\).

For these new lattices Minkowski's second theorem
bounds the last minimum by a constant, since the
covolume is fixed and the first minimum is bounded
below \cite[Ch.~VIII, \S4.3, Theorem~V]{CasselsGeometry}.
Choose independent bounded vectors \(v_1,\ldots,v_m\)
in such a lattice \(\Lambda'\). Hadamard's inequality gives
\[
 [\Lambda':\textstyle\sum_{j=1}^m\mathbb Z v_j]
   \le\frac{\prod_j\|v_j\|}{\operatorname{covol}(\Lambda')}.
\]
In their coordinates there is a common positive integer
\(D\) such that \(\mathbb Z^m\subseteq\Lambda'
\subseteq D^{-1}\mathbb Z^m\), leaving finitely many
enlargements. Choosing a
basis for each gives a uniformly bounded integral
basis, with bounded inverse matrix by fixed
covolume. In this basis, multiplication by an
integral basis of \(\mathcal O_E\) has bounded
integer matrices. The Hermitian pairing entries
have bounded conjugates in the fixed fractional
ideal, hence finitely many values. Two bases with
the same tables are carried into each other by an
\(E\)-linear rational Hermitian isometry. Choose
one rational reference basis for each realized table.
After such a rational left translation, the finite
point lies in the reference point times the compact
stabilizer of \(\widehat L\). Indeed the completions
of the rational lattices recover their finite
lattices by additive approximation. The moved real
basis and its inverse are bounded, so the real point
and its inverse lie in a compact set as well.
Consequently \(\gamma h=kD_\infty\) with
\(\gamma\in U(A)(E^+)\), \(k\) in a fixed adelic compact
and \(\|D_\infty^{\pm1}\|\ll H_h\).

\paragraph{Passage to the mixed evaluations.}
At a fixed kept point \(g\), rational target
translation permutes the rational slice indices.
With \(k_f\) in the above compact, smoothness
makes the translates of a fixed finite datum a
finite set. In a rational polarization of the
retained block, all rational coordinates of the
mixed evaluations then lie in a fixed fractional
lattice, including the coordinates of the outer
slice indices. For the resulting fractional lattice \(\Gamma\) of
all slice coordinates,
\[
 \sum_{x\in\Gamma}|f(x)|
 \le \sup_z(1+\|z\|)^N|f(z)|
           \sum_{x\in\Gamma}(1+\|x\|)^{-N},
 \qquad N>\operatorname{rk}_{\mathbb Z}\Gamma .
\]
For a real symplectic move \(s\), conjugate the position
and differentiation operators by Weil covariance.
Expanding their products and using \(L^2\) unitarity
and Sobolev embedding gives, for each Schwartz
seminorm \(p_j\),
\[
 p_j(\omega(s)v)
     \ll_j(1+\|s\|+\|s^{-1}\|)^A p_{j'}(v).
\]
for some \(A,j'\). The matrices of the linear Hom action
and its inverse are polynomially bounded in the unitary
matrices and inverses. The fixed partial Fourier transforms
are continuous in the same seminorms. Hence for some \(B,J\),
\begin{equation}
 \label{eq:cm-shallow-mixed-polynomial-bound}
 \sum_x |q_x(\omega(g,h)(v\otimes f_f))|
       \ll_g H_h^B p_J(v).
\end{equation}
The estimate is uniform on compact kept and radical
sets, since the finite translates and the required
real seminorms there have common bounds. The
rank-zero target simply has the single evaluation.
This bound is for the given finite tests, and uses
no uniformity as their depth changes.

\section{Primitive coefficients and constant terms}\label{sec:cm-primitive-periods}

\sectionopening{We compute the open-orbit coefficient and its radical means for the exchange in Section~\ref{sec:cm-shallow-exchange}.}

\subsection{The open-orbit coefficient for the partner tests}
\label{sec:cm-shallow-open-orbit}

\sectionopening{In this subsection, we compute the open coefficient used in the two radical means of Section~\ref{sec:cm-shallow-plane-means}.}

Let \(W\) be the kept space. For the squares of
Section~\ref{sec:cm-shallow-exchange} and the deep cells use
\[
 (N,b,\nu)=
 \begin{cases}
  (2d_{n+1},d_n,\lambda_\xi),&\text{forward shallow square},\\
  (2d_{n+1},d_{n+1},\lambda_\xi),&\text{reversed shallow square},\\
  (h_-+h_+,h_-,\nu_{ij,\xi}),&\text{deep square}.
 \end{cases}
\]
The source, retained space and target pair are
\[
 \begin{gathered}
 \mathcal X=H^b\perp W_0,\qquad
 W_0=H\perp W,\quad \dim W_0=2j=N+2,\\
 (B_0\perp W_0,B_0),\qquad B_0=U^-,\quad\dim B_0=b.
 \end{gathered}
\]
Use the prescribed signed bases and the tame character \(\chi\) on the
chosen halves \(S=S_M\cup\operatorname{supp}Q(\xi)\).
At \(\xi=1\) the support is \(S_M\). At an
old split place their unit determinants carry the
inflated tame character. The additional principal
digits are imposed on the matched arrays by the split
dilation, after the standard-partner equality. In
particular the extra true vacuum in the initial array
at \(Q(\xi)\) is kept in the array, while the canonical
partner has its usual unit support at every selected
half.

\paragraph{Extraction and unfolding.}
Write \(J_B\) for the rational Gram matrix of \(B_0\), and
\(j_{\rm W}\) for the skew scalar of the rational polarization.
Use the central parameter \(M-M^*\) on the chosen \(b\)-plane.
For index \(T=j_{\rm W}\beta\) the Fourier factor of a rational
matrix \(x\) with Gram \(G_x\) is
\[
 \int_{\operatorname{Mat}_b(E)\backslash\operatorname{Mat}_b(\mathbb A_E)}
        \psi_E\!\left(\operatorname{tr}((T-j_{\rm W}G_x)M)\right)
               \,dM=\one_{G_x=\beta},\qquad \int dM=1 .
\]
In the unreduced radical coordinate \(z\), the character of \(x\)
is \(\psi_E(\operatorname{tr}(zG_x)/2)\). The increment
\(-2j_{\rm W}M\) induces the central block
\[
 -\frac{(-2j_{\rm W}M)+(-2j_{\rm W}M)^*}{2j_{\rm W}}
     =M-M^* .
\]
The character changes by
\(\psi_E(-\operatorname{tr}(j_{\rm W}G_x M))\).
The average is in field coordinates with probability Haar.
For \(\beta=J_B\), Witt extension gives the two orbits and stabilizers
\[
  x_0=\binom{I_b}{0},\quad U(W_0)(E^+);
  \qquad I_b,\quad 1.
\]
With \(A_B\) the adelic basis of \(B_0\), the vector radical sends the
large slice by \((d_c,0)\) and the small slice by \(d_c\), where
\(d_c=A_B^{-1}c^*J_{\rm std}\). Thus the rational theta sum separates
into its \(B_0\) and \(W_0\) factors.

For absolute convergence, let \(A\) be the basis of \(K_D^\perp\)
for the chosen isotropic plane \(K_D\). At a selected split half
the unit minor of the covector test gives a right inverse to
\(YA\); the column test uses the transposed condition at the mate.
A point in the kept parabolic changes the basis by an invertible
matrix. With \(H_h\) the reciprocal lattice minimum cut off at one,
\eqref{eq:cm-shallow-mixed-polynomial-bound} gives
\[
 \sum_x |q_x|\le C_gH_h^B p_J(v).
\]
Choose \(D\in\mathbb Z_{>0}\) clearing the fractional pairing ideal
and \(H_0>\max(2,\sqrt D)\). For a shortest vector \(e\),
\[
 H_h>H_0\quad\Longrightarrow\quad
 Dh(e,e)\in\mathcal O_{E^+},\qquad
 |\tau(Dh(e,e))|<1\quad(\tau:E^+\hookrightarrow\mathbb R).
\]
Thus \(h(e,e)=0\). For \(H_h\le H_0\) the displayed polynomial
bound already suffices.
Take the rational Heisenberg shifts \(e c_l^*J\) for a basis
\(c_l\) of \(K_D^\perp\), made integral at the fixed source
point. They kill \(K_D\) and their rational points fix each
mixed evaluation. Their adelic probability mean annihilates
the finite test: at a chosen split half its modulations
read \(e_h^*YA\ne0\) on the full support. A finite compact-open
partition gives zero on each piece with a constant nontrivial
multiplier. By additive strong approximation the mean can
be represented with finite coefficients in a fixed ideal that
fixes the finite datum, and bounded real coefficients.

Its real shifts have size \(O_g(H_h^{-1})\).
For the termwise rational invariance used here, each shift
kills \(K_D\) and leaves the outer slice \(x\) fixed. The
remaining rational translation reindexes only the residual
theta sum inside that slice, and the rational additive phase
is one. Thus the probability mean applies to each \(q_x\)
and to arbitrary finite linear combinations of the \(q_x\).

Writing this real mean as \(A_h\), differentiation in the
shift coordinates gives
\[
 p_J((1-A_h)^\ell v)\ll_{g,\ell}
             H_h^{-\ell}p_{J_\ell}(v).
\]
Each finite linear combination of the \(q_x\) annihilates \(A_h\).
For a finite set \(\mathcal E\), choose \(|\epsilon_x|=1\) with
\(\epsilon_xq_x(v)=|q_x(v)|\). Then
\[
 \sum_{x\in\mathcal E}|q_x(v)|
   =\sum_{x\in\mathcal E}\epsilon_xq_x((1-A_h)^\ell v)
   \ll_{g,\ell}H_h^{B-\ell}p_{J_\ell}(v).
\]
Take \(\ell>B\) and let \(\mathcal E\) increase. The integrand is
bounded on the finite-volume target quotient. Over compact radical representatives the
same estimates hold with a common clearing ideal and
seminorms. This justifies Fubini in the central and vector
radicals and absolute unfolding of the surviving orbit.
On standard compact sets of source points the full-rank
test with the full source basis gives continuity of the
ordinary period by the same argument.

\paragraph{One real slice for all matched tests.}
Fix lower real vectors \(v\) on \((W_0,B_0)\) and \(z_0\) on
\((W_0,W_0)\). Near \(\operatorname{im}x_0\), choose a real
unitary section \(k(y)\) sending this plane to
\(\operatorname{im}y\). The off-diagonal Lie algebra blocks
\(Z,-J_B^{-1}Z^*J_{W_0}\) give derivative \(Z\) in the graph
chart, so the section exists by the inverse function
theorem. Extend it by cutting off its Lie algebra
coordinates and exponentiating. Choose a nonnegative
bump \(\sigma\) in the smaller chart with
\(\sigma(x_0)=1\). Put
\(P(x)=x(x^\dagger x)^{-1}x^\dagger x_0\) and
\(x^\flat=k(P(x))^{-1}x\), cutting off the inverse smoothly
away from the Gram matrices of the support.
In the mixed model take the large slice
\[
 \kappa\,\sigma(P(x))\sigma(x^\flat)
       \prod_\tau\overline{\det(x^\flat_\tau)_1}^{2\mu_\tau}
       \omega_{j-\mu}(1,k(P(x)))(v\boxtimes z_0)
\]
and the small slice
\(\kappa\,\sigma(x_0B)\prod_\tau|\det B_\tau|^{2(j+\mu_\tau)}v\).
The subscript \(1\) is the first \(b\)-block. The sections are
Schwartz by compact support in the mixed variable and
smoothness of the Weil action on the fixed Schwartz tensors.
Choose \(\kappa\) to match the integral of the small scalar
slice with the vacuum integral in the opposite Fourier
normalization. The scalar integral before multiplying by
\(\kappa\) is positive, and the same finite zero-slice
factor occurs on both sides. Thus the small opposite zero
slice is \(v\) for every finite test.

For a real target point \(h\), put \(y=P(h^{-1}x_0)\) and
\(\rho(h)=\sigma(y)\). On the support of \(\rho\),
\(hk(y)\) is block diagonal. Multiply \(h\) on the left by
the inverse block element \(p(h)=(hk(y))^{-1}\), with
finite component \(1\). For every invertible \(B\) this gives
\[
 (p(h)h)^{-1}x_0B=k(y)x_0B,\qquad
 P(k(y)x_0B)=y
\]
whenever the bump is nonzero. The projected plane is
independent of the choice of its basis. The second bump
is then \(\sigma(x_0B)\), and
\(\omega(1,p(h)h)\omega(1,k(y))=1\).
If either support condition fails, the relevant slice is
zero. Thus the same correcting translate works for all
\(B\) and for every finite datum. With \(z_B\) the idele
having entries \(\det B_\tau\) at infinity and \(1\) at
finite places, the real scalar ratio is
\[
 \rho(h)\frac{\prod_\tau\overline{\det B_\tau}^{2\mu_\tau}}
                  {\prod_\tau|\det B_\tau|^{2(j+\mu_\tau)}}
        =\frac{\rho(h)}{\nu^{\rm bc}(z_B)|z_B|^j}.
\]
The residual tensor factor integrates to the constant
equal-rank determinant period \(I_{\rm eq,\xi}(z_0)\).
The equal-rank calculation of Section~\ref{sec:cm-shallow-plane-means}
uses the same finite determinant test. A nonsingular index outside the
prescribed signature class has zero large slice by the
bump support and empty small orbit. A deficient-rank
index also gives zero on these prescribed slices.

\paragraph{Finite phase and quotient measure.}
For matching covectors in the standard test stack, let
\(B_D=(L_D,K_D,I_D)\), \(s=L_D^\vee\) and write
\(C_s(Z)=[s;Z]\). Then
\(\det C_s(Z)\det B_D=\det Z(K_D,I_D)\) on the
integral unit support. The finite completion gives the
phase \(\varepsilon_\xi=\prod_{w\in S}\chi_w(\det B_{D,w})\).
On a nonzero large slice the embedded integral orthonormal
columns extend to a basis of the target lattice. At split
places take the dual basis on the other half. At unramified
nonsplit places the unimodular complement has a unit norm
vector by nondegeneracy of the residue trace, and induction
using the unit norm map gives an orthonormal basis.
Thus the finite support in the block quotient is the image
of the full standard compact \(K_f^{\rm std}\).
At \(w\in S\) the determinant character from the moving covectors
under the compact translation cancels the twisted Weil unit
multiplier. At unselected places the compact fixes the
vacuum, also in the transported dyadic charts.

Use the Levi matrix \(q=\alpha_0 A_B Y_0\), with
\(Y_{0,f}k\) unitary for an integral invertible \(k\), and
write \(d_0=\det(\alpha_0 A_B)\). At the small block variable
\(u\), put \(X_f=(u^{-1}Y_0)_f\) and \(x=\det X_f\), regarded
as an idele with real component \(1\).
On the support \(X_fk\) is integral unitary, hence \(x\)
is a unit at each finite place. The two residual determinant
tests contribute the quotient
\[
 \prod_{w\in S}
 \frac{\chi_w^{-1}(x_w)}
      {\chi_w^{-1}(\overline{x_{\bar w}})}
       =\nu^{\rm bc}(x)^{-1}.
\]
The rank twists contribute \(\nu(\det u)^2\) in the
denominator, and the Levi ratio contributes
\(\nu^{\rm bc}(\det q)|\det q|^j\) in the numerator,
by the mixed-model action. Since
\(z_B=\det Y_0(\det u)^{-1}x^{-1}\),
\(\nu^{\rm bc}(\det u)=\nu(\det u)^2\), and
\(|\det u|=|x|=1\), the combined factor is exactly
\[
 \frac{\nu^{\rm bc}(\det q)|\det q|^j}
  {\nu^{\rm bc}(z_B)|z_B|^j\,\nu^{\rm bc}(x)\nu(\det u)^2}
       =\nu^{\rm bc}(d_0)|d_0|^j .
\]

Set \(G=U(B_0\perp W_0)(\mathbb A_{E^+})\),
\(L=U(B_0)(\mathbb A_{E^+})\),
\(H_1=U(W_0)(\mathbb A_{E^+})\) and
\(\Gamma=U(W_0)(E^+)\).
For the absolutely integrable unfolded term \(F\), disintegrate
the original Haar on \(G\) by the original product Haar
on \(H=L\times H_1\):
\[
 \int_{\Gamma\backslash G}F
   =\int_{H\backslash G}\int_L\int_{\Gamma\backslash H_1}
       F((u,h_1)h)\,dh_1\,du\,d\bar h .
\]
The equality is the quotient integral formula, applied first
to the absolute integrand. With a representative of the
outer coset fixed, change variables by the two components
of its correction \(p(h)\) in the inner integrals. Right
translation preserves both measures. The inner integrals
are the original small Fourier coefficient \(A_{\rm sm}\)
and the original equal-rank period. Hence the large
coefficient is
\begin{equation}
 \label{eq:cm-shallow-open-coeff}
 A_{\rm big}
   = R_0 (v_{\rm big}/v_{\rm sm})|d_0|^j
        \varepsilon_\xi\nu^{\rm bc}(d_0)I_{\rm eq,\xi}(z_0)
                                    A_{\rm sm},
 \qquad
 R_0=\int_{H\backslash G}\rho(h_\infty)
                      \one_{H_fK_f^{\rm std}}(h_f)\,d\bar h .
\end{equation}
Here \(v_{\rm big}\) and \(v_{\rm sm}\) are the fixed vacuum scalars.
The real bump and \(K_f^{\rm std}\) give compact support on the quotient,
and the weight is positive near the identity coset. Thus \(0<R_0<\infty\).
Its measure uses the full compact, fixed before the tame support varies. Formula~\eqref{eq:cm-shallow-open-coeff}
also holds when the equal-rank period is zero.

For the deep square, the upper ranks in this computation are
\[
 \dim\mathcal X=N+2+2h_-,\qquad
 \dim(B_0\perp W_0)=N+2+h_-,\qquad
 \dim B_0=h_- .
\]
The selected unit stack gives the same right inverse used in the
absolute estimate. For a covector test the right inverse comes
from the unit minor of the restriction to \(K_D^\perp\);
for the column test the adjoint at the mate gives the same
condition. The finite Haar disintegration uses the same
standard compact, including both dyadic halves. Thus
\eqref{eq:cm-shallow-open-coeff} gives the straight-point coefficient
at these ranks on the canonical mixed tests. The real slice in
the proof is constructed from \(v,z_0\); identifying its period
with the prescribed full deep period is the additional step in
Section~\ref{sec:deep-real-projections}.

\subsection{Primitive coefficients and the matched point tests}
\label{sec:cm-shallow-primitive}

\sectionopening{In this subsection, we establish the finite support and the split matching used in Section~\ref{sec:deep-real-projections}.}

We extend the self-dual coefficient of
Section~\ref{sec:cm-shallow-open-orbit} to the full kept group for the
canonical partners. We then apply the extension at the depths of the
shallow squares and the deep cells of Section~\ref{sec:cm-deep-exchange}.

Use \(\mathcal X=H^b\perp W_0\), \(n=\dim\mathcal X\) and \(a=n-b\).
For a deep square,
\[
 b=h_-,\qquad n=h_-+h_++2+2h_-,\qquad
 W_0=H\perp W,\qquad\nu=\nu_{ij,\xi}.
\]
The two line means use the extra plane \(H\). Write
\(S=S_M\cup\operatorname{supp}Q(\xi)\). The tame exponents have
absolute value in \([2,2m]\) on \(S_M\) and equal \(j+1\in[1,m]\)
on the added halves. Thus each residue character is nontrivial;
at \(\xi=1\) the old characters still occur. Inflate them to the
prescribed principal levels. The primitive Gram condition depends
only on the residual rank.

Let \(P\) be the finite places outside \(S\cup\overline S\).
Let \(\Psi_0(Y)=\chi^{-1}(\det(sY))\) on its integral unit
support and zero elsewhere. Write \(c_{\rm top,\xi}\)
for the scalar in \eqref{eq:cm-shallow-open-coeff}.
We use the difference \(\mathcal D\) of the large period and
\(c_{\rm top,\xi}\) times the small period.

\paragraph{The common section on the split full-rank spaces.}
Put \(F_S=\prod_{w\in S}E_w\), \(O_S=\prod_{w\in S}\mathcal O_w\)
and \(l(u)=\nu^{\rm bc}(u)|u|^{n/2}\) on \(F_S^\times\).
The test space consists of locally constant compactly supported functions
on the full-rank loci with
\[
 \Psi(Yu)=l(\det u)^{-1}\Psi(Y),\qquad
 \Phi(vX)=l(\det v)^{-1}\Phi(X)
 \quad (u\in\mathrm{GL}_b(O_S),\ v\in\mathrm{GL}_a(O_S)).
\]
On units the weight is the given tame determinant character.
For each of the two ranks choose simultaneous representatives of
left and right integral compact cosets in each compact double coset.
The two coset counts are equal by unimodularity, and every left
coset in a fixed double coset meets every right coset there.
Define
\[
 S_Y(\Psi)=\sum_r l(\det r)\Psi(Yr),\qquad
 S_X^{\rm cov}(\Phi)=\sum_r l(\det r)\Phi(r^{\mathsf t}X).
\]
For \(u\) integral invertible, replacing \(r\) by \(ru\) gives
the same summand by covariance. If \(L_Y Y=1\), the maps
\[
 r\longmapsto Yr,\qquad Y'\longmapsto L_Y Y'
\]
are inverse between \(\mathrm{GL}_b(F_S)\) and the bases of
\(\operatorname{im}Y\). The latter is closed in the full-rank locus.
The inverse image of the compact test support is compact, so only
finitely many cosets occur. The covector sum follows by transposition.

If \(Y,X\) are the first columns of \(k\in\mathrm{GL}_n(F_S)\)
and the last covectors of \(k^{-1}\), require
\begin{equation}\label{eq:cm-primitive-common-section}
 S_X^{\rm cov}(\Phi)=l(\det k)S_Y(\Psi).
\end{equation}
For integral primitive matched tests, choose bases \(Yb_0,a_0X\)
of their saturated lattices. They complete to an integral \(k_0\)
with \(\det k_0=\det k\det b_0/\det a_0\). In the two section sums
only the cosets of \(b_0\) and \(a_0^{\mathsf t}\), respectively,
can contribute. The matching law at \(k_0\) gives
\eqref{eq:cm-primitive-common-section}. Under the split translate
\[
 (\Phi,\Psi)\longmapsto
 (l(\det g_S)\Phi(\,\cdot\,g_S),\ \Psi(g_S^{-1}\,\cdot\,))
\]
the section relation at \(k\) is the relation at \(g_S^{-1}k\)
multiplied by \(l(\det g_S)\).

The large period factors through this column section. To see this,
write \(X^{\mathsf t}=Y_0t\) with \(Y_0\) an integral basis of its
saturated column lattice. The coset \(\mathrm{GL}_a(O_S)t\)
is locally constant on the full-rank locus: a sufficiently small
change in \(X^{\mathsf t}\) is an integral change of ambient basis
congruent to one. Partition the support of \(\Phi\) by these
cosets. There are finitely many pieces \(\Phi_r\), given by
\(tr^{-1}\in\mathrm{GL}_a(O_S)\). The target change of variable
in the Weil integral sends each piece to
\(\Phi_r(r^{\mathsf t}X)\) on primitive integral covectors, with
factor \(l(\det r)\). The target Haar is right invariant, so summing
gives the period of \(S_X^{\rm cov}(\Phi)\) on the primitive locus,
extended by zero. Equation~\eqref{eq:cm-primitive-common-section}
determines this function from the column test alone.

Writing \(u_g=\det g_S\), the common Weil multiplier is
\[
 \bigl((\nu^{\rm bc})^{-1}\upsilon_E^b\bigr)(u_g)^{-1}
 |u_g|^{a/2}l(u_g)^{-1}
     =(\upsilon_E(u_g)|u_g|^{1/2})^{-b}.
\]
On the small side the determinant is \(\bar u_g^{-1}\) at
the mates, and \(\upsilon_E(u_g\bar u_g)=1\) gives the same
multiplier. Thus the kernel of \(\mathcal D\) is stable under the
split translates. Absolute integration at a fixed translate follows
by changing the kept point and then using the original compact
test. The argument uses the same quotient Haar on every piece.

\paragraph{The two opposite line means.}
For \(f=\mathcal D(\Psi_0)\) let \(F_T(g)\) denote its central
coefficient with the positive Fourier factor
\(\psi_E(\operatorname{tr}(TM))\). A nonzero coefficient
requires \(T^*=-T\), since Hermitian parameters act trivially.
Let \(n_+(a),n_-(b')\) be the two shifts from the extra
hyperbolic plane of \(W_0\). Their commutator is the
central shift with parameter \(-a^*b'\), in the order
\(n_+(a)n_-(b')\). For fixed \(g\) take the mean in \(b'\)
of \(F_T(n_-(b')n_+(a)g)\). Translating \(a\) by a
rational \(a_0\) reads the Fourier coefficient of this
integrand at \(-Ta_0^*\) in the \(b'\) variable, by
rational automorphy and the commutator. For invertible
\(T\) these are all characters of its compact additive
quotient. Fourier uniqueness gives equivalence of
identical vanishing of either family of opposite means
and vanishing of the central coefficient along the
corresponding translations. Both means use probability
Haar.

There is a useful split invariance of a partial mean with the
standard datum. For an extra-line vector \(u\) and
the fixed adjoint covector \(s\), the averaged shift gives
invariance under \(Y\mapsto Y+u w sY\) by the determinant-one
split covariance and translation of the opposite line mean.
Here \(su=0\). For a covector \(r\) with \(ru=0\), average
over \(Y\mapsto Y+u r z sY\), where \(z\) runs over integral
matrices of size \(\dim\mathcal X\) by \(b\).
If \(Y+u\rho\) belongs to the support for some \(\rho\),
then \(sY\) is an integral unit matrix and
\(z_0=(Y+u\rho)(sY)^{-1}\) is integral. The equality
\[
 Y+urY+urzsY=Y+ur(z+z_0)sY
\]
shows that the mean is invariant under \(Y\mapsto Y+urY\).
If the affine slice misses the support both averages are
zero. This argument establishes these rank-one shears on
the chosen component with the matched action on its mate.

In particular these shears include the centre of the
extra-line radical at the selected split places.
Its rational centre commutes with the integrated root
shifts and the \(D\)-centre, so it fixes the mean by
automorphy. The centre is additive over \(E^+\).
Its rational points together with its selected local
factors are dense in its adeles by additive strong
approximation. Continuity gives invariance by the
full centre. Averaging over it keeps the same value
and gives the coefficient of the bordered index
\(\operatorname{diag}(0,T)\) on the combined isotropic
basis. The mixed central blocks are the root shifts
already integrated in the partial mean. This step
again uses probability Haar.

\paragraph{The block from the opposite line.}
Write \(F=E^+\), choose either extra isotropic line \(Eu\),
and let \(Ev\) be its chosen dual. In the order \(u,M,v\),
where \(M=(Eu\oplus Ev)^\perp\) has Hermitian matrix \(J_M\),
the line radical \(N_u\) consists of
\[
 n(x,z)=
 \begin{pmatrix}1&-x^*J_M&z\\0&I_M&x\\0&0&1\end{pmatrix},
 \qquad z+\bar z=-x^*J_Mx .
\]
The block \(x\) sends the opposite line into \(M\). The law
\[
 n(x,z)n(x',z')=n(x+x',z+z'-x^*J_Mx')
\]
identifies the adelic quotient by the centre with \(M(\mathbb A_E)\).
A continuous section is
\(n(x)=n(x,-c_{\rm tr}x^*J_Mx)\), using the original
\(c_{\rm tr}+\bar c_{\rm tr}=1\).

Let \(\mathcal B_T(g)\) be the bordered central coefficient
above, on the combined isotropic basis \(B=(u,K_D)\) with
index \(T_B=\operatorname{diag}(0,T)\). For a rational
\(n\in N_u(F)\), its action on \(B\) is
\(m=\left(\begin{smallmatrix}1&r\\0&I_b\end{smallmatrix}\right)\).
It conjugates the central parameter of \(B\) by
\(C\mapsto mCm^*\), and \(m^*T_Bm=T_B\).
The automorphism \(C\mapsto mCm^*\) preserves the probability
Haar of the rational additive quotient. By rational automorphy,
\[
          \mathcal B_T(ng')=\mathcal B_T(g')
          \qquad(n\in N_u(F),\ \text{every }g').
\]
The whole adelic centre of \(N_u\) fixes \(\mathcal B_T\)
at every point, since its translation is in the \(u,u\) block
of the bordered coefficient, where the character is trivial.

Choose one old split pair \(w_*,\bar w_*\), with \(w_*\)
the chosen half in the column test. Take \(x\) supported
at the \emph{mate} \(\bar w_*\) as an \(E\)-adele. In the
\(w_*\) matrix one has \(x_{w_*}=0\), while
\((-x^*J_M)_{w_*}\) is an arbitrary covector on \(M_{w_*}\).
Also \(x^*J_Mx=0\). Thus at the chosen half \(n(x)\) is
exactly a shear with image \(E_{w_*}u\), and its mate
is determined by unitarity.

For clarity, the local shear argument applies directly to
\(\mathcal B_T\). At the fixed \(g\) pull the mixed central
shifts of \(B\) to the finite datum by split covariance.
Their determinant is one and their \(T_B\) character is
trivial. On columns they are the restricted shears
\(Y\mapsto Y+(g^{-1}u)w sY\), since \(g\) fixes the fixed
\(D\)-basis at the selected pair. The compact averaging
calculation above extends them for \(\Psi_0\) to
every covector annihilating \(g^{-1}u\). Conjugating the displayed
\(w_*\)-shear by \(g\) gives a shear of that form. Hence
\[
 \mathcal B_T(n(x)g)=\mathcal B_T(g)
             \qquad(x\text{ supported at }\bar w_*).
\]
Both evaluations use the same split section and twist.

Additive strong approximation over \(E\) away from
\(\bar w_*\) gives
\[
 \overline{M(E)+M(E_{\bar w_*})}=M(\mathbb A_E),
\]
with the second factor embedded at \(\bar w_*\)
\cite[Corollary~25.17, p.~10]{SutherlandAdeles}.
Indeed approximate at all other places by a rational vector
and use the free \(\bar w_*\)-component to correct the error
there. Choose \(q_l+y_l\to x\) with \(q_l\in M(E)\) and \(y_l\) supported
at \(\bar w_*\). Since \(n(q_l)n(y_l)\equiv n(q_l+y_l)\) modulo
the centre, central invariance and continuity give
\begin{equation}
 \label{eq:cm-shallow-line-radical}
 \mathcal B_T(n(x,z)g)
    =\lim_l\mathcal B_T(n(q_l)n(y_l)g)
    =\mathcal B_T(g)
                   \qquad(n(x,z)\in N_u(\mathbb A_F)).
\end{equation}
In particular this covers \(x\) supported at \(w_*\),
whose chosen-half matrix has the opposite-line block
and zero first covector block. The same proof applies when the
extra lines are interchanged. Strong approximation is on
the additive \(E\)-space \(M\), with a single place of \(E\)
omitted.

During integral flag reduction the left radical factor
is supported in \(P\). Both the original point and its
translate therefore have the same \(D\)-basis at
the selected pairs, where the partial mean equals
\(\mathcal B_T\) by the centre calculation above.
Equation~\eqref{eq:cm-shallow-line-radical} preserves
that partial mean. The right integral compact move
preserves it by the original level of the integrand.
No further quotient averaging or change of class measure
is involved.

\paragraph{Integral minimum and the self-dual test.}
At \(P\), intersect the transported isotropic flag with
the integral lattice, take successive saturated bases and
complete them to an integral Witt basis. For a primitive
isotropic vector \(e\) choose an integral dual \(v\) and
replace it by \(v-ze\) with
\(z+\bar z=h(v,v)\). The trace is onto at every nonsplit
unramified place, and at split places use paired bases.
This completion works at the dyadic pairs as well.
By \eqref{eq:cm-shallow-line-radical}, the compact and radical
moves preserve the nonzero shifted mean. Afterwards,
the action on the chosen bases has block matrices
\(t,t',\gamma\), with \((t')^*t=1\) on the two line
coordinates. The points at the selected halves can be
kept fixed on the chosen \(b\)-plane.

Suppose the primitive coefficient is nonzero. At a
straight point with nonzero shifted mean set
\(C=\delta_{\rm W}^{-1}\gamma^*T\gamma\) at \(P\).
The original level allows the translation with parameter
\(M-M^*\) for \(M=zE_{ji}\), \(z\in\mathcal O_w\), at
each \(w\in P\). Since \(T'=\gamma^*T\gamma\) is skew,
\[
 \tfrac12\operatorname{Tr}_{E/E^+}\operatorname{tr}(T'(M-M^*))
    =\operatorname{Tr}_{E/E^+}\operatorname{tr}(T'M).
\]
Thus the test reads \(\psi_{E,w}(\delta_{{\rm W},w}zC_{ij,w})\).
At a split place one may vary one component of \(M\) with
the other zero. Self-duality forces integrality of \(C\)
entry by entry, including above \(2\). Minimize
\(I(C)=\prod_{w\in P}q_w^{v_w(\det C)}\) among such
straight points. This is a positive integer. Either
orientation of the line mean can be used in taking this
minimum, since both line shifts fix the \(b\)-plane
and their Fourier interchange detects nonvanishing.

On the support of the plus mean
\(\gamma^{-1}a^*t\in\mathcal O_P^b\).
Indeed, straighten its shifted point. If the new
block is \(\gamma'\), the blocks of the inverse compact
move give \(-a^*t=\gamma'M_{21}\) and
\(\gamma=\gamma'M_{22}\). Failure of integrality forces
a nonunit \(\det M_{22}\). But the newly straightened
Gram \(C'\) is integral, and
\[
 C=M_{22}^* C'M_{22},\qquad
 I(C)=I(C')\prod_{w\in P}q_w^{2v_w(\det M_{22})}>I(C').
\]
The product counts both members of each split pair.
The minus mean likewise has support
\(\gamma^{-1}(b')^*t'\in\mathcal O_P^b\).
For \(Cx\in\mathcal O_P^b\), choose \(a\) supported at
\(P\) with \(a^*=\gamma x(t')^*\) there.
The minus multiplier has scaled argument
\(-(\gamma^{-1}(b')^*t')^*Cx\), which is integral on
that support. Thus this translation is a period of the
plus mean by the Fourier interchange. Subtracting its
integral support conditions at a nonzero value and at its
translate gives \(x\in\mathcal O_P^b\).
Apply this to the columns of \(C^{-1}\).
The minimizing Gram is unimodular at all places of \(P\).

The selected coefficient is primitive by assumption, so
\(\delta_{\rm W}^{-1}T\) and its inverse are integral
there and at the mates by Hermitian adjunction.
Write \(T=j_{\rm W}\beta\) and \(q=\alpha_0 q_0\) in the
central chart, so the resulting finite Hermitian Gram is
\((q_0^*\beta q_0)_f\). It is unimodular everywhere.
The local integral basis argument of
Section~\ref{sec:cm-shallow-open-orbit} gives orthonormal
bases at the finite places. If \(\beta\) has the prescribed
real signatures, Landherr's theorem gives
\(\beta=c^*J_Bc\) over \(E\) \cite[pp.~246--247]{LandherrHermitian}.
The rational Levi change by \(c\) sends the index to
\(j_{\rm W}J_B\) and the point to Levi matrix
\(\alpha_0 c q_0\). The change \(M\mapsto cMc^*\)
preserves probability Haar on the rational additive
quotient. The new point satisfies the self-dual condition
of \eqref{eq:cm-shallow-open-coeff}, since
\((A_B^{-1}cq_0)_f\) is unitary after an integral change
of basis. Here the shifted point with nonzero coefficient
is in the \(D\)-parabolic: both line shifts fix the \(D\)-plane.
Its remaining coordinates are the retained \(W_0\) point and
the vector radical. In the open calculation the vector radical
displaces the small block by \(d_c\) on both sides, with zero
displacement on \(W_0\). The retained \(W_0\) point occurs in
the small functional and in the equal-rank period; the latter
is constant by Section~\ref{sec:cm-shallow-plane-means}.
Therefore the self-dual formula applies at this very shifted
point. It gives zero for the coefficient of \(\mathcal D(\Psi_0)\). For other signatures the fixed
real slice has empty support as above. In the anchor
argument for arbitrary real vectors use the signed
stabilizer vanishing proved below. Thus the primitive
test follows from the integral reduction and the
self-dual coefficient identity.

\paragraph{Residue detection and the point tests.}
In the opposite ordering write the central shear as
\(L z K^\vee\), with \(s=K^\vee\). Set
\(\Psi_z(Y)=\Psi_0(Y+Lz K^\vee Y)\).
At points trivial on the selected pairs, split covariance
and the central character give
\[
 F_T(g;\Psi_z)=
 \psi_S(\operatorname{tr}((\delta_{\rm W}^{-1}T)_S z))
                         F_T(g;\Psi_0),
\]
where \(\psi_S\) is self-dual in the integral coordinates.
Invariance of \(\Psi_0\) under integral \(z\) forces
integrality of \((\delta_{\rm W}^{-1}T)_S\) whenever
the coefficient is nonzero. Sum the tests with
\(z=\varpi^{-1}\widetilde r\) and weight
\(\chi^{-1}(\det r)\) over residue matrices \(r\),
extended by zero on singular matrices, to form \(B\).
If the scaled index is singular at some residue factor,
the change \(r\mapsto ur\), with \(u\) fixing the
frequency on the right and scaling a line in its kernel,
preserves the trace phase. Choose its determinant with
nontrivial \(\chi\)-value. This forces the residue sum
to vanish. This includes singular rational indices.
For a primitive index use the preceding primitive test.
Then all central coefficients of \(\mathcal D(B)\)
vanish at points with real component \(1\), selected
components \(1\), and arbitrary unselected components.
The central characters exhaust the compact centre in the
\(M-M^*\) chart, so Fourier uniqueness gives \(\mathcal D(B)=0\)
at those points. To extend to an arbitrary kept point \(g\), choose
rational elements whose components approximate \(g\) at infinity and
at the selected split places. The Cayley map from the skew Hermitian
Lie algebra identifies dense open sets and gives this weak
approximation by approximation in a rational vector space. For each
such rational element \(q_l\), use a point with components
\((q_l^{-1}g)_P\) at the unselected places and identity at infinity
and the selected places. Its left translate by \(q_l\) agrees with
\(g\) at every unselected place and tends to \(g\) at the other
places. Automorphy and continuity give \(\mathcal D(B)(g)=0\).

The split translate \(J(Y)=B(-\varpi^{-1}Y)\) is
a nonnegative integer multiple of
\(\chi^{-1}(\det pY)\) on integral unit support,
for \(p=L^\vee\). Indeed a contributing argument \(X\)
of \(\Psi_0\) satisfies
\[
        Y=L\widetilde r\,K^\vee X-\varpi X,\qquad
        pY\equiv rK^\vee X\bmod\varpi .
\]
At \(Y_0=L-\varpi K\) the term \(r=1\) contributes,
so \(pY_0=I_b\) and \(J(Y_0)>0\).
The compact spanning average of
Section~\ref{sec:cm-shallow-exchange}, with \(J\) as generator,
uses just this support, its determinant character and
positivity at \(Y_0\). It puts all prescribed point tests
in \(\ker\mathcal D\), including the forward
complementary point and the primitive companion tests
in the reversed Fourier extension. The singular determinant
blocks in that extension have zero tested value by the
stabilizer argument in Proposition~\ref{prop:cm-s3-shallow-squares}.
All additive integrals here are probability
quotient integrals or the stated finite sums. The averages
used for spanning divide by a positive scalar on each
test and produce no change to the open-orbit scalar
or class measures.

\paragraph{The prescribed deep levels.}
Taking the \(h_-+1\) probability line means of the canonical
identity just obtained gives the standard partner identity on
\(W\), with the original small real vector as its successive zero
slice and the large real vector obtained by the successive cone
integrals. Every large line factor is nonzero along this descent:
\eqref{eq:cm-deep-plane-ranks} has \(s_\ell>1\), the finite Gauss
factor is nonzero, and the Euler product is nonzero in this
half-plane. If \(c_0=c_{\rm top,\xi}\), the resulting scalar is
\[
 c_{h_-+1}
     =c_0\prod_{\ell=1}^{h_-+1}
                     \frac{\kappa_{A,\ell}}{\gamma_{{\rm pl},\nu,\ell}} .
\]
This identity of periods allows a zero \(c_0\).

For the deep ring \(R=\mathcal O_E/(\mathfrak bQ(\xi))\),
apply the split dilation of Section~\ref{sec:cm-shallow-exchange}
at the actual exponent \(v_w(\mathfrak bQ(\xi))\) of each selected
half. Let \(\Psi\) be the prescribed determinant-equivariant
column function for a fixed remaining line variable. By
\eqref{eq:cm-deep-completion-support}, its columns are split
injections over every factor of \(R\). Its pullback
is primitive integral, and reduction of its complementary covectors
commutes with completion: an integral lift of an invertible residue
matrix has unit determinant. After applying the dilation on both
sides, the period identity gives the matching
\(\Phi(X)=\chi(\det k)\Psi(Y)\) over \(R\) with the same scalar
\(c_{h_-+1}\). For a fixed line value, the factor
\(|R_Q|^{h_0}\one_{v'_Q=0}\) in \eqref{eq:cm-s3-first-new-line}
multiplies the column function in this finite expansion.
This scalar leaves the split-injection condition on the support
unchanged. For a primitive block read at the mate use the
transposed paired chart.

At a factor that is a residue field, right determinant equivariance
also gives a support criterion. If \(\ker Y\ne0\), choose a line in
\(\ker Y\), and let \(u\) scale it by \(\alpha\) and fix a
complement. Since \(Yu=Y\), one has
\[
 (1-\chi_w(\alpha)^{-1})\Psi(Y)=0.
\]
A choice with \(\chi_w(\alpha)\ne1\) forces \(\Psi(Y)=0\).
This applies to an equivariant column function with the other
variables held fixed, for example when the line value is zero
and the change of basis preserves its test. It is a condition on
the completed column function and gives no condition on an individual
unweighted true vacuum factor. At an old deeper factor one needs the
split-injection condition separately. For instance, over
\(\mathcal O_w/\varpi_w^2\) the rank-one column \(\varpi_w\) has
stabilizer \(1+\varpi_w\mathcal O_w\) modulo \(\varpi_w^2\), on
which the inflated tame character is trivial. Thus equivariance
there is compatible with a nonzero value at an imprimitive column.
The original array excludes such old columns by the
inclusion and vertical-edge induction of
Section~\ref{sec:initial-completion-data}. Thus the application
to this array uses the inclusion and complementary-block
induction on the full ring. At the added residue fields,
\eqref{eq:cm-deep-removed-cov} also gives the equivariance
criterion when the removed-node group acts with the other
variables fixed.

\subsection{The one-plane constant terms}
\label{sec:cm-shallow-plane-means}

\sectionopening{In this subsection, we compute the two radical means that normalize the exchanges of Section~\ref{sec:cm-shallow-exchange}.}

Use the original two shallow orders with \(\nu=\lambda_\xi\),
or the original deep canonical order with \(\nu=\nu_{ij,\xi}\).
At a removal write the adapted source and large target as
\(\widetilde W=H\perp W_1\), \(\widetilde V=H\perp V\).
Put \(N_1=\dim W_1\), \(h=\dim V\), and \(e=h-N_1/2\).
The small target \(U\) is unchanged. The rank-\(N_1\)
twist is \(\nu^{-1}\upsilon_1^{N_1/2}\).
Use the rank-\(N_1+2\) twist on the upper kernels.
All finite bases and measures are those of
Section~\ref{sec:cm-shallow-open-orbit}.
If an upper target is presented in a different
basis, identify it with \(H\perp V\) by its real signatures
and standard finite Hermitian forms, using Landherr's
theorem \cite[pp.~246--247]{LandherrHermitian}.
The resulting adelic basis change transports its rational
group by conjugation, with counting measure, and uses the
original ambient Haar. In the normalizations of the
rational theta functional this transports the period up
to a unit scalar, which is kept in the slice factor.
For the standard paired datum \(p\), the fixed upper
covectors are \(p\operatorname{pr}_{W_1}\) in the
chosen middle dual basis. The two constant terms are
\begin{equation}
 \label{eq:cm-shallow-two-constant-terms}
 \operatorname{CT}_H\Theta^+_{\rm old}(1,g)
       =\gamma_{\rm pl,\nu}\Theta^+_{\rm new}(g),
 \qquad
 \operatorname{CT}_H\Theta^-_{\rm old}(1,g)
       =\kappa_A\Theta^-_{\rm new}(g).
\end{equation}
Here \(\operatorname{CT}_H\) is the probability mean on
the source line radical quotient. On the small side the
lower vector is the zero slice. On the large side it is
the cone integral in the indicated Fourier model below.

\paragraph{The radical action and the small slice.}
In the source order \(K,W_1,L\), write a Hom variable
as \((x,Y,y)\) on the three blocks. In the right source
action the radical matrix
\[
 \begin{pmatrix}1&-c^*J_{W_1}&z\\0&1&c\\0&0&1\end{pmatrix},
 \qquad z+\bar z=-c^*J_{W_1}c ,
\]
sends these blocks to
\((x,Y-xc^*J_{W_1},y+Yc+xz)\).
At a chosen split half the normalized untwisted action
of this unipotent is substitution by that matrix on the
right. All determinant twists are one on it.
Pair \(y\) with its mate coordinate \(\eta\), using the
target Gram identification and the original scaled
additive character \(\psi_w\). If
\(\widehat f(x,Y,\eta)=\int f(x,Y,y)\psi_w(\eta y)\,dy\),
then the substitution \(y'=y+Yc+xz\) gives exactly
\begin{equation}
 \label{eq:cm-shallow-split-unipotent}
 \widehat{\omega(n(c,z))f}(x,Y,\eta)
   =\psi_w(-\eta(Yc+xz))\widehat f(x,Y-xc^*J_{W_1},\eta).
\end{equation}
All entries in this formula are in the chosen half,
with \(c^*\) read from its mate. Put
\(A=-xc^*J_{W_1}\) and \(B(Y)=-\eta Yc\). In Weyl
convention the operator
\(\psi_w(B(Y+A/2))\widehat f(Y+A)\) leaves the scalar
\(\psi_w(-\eta x(z+c^*J_{W_1}c/2))\) in
\eqref{eq:cm-shallow-split-unipotent}. Thus the
remaining scalar is exactly the character of the
skew central coordinate.

The same computation in a rational mixed polarization
uses the modulation on the dual \(y\) and the Weyl
operator on the residual symplectic space. Equivalently
the Weyl commutation law applied to the three Hom
blocks gives the residual displacement
\(-xc^*J_{W_1}\) and the central correction with skew
parameter \(z+c^*J_{W_1}c/2\). These operators implement
the displayed symplectic action and obey the radical
group law by the Weyl product formula. The normalized
elementary Fourier and quadratic multipliers are in
the Schr\"odinger convention of \cite[Ch.~I, no.~13, especially equation~(16)]{WeilOperators}.
A scalar discrepancy of two such radical actions
is a character. Both are covariant under the source
line dilation, and conjugation by its factor \(2\)
scales the vector and centre by \(2\) and \(4\).
Its commutators generate the radical, so this character
is trivial. The half in the Weyl phase is a field
coordinate of the Fourier formula. The self-dual
finite slice measures use the original integral boxes.

In the centre, \(z=-j_{\rm W}^{-1}Z\), \(Z=\bar Z\),
gives the multiplier \(\psi_E(Zh(x,x)/2)\) in the
rational mixed normalization of \cite[Section~17.2, pp.~204--205]{Dirichlet}.
The normalized central average retains exactly
\(h(x,x)=0\), by the same trace orthogonality as in
Section~\ref{sec:cm-shallow-open-orbit}. The radical
has determinant one. For retained nonzero \(x\), the
translations \(xc^*J_{W_1}\) form an isotropic
Heisenberg subgroup. Replacing \(x\) by a rational
multiple changes its additive radical coordinates by a
rational automorphism and preserves the probability mean.

For the small side, transposition to the chosen mate
identifies the projected upper covectors with the
inclusion of the lower ones. In the mixed slice the
removed column thus has the integral vacuum and
the retained test is \(\chi^{-1}(\det(pZ))\)
on its integral unit support. The nonzero line
functional is invariant under modulations pairing
with \(x^*Z^{\mathsf t}\) in the split coordinates.
Since \(pZ\) is invertible there, \(Z\) has a left
inverse and \(Z\bar x\ne0\) for a nonzero line column
\(x\). Thus the displayed covector is nonzero.
Partition the compact open test support by modulations
constant and different from one. Each piece evaluates
to zero under the invariant functional. Thus only \(x=0\)
remains. The retained source and target action is the
rank-\(N_1\) action: the contribution of the removed
pair to the rank exponent is one power of \(\upsilon_1\).
The finite zero slice is \(\kappa_A\) times the lower test,
with \(\kappa_A\ne0\) the vacuum factor. The radical quotient and the
self-dual box both have mass one, which gives the small identity in
\eqref{eq:cm-shallow-two-constant-terms}. For \(U=0\) the zero term
has the specified zero-group measure.

\paragraph{Large slice and the exact finite factor.}
At a selected old half, setting \(x=0\) gives a zero column
in the square determinant test. Thus the \(x=0\) term vanishes
both before and after Fourier transform in the opposite column.
The same old half works in the deep square
\cite[Section~36.1.3, large radical mean, pp.~464--465]{Dirichlet}.
For a nonzero isotropic \(x\) in the large target,
use the rational target line through \(x\).
In the polarization with retained target quotient
\(x^\perp/Ex\), the \(c\)-mean is the zero coefficient
in the target-line dual variables. In the opposite
polarization the same coefficient is the integral in
their Fourier duals. Both give the lower theta
functional on \(\operatorname{Hom}(W_1,V)\).
On \(\operatorname{Hom}(H,H)\), for block entries
\((a,b,c,d)\) in the displayed order, the trace against the
adjoint in the two hyperbolic bases is
\(\bar a d'+\bar d a'+\bar b c'+\bar c b'\).
The diagonal entries are therefore Fourier dual, as
are the two off-diagonal entries.

The split calculation can be read before adjoining \(p\).
In the chosen target block order \(K_V,V,L_V\), for the line
vector \(x=aK_V\) one fixes the first column at
\((a_w,0,0)^{\mathsf t}\). The Fourier frequency of the
last column is zero in its \(K_V,V\) components and is the
conjugate line parameter in its \(L_V\) component.
In the retained source columns the Weyl operator in
\eqref{eq:cm-shallow-split-unipotent} translates the
\(K_V\) component and modulates the \(L_V\) component.
Partial Fourier transform of the first component converts its
translations to modulations. Orthogonality over the
rational vector radical therefore sets the last component and
this Fourier frequency of the first component to zero. The first component
is integrated at frequency zero. The residual entries
are exactly the lower matrix \(Y\).

For the remaining two diagonal entries \(A,D\), keep this
same complementary zero term in both polarizations.
Let \(G(A,D)\) denote the resulting integral of the
chosen-half test with these entries fixed. It can have
values in the retained Schwartz space. At the split pair
write the two line coordinates as \(a_1,a_2\) after
identifying the mates and absorbing the fixed coefficient
into \(\psi_w\). The positive slice is
\(F_+(a_1,a_2)=\int G(a_1,D)\psi_w(a_2D)\,dD\).
The scaled skew trace pairing between the two scalar
polarizations is \(\psi_w(a_1b_2-a_2b_1)\).
Self-dual Fourier inversion in \(a_2\) gives
\begin{equation}
 \label{eq:cm-shallow-scalar-fourier}
 \int F_+(a_1,a_2)\psi_w(a_1b_2-a_2b_1)\,da_1\,da_2
       =\int G(A,b_1)\psi_w(b_2A)\,dA .
\end{equation}
Thus the negative slice swaps the two diagonal scalar
roles and keeps the same complementary integrations.
The scalar Fourier identity is in the rational residual
line with its chosen additive duality. Away from the
selected split factors it follows by the same partial
Fourier inversion with the retained variables held
fixed. In particular at an unselected dyadic pair
the integral boxes at zero are returned with mass one.
For the rational scalar theta sum the Fourier change
preserves the normalized distribution by adelic
Poisson summation. The negative slice is defined by
this Fourier inversion in the same bases.

On adjoining the fixed covectors the two split stacks are
\[
 \begin{pmatrix}a&z_1&0\\0&[p;Y]&z_2\\0&0&u\end{pmatrix},
 \qquad
 \begin{pmatrix}u&z_1&0\\0&[p;Y]&z_2\\0&0&a\end{pmatrix}.
\]
Here a free upper-right entry, if retained in the
integral, is also at zero frequency. The deleted
coordinates of \(p\operatorname{pr}_{W_1}\) are zero.
The fixed unit changes restoring the
source and target blocks contribute a common phase
\(\varepsilon\) from their determinant. The
determinant in either order is \(au\det[p;Y]\).
Thus the free boxes contribute mass one and
Fourier inversion in \(u\) has frequency \(\bar a\).
At a selected half \(w\) this gives
\[
 \int_{\mathcal O_w^\times}\chi_w(u)^{-1}
         \psi_w(\bar a_wu)\,du
   = g_w\chi_w(\varpi_w\bar a_w)
            \one_{\varpi_w\bar a_w\in\mathcal O_w^\times},
 \qquad |g_w|^2=q_w^{-1}.
\]
For integral frequency the sum of the nontrivial
character is zero. For deeper frequency the additive
integral on each residue coset is zero. At valuation
\(-1\), rescaling the residue variable gives the stated
Gauss sum with additive weight \(q_w^{-1}\).
Together with \(a_w\in\mathcal O_w^\times\) this
gives the finite line factor
\[
 \mathfrak g F_\varpi(a_f),\qquad
 \mathfrak g=\varepsilon\prod_{w\in S}g_w,
 \qquad
 F_\varpi(a_f)=\chi^{-1}(a_S)\chi((\varpi\bar a)_S).
\]
The support is the two unit conditions just displayed,
and integrality away from \(S\cup\bar S\).
Away from the selected pairs the zero slices and their
Fourier transforms are the original unit vacuum boxes.
The two components of the polarized pairing at each
dyadic pair have the same integral-box normalization.
The retained determinant test is the same \([p;Y]\)
in both signs, and both line functions vanish at zero.

\paragraph{Grouping, the modular factor and the two exponents.}
Witt extension gives a single rational orbit of
isotropic target lines. Group nonzero rational vectors
on that orbit by their lines first. For the chosen line
\(L_V\) in \(\widetilde V\), a target radical element
fixes its vector and acts trivially on \(L_V^\perp/L_V\).
On the target zero term it therefore acts by a
scalar character. Conjugation by line dilation by
\(2\) scales its vector coordinate and centre by \(2\)
and \(4\). The commutators generate the radical,
so this character is trivial. The grouped line term
descends to the target radical quotient and the
two Levi quotients. In the inverse line coordinate
\(a\), target Levi conjugation on the radical is
\[
 (c,z)\longmapsto(h_0c/\bar a,z/(a\bar a)).
\]
Here \(c\) has \(h\) coordinates over \(E\) and \(z\)
has one over \(E^+\). With normalized idelic absolute values, the radical Jacobian and
the quotient density are
\[
 \bigl|\det(\operatorname{Ad}|_{\rm rad})\bigr|
     =|a|_{\mathbb A_E}^{-(h+1)},\qquad
 |a|^{h+1}d^\times a
\]
with the fixed radical-volume and compact factors.
Dilation of the retained dual line acts by \(\bar a^{-1}\) in
\(N_1\) coordinates. Multiplying by the Weil half-density
\(|a|^{-N_1/2}\) gives the exponent \(h+1-N_1/2=e+1\).
Fourier inversion in the remaining scalar sends it to
\(1-(e+1)=-e\). In the first model the intrinsic
target-line phase is \(\upsilon_E(a)^{N_1}\),
from the Levi block \(a^{-1} I_{N_1}\) on the
adjoint of the retained line coordinates.
The rank-\(N_1\) twist evaluated at the target
determinant \(\bar a/a\) supplies
\(\nu^{\rm bc}(a)\upsilon_E(a)^{-N_1}\).
Their product is \(\nu^{\rm bc}(a)\). In particular
at a real place the Levi on that retained target
line has intrinsic factor
\((a_\tau/|a_\tau|)^{-N_1}|a_\tau|_{\C}^{N_1/2}\)
for the direct line dilation. The rank twist multiplies
the phase by \((a_\tau/|a_\tau|)^{N_1-2\mu_\tau}\).
This is the inverse of the phase of \(\nu^{\rm bc}(a_\tau)\).
The same cancellation with the finite unit factors
is read in the polarized determinant datum above.

In the equal-rank case \(h=N_1\) we can put a source
Levi \(m(u)=\operatorname{diag}(u,1,\bar u^{-1})\)
before \(g\). Its line substitution is \(x\mapsto xu\)
on \(h+2\) coordinates over \(E\), with half-density
\(|u|^{(h+2)/2}\). Its intrinsic splitting factor
\(\upsilon_E(\bar u)^{-(h+2)}=\upsilon_E(u)^{h+2}\)
cancels the rank-\((h+2)\) source determinant factor,
leaving \(\nu^{\rm bc}(u)\).
Since \(e+1=h+1-h/2=(h+2)/2\), the two absolute
powers combine to \(|au|^{e+1}\). The line argument
and idele character are also \(au\). This computes
the source Levi dependence before any claim of
equal-rank constancy. For unequal ranks take \(u=1\).

With \(h_0\) a lower target point and \(k\) an upper compact
point, denote the lower theta evaluation with the positive
line slice at \(a\) by \(\ell_+(a;h_0,k)\).
Write \(\ell_-\) for the other Fourier model.
After taking the common complementary zero term,
the remaining scalar line and its dual are paired
by the self-dual trace Fourier transform, with
conjugation on the dual coordinate. The lower rational
theta sum commutes with this transform: the sum of
absolute Schwartz values over the retained rational
lattice preserves every Schwartz seminorm in the line
variable by increasing the order of decay in the
lattice variables. Equivalently the rational evaluations
in the two opposite line polarizations are the two
Fourier expansions of the same residual theta
functional, with zero coefficients given by the
probability additive means. Thus adelic Poisson
\cite[Lemma~4.2.4 and Theorem~4.2.1]{TateThesis} gives
\[
 |a|\sum_{\beta\in E^\times}\ell_+(\beta a;h_0,k)
       =\sum_{\beta\in E^\times}\ell_-(\beta\bar a^{-1};h_0,k).
\]
The factor \(|a|\) is the Fourier dilation for one
\(E\)-coordinate, and the zero terms on both sides
vanish by the finite line support. The character
\(\nu^{\rm bc}\) is unchanged by
\(a\mapsto\bar a^{-1}\). In particular the decreasing
part of the line integral is computed in the dual
model by the substitution \(a'=\overline{au}^{-1}\).

\paragraph{Absolute unfolding and the real cone.}
Put
\[
 Z(s;u)=\int \nu^{\rm bc}(au)|au|^s
       \sum_{\beta\in E^\times}\ell_+(\beta au;h_0,k)
                  \,d^\times a\,dh_0\,dk
\]
with the original idele-class, lower target and compact
measures. At a fixed kept point the retained determinant
stack gives a right inverse at an old split half.
The target-height argument of
Section~\ref{sec:cm-shallow-open-orbit}, applied to
the full retained basis, bounds the lower theta
evaluations uniformly in \(h_0\) by real Schwartz
seminorms. That bound uses the primitive support
and precedes the equal-rank calculation.
The line slices in those seminorms are bounded near
zero and
decrease faster than any power in each real line
variable, uniformly for \(k\) in the compact.
Thus each sign unfolds absolutely at its own exponent
\(\sigma>1\), by the finite Dedekind series and the
real Schwartz bound. Apply Poisson to the grouped
sum before its absolute value at \(\sigma_-<0\).
The dual integral at \(1-\sigma_->1\) then supplies
an integrable majorant. With the positive bound
at \(\sigma_+>1\), the inequality
\(r^\sigma\le r^{\sigma_-}+r^{\sigma_+}\) for
\(r=|au|\) dominates closed strips. Widening the
strip absorbs every fixed power of \(\log r\).
This gives holomorphy and in particular convergence
at \(s=0,1\). It also proves absolute integrability
of the sum of the absolute values of the grouped
line terms: first integrate one such term over the
line stabilizer quotient, with the density just
computed, then apply Tonelli to its rational
line translates. Therefore the normalized large
radical mean is \(c_{\rm unf}Z(e+1;u)\), where
\(c_{\rm unf}\) is the fixed measure factor.
At fixed target point the ungrouped theta series
is absolutely convergent on the compact radical
representatives by the original Schwartz bounds.
This is the order in which central extraction and
grouped unfolding are used.

For either model at its own exponent \(s>1\), translate
the line coordinate \(z\) by \(z=K a\), where
\(K=\alpha_0 c_0^{-1}\) and \(c_0\) is the uniformizer
at each selected mate and one elsewhere.
Here \(\alpha_0\) is the fixed multiplier on the line. Thus
\(|K|=|\alpha_0|Q_S\), \(Q_S=\prod_{w\in S}q_w\).
The selected unit characters cancel
\(\nu^{\rm bc}(a_f)\) after translation, and the
unselected shells give \(L^S(s,\nu^{\rm bc})\)
with their ordinary multiplicative measures.
The integrated compact at the selected places
adds no level index. Indeed changing \(Y\) to
\(k_S^{-1}Y\) preserves \([p;Y]\)'s integral unit
support and multiplies its determinant weight by
\(\chi(\det k_S)\). This cancels the twisted Weil
unit action \(\chi(\det k_S)^{-1}\).
Taking the real cone integral as the lower
Schwartz vector yields the complex coefficient
\[
 c_{\rm unf}\,l_\pm v_\pm
     (\mathfrak g\sqrt{Q_S})\nu^{\rm bc}(K)\,
     |\alpha_0|^s Q_S^{s-1/2} L^S(s,\nu^{\rm bc}).
\]
Here \(l_\pm\) are the original nonzero vacuum scalars
and \(v_\pm\) the original finite unit masses relative
to the product multiplicative measures.
The extension to \(s=1\) follows from the grouped
bounds, convergence of the real cone in Schwartz
seminorms for \(\operatorname{Re}s>0\), and Hecke
regularity. Use \(s=e+1\) in the positive model for
\(e\ge0\) and \(s=-e\) in the negative model for
\(e<0\). This gives the large identity
of \eqref{eq:cm-shallow-two-constant-terms}, with
\[
 |\gamma_{\rm pl,\nu}|=C_{\rm pl}Q_S^{s(e)-1/2}
           |L^S(s(e),\nu^{\rm bc})|,
 \qquad s(e)=\begin{cases}e+1&e\ge0,\\-e&e<0.\end{cases}
\]
Here \(C_{\rm pl}>0\) depends on the fixed measures
and line multiplier. The lower real vector is fixed before the finite twist;
a cone image can be zero.

For the anchor and for upward equal-rank steps, a prescribed
lower real vector \(v\) can be realized in the positive
cone. In the removed block extend \(v\) to \(v_B\)
with value \(v\) on its zero slice. Near the
chosen real target line vector \(x_B\), Witt extension and
the real orbit submersion give smooth sections \(u_x\)
with \(u_xx_B=x\). Choose a nonnegative bump \(\beta\)
supported in a compact annulus there, with
\(\beta(x_B)>0\). Set the real mixed slice to
\(\beta(x)\omega_{N_1/2-\mu}(1,u_x)v_B\), extending
smoothly by zero. At \(x=k_\infty^{-1}x_Ba_\infty\),
the element \(k_\infty u_x\) induces the lower target
translate on \(x_B^\perp/Ex_B\) and line dilation
by \(a_\infty\). Its radical acts trivially on the zero
slice by the same scalar-commutator argument.
The archimedean phase cancels as above and right
translation in the lower quotient removes its induced
translate. The real factor is
\[
 B(s)=\int \beta(k_\infty^{-1}x_Ba_\infty)
          |a_\infty|^{s+N_1/2}\,dk_\infty\,d^\times a_\infty .
\]
It is entire and positive for real \(s\), since the
real compact preserves the Euclidean norm and the
line parameter lies in a compact annulus. Normalizing
by \(B(s)\) realizes \(v\) at the chosen positive
exponent. In the positive model for this section the
identity theorem continues the factorization to the
negative integers used in the anchor as well. This
use of continuation keeps the same \(\nu\), section
and quotient measures.

\paragraph{The one-plane means in a deep square.}
In the notation of Section~\ref{sec:deep-real-projections}, set
\(b=h_-\), \(N=h_-+h_+\), and \(h_+-h_-=2t\).
At the \(\ell\)-th removal the smaller target has rank \(b\).
The source and larger target after removal have ranks
\begin{equation}\label{eq:cm-deep-plane-ranks}
 \begin{aligned}
  N_\ell&=N+2+2b-2\ell,& h_\ell&=N+2+b-2\ell,\\
  e_\ell&=h_\ell-N_\ell/2=N/2+1-\ell,&
  s_\ell&=N/2+2-\ell\ge t+1>1
      \qquad (1\le\ell\le b+1).
 \end{aligned}
\end{equation}
In particular \((N_{b+1},h_{b+1})=(N,h_+)\).
Use \(\nu=\nu_{ij,\xi}\) in both means. The retained unit stack
gives the small zero slice and excludes the large zero term at
the same old split pair. Away from the selected pairs the shells
use the original self-dual boxes. At each step the small scalar
is the zero-slice factor \(\kappa_{A,\ell}\). For the standard
canonical small vector the removed real block is a fixed
Schwartz factor of value one at zero, so the lower real factor
is exactly the retained vector.

For the large mean the absolutely convergent positive unfolding
at \(s_\ell\) gives the lower cone vector multiplied by
\[
 c_{{\rm unf},\ell}l_{\pm,\ell}v_{\pm,\ell}
 (\mathfrak g_\ell\sqrt{Q_S})\,\nu_{ij,\xi}^{\rm bc}(K)
 |\alpha_0|^{s_\ell}Q_S^{s_\ell-1/2}
 L^S(s_\ell,\nu_{ij,\xi}^{\rm bc}).
\]
The integral on the fixed real slice is taken in the original
compact and line measures. The exponent and absolute convergence
here use only the downward sequence of ranks. Continuation for
the opposite definite anchor enters the scalar normalization
in Section~\ref{sec:cm-deep-normalization}.

\subsection{The equal-rank determinant period}\label{sec:cm-equal-rank-period}

\sectionopening{We apply the means of Section~\ref{sec:cm-shallow-plane-means} to the equal-rank period used in Section~\ref{sec:cm-shallow-exchange}.}
Let \(W_0=H\perp W\) have rank \(2j\) and fix a real
Schwartz vector \(z_0\). Let \(I_g(\phi)\) be its
equal-rank period with variable selected finite
function \(\phi\) and with the original vacua elsewhere.
The pair characters are both \(\nu^{-1}\upsilon_1^j\).
At the selected split halves \(S\), the prescribed determinant
test in the split stack is
\[
 \phi_\chi(X_S)=
 \prod_{w\in S}\one_{\mathrm{GL}_{2j}(\mathcal O_w)}(X_w)
                    \chi_w(\det X_w)^{-1},
\]
with the original vacua away from \(S\)
\cite[Section~35.1, pp.~444--445]{Dirichlet}. In particular it has
compact support in the invertible locus at the omitted split place.
The same full-rank bound justifies the period and its continuity. At a selected split place translation in
the target quotient gives
\[
 I_g(\phi(l^{-1}\,\cdot\,))=\lambda(\det l)I_g(\phi),
       \qquad \lambda(d)=\nu^{\rm bc}(d)|d|^j .
\]
The scalar is the inverse of the target action
\(\nu^{\rm bc}(\det l)^{-1}|\det l|^{-j}\).
On tests compactly supported in invertible matrices,
this functional is a scalar times
\(\int\lambda(\det X)\phi(X)\,d^\times X\):
decompose into cosets of a common compact open subgroup
on which the tests are constant and \(\lambda\circ\det=1\).
The weighted integral is invariant under conjugation.
Simultaneous source and target translation acts as
\(\phi(X)\mapsto\phi(l^{-1}Xl)\) with scalar one,
so the determinant period for the original \(\phi_\chi\)
is right invariant under the full selected split group.

At all other finite places the original source compact
fixes the vacuum. The group \(\operatorname{SU}(W_0)\)
is simply connected and absolutely almost simple, and
at an old split place it is the noncompact
\(\mathrm{SL}_{2j}\). Strong approximation off that
place \cite[Section~7.4, Theorem~7.12]{PlatonovRapinchuk}, rational
left invariance and continuity imply left invariance
under \(\operatorname{SU}(W_0)(\mathbb A_{E^+})\).
Indeed, for \(s'\) in this group and a fixed \(g\),
approximate \(s'\) by rational \(s_l\) away from the
old split place so that \(g^{-1}s_l^{-1}s'g\) lies in
the fixed compacts at the other finite places and
tends to the identity at infinity. At the omitted
place the full right group fixes the period.

Thus the degree-\(2j\) period equals its probability
radical mean on the chosen line. For \eqref{eq:cm-shallow-two-constant-terms} the fixed block is empty
and \(h=N_1=2j-2\). At \(m(u)=\operatorname{diag}(u,1,\bar u^{-1})\)
the mean is \(c_{\rm unf}Z(j;u)\). Translation \(a\mapsto au\)
in the absolutely convergent idele-class integral gives
\[
 Z(j;u)=Z(j;1).
\]
By local Hilbert 90, the determinant \(u/\bar u\)
of \(m(u)\) ranges over the norm-one ideles. Unit
representatives can be chosen away from finitely
many places by the unramified or split local model.
Since the period is already invariant under the
special unitary group, it is constant with value
\(I_{\rm eq,\xi}(z_0)\). This is the original
equal-rank determinant period, with its original
target quotient measure.

\section{Shallow squares and the covolume comparison}\label{sec:cm-shallow-exchange}

\sectionopening{We establish the forward and reversed squares used in Section~\ref{sec:shallow-gram-composition} and combine the two covolume estimates on the skew-different family.}

\subsection{The forward and reversed squares}\label{sec:cm-forward-reverse}

\sectionopening{We compute the measured scalars using the coefficients of Section~\ref{sec:cm-primitive-periods}.}

We compute the scalar of the forward and reversed exchanges using the Fourier
coefficient and line means of Sections~\ref{sec:cm-shallow-open-orbit}
and~\ref{sec:cm-shallow-plane-means}.

Fix a square \((i,n)\), \(d_j=r+jt\), and one admissible
\(\xi\), allowing the untwisted reference \(\xi=1\).
Put \(R=\mathcal O_E/(\pi_MQ(\xi))\), write \(S_\xi\)
for its chosen split support, and set \(q_\xi=\N Q(\xi)\).
The ranks are
\[
 (N,a,b)=
 \begin{cases}
  (2d_{n+1},d_{n+2},d_n),&\text{forward},\\
  (2d_{n+1},d_{n+1},d_{n+1}),&\text{reversed}.
 \end{cases}
\]
For either comparison use the inverse quotient
\[
 \lambda_\xi=\bigl((\mu^0_{i+n+2}/\mu^0_{i+1})
                    \xi^{\,n+1}\bigr)^{-1},
 \qquad \gamma=\lambda_\xi^{-1}\upsilon_1^{N/2}.
\]
The common negative count can be read entry by entry.
The sign at the common index \((i,j)\) for excess \(a_0\) is
\((-1)^{i+a_0+\min((a_0-i)_+,j)}\).
On passing to the other diagonal both signs change precisely
for \(a_0-i\ge n+2\), when they were opposite. The added
entries are positive. Thus both ordered decompositions
give \(q(W)=q(V)+q(U)=q_-\le2r<d_{n+1}\). The inverse weight is
\(\mu_\tau=(n+1)\Delta\) at every real place, so
\[
  2q_-+2\le N\le2\mu_\tau+2q_- .
\]
The two floor and ceiling splitting exponents add to
\(N/2\), and their determinant product is \(\gamma\)
in both orders. At each selected old and new half the
residue character \(\chi_w\) of \(\lambda_\xi\) is
nontrivial, by the tame order bound for the exponent
\(n+1\). At \(\xi=1\) the old support remains nonempty.
The base change \(\lambda_\xi^{\rm bc}\) has opposite unit
characters at the two members of each selected pair.
Its conductor there has exponent one on each member.

\begin{proposition}[Measured normalization of the shallow squares]
\label{prop:cm-shallow-exchange}
Use the mixed models of Section~\ref{sec:cm-shallow-plane-means}.
In each orientation there is a nonzero complex scalar \(c\)
and a pair of real vectors \((x,y)\) fixed before the twist.
If \(Y\) is the first column block of \(k\) and
\(X\) the last covector block of \(k^{-1}\), then the
matching relation \(\Phi(X)=\chi(\det k)\Psi(Y)\) gives
\[
 \int_{[V]}K_{W,V}^{\gamma,\alpha}(\Phi,x;g,h)\,dh
   =c\int_{[U]}K_{U,W}^{\alpha',\gamma}(\Psi,y;h,g)\,dh,
 \qquad \alpha\alpha'=\gamma .
\]
For the forward and reversed scalars \(c^{\rm f}_{i,n}(\xi)\) and
\(c^{\rm r}_{i,n}(\xi)\),
\[
 \left|\frac{c^{\rm f}_{i,n}(\xi)}{c^{\rm f}_{i,n}(1)}\right|^2
       =q_\xi^{t^2}Q_{i+1,i+n+2}(\xi)^2,\qquad
 \left|\frac{c^{\rm r}_{i,n}(\xi)}{c^{\rm r}_{i,n}(1)}\right|^2=1.
 \tag{SE}
\]
The period identity uses the fixed quotient Haar. The source
basis orders and the reversal Fourier factors are as in
Proposition~\ref{prop:cm-s3-shallow-squares}.
\end{proposition}

\begin{proof}
Write \(Q_S=\prod_{w\in S_\xi}q_w\) and abbreviate
\(L^S(s)=L(s,\lambda_\xi^{\rm bc})\) with the selected
pairs omitted. Define
\[
 H_\xi(s)=Q_S^{s-1/2}|L^S(s)|,\qquad
 M_\xi(j)=\prod_{s=1}^j H_\xi(s)^2\quad(j\ge0),\qquad
 M_\xi(-j)=M_\xi(j)^{-1}.
\]
The factors being omitted are the ramified factors.
For \(s>1\) the Euler product is nonzero. At \(1\) the
Euler-product inequality for
\(\zeta_E(s)^3|L^S(s)|^4
|L(s,(\lambda_\xi^{\rm bc})^2)|\) follows from
\(3+4\cos\theta+\cos 2\theta\ge0\); finite omitted
factors have no effect on the pole-order argument.
The squared character is nontrivial by its infinity
weight, so its \(L\)-function is regular at \(1\).
A zero of \(L^S\) there would force the product to
tend to zero. Hence all \(M_\xi(j)\) used here are
positive \cite[Theorem~4.4.1 and Section~4.5]{TateThesis}.

The two means in \eqref{eq:cm-shallow-two-constant-terms}
use the original quotient Haar. Their coefficients give
\[
 |\gamma_{\rm pl,\nu}|^2
    = C_{\rm pl}^2 H_\xi(s(e))^2
    = C_{\rm pl}^2 M_\xi(e+1)/M_\xi(e).
\]
The signed formula follows from the definition of \(M_\xi\)
for positive and negative arguments.

\emph{Scalar and anchor.}
Use the open-orbit coefficient with its fixed
positive orbit volume, its two vacuum factors and its fixed
equal-rank real vector \(z\). The initial scalar is their
product times \(I_{\mathrm{eq},\xi}(z)\), the equal-rank determinant
period, and a unit phase. Each normalized
radical mean changes the scalar by
\[
 c_{\rm new}=c_{\rm old}\kappa_A/\gamma_{\rm pl,\xi}.
\]
If \(D_{\rm new}=D_{\rm old} C_{\rm pl}^2/|\kappa_A|^2\),
then
\[
 \frac{D_{\rm new}|c_{\rm new}|^2}{M_\xi(e)}
     =\frac{D_{\rm old}|c_{\rm old}|^2}{M_\xi(e+1)} .
\]
After \(b+1\) removals the defect is
\[
 N/2+1-(b+1)=N/2-b=
 \begin{cases}t&\text{forward},\\0&\text{reversed}.\end{cases}
\]
The recurrence also holds for a zero equal-rank period.

For the anchor put \(k=N/2-q_-\) and use the definite
rank-\(2k\) group \(J\), with \(Y=H\perp J\).
We give the nonvanishing argument before fixing the seed.
Suppose the equal-rank determinant periods on \(Y\) vanish
for all real test vectors at one admissible character.
In the open model \((H^{2k}\perp Y,J^-\perp Y)\)
the coefficient of the negative Gram orbit vanishes.

Indeed the orbit complement is \(Y\), and the mixed tensor
coefficient is the small theta evaluation contracted
against the equal-rank period on \(Y\).
For an arbitrary Schwartz vector, finite Hermite sums in
the product blocks give the same zero coefficient by the
absolute mixed bounds. This uses the open-orbit coefficient
identity before dividing by the equal-rank period.

Every remaining realizable nonsingular Gram index in the
self-dual coefficient test has a positive vector at some
real place. In the orbit calculation there
choose the first positive coordinate along that vector.
The negative target block of \(J^-\perp Y\) has dimension
\(2k+1\), and there are at most \(2k-1\) independent
negative projections of the \(2k\) basis columns.
At a fixed Fock evaluation point, one further condition
kills the conjugate of the single negative source column
from \(Y\). Thus a negative covector line is orthogonal to
these projections. The circle rotating it fixes the
basis. In the signed oscillator model its vacuum and
determinant twist have exponent
\[
  (2k+1)-(k+1-\mu_\tau)=k+\mu_\tau>0 .
\]
On the chosen line the negative-source variable vanishes at
the evaluation point, while the positive-source variables
supply only nonnegative powers of the circle parameter.
The circle average of the polynomial evaluation is zero.
This holds at every evaluation point. Schwartz continuity
extends the zero average to the mixed slice, and right
invariance of stabilizer Haar under its compact circle
kills the coefficient. This is the signed stabilizer
calculation of \cite[Section~36.1.6, pp.~474--476]{Dirichlet}.
The primitive-coefficient transfer now forces the whole
upper period to vanish for all real vectors.

Descend this vanishing through \(2k+1\) planes.
To test an arbitrary lower vector at any step, insert its
real isotropic-line section in the positive cone model.
Its real scalar \(B(s)\) is the Mellin integral of a
fixed nonnegative bump on a compact annulus, so
\(B(s)>0\) at every real \(s\). By the grouped Poisson
bounds, continuation of the positive line formula gives,
at \(s=e+1\), the lower period multiplied by \(B(s)L^S(s)\)
and nonzero Gauss, norm and Haar factors. The defects
are \(k,k-1,\ldots,-k\), so \(s\ge1-k\).
For \(s\le0\), the gamma arguments \(s+\mu_\tau\)
and \(1-s+\mu_\tau\) are positive because
\(\mu_\tau\ge k\). The Hecke functional equation reduces
nonvanishing to the dual point \(1-s\ge1\).
Thus the vanishing descends at every step.

The bottom period on \(U(0)\) at the identity datum is
\(v_0>0\), since the zero Hom space has one term.
This contradiction gives a nonzero seed for the chosen
character. Fix that vector and its real images under
the two preliminary exchanges at defects \(k,-k\).
They use the same determinant kernel \(K_\xi\) on \([J]^2\).
After cancelling
their common determinant character the two equations are
\[
 \int_{[J]}K_\xi(g,h)\,dh=c_+v_0,\qquad
 c_-\int_{[J]}K_\xi(h,g)\,dh=v_0\zeta_0,
\]
where \(v_0=\operatorname{vol}([U(0)])>0\), and
\(\zeta_0\) is the fixed rank-zero real evaluation.
Both integrals use the original Haar of \(J\). The kernel
is bounded on the compact quotient product, so integrating
again and cancelling \(v_0\operatorname{vol}([J])\)
gives \(c_-c_+=\zeta_0\). Nonvanishing at the
seed character and the plane factors give \(\zeta_0\ne0\).
If \(\mathcal R_\xi\) is the seed invariant, the two
signed recursions give
\(D_\pm|c_\pm|^2=M_\xi(\pm k)\mathcal R_\xi\).
Hence
\[
             \mathcal R_\xi=\sqrt{D_+D_-}\,|\zeta_0|>0
\]
for every admissible \(\xi\).
Lift this anchor through \(q_-\) equal-rank steps with
the fixed real line sections to the open-orbit complement.
At each step division by the next \(M_\xi(j)\) absorbs
the line factor, so the resulting invariant is again
positive and twist independent. All finite lattices in
this comparison use the original unimodular models.
In the opposite pair \(J^-\perp J\) the two isotropic
columns \((u,u)\) and \((-cu,(1-c)u)\), for an integral
\(c+\bar c=1\), give the integral dual basis. Trace
surjectivity supplies \(c\) also at the dyadic pairs.
The Hermitian basis change preserves quotient
Haar. The final adjoint to the original small quotient
has a unit phase because its opposite-basis map preserves
the finite lattice and the normalized real Gaussian.
Thus \(|c^{\rm f}_{i,n}|^2=C_{\rm f}M_\xi(t)\) and
\(|c^{\rm r}_{i,n}|^2=C_{\rm r}M_\xi(0)\), with fixed
\(C_{\rm f},C_{\rm r}>0\).

\emph{Point tests and their measures.}
The preliminary identity on standard partners uses
Sections~\ref{sec:cm-shallow-open-orbit} and
\ref{sec:cm-shallow-primitive}. The extension from an
exact standard partner identity to the full principal
test spaces can be made with the following split dilation.
It also works for the deeper ring in the terminal path.

At a chosen split place write the kept module as
\(R^b\oplus R^a\), where \(a+b=N\). In the integral
coordinates the standard column datum is
\(\chi^{-1}(\det Y_1)\) on \(Y_1\in\mathrm{GL}_b(\mathcal O_w)\),
\(Y_2\in M_{a,b}(\mathcal O_w)\), and the standard
covector datum is \(\chi^{-1}(\det X_2)\) on
\(X_2\in\mathrm{GL}_a(\mathcal O_w)\),
\(X_1\in M_{a,b}(\mathcal O_w)\). Both are extended by zero.
For a prescribed depth \(c\), put
\[
 g_c=\operatorname{diag}(1_b,\varpi_w^c1_a),
 \qquad h_c=\varpi_w^c1_a .
\]
Read these in the kept and large target groups, respectively,
with the inverse transpose at the mate. The column substitution
\(Y\mapsto g_c^{-1}Y\) makes the second block divisible by
\(\varpi_w^c\). The covector substitution
\[
 X\longmapsto h_c^{-1}Xg_c
              =(\varpi_w^{-c}X_1,\ X_2)
\]
makes the first block divisible by \(\varpi_w^c\).
Thus the two outputs are the determinant-equivariant deltas
at the standard direct summand and its annihilator over the
full principal ring. To verify the match, reduce modulo
\(\varpi_w^c\); the supports have \(Y=\binom{Y_1}{0}\)
and \(X=(0,X_2)\). A completion is
\(\operatorname{diag}(Y_1,X_2^{-1})\), so the factor
\(\chi(\det k)\) gives exactly the covector character.

Apply the standard measured equality at kept variable
\(g g_c\), and substitute \(h\mapsto h h_c\) in the
large target integration. Both variables refer to the
original group quotients. The latter substitution preserves
its Haar. In the ordered convention \(K^{a',b'}(g,h)\)
of the kernels the determinant weights on the large
side give \(\gamma(\det h_c)\alpha(\det g_c)^{-1}\).
Since \(\det h_c=\det g_c\) and \(\alpha\alpha'=\gamma\),
this is \(\alpha'(\det g_c)\), the weight on the small
side. The intrinsic splitting factor and half-density
on the large side are
\[
 \upsilon_w(\det g_c)^a\upsilon_w(\det h_c)^{-N}
 |\det g_c|_w^{a/2}|\det h_c|_w^{-N/2}
 =\upsilon_w(\det g_c)^{-b}|\det g_c|_w^{-b/2}.
\]
The last expression is the small-side factor.
This checks the complex equality with its original
scalar on the depth-\(c\) pair. It uses no change of
real vector. Apply the construction at every selected
half and use integral kept translates to move the
standard summand to each free direct summand over the
full ring. In detail, for an integral kept matrix \(u\),
the companion of \(\Psi_c(u^{-1}Y)\) is
\(\chi(\det u)\Phi_c(Xu)\), by completing with \(u^{-1}k\).
The ratio of the large and small kept multipliers on this
unit determinant is
\(\gamma^{-1}(\det u)\upsilon_w(\det u)^N
=\chi(\det u)\). Here the restriction of the splitting
character to the norm-one torus on the split pair has
value \(\upsilon_w(\det u)^2\). This proves the needed
covariance with the prescribed twists.
Linear expansion in the resulting deltas gives all
matched arrays at the prescribed depth. Each expansion
is finite, so absolute integration on the standard
translated tests also gives absolute integration
on their span.

For the primitive-coefficient construction, the compact
spanning average can also be used directly.
Here the generator \(J\) constructed in
Section~\ref{sec:cm-shallow-primitive} may have
varying magnitude on its unit support. Write
\(J(Y)=a(Y)\chi^{-1}(\det pY)\) there, where
\(a(Y)\ge0\). The defining shear sum and dilation act
on the left of the column variable, so they preserve
its right determinant covariance. Fix \(Y_0\) with
\(pY_0=1\) and \(J(Y_0)>0\), and let \(\Psi\) be a
primitive column test of depth \(c\) with the same
covariance.
For \(K=\prod_{w\in S_\xi}\mathrm{GL}_N(\mathcal O_w)\)
put \(D=Y_0p+\varpi^{-c}(1-Y_0p)\), with \(\varpi\) the
tuple of local uniformizers. On the support of \(J(DkY)\),
\(pDkY\) is a unit matrix and
\(Y\equiv k^{-1}Y_0(pDkY)\bmod\varpi^c\). Hence
\[
 \int_K\Psi(k^{-1}Y_0)J(DkY)\,dk=C\,\Psi(Y),
 \qquad C=\int_K |J(DkY_0)|\,dk>0 .
\]
The integrand reduces to \(\Psi(Y)|J(DkY)|\) by
right covariance. Transitivity of \(K\) on primitive
columns makes its integral constant on that locus.
The integral at \(Y_0\) is positive by local constancy
near \(k=1\). Both sides vanish off the primitive
locus. The average uses compact Haar of mass one.

For the companion tests use coordinates adapted to
\(Y_0,p\). On the big cell write
\(L=Y_2Y_1^{-1}=-X_2^{-1}X_1\) for a matched pair.
If \(j(L)=J(\binom{1}{L})\), the two tests on this
cell have values
\(\chi^{-1}(\det Y_1)j(L)\) and
\(\chi^{-1}(\det X_2)j(L)\). This follows by taking
the complementary columns \(\binom{0}{X_2^{-1}}\).
The two split dilations above replace \(L\) by
\(\varpi^{-c}L\) on both sides, with support
\(L\in\varpi^c M_{a,b}(\mathcal O_w)\). If the
generator depends on \(L\bmod\varpi_w^{c_0}\), the
two dilated graph tests depend on \(L\bmod\varpi_w^{c+c_0}\).
They preserve the companion relation at this depth and
their Weil factors agree as above. Thus the average
uses matched translates of \(J\) and its companion
with the same canonical scalar. Since it is a finite
linear combination by compactness and local constancy,
it extends the identity for this generator to the
original primitive point tests.

With compact Haar of mass one, every reduction coset has
mass \(|\mathrm{GL}_{d_j}(R)|^{-1}\) at rank \(d_j\).
In the shallow tested square the character cancels in the
ordered-basis sums, which contribute the orders
\(w_n,w_{n+2}\) in the forward exchange and equal orders
in the reversed exchange. This is the same quotient
normalization as summing at principal level with its compact
mass and inverse rational stabilizer orders. In general,
for \(J'\subset J\), the sum of the inverse stabilizer
orders over the refinements of a class of stabilizer
\(\Gamma\) is \([J:J']/|\Gamma|\), by the orbit formula for
\(\Gamma\) on \(J/J'\). Multiplying by
\(\operatorname{vol}(J')\) gives
\(\operatorname{vol}(J)/|\Gamma|\).
Thus the passage to class pairing contributes the displayed
source weights. In \textup{(GC3)} the Fourier Gauss factor
and shear mean enter after the reverse exchange.

Finally \(\sum_{s=1}^t(2s-1)=t^2\), and
\(Q_{S_\xi}/Q_{S_1}=q_\xi\). The ratio of the products of
absolute Hecke values is \(Q_{i+1,i+n+2}(\xi)\) in the
critical-ratio notation of the shallow chain. This gives
\textup{(SE)} with \(M_\xi(0)=1\).
\end{proof}

\subsection{First returns and the two covolume bounds}\label{sec:cm-first-returns}

\sectionopening{We apply the normalized squares of Section~\ref{sec:cm-forward-reverse} to the first returns and combine the resulting lower bound with Section~\ref{sec:upper-comparison}.}

\noindent
The shallow scalar law uses the primitive reduction and the
one-plane and equal-rank calculations above. The local
splitting and rational theta transport are proved in
Sections~\ref{sec:cm-original-weil} and~\ref{sec:cm-rational-theta} with the chosen polarization and original signed-line phase convention.

\begin{proposition}[First returns and shallow squares over the auxiliary CM field]
\label{prop:cm-s3-shallow-squares}
Use the ordinary finite models of
Proposition~\ref{prop:cm-s3-rectangular-partner}, the prescribed
principal point datum and the real source-type projection of
\cite[Sections~34.2.2, 34.3.2 and~43.1]{Dirichlet}. In ranks
\[
 r\longrightarrow r+t\qquad\text{and}\qquad
 r+1\longrightarrow r+t
\]
the shallow and deep first returns are injective on the tested
source spaces. The shallow forward and reversed exchanges have
defects \(t\) and \(0\), respectively. Their source weights in
\textup{(GC1)} and \textup{(GC3)} are those of \cite[Section~44.1, equations \textup{(GC1)} and \textup{(GC3)}]{Dirichlet}.
\end{proposition}
\begin{proof}
Let \(u=r\) or \(r+1\), and \(v=r+t=6r\).
The doubled source has Siegel rank \(u\), and the target Witt
index \(i(T)\) satisfies \(v-i(T)\ge3r>u\).
This is the convergent range \(m-r>n\) of
\cite[Theorem~2, p.~237]{YamanaSW}, with \(m=v\), \(n=u\), and \(r=i(T)\)
in that theorem's notation. The Eisenstein value at \((v-u)/2\)
equals the theta integral with probability target Haar.
The inequality \(v>2u\) gives the absolute convergence used in
the unfolding, as in \cite[Section~3, p.~246]{YamanaSW}.
Let \(a_1,a_2\) be the intersection dimensions of a rational
Lagrangian with the two source summands. By isotropy each
projection lies in the annihilator of the intersection with
its summand, giving
\[
 u-a_2\le u-a_1,\qquad u-a_1\le u-a_2.
\]
Thus \(a_1=a_2\), and \(a_1=a_2=0\) gives an isometric graph.
Otherwise take \(c\ne0\) in the first intersection. At a selected
old half the zero-term functional is invariant under
\(\psi_w(\operatorname{tr}(ZXc))\) for every covector \(Z\), hence
is supported on \(Xc=0\). In fact, wherever \(Xc\ne0\), choose
\(Z\) for which the multiplier is nontrivial and constant on a
compact open neighborhood. Invariance kills the functional on
that neighborhood. The translated box has full column rank,
so the functional vanishes on its entire support.
On the graph orbit the partial Fourier transform of the
tensor with its opposite conjugate gives the original
matrix coefficient, with opposite source character
\(b^{-1}\upsilon_1^v\). The graph change of variables preserves
probability Haar on the additive quotient.
The absolute theta-product integral and graph sum have
polynomial bounds in the two reduced source heights
\cite[Sections~34.2.2 and~43.1, equation \textup{(TP1)}]{Dirichlet}.
The rapidly decreasing tested representatives justify
the two source integrations before unfolding.

At a selected split half, if \(X,Xg\) are in the point
box, their integral left inverses give \(g,g^{-1}\)
integral. Their first \(u\) covectors then give \(g=1\bmod R\).
The overlap has mass \(|R|^{-uv}\) and the source
point fixer has mass \(|\mathrm{GL}_u(R)|^{-1}\).

This uses one chosen half per pair and includes all
old prime-power digits. Let \(q\) denote the residue size of \(E^+\)
at the place under consideration. At an unselected
split place the modulus of a graph coefficient with elementary
exponents \(a_i\) is
\(q^{-(v/2)\sum_i|a_i|}\). This follows from the
overlap of integral boxes times the determinant
half-density. In one split coordinate the box overlap
for \(\varpi^{a_i}\) is \(q^{-\max(a_i,0)}\) and the
half-density is \(q^{a_i/2}\). The product is
\(q^{-|a_i|/2}\), and taking the \(v\) target coordinates
gives the displayed modulus. This calculation also
applies to the transported dyadic boxes, with the
same self-dual Haar. For an unselected
nonsplit place take distinct self-dual lattices \(\Lambda,\Lambda'\)
and \(x\in\Lambda'\) with \(y=\varpi x\) primitive in \(\Lambda\).
Set \(\Lambda_0=\{z\in\Lambda:h(y,z)\in\varpi\mathcal O_{E,w}\}\).

Then \(\Lambda_0+\mathcal O_{E,w}x\) is integral and self-dual.
Its intersection with \(\Lambda'\) contains the old intersection
and \(x\), decreasing the intersection length over the
quadratic residue field by at least one.
After fixing the representative of the residue line of \(y\),
the lifts \(x+z\) satisfy the trace condition
\[
 \varpi\bigl(h(x+z,x+z)-h(x,x)\bigr)
   \equiv \operatorname{Tr}_{k_{E,w}/k_{E^+,w}}h(\bar y,\bar z)
             \pmod\varpi .
\]
The perfect residue pairing and the trace map give \(q\) allowable
classes in \(\Lambda/\Lambda_0\) for each residue line. The counts
and weights per step are bounded by
\[
 \begin{array}{c|cc}
  &\text{count}&\text{weight}\\ \hline
  \text{nonsplit}&q(q^{2u}-1)/(q^2-1)\le2q^{2u-1}&q^{-v}\\
  \text{split}&2(q^u-1)/(q-1)&q^{-v/2}.
 \end{array}
\]
At a split place the two moves enlarge or contract along a residue
line. Since \(2u-1-v\le-2r\) and \(u-1-v/2\le-2r\), the total
one-step weight is \(\eta\ll [E:\Q]\sum_{q\ge2}q^{-2r}\).
Successively decrease intersection length and reverse one
chosen word for each coset. Summing the geometric series gives,
uniformly in the omitted places,
\[
 \mathcal V_i=I+\mathcal E,\qquad
 \|\mathcal E\|\le\eta/(1-\eta)<\tfrac12.
\]
On the real coefficient-line projection of the
principal-level source the exact first-return
operator is
\[
  A_i^*A_i=\frac{C_i}{w_0|R|^{uv}}\,\mathcal V_i,\qquad
  C_i=\operatorname{vol}([U_v])
            \prod_\tau d_{\lambda,\tau}^{-1}
                         \|p_{\lambda,\tau}P_{i,\tau}\|^2>0 .
\]
Here \(w_0=|\mathrm{GL}_u(R)|\), with \(R=R_\xi\)
for the shallow \(W\) and \(R=R_b\)
for the true deep source at \(\mathfrak b\).
The space on the deep side is the conjugate of
the tested \(W_Z\) with the bounded cusp
representatives in the original first-column
calculation. Discrete-series Schur orthogonality on the
real coefficient line supplies \(d_{\lambda,\tau}^{-1}\),
with \(d_{\lambda,\tau}\) the formal degree for the original Haar.
The prescribed joint harmonic has
\(p_{\lambda,\tau}P_{i,\tau}\ne0\)
\cite[Sections~34.2.2 and~43.1]{Dirichlet}.
For the true return the shifted stem entries are
\(\Delta+1-2(a-i)\Delta\), with relative signs given by their
signs, and the inserted positive block is \(t-2,t-4,\ldots,2-t\).
The first descent follows by conjugating the kernel and
interchanging the two original quotient integrations.
In the opposite model the residue datum is
\(c_i^{\rm op}\overline{k_i'}\,\overline{p(u_-^{-1}X)}\)
with the real coefficient-line replacement \(k_i'\) and
\(u_-\bar u_-=-1\), as in
Proposition~\ref{prop:cm-s3-rectangular-partner}.
Simultaneous
translation by \(\operatorname{diag}(k,I)\)
on the target preserves the point test up
to its determinant phase. Thus \(A_i^*A_i\)
preserves the original source level and
commutes with the good projection there.
It is invertible before division by any
exchange scalar.

On the shallow good source the phased series
is \(R_{i+1}\), with source character
\(b_j=\mu_j^0\xi^j\upsilon_1^{\lfloor(r+t)/2\rfloor}\)
for the \(j\)-th return. The single lift on
\(W_j\) has this same spherical series.
Its extra mass at the twist places is
\[
       c_Q(\xi)=\prod_{w\mid Q(\xi)}
            q_w^{rt}\prod_{h=t+1}^{t+r}(1-q_w^{-h}).
\]
The single test is \(\chi(\det U)\) on
\(\binom UV\) with \(U\) invertible. Its source compact is full,
and its squared norm is \(|\mathrm{GL}_r(k_w)|q_w^{rt-r(r+t)}\).
Its target stabilizer is the opposite parabolic. Indeed if
\((A,B)\) is the upper block of covectors of a support stabilizer,
\(U=I,V=0\) gives \(A\) invertible. If \(Bb\ne0\), choose
\(a=-A^{-1}Bb\) and \(Va=b\); then \((A+BV)a=0\).
The target index is the number of full-rank \((r+t)\)-by-\(r\)
matrices divided by \(|\mathrm{GL}_r(k_w)|\). Multiplying it
by the squared norm gives the displayed mass. The Weyl
dimension and the old factors are fixed.
The spherical trace identity applies on the
rank-\(r\) spaces using the two
primitive old split tests; the transported
spherical coefficients, including their
dyadic phases, are identical. Apply it to
finite convolution powers of truncations by finite unions
of double cosets and pass to the limit in operator norm.
Newton identities give equality of
the spherical determinants used here, with
the distinct factors \(w_0|R|^{uv}\) and
\(c_Q(\xi)\) kept in the class conversion.

For the two shallow squares use the ordered ranks, characters
and measured scalars of Proposition~\ref{prop:cm-shallow-exchange}.
Write \(d_j=r+jt\), and set \(c_{i,n}=c^{\rm f}_{i,n}(\xi)\)
in the forward identity.

Put \(R=R_\xi\) and \(w_n=|\mathrm{GL}_{d_n}(R)|\).
For paired covectors \(X=(X_1,X_2)\) and columns \(Y=\binom{Y_1}{Y_2}\),
complementary inverse blocks give
\[
 X_2^{-1}X_1=-Y_2Y_1^{-1},\qquad \det k=\det Y_1/\det X_2
\]
when the square blocks \(X_2,Y_1\) are invertible. At fixed common
block \(w\), weight the two tests by \(\chi^{-1}(\det X_2)\) and
\(\chi^{-1}(\det Y_1)\). Determinant covariance cancels each weight,
so summing over the ordered bases gives the two outer group orders.
For \(a=d_n,h=d_{n+1},e=t\), in the order \(h,a,e\) the arguments are
\(\bigl(\begin{smallmatrix}-M\\I_a\\0\end{smallmatrix}\bigr)\)
and \(\bigl(\begin{smallmatrix}I_h&M&S\\0&0&I_e\end{smallmatrix}\bigr)\).
The determinant-one shear fixes the covector value. Its probability
mean gives the next descent datum
\[
 p^+\begin{pmatrix}M&S\\0&I_e\end{pmatrix}=|R|^{-he}p(-M)
\]
on this block support, with value zero elsewhere. The normalized
exchange on the original signed projections gives \textup{(GC1)}
with weights \(w_n,w_{n+2}\).

In the reversed square the unnormalized transform gives
\[
 \mathcal F(p^+)\begin{pmatrix}A&B\\C&D\end{pmatrix}
    =\one_{C=0}\mathcal Fp(-A)\psi(\operatorname{tr}D).
\]
The mean over \(S\) forces \(C=0\) by primitivity. At each residue
factor a singular \(D\) has a stabilizer with arbitrary determinant.
The nontrivial determinant character thus vanishes there after
zero extension. Its transform is a constant \(\mathcal G\) times
the inverse determinant character, again by covariance. Parseval
gives \(|\mathcal G|^2=|R|^{t^2}\).
The reverse shear sum contributes \(|R|^{d_nt}\) relative to its
mean. The reverse commutation scalar includes the inverse of
\(\mathcal G|R|^{d_nt}\) and the defect-zero exchange factor.

Use matrix reversal \cite[Section~36.2.2, equation \textup{(MR)}]{Dirichlet} in
the ordinary bases. With the splitting basis scalar \(\alpha_f\)
of that identity and the modulus generator \(t_{\mathfrak m}\),
both translations are by \(s^{-1}\) for
\(s=\overline{t_{\mathfrak m}\alpha_f}/(t_{\mathfrak m}\alpha_f)\).
The source dilation has determinant norm \(|R|^u\), so the half-density
and the unnormalized Fourier sum give squared multiplier \(|R|^{-uv}\).
At two the tests are the integral vacua in the paired charts.
The lower kernel's simultaneous central translation fixes the Hom
variable and has phase
\(\eta_{\rm rev}=a_f(s^{d_n+t})b_f(s^{d_n})^{-1}\).
Changing the source variable leaves the original quotient Haar fixed.
The resulting tested identities are
\[
 \begin{aligned}
 w_n a_{i+1,n}d_{i,n}
   &=(k_{i,n}/c_{i,n})w_{n+2}d_{i,n+1}a_{i,n+1},\\
 \langle D_0a_{\rm up}^*x,y\rangle
   &=s_0\gamma_{\rm rev}\eta_{\rm rev}s_1
                    \langle D_1x,a_{\rm low}y\rangle .
 \end{aligned}
\]
Here the descent maps and adjoints are the original
ones. In the second equation the two central
translations use the same reversal element,
whose determinant-character quotient satisfies
\(|\eta_{\rm rev}|=1\). This places its phase
in the tested identity, before taking a squared
norm. The reversed exchange has critical factor \(M_\xi(0)=1\).
Put \(a_*=r+nt\). After removing the fixed real factors,
\[
 \begin{aligned}
 |s_0|^2&=|R_\xi|^{-a_*(a_*+t)},&
 |\gamma_{\rm rev}|^2&=|R_\xi|^{-t(t+2a_*)},\\
 |s_1|^2&=|R_\xi|^{(a_*+t)(a_*+2t)},&
 |s_0\gamma_{\rm rev}s_1|^2&=|R_\xi|^{t^2}.
 \end{aligned}
\]
The middle factor comes from the determinant Gauss sum and its
shear factor; the other two come from Fourier reversal. The
forward critical factors remain in the forward squares. Write \(j_i\) for the base isometries and
\(X_{i,n}=w_{n-1}a_{i,n-1}\cdots w_0a_{i,0}\) with \(X_{i,0}=1\).
Iterating the first identity gives
\[
 X_{i+1,n}d_{i,0}a_{i,0}
   =\frac{w_{n+1}}{w_0w_1}
      \left(\prod_{s<n}k_{i,s}/c_{i,s}\right)
                         d_{i,n}X_{i,n+1}.\qquad\textup{(GC2)}
\]
For \(n=0\) this is the identity. The next step multiplies on
the left by \(w_na_{i+1,n}\) and applies \textup{(GC1)}.
On \(j_i y\) the left side is \(X_{i+1,n}j_{i+1}A_i^*A_i y\).
Since the first return is injective, induction proves injectivity
of \(X_{i,n}j_i\) before dividing by \(k_{i,s}\). On a nonzero
base the same equality then forces every \(k_{i,s}\ne0\).
\end{proof}

\begin{theorem}[Conditional covolumes on the skew-different family]
\label{thm:cm-two-covolumes}
Assume the fixed Galois field and the finite completions
of Lemma~\ref{lem:skew-different}. On this family use the
span and moments, the common finite-order twist and arithmetic estimates
of Proposition~\ref{prop:cm-regular-family}, and the measured
shallow and deep identities of Part~\ref{part:lower},
with the applicable inputs and uniformity of Section~\ref{sec:inputs}.
For every sufficiently large integer \(x\), the tuple \(y\) obtained
from the images \(p_{\rm good}\rho(g)\Pi(S_0)\) satisfies
\[
 \begin{gathered}
 n=\#y\ge(1-4/b^2)D,\qquad L\asymp faB^4,\qquad I_0=O(faB^4),\\
 \mathrm{Cov}(y)\le n(A-m\mathcal R_\chi+L),\qquad
 \mathrm{Ind}(y)\le DI_0,\qquad
 \mathrm{Cov}(y)+2\mathrm{Ind}(y)\ge D(A-3L).
 \end{gathered}
\]
Here the Gram norm, the two coefficient lattices and the
finite level of each twist all belong to
\(\Theta_\xi=L_\xi|_{p_{\rm good}T_{\rm full}}\).
\end{theorem}
\begin{proof}
The span and upper estimates use \(P_g=c_BU_g\) from
Section~\ref{sec:covolume}, with the operator identification of
Proposition~\ref{prop:cm-seesaw}. Pick \(y\) from the integral
source generators in Proposition~\ref{prop:cm-upper-norm}.
At each coefficient prime and its conjugate the upper
clearing module works for all permitted twists, in
particular the same \(\xi_\iota\) of
Proposition~\ref{prop:cm-regular-family}.
The weighted adjoint squares above give injectivity, and
the free terminal classes give the integral mixed
pairings between the two integral local realizations. The determinant and
completion estimates give both inputs in
\eqref{eq:cm-lower-inputs} with a sufficiently large fixed
multiple \(L\) of \(faB^4\). Apply
\eqref{eq:cm-mixed-gram} to the completion of this \(y\).
\end{proof}

\part{Finite coordinate transport and the comparison}\label{part:transport}
\section{Finite string coordinates for the different ideal}
\label{sec:dyadic-string-gauge}

\sectionopening{We use the different of Section~\ref{sec:cm-aux-fields} to compare the finite models, the lift operators, and the orbital integrals entering Section~\ref{sec:cm-upper-moment-proof}.}

Use the different and the local skew generators
\[
 \mathfrak d_{E/\Q}=(\delta_0)\mathfrak b_2,\qquad
 C_2=\N\mathfrak b_2,\qquad
 t_w=\delta_0/\delta_w .
\]
Here \(\delta_w=\delta_0\) away from two. At a split dyadic pair
the conjugation-invariant different has a skew generator of the
form \((a,-a)\). Thus \(t\) is a finite idele of \(E^+\).
For a conjugation-invariant set \(T\) containing the dyadic places,
write \(\operatorname{md}_T\) for the product of normalized
\(E\)-absolute values. Lemma~\ref{lem:dyadic-different-ideal} gives
\[
 \operatorname{md}_T(t)=C_2,\qquad
 \prod_\tau|\tau(\delta_0)|=\operatorname{rd}(E)^f C_2^{-1/2}.
\]

\begin{proposition}[Compatible finite coordinates on all strings]
\label{prop:dyadic-compatible-strings}
Let \(Y_j\) be the rational Hermitian spaces of the
automorphic family, with string length \(s=m-1-j\) at stage
\(j<m\). On the string of length \(s\) use the finite change
of basis \(D_s\) with diagonals
\[
 \begin{array}{ll}
 s=2a+1:& t^a,\ldots,t,1,t^{-1},\ldots,t^{-a},\\
 s=2a:& t^a,\ldots,t,t^{-1},\ldots,t^{-a}.
 \end{array}
\]
It fixes the definite block. For each adjacent pair, write
\(T_s(c)\) for the string map with the coefficients of the
rational orbit calculation of \cite[Sections~17.4 and~18.1.1]{Dirichlet}. Then
\begin{equation}\label{eq:dyadic-diag-intertwine}
 D_{s-1}^{-1}T_s(c_0)D_s=T_s(c_w),\qquad
 c_0=-\frac1{j_0M_{\rm lev}\delta_0},\qquad
 c_w=-\frac1{j_0M_{\rm lev}\delta_w}.
\end{equation}
In the two finite bases the Bessel characters are
\[
 \psi_{E,w}\!\left(-\frac{\mathfrak s}{M_{\rm lev}\delta_0}\right),
 \qquad
 \psi_{E,w}\!\left(-\frac{\mathfrak s}{M_{\rm lev}\delta_w}\right),
\]
respectively. The definite source level and its prescribed
reduction agree in the two bases.
\end{proposition}
\begin{proof}
The paired entries of \(D_s\) multiply to one and the odd
middle entry is one. Hence \(D_s\) is unitary and fixes the
glued vector. It is the identity at the old level primes and
commutes with the definite Levi. In particular, for the finite
lattice \(L\) and definite Levi \(H\),
\[
 \operatorname{Stab}(D_s L)\cap H=\operatorname{Stab}(L)\cap H .
\]

The source-to-target ratios in \(D_{s-1}^{-1} T_s(c_0)D_s\)
multiply the nonzero coordinates of \(T_s(c_0)\).
\[
 \begin{array}{c|c|c|c}
 &\text{coefficients}&\text{ratios}&\text{transformed coefficients}\\ \hline
 s\text{ odd}&(1,-N_{\rm lev}c_0,c_0)&(1,t,t)&
                     (1,-N_{\rm lev}c_w,c_w)\\
 s\text{ even}&(c_0,1)&(t,1)&(c_w,1)
 \end{array}
\]
This uses \(tc_0=c_w\) and proves \eqref{eq:dyadic-diag-intertwine}.
Unitarity gives the conjugated adjoint
\(D_s^{-1}T_s(c_0)^\dagger D_{s-1}=T_s(c_w)^\dagger\).
For the initial odd string the rational simple-root coordinate
is \(t_w\) times its coordinate in the new basis. The identities
\[
 t_w/\delta_0=1/\delta_w,\qquad
 \delta_w^{-1}\mathcal O_{E,w}=\mathfrak d_{E_w/\Q_p}^{-1}
\]
give the local character and its triviality at principal level.
The global product formula uses the rational argument
\(-\mathfrak s/(M_{\rm lev}\delta_0)\).
\end{proof}

\begin{proposition}[Dyadic slices and the common measured scalar]
\label{prop:dyadic-pair-haar}
Use the rational probability measures on an adjacent pair of
lifts and the coordinates of
Proposition~\ref{prop:dyadic-compatible-strings}.
Since \(2\mid q_0\), Proposition~\ref{prop:cm-host-existence}
gives \(E\otimes_{E^+}E_v^+\simeq E_v^+\times E_v^+\) at each
dyadic place \(v\).
The two Fourier slices give the definite vacuum without a
residue sum.
For an odd initial string \(s=2h+1\), let \(x,x',x''\)
be the three definite ranks and \(H_h=h(h+1)/2\).
Define
\[
 \begin{split}
 U_h={}&(x+x''+2)H_h+
         \sum_{j=1}^h\bigl(jx'+j(j-1)+2H_h\bigr)\\
       &+\sum_{j=1}^{h-1}\bigl(jx'+j(j-1)+2H_h\bigr)
                 \qquad(h\ge1),\qquad U_0=0 .
 \end{split}
\]
The conversion from the modified coordinates to
the original rational slice measure contributes
\(C_2^{U_h/2}\). This scalar is common to every
finite anchor and every twist on the chosen pair.
\end{proposition}
\begin{proof}
For \(s=1\) there is no joined shift or removed
direction. The last column is integral at the dyadic
places since its level generator is a unit there.
This gives the residual vacuum with scalar one.
For \(s\ge3\) retain the rational string maps \(T,T'\) with
coefficient \(c_0\) through the orbit sum. With the first sign
reversed the joined shift satisfies
\[
 S=(T^\dagger,T')^{\mathsf t},\qquad S^\dagger S=0 .
\]
The degree-zero direction is \(z+z'\), fixed by the two basis
changes. Since
\[
 c_w\widehat{\mathcal O}_{E,w}
  =\mathbf a\bar{\mathbf a}\widehat{\mathcal O}_{E,w},
\]
the positive pivot \(P\) is integral after division by \(\mathbf a\).
After the basis change \(\bar\eta_-\bar{\mathbf a}/\mathbf a\)
the opposite pivot is \(\bar\eta_-^{-1}P^\dagger\), where
\(\eta_-\bar\eta_-=-1\) and \(\eta_-\) is a unit in the split
algebra. Hence the joined shift preserves the integral vacuum,
and its quadratic translation phase is one. The level generators
are dyadic units.

In the split Schr\"odinger chart the two removed
directions \(I_+\) and \(I_-\) in the position and
dual spaces annihilate each other. Their intersections
with the integral lattices are saturated, so they
can be completed to paired integral bases.
In those coordinates the slice is
\[
        F\longmapsto \int F(x,0,u)\,dx ,
        \qquad \operatorname{vol}(O^{\dim I_+})=1 .
\]
This sends the basic indicator to the residual
basic indicator. The finite residual inclusions and
their adjoints are integral, including the last
basis vector divided by the level generator, a unit
at two. Hence the residual vacuum is the ordinary
definite one.

The map to the original joined Hom coordinates and its determinants
on the removed subspaces are
\[
 G(X)=(D_s\oplus D_{s-2})XD_{s-1}^{-1},\qquad
 \det(G|_{I_1})=t^{U_h}\ \text{on each split half},\qquad
 \det(G|_{I_2})=1 .
\]
Here \(I_1\) has positive degree and \(I_2\) is the degree-zero
plane. The middle multiplicities for outer grades \(2j,-2j\)
are \(x'+h+j,h-j\), respectively. The sum of middle exponents
in either block is \(H_j-H_h\), so their combined contribution is
\[
 j(x'+h+j)-j(h-j)-2(H_j-H_h)
     =jx'+j(j-1)+2H_h .
\]
The grade-zero outer coordinates contribute \((x+x''+2)H_h\).
The residual definite positions contribute zero.

On the position space the change is
\(\operatorname{diag}(G_+,G_-^{-\mathsf t},I)\).
The two split determinants agree and the original unitary
diagonals have determinant one. Thus the position half-density
and splitting factor are both one. The slice changes by
\[
 J_v=|t|_v^{U_h},\qquad
 \prod_{v\mid2}J_v=\operatorname{md}_T(t)^{U_h/2}=C_2^{U_h/2}.
\]
Indeed the slice Jacobian is the square root of the absolute
determinant on \(I_1\oplus I_2\) over both halves. The unfolded
additive integral keeps its original quotient volume, and the
plane quotient keeps its probability measure.
\end{proof}

Write \(D_j\) for the change of basis at stage \(j\). For an
arrow from \(Y_j\) to \(Y_{j+1}\), put
\(U_j=R(D_j)\) and \(\Phi'=\omega(D_j,D_{j+1})\Phi\), with the
finite levels transported as well. Then
\[
 A_{\Phi'}=U_{j+1}A_\Phi U_j^{-1},\qquad
 A_{\Phi'}^*=U_j A_\Phi^* U_{j+1}^{-1}.
\]
The first equation follows by substituting \(gD_j^{-1}\) in the
source integral of
\(\theta_{\Phi'}(g,h)=\theta_\Phi(gD_j,hD_{j+1})\).
The second follows by unitarity, and the transported levels have
the same indices. In the split polarization
\(X\mapsto D_{j+1}XD_j^{-1}\) has determinant one and sends the
vacuum to its transported vector. On the dual half it acts by
inverse transpose.

Since \(D_m=1\), the composition of the transported arrows is
\(A_{m-1}\cdots A_0 U_0^{-1}\), where the \(A_j\) are the original
arrows. The \(U_j\) commute with the good projector at the old
level. This gives the common terminal images for the transported
source columns and completion vectors. In the Bessel calculation
the rational orbit sum precedes the finite change of variables.
The factors of Proposition~\ref{prop:dyadic-pair-haar} enter
the common normalization and divide out before the upper
coefficient bounds.

\begin{proposition}[Covolume and zero-frequency normalizations]
\label{prop:dyadic-open-normalization}
Use the coordinates of Proposition~\ref{prop:dyadic-compatible-strings}
and the real Bessel parameters \(K_\tau^{\rm B}=M_{\rm lev}\tau(\delta_0)/(2\pi i)\).
Write \(h_a=\varrho-a\), \(d_a=k-1+2h_a\),
\(a_{\tau,a}=(K_\tau^{\rm B})^{2h_a}/N_{\rm lev}\) for
\(0\le a\le\varrho\), and set
\[
 \Lambda'=
 \prod_{\tau,a} a_{\tau,a}^{d_a+1}\,
 C_2^{\sum_a h_a(d_a+1)}.
\]
In the notation of the open-orbit computation of \cite[Sections~13.6--13.8]{Dirichlet},
the unipotent lattice covolume \(\nu'\) and the factor
\(\Delta'\) of the zero-frequency integrals are
\begin{align}
 \nu'\Lambda'&=m_U N_{\rm lev}^{-kf}
                 v_E^{-d_U}|D_E|^{\varrho/4},\label{eq:dyadic-nu}\\
 \Delta'&=\frac{v_E^{\varrho+1}}{c_G^f}
                   \left(\frac{d_B}{\Lambda'}\right)^2 .
                    \label{eq:dyadic-delta}
\end{align}
Here \(v_E=2^f/|D_E|^{1/2}\), \(d_U=\varrho(k+\varrho)\),
and \(c_G\) is the real open-cell constant. In particular
the mass comparison for the coefficient of the main moment
is the same as in Proposition~\ref{prop:cm-moments}, using
positive parameters with product \(\operatorname{rd}(E)^f\)
in the definition of \(\prod_\tau\mathrm{fr}_\tau\).
\end{proposition}
\begin{proof}
In covector \(a<\varrho\), conjugation by \(D_{2\varrho+1}\)
acts on the tail and center by
\[
 t^{h_a}D_{\rm tail},\quad t^{2h_a},\qquad
 \det D_{\rm tail}=1,\qquad
 \operatorname{md}_{E^+}(t^{2h_a})=C_2^{h_a}.
\]
The tail has \(d_a\) free \(E\)-coordinates. The two finite
volume factors are therefore \(C_2^{h_ad_a}\) and
\(C_2^{h_a}\), and they enter the rational lattice volume with
inverses. Applying the original covector-box computation gives
\eqref{eq:dyadic-nu}. On a tail pair the exponents in the free
coordinates have the form \(h_a+e\ge1\), with \(|e|<h_a\).
Since \(v_w(t)\le0\), the new finite tail and center lattices
contain the original ones. A fundamental domain can therefore
be chosen within the original real box.

Evaluate the basis product on \(t^{h_a}e_a\) to obtain
\[
 p'_{a,w}=t_w^{2h_a}p_a,\qquad
 \operatorname{md}_T(p'_a)^{1/2}\prod_\tau|\tau(p_a)|
       =C_2^{h_a}.
\]
The second equality uses the product formula, with all dyadic
places in \(T\) and the heads units off \(T\) as in the original
unfolding. At the terminal entry \(h_\varrho=0\).
The resulting top tensor normalization and zero-frequency factors are
\[
 (R_0\sqrt G)'=C_2^{\sum_a h_ad_a}R_0\sqrt G,\qquad
 P'_a=\frac{v_E C_2^{-2h_a}}{\prod_\tau a_{\tau,a}^2}.
\]
The terminal factor \(G\) and the one-vector density stay
fixed. The factor \(P'_a\) uses the components
\(a_{\tau,a}z_\tau\) at infinity and \(t_w^{2h_a}z_w\) on \(T\).
The product of the \(P'_a\) divided by the square of the
modified \(R_0\) gives \eqref{eq:dyadic-delta}.

For the one-vector density use the local codifferent
generator \(\delta_w^{-1}\) in the frequency integral.
The trace-one element and the local quadratic Gauss estimate
of \cite[Sections~13.3 and~13.6--13.8]{Dirichlet} hold at every finite place, including
the split dyadic places. The zero-frequency density constant
therefore depends only on \(D_E,v_E,N_{\rm lev}\) and the
rank as before. In the consecutive mass formula, take
positive \(d_\tau=|\tau(\delta_0)|C_2^{1/(2f)}\) and replace
\(|\tau(\delta_E)|\) by \(d_\tau\). Their product is
\(|D_E|^{1/2}\), which is the only use of the product of
skew-generator sizes in the mass identity. Equations
\eqref{eq:dyadic-nu} and \eqref{eq:dyadic-delta} now give
the coefficient \((1+b^{-9})\nu'^2D_{\rm main}\deg_B\).
\end{proof}

\begin{proposition}[Nonzero frequencies in the modified open-orbit sum]
\label{prop:dyadic-open-frequencies}
With the same finite coordinates, the common-entry
Poisson error and the unequal-head error obey the bounds
of the open-orbit proof of \cite[Sections~13.4.1 and~13.8]{Dirichlet} with the
additional factor \(C_2^{3(2\varrho+1)}\) in the absolute
frequency sum. In particular the normalized open-orbit
estimate retains its \(1+b^{-4}\) margin.
\end{proposition}
\begin{proof}
In the notation of that proof, put \(n_o=\varrho+1\),
\(K_*=k-n_o^7\) and \(X_\tau=|K_\tau^{\rm B}|^{2\varrho+1}/
(M_{\rm lev}N_{\rm lev})\). Include the support of \(t\) in
the finite set \(T\). Write \(\mathcal C(g)=D^{-1}gD\)
for the string isometry in these finite coordinates.
It transports the compact, its level subgroup and
each floor stabilizer and unipotent. Their normalized
measures and the positive floor convolutions are
transported by the same isomorphism. On the residue
vector the Bessel test satisfies
\[
 W_Z^D(g)=W_Z(\mathcal C(g)),
\]
where the right side uses the self-dual character
with \(\delta_w\). This follows from the
simple-root scaling in
Proposition~\ref{prop:dyadic-compatible-strings}
and the identity of the residue vector and its
reduction at the selected places. The sign and
character at other places use the original vacuum.

On each hyperbolic pair the Weyl element satisfies
\[
 \mathcal C(w_a(c))=w_a(t^{2h_a}c),\qquad
 Z_a(\mathcal C(g))=t^{2h_a}Z_a(g).
\]
Indeed \(w_a(c)\) exchanges \(e_a,e_a^*\) with
entries \(c,\bar c^{-1}\); the diagonal entries
of \(D\) are \(t^{h_a},t^{-h_a}\). This also
transports the pivot and all earlier entries.
For \(p'_j=t^{2h_j}p_j\), \(q'_j=t^{2h_j}q_j\),
substitute \(\mathcal C\) in both pivot integrations
of the normalized finite floor form. The head
density is the product of
\(\operatorname{md}_T(p'_jq'_j)^{d_j/2}\).
In the notation of the finite common-entry form of
\cite[Section~10.4]{Dirichlet}
this gives
\[
 \frac{\mathcal I_{a,D}^T(p,q;\omega)}{\mathcal R_{Z,D}}
   =\frac{\mathcal I_a^T
        (p',q';\omega(t^{-2h_a}\,\cdot))}{\mathcal R_Z}.
\]
The right side is in the standard basis over
the actual local fields with their self-dual
characters. This is a change of integration
variables and applies to the absolute majorants
as well. At the terminal floor \(h_\varrho=0\),
so the finite quadric and its density are unchanged.
In the fixed-entry tensor \(V_{p,D}(l)\) of that
floor, \(l\in G_\varrho\) fixes the earlier
hyperbolic pairs. Therefore \(\mathcal C(l)=l\),
and substituting \(\mathcal C(y)\) in its two
\(W_Z^D\) factors gives \(V_{p,D}(l)=V_{p'}(l)\)
with the original head density at \(p'\).
The Haar on the common entry contributes its
Jacobian \(C_2^{-2h_a}\) in the global Fourier
extension, as in the preceding zero term.

For a rational additive frequency
\(\lambda\in E^\times\), let \(y=\delta_0\lambda\).
The Fourier coefficient of the extension off \(T\)
vanishes unless \(y\) is integral there, since
\(\delta_0\) generates the different off \(T\). At floor
\(a\) the changes of finite coordinate and of local
character send the frequency to
\[
 y'_w=\delta_w t_w^{-2h_a}\lambda
         = t_w^{-(2h_a+1)}y,\qquad w\in T.
\]
The real frequency is \(2\pi i\tau(y)/
(\tau(\delta_0)a_{\tau,a})\), up to sign.
For unequal heads \(p_a,q_a\), use
\(y=(p_a^{-1}-q_a^{-1})/M_{\rm lev}\). It is integral
off \(T\) by the unit condition on the heads. The finite
frequency is \(t_w^{-2h_a}y\), since the pair of heads
there is \((t_w^{2h_a}p_a,t_w^{2h_a}q_a)\). The real
frequency is \(M_{\rm lev}\tau(y)/a_{\tau,a}\).

In both cases write \(y'=t^{-A}y\) with \(0\le A\le2\varrho+1\).
The finite form is exactly the form of the classical
frequency estimate in the modified coordinates, with
the modified heads and the self-dual local character.
Its frequency factors are
\(\operatorname{md}_T(y')^{-K_*/2}D_T(y')^{-6}\),
where \(D_T\) is the norm of the denominator ideal over \(T\).
By the product formula and \(v_w(t)\le0\),
\[
 \operatorname{md}_T(y')^{-1/2}
     \le C_2^{A/2}\prod_\tau|\tau(y)|,\qquad
 D_T(y')^{-6}\le D_T(y')^{-3}
     \le C_2^{3A}D_T(y)^{-3}.
\]
At each archimedean place the reciprocal of the real frequency
multiplier is at most \(X_\tau\). Multiplication with the two
real decay powers therefore gives the same majorant for
the summable factor
\(\prod_\tau\max(1,|\tau(y)|)^{-6}/D_T(y)^3\).
For the main decay power, the new factor satisfies
\[
 C_2^{AK_*/2}\prod_\tau X_\tau^{K_*}
 \le
 \left(\frac{(M_{\rm lev}\operatorname{rd}(E)/(2\pi))^{2\varrho+1}}
                 {M_{\rm lev}N_{\rm lev}}\right)^{fK_*},
\]
using \(\prod_\tau|\tau(\delta_0)|=\operatorname{rd}(E)^f C_2^{-1/2}\).
This is the original product estimate. The ideal and
half-unit-box count for the summable factor in
\cite[Section~13.4.1]{Dirichlet}
is unchanged, because it now counts the rational \(y\).
The factor \(P'_a\) of Proposition~\ref{prop:dyadic-open-normalization}
multiplies both the main integral and its Poisson error.

For the accumulated head weights let
\(S_i=\sum_{a<i}h_a\).
A nonzero finite majorant has
\(t^{2S_j}p_0\cdots p_{j-1}\) integral at \(T\).
Since \(v_w(t)\le0\), the corresponding rational
partial product is integral there as well, and
is a unit off \(T\).
Each finite weight for a nonempty head of
length \(j\) contains
\(\operatorname{md}_T(t^{2S_j}p_0\cdots p_{j-1})^{-n_o^6/2}\).
The real weights use the original rational
partial products. For \(w_i'\) the modified head
sum and \(w_i\) the ordinary majorant on these
heads, the preceding zero factors therefore give
\[
 \frac{(w_i')^2}{\prod_{a<i}P'_a}
  \le C_2^{2S_i-2n_o^6\sum_{j=1}^i S_j}
                        \frac{w_i^2}{\prod_{a<i}P_a}
  \le \frac{w_i^2}{\prod_{a<i}P_a}.
\]
Thus no extra loss accumulates from the head
sum in the common-entry recursion.

Thus the final normalization uses \(\nu'\) and
\(\Delta'\) from \eqref{eq:dyadic-nu} and \eqref{eq:dyadic-delta}
and the same \(X_*^{fK_*}\), where
\(X_*=(M_{\rm lev}\operatorname{rd}(E)/(2\pi))^{2\varrho+1}
/(M_{\rm lev}N_{\rm lev})\).
The extra logarithmic loss is
\(O_K(\varrho\log x)=o(n_o^9 fB)\) by
Lemma~\ref{lem:dyadic-different-ideal}.
It is absorbed by increasing the frequency error power
of \(b\) by \(n_o^9 f\). The final comparison has
\(k\ge512000n_o^9\), so this addition gives the same
open-orbit error bound after the \(b^{-6k|\mathcal A|}\)
factor of the selected stabilizer.
\end{proof}

\begin{proposition}[The other orbital terms in the modified finite coordinates]
\label{prop:dyadic-remaining-orbits}
The count of ordered bases, the paired-lattice discriminant
bound and the two near-orbit amplitude bounds of
\cite[Sections~14.4.1--14.4.4, 14.7, 15.5 and~15.7]{Dirichlet} hold for the modified Bessel point.
They use the original definite class lattice, the modified
unipotent covolume \(\nu'\), and the finite index of each
leading minor in the modified lattice.
\end{proposition}
\begin{proof}
Let \(F=(e_0,\ldots,e_{\varrho-1},z)\), \(Z=F^*h\gamma F\),
and \(S_j=\sum_{0\le a<j}h_a\) with \(h_\varrho=0\).
In the finite basis \(F'=F T_f\) with
\(T_f=\operatorname{diag}(t^{h_0},\ldots,t^{h_\varrho})\),
the product matrix is \(Z'=T_f Z T_f\). At the real
places use \(Z\) and the real chart of
Proposition~\ref{prop:dyadic-open-normalization}.
The two rational flags, their common vectors and the
two definite projections on their link are unchanged.
Rational character agreement uses the nonzero rational
scalar \(1/(M_{\rm lev}\delta_0)\), so testing all rational
parameters gives the same equalities on the flags.
Finite character agreement at the level primes has
the primitive reduction of Proposition~\ref{prop:dyadic-compatible-strings}.
The reduction, its meeting places and its norm-one
scalar classes therefore have the same tests.

Write \(\delta_j\) for the \(j\)-th leading minor of \(Z\).
The finite index of the corresponding minor of \(Z'\) is
\[
 \operatorname{ind}(t^{2S_j}\delta_j)
     = C_2^{-2S_j}|\N_{E/\Q}(\delta_j)|.
\]
The two pairing indices in the modified lattice are
\[
 \widetilde\mu_\gamma=C_2^{-2S_j}\mu_\gamma,\qquad
 \widetilde{\mathfrak g}_{\rm norm}
        =C_2^{-2S_\varrho}\mathfrak g_{\rm norm}.
\]
At top rank \(S_j=S_\varrho\), so their ratio in the orbital
estimate of \cite[Section~15.5]{Dirichlet} is unchanged. Below top rank the
discriminant term is zero. Every determinant in the local comparison of the
link lattices is taken in integral finite bases, so the
quotient Jacobi identity gives
the bound with \(\widetilde\mu_\gamma\) for the
integral lifts of the link. The last two forms are unchanged
because the transport fixes \(z\). The lower bound for their
pairing determinant uses the old level residues, where
\(t=1\). The saturation, complement and torsion
comparisons use only the integral lattices and that
same residue congruence. Thus the discriminant estimate
for the paired lattice holds with the modified coordinates.
The lattice in the definite block and its \(N_{\rm lev}\)
covector condition are unchanged, so the weighted
count of integral definite lattices applies as stated.

For the count of ordered bases use the finite coordinates
for all residue classes. If \(Y\) consists of the first
\(j\) covectors of \(Z\) and the remaining standard covectors,
its finite counterpart is \(Y'=U_f Y T_f\), with
\((U_f)_{aa}=t^{h_a}\) for \(a<j\) and \(t^{-h_a}\)
otherwise. Thus
\[
 \det Y'=t^{2S_j}\det Y,\qquad
 (\gamma F T_f)\operatorname{adj}Y'
    =t^{2S_j}(\gamma F)\operatorname{adj}Y\,U_f^{-1}.
\]
The fixed-lattice lift equations, the residue counts modulo
\(M_{\rm lev}\det Y'\) and
\(M_{\rm lev}\det Y'\overline{\det Y'}\), and the
skew-matrix equation for joining two isotropic blocks
are the integral equations of \cite[Sections~14.4.1--14.4.4]{Dirichlet} in each
modified basis. Their moduli have index at most the old
archimedean upper bounds since \(C_2^{-2S_j}\le1\).
The definite exceptional last column of a lift difference
times \((Y')^{-1}\) is the same rational vector as before
because its diagonal multiplier is one. It is integral
in the unchanged definite lattice and has squared norm
at most \(4/N_{\rm lev}\) at each real place, so it vanishes.
The other forced zero columns follow from the common
flag equations. The shear and skew-matrix systems are
linear over \(E^+\) in their rational unknowns.
The integral finite solutions, converted back by the
diagonal bases, give rational solutions in the required
lattice classes by additive approximation on the affine
solution space. These moves belong to the modified
basis-fixing unipotent level.

In counting rational product matrices and shared
isotropic coordinates, the finite multipliers in the
last display, including the final change of covectors,
have exponents bounded by \(4(\varrho+1)^2\).
They change integrality only at \(2\). By
Lemma~\ref{lem:dyadic-different-ideal},
\(4c_2(\varrho+1)^2< e_2\) for large \(x\).
The rational entries therefore lie in
\(\tfrac12\mathcal O_E\) wherever the original argument
used \(\mathcal O_E\) in these counts. The same holds for
the successive transported basis coefficients in the
packing step. A nonzero difference has maximum complex
modulus at least \(1/2\); halving the separation radius
in the product-disc count gives the same stated powers
of \(b\), since there is a spare power \(b\) per coordinate
in the box bounds. Equivalently one can double the
constant \(2000\) in the fixed-lattice exponent, since
\((\varrho+1)^9=o(k)\). This gives the same bound by
\(\mathfrak t^{l+2}\), \(\mathfrak t=b^{kf/4}\), for the weighted
pair count. Basis equality identifies terms as before
by their residue parameter, definite source level and
freeness.

For the Schur bound in cell rank \(j\), use the colors
from the modified pairing lattice. Within one color
the rational free shear coefficients of the first
\(i=\min(j,\varrho)\) covectors belong to
\(t^{h_a}\Lambda_c^0\) at the finite places. In fact the
normalized product matrix is \(T_fZT_f\), and undoing
the right column scaling leaves the factors \(t^{h_a}\)
on the covectors used for the shear. Thus integrating
over the shear torus introduces \(C_2^{kS_j}\) in the
inverse real covolume. The real Schur integral uses
\(\mu_\gamma^{-k/2}=C_2^{-kS_j}\widetilde\mu_\gamma^{-k/2}\).
These factors cancel in each of the two orientations.
In the remaining coarse power of the minor, one still
has \(\prod_\tau|\tau(\delta_j)|\ge1\), because the
nonzero finite integral minor has index at least one and
\(\operatorname{ind}(t^{2S_j}\delta_j)=
C_2^{-2S_j}|\N\delta_j|\).
The cutoff disintegration uses exactly \(\nu'\).
This gives the same Schur amplitude bound.

For the dominant part at top rank,
\(x_\gamma'=\widetilde{\mathfrak g}_{\rm norm}\ge1\),
since the corresponding nonzero finite discriminant is
integral. The real kernel estimate uses
\(x_\gamma=C_2^{2S_\varrho}x_\gamma'\)
with power \(-q_*-k+1\), where \(q_*=10^5(\varrho+1)^4\).
In rewriting its prefactor with \(\Lambda'\) instead of
the real product \(\Lambda_0=\prod_{\tau,a}
a_{\tau,a}^{d_a+1}\), the combined additional factor is
\[
 C_2^{\,2\sum_a h_a(d_a+1)-2S_\varrho(q_*+k-1)}
    = C_2^{\,2\sum_a h_a(2h_a-q_*+1)}\le1 .
\]
Consequently the dominant bound has the same constant
with the primed coordinates and \(\nu'\), by
\eqref{eq:dyadic-nu} and \eqref{eq:dyadic-delta}.
Section~\ref{sec:cm-upper-moment-proof} uses these
transported amplitude and counting estimates to sum the
distinct and equal rational links and to pass from cut
blocks to full Petersson blocks.
\end{proof}

\section{Upper moments of the original period map}
\label{sec:cm-upper-moment-proof}

\sectionopening{We prove the first and mixed moments used in Section~\ref{sec:bessel-span} on the finite models of Section~\ref{sec:dyadic-string-gauge}.}

Write
\[
 M_0=M_{\rm lev},\quad N=N_{\rm lev},\quad
 n_o=\varrho+1,\quad F_0=E^+,\qquad
 H_R\subset G=G_0\times G_1,\quad |H_R|=m_U|\bar H|.
\]
Here \(H_R\) is the residue Bessel subgroup. Use the
transported finite Bessel point, the signed real Bessel parameters
\(K_\tau^{\rm B}\), and the original principal target level
\(J\) of Petersson mass \(v_G\). The unipotent covolume is
\(\nu'\) in \eqref{eq:dyadic-nu}. In this section \(t\) is
the finite idele in the string coordinates. In the skew-generator case
\((t,C_2,\delta_0)=(1,1,\delta_E)\).
All norms use the original class weights and Petersson measure.

\subsection{Full blocks and the cutoff error}
\label{sec:cm-upper-cut-error}

\sectionopening{We bound the error from truncating the orbital sums before using the ordered-pair estimates of Section~\ref{sec:cm-upper-orbit-pairs}.}

For a source class \(c\), let \(\Lambda_c\) be its transported
lattice and \(U_c\) the rational unipotent stabilizer at principal
level. Set
\[
 F=(e_0,\ldots,e_{\varrho-1},z),\qquad
 U_c^0=\operatorname{Stab}_{U_c}F,\qquad
 \mathcal T(c,s,c')
  =\{\gamma:\gamma\Lambda_{c'}=\Lambda_c,                 \operatorname{red}_{c,c'}(\gamma)=s\}.
\]
The reduction uses both conjugate halves in their own Gram
matrices. The string transport fixes the definite block and \(z\)
and commutes with definite translations. Hence the Levi condition
on the middle lattice is the original one. The middle block
identifies the \(J_H\)-class, freeness removes its rational
stabilizer, and additive approximation in the unipotent gives
the Bessel quotient slices \(U_c\backslash R_\infty\).

The image of \(U_c\) on \(F\) is upper unitriangular with entry
ideals
\[
 M_0t^{h_a-h_j}\widehat{\mathcal O}_E
                    \qquad (a<j).
\]
Conjugation by the string transport gives the inclusion in
these ideals. Conversely, integral Eichler transformations
supply elementary moves in the transported basis. A trace-one
element completes the skew part, and the glued covector at
\(N\) is unchanged. Additive approximation solves the finite
linear conditions in each rational affine solution space.
Multiplying the elementary moves gives the image.

Reduce the Gram--Schmidt entries in descending covector order and
choose a measurable fundamental domain for \(U_c^0\) on the
remaining directions. This gives a cutoff \(\beta_c\) with
\[
 \sum_{u\in U_c}\beta_c(uy)=1,\qquad
 \int_{U_\infty}\beta_c(uy)\,du=\nu'.
\]
The integral is obtained by unfolding the sum. Since
\(v_w(t)\le0\) and \(h_a-h_j\ge0\), the entry lattices
contain \(M_0\mathcal O_E\). Use the fixed integral basis
of \(K\), multiplied by \(1,(1+\sqrt{-d})/2\) and the
cyclotomic powers, to put their real domains in boxes of size
\(O_K(fM_0\sqrt d)\le b^{26}\), uniformly in \(d\le x\).

Use the full real Bessel vector \(W=\otimes_\tau W_\tau\)
in its orthonormal quotient coordinates and the cut vector
\(W^\flat\) of \cite[Sections~11.2, 12.4 and~12.8--12.10]{Dirichlet}. The signed real chart uses the original compact types and
\[
 1\le |K_\tau^{\rm B}|\le b^{23},\qquad
 |\tau(\delta_0)|\asymp_K M\sqrt d,\qquad
 b^{10}\le p_i\le b^{11}.
\]
Here \(M\sqrt d\) is polynomial in \(x\). Write
\[
 I_*=r^3f,\qquad
 H_\tau(y)=\max(1,\ell_\tau(y)/b^{6n_o}),\qquad
 L_*(y)=\prod_\tau H_\tau(y_\tau),
\]
where \(\ell_\tau\) is the real unipotent-invariant length.
The real decay and cutoff estimates give majorants
\[
 H_\tau^{3I_*}\|W_\tau\|\le w_\tau,\qquad
 A_\tau\int_{U_\tau\backslash G_\tau}w_\tau
                        \le b^{400r^2}|I_\tau|,
 \qquad A_\tau=\sup w_\tau .
\]
Here \(|I_\tau|\) is the dimension of the local Bessel value
space, with product \(d_B\). The real proof uses the
operator-norm chart, the weight gap and its stationary point.
The signed scaling and the finite change of coordinates do not change
these hypotheses. In particular the cutoff has multiplier
of modulus at most one and the full and cut product kernels
agree when \(L_*(y)L_*(\gamma^{-1}y)<b\).

We give the packing argument for the new class lattices.
A nonzero rational coordinate used in the basis separation
has maximum conjugate modulus at least \(1/2\), since
the denominator bound in Proposition~\ref{prop:dyadic-remaining-orbits}
puts it in \(\tfrac12\mathcal O_E\). Fix \(c,s,y\) and
consider right terms with \(\beta_{c'}(\gamma^{-1}y)>0\)
and \(L_*(\gamma^{-1}y)\le R\).

Gram--Schmidt reduction bounds the transported columns in
each real chart by \(B_R=b^{37n_o}R\): the reduced entries are
at most \(b^{26}\), and the orthogonalized columns have length
at most the unipotent-invariant length. For two such tuples
at distance less than \((2NB_R)^{-1}\), pair their difference
against the first set of columns. The product of the real basis multipliers
in each pairing has modulus at least \(N^{-1}\). The resulting
rational pairing differences have all conjugate moduli below
\(1/2\), hence vanish. Equality of the pairings eliminates the
dual and \(z\)-coordinates of the difference, and equality
of the Hermitian norms eliminates its positive definite
component. Descend through the remaining top covectors.
A real unipotent carrying the first point to norm at most
\(b^{6n_o+2}R\) preserves the current coefficient once the
later ones agree. Undoing the change of basis contributes at most
\(b^{23\varrho}\); the current coefficient is still below
\(1/2\) at all embeddings and is zero. Thus the relative
term fixes \(F\) pointwise.

For equal rational basis images the Levi condition identifies
the right classes, and principal-level freeness gives relative
Levi part one. Their right cutoff weights sum to at most one,
by the \(U_{c'}^0\)-partition. Distinct images are separated
as just proved. Packing in real dimension \(2n_orf\)
therefore bounds the total weight with length at most \(R\)
by
\[
  (1+8NB_R^2)^{2n_orf}\le(b^{6n_o^2}R^2)^{2n_orf}.
\]
Integrate the layers against \(I_*R^{-I_*-1}\,dR\) on
\([1,\infty)\), using \(I_*>8n_orf\). This gives
\begin{equation}\label{eq:cm-upper-packing}
 \sum_{c',\gamma\in\mathcal T(c,s,c')}
     \beta_{c'}(\gamma^{-1}y)L_*(\gamma^{-1}y)^{-I_*}
                 \le 2b^{12n_o^3rf}.
\end{equation}

Write \(W^{\rm full}=W\) and \(W^{\rm cut}=W^\flat\). The two
orbital blocks are
\[
 A^\sharp(c,s,c')
 =\sum_{\gamma\in\mathcal T(c,s,c')}\int
 \beta_c(y)\beta_{c'}(\gamma^{-1}y)
       W^\sharp(y)\otimes\overline{W^\sharp(\gamma^{-1}y)}\,dy .
\]
For the difference of the unweighted kernels, their agreement
region and the real majorants give the bound
\[
 2b^{-2I_*}\Bigl(\prod_\tau w_\tau(y_\tau)A_\tau\Bigr)
                                      L_*(\gamma^{-1}y)^{-I_*}.
\]
Without \(2b^{-2I_*}\) this is a majorant for either kernel.
Apply \eqref{eq:cm-upper-packing} and integrate \(\beta_c\)
on the unipotent fibers. This proves absolute convergence
and, for every subset of the rational terms in the blocks,
\[
 \sum_{c'}\|A^{\rm full}(c,s,c')-A^{\rm cut}(c,s,c')\|_{\rm HS}
  \le 4\nu' b^{-2r^3 f+12n_o^3rf+400r^2f}d_B
  \le \tfrac12\nu'b^{-k^3 f}.
\]
The same bound holds when both sums are restricted to that
subset. Since \(|G|\le b^{23r^2f}\) and
\(d_C\le D_{\rm id}=|H_R|d_X\), squaring and summing
over the left classes and residues gives
\begin{equation}\label{eq:cm-upper-full-cut}
 (\nu')^{-2}\sum_{c,s,c'}
    \|A^{\rm full}(c,s,c')-A^{\rm cut}(c,s,c')\|_{\rm HS}^2
                              \le b^{-40}D_{\rm id}.
\end{equation}

For the full seed let \(v_R\) be the finite Bessel slice mass
including its Haar factor, and let \(t_0\) be the seed
functional. Its pairing with a bounded reproduced test \(Y\)
and the original source form \(\phi\) is
\[
 t_{\rm B}=(v_G/v_R)t_0,qquad
 \langle\Pi\phi,Y\rangle_{\rm bil}
   =\int_{[R]}W_{t_{\rm B},\phi}(r)Y(rg_0)\,dr,
\]
where \(g_0\) is the signed stationary point. Indeed
\eqref{eq:cm-upper-packing} bounds the absolute periodization
uniformly after moving a point of support to its class slice.
Convolve termwise with the \(L^1\) real reproducing coefficient,
unfold the class cutoff, and apply the \(U_c\)-partition to the
Bessel variable. This is legitimate by absolute integrability on
the Bessel slice and \(L^1\) convolution. The source argument
includes the inverse scalar translation of the class slice as in
\cite[Sections~8.1--8.2]{Dirichlet}. Bounded reproduced tests are dense
by truncation and application of the bounded reproducing projection.

In the Euclidean source coordinates \(C\), including this scalar
translation, put
\[
 B=(v_G\nu')^{-1/2}\Pi C^{-1},\qquad
 B_s=B^*\rho(s)B,\qquad
 (B_s)_{c,c'}=(\nu')^{-1}\overline{A^{\rm full}(c,s,c')}.
\]
The last equality is the Petersson unfolding of
\cite[Sections~8.2 and~8.4]{Dirichlet}. The translated finite slice has
membership condition \(\mathcal T(c,s,c')\) and mass \(v_G\).
Its phase and source coordinates are those of the finite
isometry in Section~\ref{sec:dyadic-string-gauge}.

The rational Bessel terms give \(\nu'\) times unitary class
transport by the right cutoff partition and the full real Gram
integral. Write \(r_\psi\) for the resulting representation of
\(H_R\), extended by zero off \(H_R\). To transport a full block
on the right, take a Bessel transporter \(\delta\) over
\((d,h^{-1},d')\). Then
\[
 \gamma\longmapsto\gamma\delta^{-1},\qquad
 \delta U_{d'}\delta^{-1}=U_d,qquad
 A^{\rm full}(c,sh,d)=A^{\rm full}(c,s,d')M_\delta^* .
\]
Indeed \(\beta_d(\delta\,\cdot)\) has orbit sum one for
\(U_{d'}\), so the cutoff change is legitimate by the partition
and absolute convergence. Here \(M_\delta\) is the matrix of the
Bessel transport in the block convention
of \cite[Section~8.5]{Dirichlet}. Taking normalized conjugates
and adjoints gives, for \(h\in H_R\),
\[
 \begin{aligned}
 B_{sh}&=B_s r_\psi(h),& B_{hs}&=r_\psi(h)B_s,\\
 E_s&=B_s-r_\psi(s),&
 E_{sh}&=E_s r_\psi(h),\quad E_{hs}=r_\psi(h)E_s .
 \end{aligned}
\]
Thus \eqref{eq:cm-upper-full-cut} estimates the truncated
approximation to the full map, on which these covariance
identities hold.

\subsection{Rational pairs and the projected estimates}
\label{sec:cm-upper-orbit-pairs}

\sectionopening{We combine the ordered rational pair counts with the cutoff estimate of Section~\ref{sec:cm-upper-cut-error} to prove the projected moments in Section~\ref{sec:bessel-span}.}

For a stable set of rational terms, disintegrate the integral
over the stabilizer of a term under the two unipotent actions.
The character quotient on its real intersection is trivial
on the rational lattice, by the product formula for the single
rational phase with \(\delta_0\). If the rational characters
disagree, the real quotient has a nontrivial translation and
its integral is zero. The same change of variables with
integral finite unipotents gives the agreeing-residue condition.
Both changes use absolute convergence from
\eqref{eq:cm-upper-packing}. In the rational flag test an
Eichler move with arbitrary rational parameter tests the
full annihilator relation, since \(\delta_0\ne0\). Thus the
common-flag and cell-rank classification of
\cite[Sections~15.1--15.3]{Dirichlet} is unchanged. Terms preserving
the isotropic span and agreeing rationally lie in the
norm-one scalar cosets of the Bessel group. The scalar
is an integral unit even in the transported basis, since
it is the diagonal on the initial isotropic line. Reduction
is injective on those scalars at the old primes. The remaining
terms lie in the classical set \(\Gamma_*\), namely the top
cell with nonzero discriminant and the agreeing lower cells
moving the isotropic span.

In each block on \(\Gamma_*\) group the top-cell terms by
their rational link in \((A_{\rm iso}^\perp/A_{\rm iso})^2\), with
\(A_{\rm iso}=\langle e_0,\ldots,e_{\varrho-1}\rangle_E\), and group
all lower terms together. A link is preserved by the two
unipotent moves because these act trivially on the middle
quotient. The finite change of coordinates at two fixes the middle quotient of the
link.
For the pair count use the same boxed representatives for
all subblocks. Here are the inputs from
\cite[Sections~14.5--14.7 and~15.8]{Dirichlet} with their transport.
Write \(d_{12}\) for the discriminant of the common rank
\(k-l\) definite lattice, and \(i\) for the codimension
of the link intersection. With the modified coordinates
\(G_\gamma,G_{\gamma'}\) of
Proposition~\ref{prop:dyadic-remaining-orbits}, the pair bound is
\[
 (d_{12}X)^2\le (2/M_0)^{2if}G_\gamma G_{\gamma'},\qquad
 l\le i+1,
\]
where \(X\) may be the meeting norm \(Q_\cap(s)\) for equal
top links and is one otherwise. The \(M_0\)-valuation compares two
transporters with the same reduction \emph{in the left
transported lattice}: \(1-\gamma\gamma'^{-1}\) maps it into
\(M_0\) times that lattice. The positive complementary
pairing has operator norm at most two. The torsion indices
compare the intersections with \(A_{\rm iso}+\gamma A_{\rm iso}\) in that same
lattice. The valuation at the intersection uses the two terminal pairings with
\(z,\gamma z\); the local multiplier is one on both terminal vectors, and the
meeting primes are old split places where the transport is
the identity. Thus the complementary and intersection valuations use the
original \(M_0\) and \(Q_\cap(s)\), with the modified minor
indices as in Proposition~\ref{prop:dyadic-remaining-orbits}.
Equal links have the same cell status because their two
terminal forms have joint rank two at the top and one below.

For fixed left class, residue Bessel parameter and common
lattice, the bound for ordered bases in the modified basis
counts at most \(b^{4000n_o^6(l+1)f}\) individual terms,
allowing the enlarged packing constant there. For ordered
pairs this still contributes at most \(\mathfrak t=b^{kf/4}\),
since \(l\le n_o^3\) and \(k/n_o^9\to\infty\).
The weighted count of definite lattices at \(N\) is
unchanged. The parameter and lattice counts give, for each
\(l\),
\[
      \sum_{\text{ordered pairs}} d_{12}^{-k}
              \le n_p\mathfrak t^{l+2},
             \qquad n_p=|H_R|d_C/N^{kf}.
\]
A pair determines its common residue via either transporter.
In the equal-link sum it also determines its link.
Thus each ordered pair contributes at its unique residue
and, when the two links agree, at that common link.

The two cut amplitude bounds in
Proposition~\ref{prop:dyadic-remaining-orbits}, with
the real and finite factors from \cite[Sections~15.4--15.7]{Dirichlet},
give weights \(w_\gamma\) with
\[
 \|A_{S}^{\rm cut}(c,s,c')\|_{\rm HS}
       \le\nu'\sum_{\gamma\in S}w_\gamma,qquad
 w_\gamma=\mathfrak t^2
          \left(\frac{D_j}{n_pG_\gamma^k}\right)^{1/2},
 \qquad
 D_j=\begin{cases}
      D_{\rm main},&j=n_o,\\
      \mathfrak t^{-16}D_{\rm id},&j<n_o .
     \end{cases}
\]
The sum is over the chosen boxed representatives in a stable
piece. The Schur bound uses both orientations of each orbit,
whose cutoffs and pairing indices are interchanged by inversion.
The dominant bound has the primed covolume and zero-frequency
normalization. These choices give one set of weights for
both the individual amplitudes and their ordered products.

In particular if \(G_\gamma G_{\gamma'}\ge(d_{12}\eta)^2\)
and \(D_j,D_{j'}\le D_0\), the contribution at a fixed
\(l\) is at most \(\mathfrak t^{l+6}D_0\eta^{-k}\).
For distinct links take \(\eta=(M_0/2)^{if}\), \(i\ge1\);
for equal lower links take \(l=i=0\), \(\eta=1\).
Using \eqref{eq:cm-moment-ratio}, each bound is at most
\(\mathfrak t^{-10}D_{\rm id}\).
Summing the coranks contributes at most \(\mathfrak t\). For
equal top links with \(Q_\cap(s)\ge z_0\ge1\) take
\(\eta=z_0\) and \(l=1\), giving a bound at most
\(\mathfrak t^8 z_0^{-k}D_{\rm main}\).

To apply these pair bounds, write a cut block as
\(A_-+\sum_L A_L\), with \(A_-\) the lower part.
After subtracting \(\sum_L\|A_L\|_{\rm HS}^2\) from
its squared norm, the remaining terms are the lower square,
both orders of the lower--top cross terms and the ordered
products of distinct top links. Cauchy--Schwarz bounds their
sum by the stated ordered weight sum; the same representative
is used on both sides of each square. Absolute convergence
justifies the expansion. If \(\mathcal L(\Omega)\) denotes
the sum of \(\|A_L\|_{\rm HS}^2\) on residues in \(\Omega\),
we obtain
\begin{align}
 (\nu')^{-2}\sum_{s\in\Omega,c,c'}
       \|A^{\rm cut}_{\Gamma_*}(c,s,c')\|_{\rm HS}^2
    &\le (\nu')^{-2}\mathcal L(\Omega)+b^{-kf}D_{\rm id},\\
 (\nu')^{-2}\mathcal L(\Omega)
    &\le (b^{2f}/z_0)^k D_{\rm main}
                     \quad(Q_\cap(s)\ge z_0\text{ on }\Omega).
 \label{eq:cm-upper-equal-pair}
\end{align}

There is a sharper equal-link estimate on the open residues.
For a set \(\mathcal A\) of selected places at \(p_0\), fix
a nonzero vector in the span of the prescribed Bessel columns after
reduction, or a nonzero covector in the corresponding span at the
conjugate place. Write \(\Gamma_{\mathcal A}\)
for the common fixer. The open portion is the set for which
all the proper leading minors are nonzero at at least one
chosen place over \(p_0\). These minors give the rational open
factorization of \cite[Sections~13.1--13.2]{Dirichlet}. At finite places
the pivots use the actual transported columns. By
Propositions~\ref{prop:dyadic-open-normalization} and
\ref{prop:dyadic-open-frequencies}, the normalized terminal
and zero-frequency calculation in the equal-link estimate
uses \((\nu',\Delta')\), with the original finite fixer
mass and the same decay parameter \(X_*^{fK_*}\).
The finite fixer mass is unchanged by the dyadic conjugation
with its probability Haar, and the prescribed reductions
are away from two. The factor in the main term is
\(C_0\Delta'\le(1+b^{-9})(\nu')^2D_{\rm main}\deg_B\).
Absorb the extra frequency loss using \(k\ge512000n_o^9\),
as in the decay comparison of \cite[Sections~13.2--13.3 and~13.4.1]{Dirichlet}.
The summed decay part is at most
\(b^{-10}(\nu')^2 b^{-6k|\mathcal A|}D_{\rm main}\);
the leading term uses the same real formal degrees and the
finite fixer factor. It follows that
\begin{equation}\label{eq:cm-upper-open-pair}
 (\nu')^{-2}\mathcal L(\Gamma_{\mathcal A}^{\rm open})
              \le (1+b^{-4})b^{-6k|\mathcal A|}D_{\rm main}.
\end{equation}
This uses the open-cell contraction and common-entry estimates
of the cited calculation on the transported integrals.

Combine \eqref{eq:cm-upper-full-cut} with the ordered-pair
bound in the block Hilbert norm. On any residue set avoiding
the nonidentity scalar cosets, the error from the cut,
normalized by \(\nu'\), is at most \(b^{-20}\sqrt{D_{\rm id}}\),
and the excess squared mass from the rational cross terms is at
most \(b^{-kf}D_{\rm id}\). Thus
\begin{equation}\label{eq:cm-upper-block-norm}
 \Big(\sum_{s\in\Omega}\|E_s\|_{\rm HS}^2\Big)^{1/2}
       \le(\nu')^{-1}\sqrt{\mathcal L(\Omega)}
                        +b^{-15}\sqrt{D_{\rm id}} .
\end{equation}
The residue classifications give
\[
 \begin{array}{c|c|c}
 \text{residue set} &\text{intersection with scalar cosets}
                       &\text{lower bound for }Q_\cap(s)\\ \hline
 H_RG_i &\text{contained in }H_R &(M_0/b)^f\\
 \Gamma_{\mathcal A}^{\rm open} &\varnothing &\ \text{--}\\
 \Gamma_{\mathcal A},\quad |\mathcal A|=f
                         &\text{contained in }H_R&p_0^f
 \end{array}
\]
The first bound comes from the flag and its inverse-adjoint
flag above the untouched old rational prime. Scalar cosets
have vanishing first minor. A vector or covector fixed at every
first-prime place gives the last intersection and bound.
By \eqref{eq:cm-upper-equal-pair} and
\eqref{eq:cm-moment-ratio} the coarse equal-link bound on
\(H_RG_i\) is at most \(b^{-3kf}D_{\rm id}\). Consequently
\[
 \sum_{H_RG_i}\|E_s\|_{\rm HS}^2\le b^{-12}D_{\rm id},
 \qquad \|B^*B-I\|_{\rm HS}\le b^{-6}\sqrt{d_X}.
\]
The second estimate follows by covariance on \(H_R\).
Put \(\beta(s)=\|B_s\|_{\rm HS}^2\).
Hilbert--Schmidt Cauchy--Schwarz gives
\(\beta(s)\le\|B^*B\|_{\rm HS}^2\le2d_X\).
With \(C_{\mathcal A}=b^{-6k|\mathcal A|}D_{\rm main}\),
\eqref{eq:cm-upper-open-pair} and \eqref{eq:cm-upper-block-norm}
bound the open mass by \((1+b^{-4})^2 C_{\mathcal A}\),
since \(C_{\mathcal A}\ge b^{5kf}D_{\rm id}\).
On the full fixer, its portion in \(H_R\) has mass at
most \(2D_{\rm id}\), and the remaining portion has
equal-link term at most \(b^{-8kf}D_{\rm main}\), by
\(p_0\ge b^{10}\). Applying \eqref{eq:cm-upper-block-norm}
to that portion bounds the total mass by \(C_{\mathcal A}\).

\begin{proposition}[First and mixed moments of the period map]
\label{prop:cm-original-projected-moments}
With \(p=p_{\rm good}\), \(D=\dim pT_{\rm full}\) and
\(P_U\) the orthogonal projection onto any source subspace,
\[
 \|pBP_U\|_{\rm HS}^2\ge\dim U-5b^{-4}d_X,
 \qquad
 D\,\mathbb E_{s\in G}\|B_s\|_{\rm HS}^2
                                      \le(1+9b^{-4})d_X^2 .
\]
The second bound also holds with \(B_s\) replaced by
\(B^*\rho(s)pB\).
\end{proposition}
\begin{proof}
For each of the two rational-prime factors \(G_i\), let
\(q_i=1-h_i\) be the bad central idempotent and
\(P_i=\rho(h_i)\) the corresponding good projection.
The identity coefficient of \(q_i\) is
\(q_i(1)\le (2b^8)^{-1}\), and the squared counting norm
of the conjugacy average of \(\operatorname{tr}r_\psi|_{G_i}\)
is at most \(2d_X^2\) by the residue estimates of
\cite[Section~14.2]{Dirichlet}. These use the split residue
groups and the same primitive Bessel character. The
degree and counting thresholds there use
\(f\gg_K x^{11}\log x\) and \(q_2=x^{O_K(1)}\),
uniformly for \(d\le x\). The diagonal trace in
\(G_i\) uses the untouched old prime to eliminate
a nontrivial definite stabilizer, which applies to the
original classes by their freeness. Thus the estimates
apply to this \(r_\psi\) and these \(h_i\).
Right convolution by \(q_i\) contracts counting
Hilbert--Schmidt norm. Apply it to \(E_s\) restricted to
\(H_RG_i\). At \(h\in H_R\) the result is
\(r_\psi(h)\sum_{s\in G_i}q_i(s)E_s\). Unitarity and
summing over \(h\) divide the squared norm bound by
\(|H_R|\), giving
\[
   \left\|\sum_{s\in G_i}q_i(s)E_s\right\|_{\rm HS}
                                    \le b^{-6}\sqrt{d_X}.
\]
The trace of this error is at most \(b^{-6}d_X\).
Centrality of \(q_i\) permits conjugacy averaging in the
trace of the Bessel term. Its bound by Cauchy--Schwarz is
\(\sqrt{2d_X^2q_i(1)}\le b^{-4}d_X\), using
\(\sum_s|q_i(s)|^2=q_i(1)\). Thus
\[
 \|(1-P_i)B\|_{\rm HS}^2
     =\operatorname{tr}\bigl(B^*(1-P_i)B\bigr)
     \le (b^{-4}+b^{-6})d_X .
\]
Since \(p=P_0P_1\), the orthogonal sum
\(1-p=(1-P_0)+P_0(1-P_1)\) gives
\(\|(1-p)B\|_{\rm HS}^2\le4b^{-4}d_X\).
Taking the trace of \(B^*pB\) on \(U\) now gives an error of at most
\(b^{-6}\sqrt{d_X\dim U}+4b^{-4}d_X\) relative to
\(\dim U\). This proves the first inequality.

For the mixed inequality, maximize
\(b^{6k|\mathcal A|}\mu_{\mathcal A}\), where
\(\mu_{\mathcal A}=\sum_{\Gamma_{\mathcal A}}\beta(s)\),
over the vector and covector fixers, including the empty
set. If a place is unused, intersecting with any one
of its fixers reduces the mass to at most
\(b^{-6k}\mu_{\mathcal A}\).
For a leading block of size \(j\) at this place write it
as \(A_1^{\mathsf t}s_w A_0\), with \(A_0,A_1\) the
two full-rank column arrays in the prescribed residue Gram.
Put \(q=p_0\). Orthogonality of additive characters
counts its left kernel by
\(\sum_y\mathbb E_v\psi_q(y^{\mathsf t}A_1^{\mathsf t}s_w A_0v)\).
The two axes contribute at most \(2\mu_{\mathcal A}\).
For \(y,v\ne0\), use the vectors
\[
 \sum_{a\in\Gamma_{\mathcal A}}
       \widehat e_{a_w^{-\mathsf t}A_1y}\otimes D_a,
 \qquad
 \sum_{c\in\Gamma_{\mathcal A}}
       e_{c_wA_0v}\otimes D_c,
 \qquad D_a=\rho(a)BB^*\rho(a)^* .
\]
The Fourier and delta vectors are unit vectors in the
residue space. The squared norms are
\(|\Gamma_{\mathcal A}|\) times the respective fixer masses,
since \(\langle D_a,D_c\rangle_{\rm HS}=\beta(a^{-1}c)\).
The inner product is the desired weighted character sum
times \(|\Gamma_{\mathcal A}|q^{-r/2}\), with the
Fourier sign chosen accordingly. Cauchy--Schwarz thus
bounds the singular-minor mass by
\[
       q^{-1}\bigl(2+q^{j+r/2}b^{-6k}\bigr)\mu_{\mathcal A}.
\]
Since \(b^{10}\le q\le b^{11}\), \(j\le\varrho\) and
\(11j+6m\le r/2\), summing over the minors contributes at most
\(b^{-4}\mu_{\mathcal A}\).
An unused place therefore gives
\((1-b^{-4})\mu_{\mathcal A}\le(1+b^{-4})^2 C_{\mathcal A}\).
If every place is used, the full fixer bound gives
\(\mu_{\mathcal A}\le C_{\mathcal A}\).
Maximality yields
\(\sum_{s\in G}\beta(s)\le(1+9b^{-4})D_{\rm main}\).
The stable definite dimension comparison in
Section~\ref{sec:covolume} gives
\(DD_{\rm main}/|G|\le d_X^2\).
Averaging conjugates of \(D_1=BB^*\) is the orthogonal
projection onto the commutant of \(\rho(G)\). Set
\(D_{\rm av}=\mathbb E_s\rho(s)D_1\rho(s)^*\). Since
\(p\) commutes with \(\rho(G)\), the average for \(pB\)
is \(pD_{\rm av}p\). Thus
\[
 \begin{aligned}
 \mathbb E_s\|B_s\|_{\rm HS}^2
   &=\langle D_1,D_{\rm av}\rangle_{\rm HS}
     =\|D_{\rm av}\|_{\rm HS}^2,\\
 \mathbb E_s\|B^*\rho(s)pB\|_{\rm HS}^2
   &=\|pD_{\rm av}p\|_{\rm HS}^2
     \le\|D_{\rm av}\|_{\rm HS}^2 .
 \end{aligned}
\]
\end{proof}

\begin{theorem}[Conditional covolumes for Galois totally real or CM fields]
\label{thm:all-cm-covolumes}
Let \(K_{\rm in}/\Q\) be Galois and totally real or CM.
Use the fixed enlargement and different of
Lemma~\ref{lem:dyadic-different-ideal} and the corresponding
auxiliary field \(E\). Use the arithmetic inputs of Section~\ref{sec:inputs}
with their uniform thresholds and the moments of
Proposition~\ref{prop:cm-original-projected-moments}.
Use the shallow and deep measured identities of
Part~\ref{part:lower} with their analytic
inputs from Section~\ref{sec:inputs} in the indicated finite
coordinates on this auxiliary field. The tuple and the three inequalities of
Theorem~\ref{thm:cm-two-covolumes} hold with the weights
and \(\mathcal R_\chi\) for this \(K\), on a single family
of the spaces and maps \(\Theta_\xi\). The constants have
the uniformity of Proposition~\ref{prop:cm-uniform-d}
for the selected prime \(d\).
\end{theorem}
\begin{proof}
Use the rational phase with \(\delta_0\) and the real
Bessel parameters \(K_\tau^{\rm B}\) of
Proposition~\ref{prop:dyadic-open-normalization}.
Choose \(N_{\rm lev}\) by \eqref{eq:cm-log-level-target},
with its center expressed in the integer weights \(\kappa_\tau\).
In the argument for
Proposition~\ref{prop:cm-moments}, substitute the positive
parameters of Proposition~\ref{prop:dyadic-open-normalization},
\[
 d_\tau=|\tau(\delta_0)|C_2^{1/(2f)},\qquad
 \prod_\tau d_\tau=\operatorname{rd}(E)^f .
\]
The consecutive-rank mass identity uses only this product.
The formal-degree formula uses the integer weights
\(\kappa_\tau\), which match the center in
\eqref{eq:cm-log-level-target}. The error is
\(o(fkB)\) by \(\log\operatorname{rd}(E)=O_K(\log x)\)
and \(\log\kappa_\tau\le B\).

Proposition~\ref{prop:cm-original-projected-moments} applies to
the measured \(\Pi\) with the normalization by \(\nu'\).
The identity term has the same class factors, since the
middle block of the gluing and the reduction at the prescribed level
are unchanged. The stable definite comparison uses the
same signed archimedean types, split primitive types
and finite compact levels in their own coordinates.
Translate selection and passage to \(S_0\) give the
dimension and cardinality bounds for the maps
\(p_{\rm good}\rho(g)\Pi|_{S_0}\).

For the lower lifts use the modified finite points in
all \(Y_j\). In standard local coordinates take the integral
Hom tests and the prescribed inclusion reductions of
Proposition~\ref{prop:cm-seesaw}. The Hom coordinate map
\(X\mapsto D_{s-1}^{-1}XD_s\) preserves the grade
filtrations and the adjoint pairing. It takes every
negative-degree pivot of the rational string map and
of its adjoint to the local pivots of
\(T_s(c_w)\) and \(T_s(c_w)^\dagger\).
The initial phase uses \(c_0\) as a single rational
constant, so the rational orbit cancellation and the
two Fourier projections of \cite[Sections~17.4, 18.1.1 and~18.2.1--18.2.2]{Dirichlet} apply. At each
finite place, the polarized ideal identity gives
\[
 c_w\widehat{\mathcal O}_{E,w}
      =a_{\rm f}\bar a_{\rm f}\widehat{\mathcal O}_{E,w}.
\]
Here \(a_{\rm f}=\mathbf a/\overline{c_M}\) and
\(a_{\rm f}\bar a_{\rm f}=\mathbf a\bar{\mathbf a}/(c_M\bar c_M)\).
The idele \(c_M\bar c_M\) generates the ideal
\(M_{\rm lev}\widehat{\mathcal O}_E\); it is one
off the old places. In particular
\(a_{\rm f}\bar a_{\rm f}\widehat{\mathcal O}_E
 =(\mathbf a\bar{\mathbf a}/M_{\rm lev})\widehat{\mathcal O}_E\).
Consequently the string-line intersections and projections
of \cite[Sections~18.4.1--18.4.3]{Dirichlet}
give \(T_{j,f}\Lambda_j^+=a_{\rm f}\Lambda_{j+1}^-\)
in the modified lattices. At \(N_{\rm lev}\) the extra
middle residue line and the averaging condition on \(S_0\)
are unchanged, since \(D_s=1\) there. This gives the
support sandwich for these lower lifts.

Take the twist primes away from \(q_0\), using the
arbitrary finite forbidden set in the auxiliary selection
of \cite[Section~27.2]{Dirichlet}.
At the dyadic places \(q_{\rm id}=1\), so the supporting
string lattices equal the prescribed lattices in the modified
coordinates. The cut there has orbit index one. The
inverse Hom coordinate map transports the self-dual lattice
and its signed vacuum together. The pairing is the one
with \(j_0\mathbf a\bar{\mathbf a}\) generating the
codifferent. Thus the two sliced supports and their phase
identity use the standard local vacuum, with the dyadic
measure and vacuum scalars fixed before the twist. At
the old and twist places the same reduction tests give
the same cut factors, source indices and simultaneous
equivariance. This proves Proposition~\ref{prop:cm-seesaw}
on the modified measured map with its asserted coefficient
and denominator bounds.

Proposition~\ref{prop:dyadic-pair-haar} computes
the rational probability-to-slice conversion on this auxiliary field. The split plane is fixed,
while the positive Hom part of the removed isotropic
space has a nontrivial restricted determinant of the
diagonal transport. The slice Jacobian is
\(C_2^{U_h/2}\), with \(U_h\) given by the three
definite ranks in Proposition~\ref{prop:dyadic-pair-haar}.
This factor is common to the twists and finite points of
the pair and enters \(c_{\rm ss}\) before the columns
are normalized.

The definite upper spaces, their relative inclusions, and
the terminal space \(Y_m\) have no finite change of coordinates.
The trace decomposition of Proposition~\ref{prop:integral-trace-decomposition}
and the scalar \(\gamma_E\) use the actual different ideal
via \(\mathfrak A\). The split dyadic primes have zero
quadratic contrast, so the quotient lengths for the exceptional Hecke
operators and the valuation sums use the same tests.

In the lower determinant and completion calculations the
local matrix tests, reductions, coefficient lattices and
source indices are all in standard finite coordinates.
Equivariance of the Weil action identifies those paired
tests and local measures after the coordinate change.
The twisted terminal spaces, the definite branching and
the upper representatives use the unchanged \(X_j,Y_m\).
The common twist uses the actual \(E\) in the cocycles
and residue values. The clearing conditions
\(Md\in\mathfrak d_{E/\Q}\) and
\(M\mathfrak A\subseteq\mathcal O_E\) follow from
\eqref{eq:polarized-ideal} and its different bound.
With those shallow and deep identities, the four-block,
determinant-ratio and completion estimates apply to
the same \(\Theta_\xi\). Apply the
exterior product argument of Theorem~\ref{thm:cm-two-covolumes}
to the independent columns of these measured maps.

Finally \(|\tau(\delta_0)|\asymp_K M\sqrt d\), and
\(\log C_2=O_K(\log x)\) uniformly in \(d\le x\).
The root discriminant and the bound on the dyadic
ramification index in the box and orbital calculations
are uniform. The remaining estimates use the same
\(Md\), CM period normalization and level intervals
as in Proposition~\ref{prop:cm-uniform-d}.
\end{proof}

\section{Uniformity in the auxiliary prime}

\sectionopening{We bound the dependence on \(d\) before combining the two estimates in Section~\ref{sec:cm-comparison}.}

\begin{proposition}[Quantitative uniformity on the auxiliary fields]
\label{prop:cm-uniform-d}
Assume the measured comparison and arithmetic inputs on
the original tests. Fix the working field, the growth exponent,
and a constant in the logarithmic-derivative bound
\[
 d\le x,\qquad
 \left|L'(1,\chi_{-d})/L(1,\chi_{-d})\right|
                       \ll (\log x)^2 .
\]
Then \(L\asymp faB^4\), \(I_0=O(faB^4)\), and the
threshold for \(x\) are uniform over these primes \(d\).
\end{proposition}
\begin{proof}
The field and different bounds in Section~\ref{sec:level-selection}
and Lemmas~\ref{lem:dyadic-different-ideal}
and~\ref{lem:cm-general-different-depth} give
\[
 |\tau(\delta_0)|\asymp_K M\sqrt d,\qquad
 \log C_2=O_K(\log x),\qquad
 Md\in\mathfrak d_{E/\Q},\qquad
 \log\operatorname{rd}(E)=O_K(\log x).
\]
For the Bessel cutoff take an independent subset of the
products of the fixed integral basis of \(K\),
\(1,(1+\sqrt{-d})/2\) and powers of \(\zeta_M\). These
span a full sublattice, as in Section~\ref{sec:covolume}.
Reducing modulo the scaled sublattice supplies representatives
also modulo \(M_{\rm lev}\mathcal O_E\), with coordinates
bounded by \(O_K(f M_{\rm lev}\sqrt d)\).
The numerical moment bounds are therefore uniform.
The modulus \(q_2^2=(dq_0^{s+6})^2\) is polynomial in
\(x\). The fixed-field count of
\eqref{eq:marked-level-split} supplies the original
prime intervals uniformly. The class number of
\(k_0\) is at most a fixed power of \(d\) by Minkowski,
and the prime counts in those intervals exceed every
fixed power of \(x\). The class group pigeonhole thus
supplies the same norm generator \(\pi_M\).

For the normalized elliptic torsion values used in the product theta section,
the logarithms of the absolute values of the conjugates have a
uniform upper bound \(O(1+\sqrt d)\). Use
the conjugate-lattice formula of \cite[Sections~7.4.3--7.4.4 and Lemmas~7.6--7.7]{Dirichlet}.
It expresses each conjugate as a normalized even theta
value on a homothetic CM lattice, with the Gaussian
factor of its translation and a unit phase.
Write the lattice parameter in reduced form
\(\tau=u+iy\), with \(\sqrt3/2\le y\le\sqrt d/2\)
by reduction of forms of discriminant \(-d\).
For each even characteristic, completion of the square
in the theta series gives
\[
 e^{-\pi(\Im z)^2/y}
 \left|\sum_{n\in\mathbb Z}
 e^{\pi i(n+\alpha)^2\tau+2\pi i(n+\alpha)(z+\beta)}\right|
 \le \sum_{n\in\mathbb Z}
           e^{-\pi y(n+\alpha+\Im z/y)^2}\ll1 .
\]
At zero its absolute value is \(\gg e^{-\pi y/4}\)
by the product of the theta constant, uniformly for
\(y\ge\sqrt3/2\). Dividing by this constant gives the
claimed bound. Homothety preserves the Gaussian-normalized
supremum. Hence there is no dependence on the chosen
torsion order.
The first trace decomposition in Proposition~\ref{prop:integral-trace-decomposition}
has length \(H_1\ll_K M\) by its fixed rational trace
basis over \(K\). In the second decomposition the \(\sqrt d\)
factor in the dual length bound is polynomial in \(x\).
Thus \(\log D_0=O_K(\log^2 x)\) for the seed.
Its averaging sum bounds the logarithms of the
integral vacuum values by \(\exp(O_K(\log^2 x))\),
even after including the factor \(O(1+\sqrt d)\)
for each elliptic value. The Gaussian packing
constant contributes only polynomial factors in \(d\)
and the rank. The hypothesis at \(1\) gives
\[
 \log\Omega_E=O_K((\log x)^2)=o(B).
\]

The inert congruences and ratio tests use the same ranks and
the modulus \(M(x)\), chosen for \(x\) before \(d\). At the one
ramified prime \(d\) the \(e=0\) loss in
\eqref{eq:cm-one-arrow} contributes
\(O(mfb\log d)=o(faB)\) after summing the chain.
At \(d\le x<k_X\) the small-prime case of
Proposition~\ref{prop:attained-direction} applies
with the same factorial buffers, since \(b/(k_X x)\)
dominates its polynomial errors.
At coefficient characteristic \(d\), the spherical
attachment of Section~\ref{sec:cm-raised-attachments}
gives the crystalline types since the level is hyperspecial
there. The inequality \(d\le k_Xt\) puts this prime in
the small-prime calculation, with absolute local ramification
index \(2\) as in Lemma~\ref{lem:cm-general-different-depth}. The bounds for the cocycle lengths, the norm-one class counts, and the
auxiliary torsion and trace bounds remain polynomial
in \(x\) in the logarithm. Their only term of order
\(b\) in \eqref{eq:cm-regular-height-bounds} is the same
factorial exponent bound \(O((fm/k)b B)\).

The finite period and theta identities depend on \(d\)
through the actual \(j_0\), the inverse different and
the normalized Taylor coordinate multiplier. All volume identities use
these exact data before the estimates. The nonarchimedean
estimates at the old and deep levels already include the
factor \(d\) in the ordinary derivative multiplier.

Its logarithm is \(O(\log x)\). The separation and cusp
arguments have \(Md\) in the different and the real
Fock factor \((2\pi/\sqrt d)^{1/2}\); both have polynomial
size in \(x\), so the same strict inequalities with powers
of \(b\) hold. The conjugate norm exponents that enter the
reference, comparison operator and completion proofs
use the uniform vacuum and derivative bounds just shown.

In particular the polynomial and quasi-polynomial terms
are \(o(x_1)\), \(\log\Omega_E=o(B)\), and the
norm and height errors meet the same bounds as before.
The dyadic factors also admit uniform bounds. For \(h=O(m)\)
and three definite ranks \(O(n_m)\), Proposition~\ref{prop:dyadic-pair-haar}
gives
\[
 U_h=O(n_m m^2),\qquad
 \sum_{\text{paired arrows}}\log(C_2^{U_h/2})
                  =O_K(n_m m^3\log x).
\]
These factors enter the common normalization \(c_{\rm ss}\) before
column selection. For the upper bound, Proposition~\ref{prop:cm-upper-norm}
uses \(D_{\rm lat}\mid Md\) and gives an error \(O_K(faB^3)\)
per column on the original lift. The bounds for the local quotient lengths
and the translate count give
\[
 \sum_p e_p\log p=O_K(faB^3),\qquad
 |\mathcal T|\dim S_0=O(DB),\qquad I_0=O_K(faB^4).
\]
The second estimate is the translate selection of Section~\ref{sec:covolume};
its multiplication with the per-source-dimension bound gives the
third.

For the lower bound use the original weighted valuation
sums in \eqref{eq:cm-regular-height-bounds}. Write \(k=k_X\).
The determinant and completion estimates use the following uniform bounds.
\begin{align*}
 \frac{4f\sum_\ell F_\ell\log\ell}{J_*}
     &\ll_K \frac{m^2}{xB^2},\\
 \frac{m\bigl(fmbB^2+(r+k)J_*+mx_1\bigr)}{faB^4}
     &\ll_K \frac{m^2}{xB^2}+\frac{1}{B}
                   +\frac{m^2x_1}{faB^4},\\
 \frac{m^2t x_1+x_1^2}{b}&=o(1).
\end{align*}
Here the first inequality is the factorial estimate in
Section~\ref{sec:cm-original-rb}, and the second bounds the
positive errors in \eqref{eq:cm-single-lift-height}.
The remaining arithmetic terms have polynomial
majorants in \(x\) in the weighted logarithmic sums.
For the completion vectors, \(j_\gamma\le 2m^2t x_1\)
and \(b_{\rm short}\le 2x_1^2b^2\), so
\[
 (D-n)(b_{\rm short}+j_\gamma)
 \le D(8x_1^2+4/b)\le Db
\]
for the selected rank \(n\ge(1-4/b^2)D\) and all large \(x\).
The scalar common to the twisted and reference terminal
pairings cancels before this estimate.
The numerical threshold in both inequalities thus
depends only on the fixed field and growth parameters
and the constant in the bound at \(1\).
\end{proof}

\section{The two bounds for the same family}\label{sec:cm-comparison}

\sectionopening{In this section, we apply the two comparisons to one automorphic family and obtain the inequalities used in Section~\ref{sec:dedekind-proof}.}

\paragraph{Compatibility with prime selection.}
Fix a prime \(d\) in the progression of Lemma~\ref{lem:one-scale-d}.
The progression \(1\bmod Q_{\rm lev}\) with the fixed
field \(K\) gives the split levels on
\(E=K\Q(\zeta_M,\sqrt{-d})\). The only varying ramified
prime outside \(q_0\) is \(d\). There \(E/E^+\) is split
and the absolute ramification index and different exponent
are \(2\) and \(1\), respectively. Thus the divided-step
constant is one, and
\[
 d\le x<kt,\qquad
 d^2\equiv1\pmod{q_0},\qquad
 d^a\not\equiv-1\pmod{q_0}.
\]
The last inequality follows from the prescribed class of \(d\).
These are the small-prime hypotheses with the original inertial
correction, uniform over the candidate primes.

The finite forbidden set in the joint specialization can
now contain all primes dividing \(\ell q_0d M_{\rm lev}N_{\rm lev}\).
Indeed, at a place of the generating inertia the coefficient
characteristic is different from the residue characteristic.
The relevant \(T\)-units are units there, so adjoining their
\(\ell^N\)-th roots and the roots of unity gives an unramified
local extension. The prescribed target fixes this Kummer
extension. Chebotarev in the finite testing extension therefore
allows the entire forbidden set to be removed after \(d\) and the
levels have been chosen. The grid and all the Selmer minors and
signed norm arrays are then formed at this fixed \(d\).
Once \(\xi_\iota\) has been selected, the later rank-raising primes
are chosen outside its support. The estimates
\eqref{eq:cm-original-rb4} and \eqref{eq:cm-original-rb1} use the
original bounds and the return to the original lattice.
In particular the selection of these auxiliary primes requires no
upper bound on their norms in terms of \(x\).

The measured tests can use the resulting support: it is split and
disjoint from the transported dyadic charts and the original
levels, and the same support occurs for every prescribed power
of \(\xi_\iota\). The unramified finite norm maps, polarized
trace character and real signs are those of the same auxiliary field.
These checks verify the prime, support and local-data requirements.
The original deep arrays at such a prime have the measured pairing
of Proposition~\ref{prop:cm-original-deep-terminal}. Write
\(\mathcal G_x\) for the primes in the prescribed interval and
progression satisfying all three estimates with the fixed constants
from Lemma~\ref{lem:one-scale-d}. The numerical comparison below applies with a common
threshold for every \(d\in\mathcal G_x\).

\begin{theorem}[The same-family comparison on the enlarged CM fields]
\label{thm:marked-cm-same-family}
Let \(K_{\rm in}\) be Galois totally real or CM and use
the fixed enlargement and varying auxiliary fields of
Lemma~\ref{lem:dyadic-different-ideal}. Use the
ordinary normalized exchanges, projection and
reproduction, separation and full false-lift descent
of \cite[Sections~33.1, 34.3.1--34.3.3, 35--36 and~40--42]{Dirichlet} and the first and mixed moments of
Proposition~\ref{prop:cm-original-projected-moments}.
Use the measured identities of Part~\ref{part:lower}.
Apply Proposition~\ref{prop:cm-regular-family}
on the indicated fields, with one \(\xi_\iota\) for the signed
estimates, integral clearing and measured deep pairing.
For each \(d\in\mathcal G_x\), at a common numerical threshold in \(x\),
there are \(D>0\) and \(n\ge(1-4/b^2)D\) independent
columns \(y\) in \(V=p_{\rm good}T_{\rm full}\), with
\(D=\dim V\) and \(\Theta_\xi=L_\xi|_V\). The upper archimedean
Gram uses \(\Theta_1\), and the two finite-place arguments at
\(\iota,\bar\iota\) use the same \(\Theta_{\xi_\iota}\).
With \(L\asymp faB^4\) and \(I_0=O(faB^4)\) uniformly in \(d\), the
tuple satisfies
\[
 \begin{gathered}
 \mathrm{Cov}(y)\le n(A-m\mathcal R_\chi+L),\qquad
 \mathrm{Ind}(y)\le DI_0,\\
 \mathrm{Cov}(y)+2\mathrm{Ind}(y)\ge D(A-3L).
 \end{gathered}
\]
\end{theorem}
\begin{proof}
At a space \(A\) with finite compact \(K_A\), write
\(D_A\) for the change of coordinates and \(U_A=R(D_A)\).
For a lift from \(A\) to \(B\) the transported point, compact,
operator, and Haar adjoint are
\[
 hD_A^{-1},\qquad D_AK_AD_A^{-1},\qquad
 U_BT_{BA}U_A^{-1},\qquad U_AT_{BA}^*U_B^{-1}.
\]
The test basis becomes \(D_Ax\), with
\((hD_A^{-1})(D_Ax)=hx\). For the bilinear pairings set
\(U_A^\vee=(U_A^{-1})^{\mathsf t}\), and similarly for \(B\). Then
\[
 (U_BT_{BA}U_A^{-1})^{\mathsf t}
     =U_A^\vee T_{BA}^{\mathsf t}(U_B^\vee)^{-1}.
\]
Change of variables preserves
the class indices and stabilizer weights. At the bottom of
the true chain take \(D_{Z_0}=D_{V_0}\oplus1\).

The first estimate of Proposition~\ref{prop:cm-original-projected-moments}
gives \(\|p_{\rm good}B P_U\|_{\rm HS}^2
\ge \dim U-5b^{-4}d_X\)
for each source projection \(P_U\), with the
actual class mass and \(\nu'\).
The source dimension \(d_X=\dim X_0=|\bar H|(N_{\rm lev}^k-1)^f\mu_k d_B\)
is positive. Taking \(U=\ker(p_{\rm good}B)\)
therefore gives \(D\ge(1-5b^{-4})d_X>0\).

For the three period exchanges the normalized comparison
uses the nontrivial old and new tame characters on split
supports and the polarized trace character on the unselected
self-dual boxes of Proposition~\ref{prop:cm-s3-rectangular-partner}.
On the prescribed real tensors the stacked determinant
expansion in Section~\ref{sec:cm-third-exchange}
has \(c_\tau\ge0\), so \(2\ell+2\le N\le2\mu_\tau+2\ell\)
at each real place, in the notation of that computation.

The third exchange uses the compact coset sum at the actual
old modulus \(\pi_M^2\), with class weights given by the
reciprocals of the stabilizer orders. These real and finite
calculations give \(c'_\eta G_\eta^*u_{j,\eta}=P\) as an
identity of maps. The fixed vacuum and reflection phases
cancel in the twist-to-reference ratios.

For any \(\Xi\in F_w\) the hyperbolic zero slice and block
extraction in Section~\ref{sec:cm-third-exchange} apply.
The unit norm and trace equations use the split dyadic
models and the unramified norm map elsewhere. The spherical
descent has contraction constant at most \(e^{1/2}-1<1\)
for every residue cardinality. The extracted second-block
period retains the original stabilizer weights. Its vanishing
and the composition identity give
\begin{equation}\label{eq:cm-selected-fixed-host}
 c'_\eta G_\eta^*u_{j,\eta}=P,\qquad
 U_\eta\operatorname{im}u_{j,\eta}\subseteq\bigcap_w F_w^\perp .
\end{equation}
These calculations apply at the chosen \(d\) on the
original tests.

Proposition~\ref{prop:cm-s3-shallow-squares}
and the Gram recursion in Section~\ref{sec:shallow-gram-composition}
give the measured shallow chain on the original target.
The arithmetic estimates for the chosen twist supply the
first-order operator on this original class Weyl
lattice. Its determinant bound and the
shallow composition give the first inequality of
\eqref{eq:cm-lower-inputs}.

For the deep identity the true rectangular partner and first
return are given by Propositions~\ref{prop:cm-s3-rectangular-partner}
and~\ref{prop:cm-s3-shallow-squares}. The weighted true transpose
and the Riesz restriction at \(\omega\) are both onto, so their
composition \(r_0\) is onto. The signed comparison starts with
\eqref{eq:cm-s3-initial-deep-period} and transports
\eqref{eq:cm-deep-all-real-base} through the real projected turns
with the finite diagonal line points fixed. The compact branching
factor is independent of the finite tuple.

Proposition~\ref{prop:cm-original-deep-terminal} gives a common
scalar on those tuples. The full principal point mass is used
for the delta evaluation and the forward parabolic measure for
the Gram pairing. The deep construction gives a spanning set
of \(V\) independent of \(\iota\), cleared by \(\gamma_\iota\)
at both \(\iota\) and \(\bar\iota\). Its norm and height bounds
give the second inequality of \eqref{eq:cm-lower-inputs}.

For the upper and lower source coordinates, let
\(B_\pi\) be the orbital basis with glued column
\(x_0/\bar\pi_N+z/N_{\rm lev}\) and let \(u_0\)
be the norm-one scalar used on the lower string.
Let \(\iota_{\rm rat}\) denote the definite embedding in rational
coordinates, and put \(\eta_X=u_0^{-1}I_X\). In the orbital coordinates
its matrix is \(\eta_H=B_\pi^{-1}\iota_{\rm rat}(\eta_X)B_\pi\).
The lower basis before the integral correction is
\[
 B^{\rm low}=(u_0 I)\iota_{\rm rat}(\eta_X)B_\pi
            =(u_0 I)B_\pi\eta_H .
\]
This fixes the definite columns and gives the
glued column \(x_0/\bar\pi_N+u_0z/N_{\rm lev}\). The orthonormal lower finite point
has the additional right change \(\gamma_0\)
of \cite[Sections~8.1--8.2, especially pp.~65--66]{Dirichlet}. It is integral
and has identity reduction at every chosen old
half. Thus \(\operatorname{Ad}(\gamma_0)\)
identifies the two integral compact groups in
their respective Gram matrices, and intertwines
the two old residue actions. On the opposite
half this is the inverse adjoint in the
transported Gram. For a rational orbit element \(\gamma\), its standard lower
coordinate matrix is \((B^{\rm low}\gamma_0)^{-1}\gamma
B^{\rm low}\gamma_0\). The identification gives
\[
 \gamma_0\bigl((B^{\rm low}\gamma_0)^{-1}
          \gamma B^{\rm low}\gamma_0\bigr)\gamma_0^{-1}
     =\eta_H^{-1}B_\pi^{-1}\gamma B_\pi\eta_H .
\]
The ambient scalar \(u_0 I\) cancels in this
conjugation. The corresponding standard class
slice uses \(c^\circ\eta_X^{-1}\) for the
orbital representative \(c^\circ\). Hence the
change to Euclidean source coordinates is the
same unitary map \(C=C_X R_X(\eta_X^{-1})\) as in
the classical moment-to-span argument.
The source scalar translation commutes with
the defining scalar averages of \(S_0\);
the old projector is identified by the
transported reduction in the lower chart.
The integral Weyl generators are taken in
that lower chart. These identities compare
the orbit sums before translate selection.

In the upper calculation the first old point is
the lower finite point \(x_f=B^{\rm low}\gamma_0\),
as in the construction preceding
Proposition~\ref{prop:cm-seesaw}.
Write \(x_f'\) for the next chosen finite basis.
If \(i_0\) is the inclusion matrix being tested,
the induced map in the original coordinates is \(x_f'i_0x_f^{-1}\).
The paired transformations are
\(x_f k x_f^{-1}\) and \(x_f'k'(x_f')^{-1}\),
where \(k'\) is the first-block lift of \(k\).
In the residue test they give
\[
 (x_f')^{-1}\bigl[x_f'k'(x_f')^{-1}
      (x_f'i_0x_f^{-1})(x_fk^{-1}x_f^{-1})\bigr]x_f
        =k'i_0k^{-1}\equiv i_0\pmod{\pi_M}.
\]
The old determinant factors cancel on these
reductions, and the twist components of the lifts
are the identity. The mate uses the inverse
adjoint with the same cut. Thus the upper
clearing applies to \(\rho(g)\Pi\) in the original
lower point charts, with \(g\) lifted in those
charts.

In comparing the orbital model with this
model an integral algebraic value is transported
with its basis, in both coefficient embeddings.
A fixed basis in the original coordinates on both sides would
instead insert a coefficient matrix involving
\(1_X\oplus u_0 I_{\rm string}\) at the old primes.
The probability-to-slice factors computed in
Proposition~\ref{prop:dyadic-pair-haar} enter the common
scalar \(c_{\rm ss}\) of Proposition~\ref{prop:cm-seesaw}.
We check nonvanishing of its real unfolding factor on this family.
In the Euclidean source coordinates \(C\) of
Section~\ref{sec:cm-upper-moment-proof}, the first moment and the
codimension of \(S_0\) give
\[
 \|p_{\rm good}B P_{C(S_0)}\|_{\rm HS}^2
     \ge \dim S_0-5b^{-4}d_X
     \ge (1-b^{-8}-5b^{-4})d_X>0 .
\]
As \(B=(v_G\nu')^{-1/2}\Pi C^{-1}\), there is
\(\varphi\in S_0\) with \(p_{\rm good}\Pi\varphi\ne0\).
If the real factor vanished, the zero-tensor case of
Proposition~\ref{prop:cm-seesaw} would give \(L_1\Pi\varphi=0\).
Finite equivariance then gives
\(\Theta_1(p_{\rm good}\Pi\varphi)=L_1p_{\rm good}\Pi\varphi=0\),
contradicting injectivity of \(\Theta_1\) on \(V\) from the first
returns and \textup{(GC2)} in Section~\ref{sec:cm-first-returns}.
This is the nonvanishing argument of
\cite[Section~45, opening of the proof of Proposition~5.2]{Dirichlet} applied to
the same projected first moment.
Choose the upper columns from the integral source
generators under
\[
 P_g=c_B\,|G|\,p_{\rm good}\rho(g)c_{\rm ss}^{-1}\Pi|_{S_0}.
\]
Both scalars in this definition are fixed before choosing
the local twists. Translate selection gives the required
rank \(n\), and the upper norm and local source modules
give the first two bounds for \(y\).
Choose \(z_1,\dots,z_{D-n}\) from the deep spanning set
with images forming a basis of \(V/\langle y\rangle\).
This fixes \(w=(y,z)\) before any local clearing matrix is
applied. At \(\iota\) and \(\bar\iota\) use \(\Theta_{\xi_\iota}\)
for both the upper clearing of \(y\) and the lower clearing
of \(z\), with the parabolic class pairing for that same
\(\xi_\iota\). The principal index occurs in the deep
delta evaluation. The two bounds in \eqref{eq:cm-lower-inputs}
and the covolume inequality \eqref{eq:cm-mixed-gram}
give the third inequality for \(y\).
Proposition~\ref{prop:cm-uniform-d} gives a single threshold
and constants. Across a twist and its reference case,
the auxiliary field, old levels and Haar normalizations are fixed,
with the auxiliary level indices computed at each level.
\end{proof}

\begin{corollary}[Both bounds at the selected prime]
\label{cor:cm-one-prime-covolumes}
Use the classical comparison inputs of Section~\ref{sec:inputs}.
For every sufficiently large integer \(x\) the set \(\mathcal G_x\)
is nonempty. Each \(d\in\mathcal G_x\) gives both bounds of
Theorem~\ref{thm:marked-cm-same-family} on one original family, with the same chosen columns, finite-order twists
and quotient measures. The constants and the threshold
for \(x\) are independent of \(d\).
\end{corollary}
\begin{proof}
Fix the working field, the progression and the growth parameters.
Write \(X_{\rm sel}\) and \(X_{\rm cmp}\) for the thresholds in
Lemma~\ref{lem:one-scale-d} and Proposition~\ref{prop:cm-uniform-d}.
Then
\[
 x\ge\max(X_{\rm sel},X_{\rm cmp})
 \quad\Longrightarrow\quad \mathcal G_x\ne\varnothing.
\]
For any \(d\in\mathcal G_x\), choose the split levels by
\eqref{eq:marked-level-split} on its auxiliary field.
Proposition~\ref{prop:cm-regular-family} gives one
\(\xi_\iota\) at each coefficient embedding for both signed
estimates, the clearing and the measured deep pairing.
All later rank raisings avoid its support. The chosen twist
\(\xi_\iota\) satisfies the upper support conditions at both
\(\iota\) and \(\bar\iota\). Invoke the upper modules at each
of these embeddings for this one twist. Apply Theorem~\ref{thm:marked-cm-same-family}
to the same maps \(\Theta_{\xi_\iota}\) and the same selected
columns \(y\), using \eqref{eq:cm-selected-fixed-host} at
this fixed host. Proposition~\ref{prop:cm-uniform-d}
gives the stated uniformity.
\end{proof}

\part{The zero theorem and its consequences}\label{part:analytic}
\section{The Mellin criterion}\label{sec:mellin}

\sectionopening{In this section, we relate a one-sided bound for the remainder of Section~\ref{sec:center} to the zero theorem of Section~\ref{sec:dedekind-proof}.}

\begin{lemma}[One-sided Mellin criterion]\label{lem:mellin}
Let \(P=\zeta_K\), \(R=R_P\) and \(1/2<\beta<1\).
If \(R(x)\le x^{\beta-1}\) for all sufficiently large \(x\),
then \(P\) is zero-free on \(\Rea s>\beta\) wherever finite.
\end{lemma}
\begin{proof}
For \(\Rea s>1\), the coefficients of \(-P'/P\) are \(a_K(n)\).
By absolute convergence,
\[
 \int_y^\infty (y^{-1}-x^{-1})x^{-s}\,dx=\frac{y^{-s}}{s(s-1)},
 \qquad
 \mathcal M R(s):=\int_1^\infty R(x)x^{-s}\,dx
          =\frac{D_P(s)-h-c_Ps}{s(s-1)} .
\]
At \(s=1\) the numerator vanishes by \eqref{eq:center}.
For any zero \(\rho\) with \(\Rea\rho>\beta\), the
logarithmic derivative \(-P'/P\) has residue
\(-\ord_\rho P\). Since \(\rho\ne0,1\),
\begin{equation}\label{eq:residue}
 \operatorname{Res}_{s=\rho}\mathcal M R(s)
     =\frac{\ord_\rho P}{\rho(1-\rho)}.
\end{equation}
At real zeros in \((\beta,1)\) this is positive.

Choose \(X\) so that \(H(x)=x^{\beta-1}-R(x)\ge0\) for
\(x\ge X\). Partial summation using \(\psi_K(x)\ll_K x\) gives
\(R(x)=O_K(\log x)\). Hence for \(\Rea s>1\),
\[
 \mathcal M_XH(s):=\int_X^\infty H(x)x^{-s}\,dx
   =\frac{X^{\beta-s}}{s-\beta}-\mathcal M R(s)
                         +\int_1^X R(x)x^{-s}\,dx .
\]

Suppose its abscissa of convergence \(a\) satisfies \(\beta<a\le1\).
If the continuation is holomorphic at \(a\), choose \(\delta>0\)
so that the Taylor series at \(a+\delta\) converges at
\(a-\delta/2\). Its coefficients in powers of \(a+\delta-s\) are
\[
 c_n=\frac{1}{n!}\int_X^\infty
             H(x)x^{-a-\delta}(\log x)^n\,dx\ge0.
\]
Tonelli gives
\[
 \int_X^\infty H(x)x^{-a+\delta/2}\,dx
      =\sum_{n\ge0}c_n(3\delta/2)^n<\infty,
\]
contradicting the definition of \(a\). Regularity at \(1\)
therefore gives \(a<1\). By \eqref{eq:residue}, the only
possible singularity at \(a\in(\beta,1)\) is a simple pole with
\[
 \operatorname{Res}_{s=a}\mathcal M_XH(s)
       =-\frac{\ord_a P}{a(1-a)}<0.
\]
This contradicts \(\mathcal M_XH(s)\ge0\) for real \(s>a\).
The integral is thus holomorphic on \(\Rea s>\beta\),
and \eqref{eq:residue} excludes zeros there.
\end{proof}

\section{Descent from Galois working fields}\label{sec:descent}

\sectionopening{In this section, we give the zeta descent used in Section~\ref{sec:dedekind-proof} and the corresponding inequality for Hecke twists.}

We use the following form of Brauer's positive induction identity
\cite[Lemma~5.1]{LOTS}. Let \(C\) run through all nontrivial cyclic
subgroups of a finite group \(G\), including conjugate subgroups.
Define on \(C\)
\[
 u_C(y)=\varphi(|C|)\one_{y=1}-\one_{\langle y\rangle=C}.
\]
Fourier inversion gives
\[
 u_C=\sum_{\chi\in\widehat C\setminus\{1\}}a_{C,\chi}\chi,\qquad
 a_{C,\chi}=\frac{1}{|C|}\sum_{\langle z\rangle=C}(1-\overline{\chi(z)})
              \in\Q_{>0}.
\]
Rationality follows from Galois invariance of the sum over generators.
Each generator has nontrivial image under \(\chi\ne1\), so the real
part of the sum is positive. For \(g\ne1\), the induced class functions
satisfy
\[
 \sum_C\frac{|C|}{|G|}\operatorname{Ind}_C^G u_C(g)
    =-\frac{1}{|G|}\sum_{y\in G}\sum_C
               \one_{\langle y^{-1}gy\rangle=C}=-1.
\]
At \(1\) the value is \(\sum_C\varphi(|C|)=|G|-1\). Thus
\begin{equation}\label{eq:brauerpositive}
 \operatorname{reg}_G-1_G
    =\sum_C\sum_{\chi\ne1}\frac{|C|a_{C,\chi}}{|G|}
                      \operatorname{Ind}_C^G\chi .
\end{equation}

\begin{proposition}[Twisted Galois descent]\label{prop:descent}
Let \(E/K\) be finite Galois and let \(\omega\) be a unitary
Hecke character of \(K\). Set \(\omega_E=\omega\circ\N_{E/K}\).
Then
\[
 \ord_s L_E(s,\omega_E)\ge \ord_s L_K(s,\omega)
                  \qquad(0<\Rea s<1).
\]
\end{proposition}
\begin{proof}
For \(\omega=1\), the Aramata--Brauer theorem
\cite[Lemma~5.2, p.~18]{LOTS} gives
\[
 \ord_s\zeta_E-\ord_s\zeta_K
     =\ord_s(\zeta_E/\zeta_K)\ge0,
 \qquad \zeta_E/\zeta_K\ \text{entire}.
\]
For the twisted case, put \(G=\operatorname{Gal}(E/K)\),
\(F_C=E^C\). Inflate
\eqref{eq:brauerpositive} to \(W_K\), tensor with \(\omega\),
and clear denominators by an integer \(M>0\). For each
induced term use the projection formula \cite[Lemma~2.3]{Langlands}
\[
 \omega\otimes\operatorname{Ind}_{W_{F_C}}^{W_K}\chi
       \simeq\operatorname{Ind}_{W_{F_C}}^{W_K}
               ((\omega|_{W_{F_C}})\chi).
\]
Induction of local factors \cite[Ch.~20, pp.~211--212]{Langlands}
and reciprocity give
\[
 \left(\frac{L_E(s,\omega_E)}{L_K(s,\omega)}\right)^M
  =\prod_C\prod_{\chi\ne1}L_{F_C}
       (s,(\omega\circ\N_{F_C/K})\chi)^{M|C|a_{C,\chi}/|G|}.
\]
Here \(\chi\) on \(C_{F_C}\) is given by reciprocity for \(E/F_C\)
\cite[Ch.~V, Theorems~5.3 and~5.5]{MilneCFT}. Restriction corresponds to norm pullback
\cite[(1.2.2)]{TateWeilGroups}. The product identity continues meromorphically from
\(\Rea s>1\). Each Hecke factor is holomorphic in the open strip
\cite[Sections~4.4--4.5]{TateThesis}, so
\[
 M\bigl(\ord_s L_E(s,\omega_E)-\ord_s L_K(s,\omega)\bigr)
 =\sum_C\sum_{\chi\ne1}\frac{M|C|a_{C,\chi}}{|G|}
        \ord_s L_{F_C}(s,(\omega\circ\N_{F_C/K})\chi)\ge0 .
\]
\end{proof}

\section{The Dedekind zero theorem}\label{sec:dedekind-proof}

\sectionopening{In this section, we subtract the bounds of Section~\ref{sec:cm-comparison}, then use the Mellin criterion and Galois descent.}

\begin{lemma}[Subtraction on one tuple]\label{lem:subtract-covolumes}
Suppose \(A,L\ge0\), \(1\le n\le D\), and \(y\) satisfies the
three inequalities of Theorem~\ref{thm:marked-cm-same-family}
with these parameters. Then \(nm\mathcal R_\chi\le D(4L+2I_0)\).
\end{lemma}
\begin{proof}
\[
 D(A-3L)\le\mathrm{Cov}(y)+2\mathrm{Ind}(y)
       \le n(A-m\mathcal R_\chi+L)+2DI_0.
\]
Hence
\[
 nm\mathcal R_\chi\le(n-D)A+(n+3D)L+2DI_0
                      \le D(4L+2I_0).
\]
\end{proof}

\begin{proof}[Proof of Theorem~\ref{thm:dedekind}]
Every conjugate of a totally real field is real. For a CM
field \(F\), each embedding \(\sigma:F\hookrightarrow\C\) satisfies
\(\sigma c_F=c_{\C}\sigma\), where \(c_F\) is the involution
over the maximal real subfield. Thus on the Galois closure
\(K_{\rm in}\) complex conjugation \(c\) is central. In the CM
case \(K_{\rm in}\) is totally imaginary and \(K_{\rm in}^{\langle c\rangle}\)
is totally real, with
\([K_{\rm in}:K_{\rm in}^{\langle c\rangle}]=2\).
Thus the closure is again totally real or CM.

Take the fixed enlargement \(K\) of Lemma~\ref{lem:dyadic-different-ideal}.
Use Corollary~\ref{cor:cm-one-prime-covolumes} at each sufficiently
large integer \(x\). It supplies both inequalities with
\(D/2\le n\le D\) for large \(x\), and with \(A\ge0\) as in
\eqref{eq:cm-centered} and the bound for \(S(\kappa_\tau,\tau)\)
following it.
Lemma~\ref{lem:subtract-covolumes} gives
\[
 nm\mathcal R_\chi\le D(4L+2I_0).
\]
Substituting \eqref{eq:cm-centered} gives
\[
 R_K^\chi(x)-R_K^\chi(x_1)+[K:\Q](u/v)R_\Q^\chi(x_1)
 \le\frac{[K:\Q]D(4L+2I_0)}{avnm}
 \ll_K\frac{B^5}{m},
\]
using \(L+I_0\ll_K faB^4\), \(f/v\ll_K B\), and \(D/n\le2\).
The fixed-field prime ideal theorem
\cite[Theorem~2.3.2]{Kai} and
\eqref{eq:d-far} and \eqref{eq:untwist} give
\[
 \bigl|R_H^\chi(x_1)\bigr|\ll_{K,\delta}x^{-2}
       \quad(H=K,\Q),\qquad
 \sqrt{\log x_1}\asymp x^{\delta/12}.
\]
At the short endpoint, \eqref{eq:untwist} and
\eqref{eq:d-short-remainder} now give
\[
 R_{\zeta_K}(x)\le C_{K,\delta,\eta}
       \bigl(x^{-1/2+5\delta}+x^{-1/2+\eta}+Bx^{-2}\bigr).
\]
The remainder is independent of \(d\). It is continuous, and
off the integers its derivative satisfies
\[
 R_{\zeta_K}'(x)=\frac{\psi_K(x)}{x^2}-\frac1x=O_K(x^{-1}).
\]
The bound therefore extends to real \(x\). For any
\(1/2<\beta<1\), choose \(5\delta,\eta<\beta-1/2\).
Lemma~\ref{lem:mellin} then excludes zeros in \(\Rea s>\beta\).
Letting \(\beta\) approach \(1/2\) and applying the functional
equation gives the critical-line result for \(K\).

The extension \(K/F\) is Galois. For \(s\in\mathcal S\) off the
critical line, Proposition~\ref{prop:descent} with the trivial character
gives
\[
 0=\ord_s\zeta_K\ge\ord_s\zeta_F\ge0 .
\]
\end{proof}

\paragraph{The \(S_3\) example and its composita.}
The polynomial \(X^3-4X+2\) is Eisenstein at \(2\), and its
discriminant \(148=4\cdot37\) is positive and nonsquare. Thus its
splitting field \(K_0\) is totally real with Galois group \(S_3\).
For a finite abelian extension \(A/\Q\), restriction gives
\[
 \operatorname{Gal}(K_0A/\Q)\lhook\joinrel\longrightarrow
        S_3\times\operatorname{Gal}(A/\Q),\qquad c\longmapsto(1,c|_A)
\]
for complex conjugation \(c\). The image of \(c\) is central,
so \(K_0A\) is totally real or CM by
Lemma~\ref{lem:central-complex-conjugation}. The Dedekind theorem
therefore applies. For \(A=\Q(i)\), the intersection
\(K_0\cap\Q(i)=\Q\) gives
\(\operatorname{Gal}(K_0\Q(i)/\Q)\simeq S_3\times C_2\).
Proposition~\ref{prop:s3-marked-host} gives the explicit dyadic
calculation for \(K_0\).

The totally real example is the Galois closure of the cubic
field in \cite[Theorem~1.1]{JaswalCubic}. If \(\theta^3-4\theta+2=0\),
put \(\alpha=3-\theta-\theta^2\). Then
\[
 \alpha^3-\alpha^2-3\alpha+1=0,\qquad
 \theta=\alpha^2-\alpha-2 .
\]
These formulas identify the cubic fields and hence their Galois
closures. Jaswal's covolume argument \cite[Sections~9.3--9.4, pp.~39--40]{JaswalCubic}
fixes \(d\) before \(x\) grows. The comparison in
Section~\ref{sec:cm-comparison} uses \(d\in[x/2,x]\).

\section{Artin factors and finite-order Hecke characters}\label{sec:artin}

\sectionopening{In this section, we use the Dedekind theorem of Section~\ref{sec:dedekind-proof} to control the orders of the Artin factors. We give the splitting-field criterion for finite-order Hecke characters and use the norm translation of Section~\ref{sec:norm}.}

\begin{lemma}[Complex conjugation and the CM criterion]\label{lem:central-complex-conjugation}
Let \(L\subset\C\) be finite Galois over a totally real field \(F\).
Then \(L\) is totally real or CM if and only if the restrictions to
\(L\) of complex conjugation under all embeddings \(L\hookrightarrow\C\)
are the same element of \(\operatorname{Gal}(L/F)\).
When \(F=\Q\), this condition is equivalent to centrality of the
image of complex conjugation in \(\operatorname{Gal}(L/\Q)\).
\end{lemma}
\begin{proof}
For an embedding \(\tau:L\hookrightarrow\C\), put
\(c_\tau=\tau^{-1}c\tau\), where \(c\) is complex conjugation.
This belongs to \(\operatorname{Gal}(L/F)\) since \(F\) is totally
real and \(L/F\) is normal. If all \(c_\tau\) are \(1\), then \(L\)
is totally real. If all are the same involution \(c_L\), then
\[
  L^{\langle c_L\rangle}\text{ is totally real},\qquad
  [L:L^{\langle c_L\rangle}]=2,\qquad L\text{ is totally imaginary}.
\]
Conversely, for a totally real field every \(c_\tau=1\). For a CM
field each \(c_\tau\) fixes its maximal totally real subfield
and is nontrivial, so all equal the CM involution.
For \(F=\Q\), the \(c_\tau\) are exactly the conjugates of
\(c|_L\) in \(\operatorname{Gal}(L/\Q)\).
\end{proof}

\phantomsection\label{proof:artin-a}
\begin{proof}[Proof of Theorem~\ref{thm:artin-main}(a)]
Put \(G=\operatorname{Gal}(L/F)\).
Use Brauer induction and induction of local factors
\cite[Lemma~2.2 and Ch.~20, pp.~211--212]{Langlands},
together with cyclic reciprocity
\cite[Ch.~V, Theorems~5.3 and~5.5]{MilneCFT}. The Hecke
continuation used for the induced factors is
\cite[Sections~4.4--4.5]{TateThesis}. At any \(s_0\in\mathcal S\) off the
critical line define the virtual character
\[
 \Theta_{s_0}=\sum_{\tau\in\operatorname{Irr}(G)}
                     \ord_{s_0}L_F(s,\tau)\,\tau .
\]
The order is positive for a zero and negative for a pole.
The regular character identity gives
\[
 \Theta_{s_0}(1)
 =\sum_\tau \dim(\tau)\,\ord_{s_0}L_F(s,\tau)
 =\ord_{s_0}\zeta_L=0
\]
by Theorem~\ref{thm:dedekind}. For every cyclic \(C\le G\) and
\(\lambda\in\widehat C\), induction of local factors and Frobenius
reciprocity give
\[
 \langle\Theta_{s_0}|_C,\lambda\rangle_C
 =\ord_{s_0}L_F(s,\operatorname{Ind}_{C}^{G}\lambda)
 =\ord_{s_0}L_{L^C}(s,\lambda)\ge0.
\]
In the last term \(\lambda\) is the finite-order Hecke character
given by reciprocity for \(L/L^C\). Its \(L\)-function is holomorphic
in \(\mathcal S\), also for the trivial character. Since \(\lambda(1)=1\) for \(\lambda\in\widehat C\), we have
\[
 \sum_{\lambda\in\widehat C}
     \langle\Theta_{s_0}|_C,\lambda\rangle_C
    =\Theta_{s_0}(1)=0
 \quad\Longrightarrow\quad \Theta_{s_0}|_C=0 .
\]
Every element of \(G\) belongs to a cyclic subgroup. Hence
\(\Theta_{s_0}=0\), and multiplicativity gives the order for
every finite-dimensional \(\rho\).

For a finite-image representation over \(\Q\), let \(L\) be the
fixed field of its kernel. Centrality of complex conjugation in
the image gives the field condition by
Lemma~\ref{lem:central-complex-conjugation}.
\end{proof}

\phantomsection\label{proof:artin-b}
\begin{proof}[Proof of Theorem~\ref{thm:artin-main}(b)]
Let \(F\) be totally real. For each real place \(v\) write \(c_v\)
for the image of \(-1\) under local reciprocity in
\(G=\operatorname{Gal}(L/F)\) \cite[Ch.~V, Proposition~4.12(a) and Proposition~5.2]{MilneCFT}. It is the complex conjugation for any
extension of \(v\) to an embedding of \(L\). The image is independent
of the extension since \(G\) is abelian. Under the faithful
character of \(G\) attached to \(\eta\),
\[
 \eta(c_v)=\eta_v(-1).
\]
Hence the \(c_v\) agree exactly when the signs agree, and
Lemma~\ref{lem:central-complex-conjugation} gives the criterion.
In the all-positive case \(L\) is totally real, and in the
all-negative case it is CM. Odd order forces \(\eta_v(-1)=1\).
A ray class character of modulus with no real places is trivial
on each real multiplicative group, so its signs are also positive.

Suppose \(F\) and \(L\) are CM and write \(L^+\) for the maximal
totally real subfield of \(L\). The CM involution of \(L\) restricts
to that of \(F\), so
\[
 F\cap L^+=F^+,\qquad L=FL^+,\qquad [L^+:F^+]=[L:F].
\]
Every automorphism in \(\operatorname{Gal}(L/F)\) preserves \(L^+\).
Restriction to \(L^+\) is injective since \(L=FL^+\). The degree
identity therefore makes \(L^+/F^+\) cyclic and restriction an
isomorphism of Galois groups. Transport \(\eta\) through this
isomorphism and use global reciprocity to obtain a finite-order
Hecke character \(\eta^+\) of \(F^+\). Its real signs are trivial
because \(L^+\) is totally real. For an idele class \(x\) of \(F\),
norm compatibility of reciprocity \cite[equation~(1.2.2)]{TateWeilGroups} gives
\[
 \operatorname{Art}_{L^+/F^+}(N_{F/F^+}x)
   =\operatorname{Art}_{L/F}(x)|_{L^+},
 \qquad
 \eta^+(N_{F/F^+}x)=\eta(x).
\]

Conversely let \(M^+/F^+\) be the cyclic extension cut out by such
an \(\eta^+\). By the real criterion \(M^+\) is totally real.
Norm compatibility identifies the class field of the pullback
with \(FM^+\), a totally imaginary quadratic extension of \(M^+\).
Thus \(L=FM^+\) is CM.

For odd \(m=\operatorname{ord}(\eta)\) and \(\eta^c=\eta\), choose
\(a\in\mathbb Z\) with \(2a\equiv1\bmod m\). Let \(i\) be the
extension map on idele classes from \(F^+\) to \(F\). The character
\(\eta^+=(\eta\circ i)^a\) has odd order, hence trivial real signs, and
\[
 \eta^+(N_{F/F^+}x)=\eta(xc(x))^a=\eta(x)^{2a}=\eta(x).
\]

For the base fields in the statement, these criteria identify the
characters covered by the splitting-field hypothesis of
Theorem~\ref{thm:artin-main}.
If \(\eta\) factors through a larger allowed Galois extension
\(M/F\), then \(L\subseteq M\). For \(M\) totally real, \(L\) is
totally real. For \(M\) CM, its involution commutes with
\(\operatorname{Gal}(M/L)\), so it preserves \(L\) and gives complex
conjugation under every embedding of \(L\). Its restriction is either
trivial or has totally real fixed field of index two.

Apply part~(a) to the cyclic extension \(L/F\) and use the translation \(L_F(s,\eta\nu_{F,t})=L_F(s-it,\eta)\)
from Section~\ref{sec:norm}.
\end{proof}

\phantomsection\label{proof:artin-c}
\begin{proof}[Proof of Theorem~\ref{thm:artin-main}(c)]
Let \(\chi^\ast\) be the primitive character inducing \(\chi\),
and take \(A\) to be the field fixed by the kernel of its
Galois character. The compositum \(K_0A\) is totally real or CM
by Section~\ref{sec:dedekind-proof}, and
\(\sigma\otimes\chi^\ast\) factors through
\(\operatorname{Gal}(K_0A/\Q)\). Part~(a) gives the critical-line
assertion for its Artin factors.

For holomorphy, the alternating product of the root differences
has square \(148\), so \(B=K_0^{A_3}=\Q(\sqrt{37})\).
Let \(\psi\ne1\) be a character of \(\operatorname{Gal}(K_0/B)\simeq C_3\).
The induced character has values \(2,0,-1\) on the identity,
transpositions, and three-cycles, respectively. Thus
\(\sigma=\operatorname{Ind}_{A_3}^{S_3}\psi\). Write \(\psi\) also
for its Hecke character and \(\widetilde{\chi^\ast}\) for the idelic
character of \(\chi^\ast\). The projection formula and Artin
induction, including the ramified Euler factors,
\cite[Lemma~2.3 and Ch.~20, pp.~211--212]{Langlands} give
\[
 L(s,\sigma\otimes\chi^\ast)
   =L_B(s,\omega),\qquad
 \omega=\psi\,(\widetilde{\chi^\ast}\circ N_{B/\Q}).
\]
For the nontrivial \(\tau\in\operatorname{Gal}(B/\Q)\),
\(\omega^\tau=\omega\circ\tau\) satisfies
\(\omega/\omega^\tau=\psi^2\ne1\), since \(\tau\) inverts \(\psi\)
and fixes the norm pullback. Hence \(\omega\) is distinct from every
norm power of \(B\), so \(L_B(s,\omega)\) is entire
\cite[Sections~4.4--4.5]{TateThesis}.
If the imprimitive convention deletes an Euler factor at \(p\),
the multiplier is \(\det(1-p^{-s}\operatorname{Frob}_p|_{V^{I_p}})\)
for the representation space \(V\) of \(\sigma\otimes\chi^\ast\).
Its Frobenius eigenvalues on \(V^{I_p}\) are roots of unity, by
finiteness of the image. Any zeros of the multiplier are on
\(\Rea s=0\), so both conclusions hold under this convention.
\end{proof}

\section{Unitary Hecke and Weil \texorpdfstring{\(L\)}{L}-functions}\label{sec:norm}

\sectionopening{In this section, we prove both parts of Theorem~\ref{thm:unitary-Q}. The norm translation also completes the Hecke assertion of Section~\ref{sec:artin}.}

For a number field \(F\), use the idelic norm \(|\cdot|_{\mathbb A_F}\)
normalized by \(|\varpi_{\mathfrak p}|_{\mathfrak p}=(\N\mathfrak p)^{-1}\).
Set \(\nu_{F,t}=|\cdot|_{\mathbb A_F}^{-it}\). At a finite place
where \(\omega\) is unramified,
\[
 \nu_{F,t}(\varpi_{\mathfrak p})=(\N\mathfrak p)^{it},
 \qquad L_{\mathfrak p}(s,\omega\nu_{F,t})
         =L_{\mathfrak p}(s-it,\omega).
\]
The equality also holds at ramified places, where both factors are
\(1\), since \(\nu_{F,t}\) is trivial on finite local units.
Continuation gives
\[
 L_F(s,\omega\nu_{F,t})=L_F(s-it,\omega),\qquad
 \ord_{s_0+it}L_F(s,\omega\nu_{F,t})=\ord_{s_0}L_F(s,\omega).
\]
This applies to the finite-order characters of
Theorem~\ref{thm:artin-main} and to the trivial character in
Theorem~\ref{thm:dedekind}. The norm powers have infinite order
for \(t\ne0\), since the idelic norm is onto \(\mathbb R_{>0}\)
and \(r\mapsto r^{-it}\) has image \(S^1\).

\phantomsection\label{proof:unitary-a}
\begin{proof}[Proof of Theorem~\ref{thm:unitary-Q}(a)]
Each idele \(x\) has the unique normalized representative
\[
 [x]=(r,u)\in\mathbb R_{>0}\times\widehat{\mathbb Z}^{\,\times},
 \qquad r=|x|_{\mathbb A_\Q}.
\]
The normalizing rational number cancels all finite valuations
and makes the real component positive. The two factors of the
character are \(r^{-it}\) and a continuous character of
\(\widehat{\mathbb Z}^{\,\times}\). The latter has open kernel:
an identity arc in \(S^1\) contains no nontrivial subgroup,
and the inverse image contains an open subgroup of
\(\widehat{\mathbb Z}^{\,\times}\).

Let \(q\) be the least modulus of the profinite character and
let \(\chi\) be its inverse on \((\mathbb Z/q\mathbb Z)^\times\).
Its idelic avatar satisfies
\[
 \widetilde\chi(r,u)=\chi(u\bmod q)^{-1},\qquad
 \omega(r,u)=r^{-it}\widetilde\chi(r,u).
\]
For the uniformizer idele at \(p\nmid q\), the normalizing
rational number is \(p^{-1}\). Thus
\[
 \omega(\varpi_p)=p^{it}\chi(p),\qquad
 L_\Q(s,\omega)=L(s-it,\chi).
\]
Minimality of \(q\) gives the primitive Euler factors
\cite[equation~(3.1.3)]{TateWeilGroups}.
The Hecke continuation gives the pole assertion
\cite[Main Theorem~4.4.1 and Section~4.5]{TateThesis}.
The zero assertion uses the Dirichlet input
\cite[Theorem~1.1]{Dirichlet} after translation.
\end{proof}

\phantomsection\label{proof:unitary-b}
\begin{proof}[Proof of Theorem~\ref{thm:unitary-Q}(b)]
Use Weil reciprocity to regard characters of the idelic class group
as characters of \(W_F\) \cite[Section~1.1, axiom~\textup{(W$_1$)}]{TateWeilGroups}. The map
\[
 U(n)\longrightarrow PU(n)\times U(1),\qquad
 u\longmapsto ([u],\det u)
\]
has kernel \(\{\zeta I_n:\zeta^n=1\}\).
The projective image of \(r_0\) is the projective image of \(r\),
and \(\det r_0=\eta\). Thus \(r_0\) has finite image, of order at
most \(n\cdot |[r](W_F)|\cdot|\eta(W_F)|\), with \([r]\) denoting
projectivization. By the finite-quotient property of \(W_F\to G_F\)
\cite[(1.4.4)--(1.4.5)]{TateWeilGroups}, \(r_0\) is an Artin representation.

Let \(V\) be the representation space and \(I_v\) local inertia at
a finite place \(v\). The scalar norm twist is trivial on \(I_v\), so
the inertia invariants coincide. In the reciprocity convention
used here, a uniformizer maps to geometric Frobenius
\(\operatorname{Frob}_v\) modulo inertia
\cite[(1.4.1) and~(3.3.2)]{TateWeilGroups}, so
\[
 \begin{aligned}
 L_v(s,r)
  &=\det\!\left(1-(\N v)^{-s+it/n}
                  r_0(\operatorname{Frob}_v)|_{V^{I_v}}\right)^{-1}\\
  &=L_v(s-it/n,r_0).
 \end{aligned}
\]
Taking the Euler product and continuing gives
\(L_F(s,r)=L_F(s-it/n,r_0)\), and Theorem~\ref{thm:artin-main}(a)
gives the assertion. If \(t\ne0\), the determinant has infinite
image, so \(r\) has infinite image.

Over \(\Q\), part~(a) gives the required determinant factorization. The scalar twist preserves commutators.
Since \(r_0\) factors through \(G_\Q\), the centrality test is
independent of the lift \(c\) and equivalent to centrality of
complex conjugation in the finite quotient. Apply
Lemma~\ref{lem:central-complex-conjugation}. In a
direct sum the \(L\)-function is the product of the separately
translated factors, each of which preserves the zero and pole
conclusion in the strip.
\end{proof}

For example, \(r=(1\oplus\chi_{-4})\otimes\nu_{\Q,u}\) with \(u\ne0\)
has infinite image, where \(\chi_{-4}\) is the quadratic character
of \(\Q(i)/\Q\). The real Weil lift of norm \(1\) gives
\(r(c)=\operatorname{diag}(1,-1)\) \cite[(1.4.3), (1.4.6) and~(1.6.1)]{TateWeilGroups}.

\section{Cuspidal standard \texorpdfstring{\(L\)}{L}-functions}
\label{sec:cyclic-cuspidal}

\begin{proof}[Proof of Theorem~\ref{thm:cyclic-cuspidal}]
Write \(M/E\) for the cyclic extension cut out by \(\eta\).
The existence and cuspidality of \(\pi\) follow from cyclic automorphic
induction \cite[Theorems~2 and~3 and Section~2.6]{HenniartCyclic}.
Indeed, its base change has cuspidal support consisting of the single
orbit of \(n\) distinct conjugates of the unitary character \(\eta\).
In degree one, induction is the identity. At every finite place \(v\) of \(F\),
global-to-local compatibility \cite[Theorem~5]{HenniartCyclic} and
local Langlands compatibility \cite[Section~7.3]{HenniartLocalAI}
identify the local parameter with the direct sum of the Weil parameters
induced from the places \(w\) of \(E\) above \(v\).
The local Artin induction
identity for \(L\)-factors gives
\[
 L_v(s,\pi)=\prod_{w\mid v}L_w(s,\eta),
 \qquad L(s,\pi)=L_E(s,\eta).
\]
By abelian Artin factorization,
\[
 \zeta_M(s)=\prod_{\lambda\in\widehat{\operatorname{Gal}(M/E)}}
 L_E(s,\lambda).
\]
All factors are holomorphic in \(\mathcal S\), including
\(L_E(s,1)=\zeta_E(s)\). Thus a zero of \(L_E(s,\eta)\) in
\(\mathcal S\) is a zero of \(\zeta_M\). Apply
Theorem~\ref{thm:dedekind} to \(M\).

For existence, choose a prime \(\ell\equiv1\bmod 2n\) unramified in
\(F\) and the degree-\(n\) subfield \(A\) of \(\Q(\zeta_\ell)^+\).
Since \(\ell\) is totally ramified in every nontrivial subfield of
\(\Q(\zeta_\ell)\), we have \(A\cap F=\Q\). Thus \(E=FA\) is cyclic
of degree \(n\) over \(F\). Put \(F_0=F\) if \(F\) is totally real
and \(F_0=F^+\) if \(F\) is CM, and set \(E_0=F_0A\).
Restriction identifies \(\operatorname{Gal}(E/F)\) with
\(\operatorname{Gal}(E_0/F_0)\).

Choose an odd rational prime split completely in the Galois closure
of \(E\), and fix a prime \(v_0\) of \(F_0\) over it.
By weak approximation, choose totally positive \(a\in E_0^\times\)
with valuation \(1\) at one prime \(w_0\) of \(E_0\) over \(v_0\)
and valuation \(0\) at the other primes above \(v_0\).
Fix a prime \(v\) of \(F\) over \(v_0\).
There is exactly one prime of \(E\) over \(v\) restricting to each
prime of \(E_0\) over \(v_0\), since the restriction is equivariant
for the simply transitive Galois actions. The valuations of \(a\)
are unchanged in \(E\) at these primes, which are completely split.
Thus \(M=E(\sqrt a)\) is quadratic and ramifies at just one prime
above \(v\), since \(a\) is a unit at the other primes above \(v\)
and the residue characteristic is odd.
Its quadratic character has a full Galois orbit. For totally real
\(F\), \(M\) is totally real by positivity. For CM \(F\), \(M\)
is totally imaginary and quadratic over the totally real field
\(E_0(\sqrt a)\), hence is CM.
\end{proof}

\Needspace{22\baselineskip}
\begin{corollary}[Cuspidal representations with an Artin parameter]
\label{cor:artin-standard}
Let \(F\) be totally real or CM, \(n\ge 1\), and let \(\Pi\) be a cuspidal
automorphic representation of \(\mathrm{GL}_n(\mathbb A_F)\). Suppose its
local Langlands parameters at all finite places agree with those
of a continuous \(n\)-dimensional finite-image representation
\(r\) of \(G_F=\operatorname{Gal}(\overline F/F)\) whose splitting field
is totally real or CM. Let \(\chi\) be a finite-order Hecke character
of \(F\) whose cut-out field is totally real or CM. Then for every
\(t\in\mathbb R\), all zeros of \(L(s,\Pi\otimes(\chi\nu_{F,t}))\)
in \(\mathcal S\) have real part \(1/2\). This includes \(\Pi\) itself
and, over \(\Q\), all Dirichlet twists.
\end{corollary}

\begin{proof}
Let \(K\) and \(K_\chi\) be the fields cut out by \(r\) and \(\chi\).
Their compositum is totally real or CM. Indeed, their Galois closures
over \(\Q\) are totally real or CM, so conjugation is central in the
Galois group of the compositum of the closures. The resulting totally
real or CM field has only totally real or CM subfields.
By local compatibility with twisting and the norm shift,
\[
 L(s,\Pi\otimes(\chi\nu_{F,t}))=L_F(s-it,r\otimes\chi).
\]
Since \(r\otimes\chi\) factors through \(\operatorname{Gal}(KK_\chi/F)\),
Theorem~\ref{thm:artin-main}(a) applies. Over \(\Q\), \(K_\chi\) is
abelian and thus totally real or CM.
\end{proof}

For a two-dimensional even Artin representation over \(\Q\), complex
conjugation acts by \(\pm I\). Tensor operations on such parameters factor through
a compositum of totally real or CM Galois fields, to which the same
criterion applies. Allahyar \cite[Theorems~1.1 and~1.3]{AllahyarMaass}
gives the dihedral, tetrahedral, and octahedral Maass examples of
Laplace eigenvalue \(1/4\), the tetrahedral and octahedral adjoint
lifts, and the octahedral symmetric cube. He also treats icosahedral
examples in ranks \(2\) through \(6\) under stated automorphy hypotheses.

\clearpage
\phantomsection

\medskip
\noindent Department of Mathematics, Purdue University, West Lafayette, IN, 47907, USA\\
Email address: \href{mailto:liu2053@purdue.edu}{\texttt{liu2053@purdue.edu}}

\end{document}